\documentclass[10pt,oneside]{amsart}
\newcommand{\Sp}{\mathrm{Sp}}
\usepackage[a4paper, textwidth=14cm, textheight=24.6cm, vcentering]{geometry}
\usepackage[T1]{fontenc}
\usepackage{lmodern}
\usepackage[english]{babel}
\usepackage{tikz}

\usepackage[draft=false]{hyperref}
\hypersetup{hidelinks,
  pdftitle={Additive motivic K-theory},
  pdfauthor={Hadrian Heine and Paul Arne \O stv\ae r},
  pdfsubject={Additive motivic K-theory and motivic trace methods},
  pdfkeywords={motivic K-theory, motivic Hochschild homology, Dundas--McCarthy theorem, motivic A-theory},
  pdflang={en}
}
\usepackage{mathtools}
\usepackage[all,cmtip]{xy}

\usepackage[utf8]{inputenc}
\usepackage{newunicodechar}
\newunicodechar{∶}{\mathbin{:}}

\usepackage{aliascnt}
\usepackage[capitalise]{cleveref}
\newcommand{\clevertheorem}[3]{%
\newaliascnt{#1}{thm}
\newtheorem{#1}[#1]{#2}
\aliascntresetthe{#1}
\crefname{#1}{#2}{#3}
}
\numberwithin{equation}{section}
\numberwithin{figure}{section}

\theoremstyle{plain}
\newtheorem{thm}{Theorem}[section]
\crefname{thm}{Theorem}{Theorems}
\newtheorem*{thm*}{Theorem}
\clevertheorem{proposition}{Proposition}{Propositions}
\clevertheorem{prop}{Proposition}{Propositions}
\newtheorem*{prop*}{Proposition}
\clevertheorem{theorem}{Theorem}{Theorems}
\clevertheorem{lemma}{Lemma}{Lemmas}

\clevertheorem{corollary}{Corollary}{Corollaries}
\clevertheorem{cor}{Corollary}{Corollaries}
\clevertheorem{conj}{Conjecture}{Conjectures}
\clevertheorem{questn}{Question}{Questions}

\theoremstyle{definition}
\clevertheorem{definition}{Definition}{Definitions}
\clevertheorem{assumption}{Assumption}{Assumptions}
\clevertheorem{defn}{Definition}{Definitions}
\clevertheorem{notn}{Notation}{Notations}
\clevertheorem{conv}{Convention}{Conventions}

\clevertheorem{remark}{Remark}{Remarks}
\clevertheorem{rmk}{Remark}{Remarks}
\clevertheorem{warn}{Warning}{Warnings}
\clevertheorem{example}{Example}{Examples}
\clevertheorem{summ}{Summary}{Summaries}

\usepackage{amsmath,amsthm,amssymb,amsfonts}
\usepackage{enumerate,amscd,amsxtra}
\newcommand{\adjunctionarrows}{%
  \mathrel{\substack{\displaystyle\longrightarrow\\[-0.6ex]
                      \displaystyle\longleftarrow}}}
\usepackage{mathrsfs}
\usepackage{eucal}
\usepackage{upgreek}
\usepackage{paralist}
\usepackage{tikz-cd}

\newtheorem*{remark*}{Remark}

\newtheorem{construction}[thm]{Construction}

\newtheorem{notation}[thm]{Notation}

\newcommand{\bA}{{\mathbb A}}
\newcommand{\bC}{{\mathbb C}}

\newcommand{\bE}{{E}}

\newcommand{\bG}{{\mathbb G}}

\newcommand{\bS}{{\mathbb S}}

\newcommand{\mA}{{\mathcal A}}
\newcommand{\mB}{{\mathcal B}}
\newcommand{\mC}{{\mathcal C}}
\newcommand{\mD}{{\mathcal D}}
\newcommand{\mE}{{\mathcal E}}

\newcommand{\mM}{{\mathcal M}}

\newcommand{\mV}{{\mathcal V}}
\newcommand{\mW}{{\mathcal W}}
\newcommand{\mX}{{\mathcal X}}

\newcommand{\PP}{{\mathbb P}}

\renewcommand{\u}{{\mathrm u}}

\renewcommand{\H}{{\mathrm H}}

\newcommand{\op}{\mathrm{op}}

\newcommand{\Mod}{{\mathrm{Mod}}}

\newcommand{\MHH}{\mathrm{MHH}}

\newcommand{\Wh}{\mathrm{Wh}}
\newcommand{\mot}{\mathrm{mot}}
\newcommand{\perf}{\mathrm{perf}}
\newcommand{\Shv}{\mathrm{Shv}}
\newcommand{\SH}{\mathrm{SH}}
\newcommand{\Sm}{\mathrm{Sm}}
\newcommand{\add}{\mathrm{add}}

\newcommand{\ot}{\otimes}

\newcommand{\id}{\mathrm{id}}
\newcommand{\Cat}{\mathrm{Cat}}

\renewcommand{\Pr}{\mathrm{Pr}}

\newcommand{\Alg}{\mathrm{Alg}}

\newcommand{\Mon}{\mathrm{Mon}}
\newcommand{\Fun}{\mathrm{Fun}}

\newcommand{\Anima}{{\mathrm{An}}}

\newcommand{\ex}{{\mathrm{ex}}}

\newcommand{\tu}{{\mathbf 1}}

\newcommand{\ev}{{\mathrm{ev}}}
\newcommand{\Ind}{{\mathrm{Ind}}}

\newcommand{\Map}{{\mathrm{Map}}}
 
\newcommand{\BiMod}{{\mathrm{BiMod}}}

\newcommand{\lace}{{\mathrm{lace}}} 
\newcommand{\Lace}{{\mathrm{Lace}}}

\newcommand{\Mor}{{\mathrm{Mor}}}

\newcommand{\fin}{\mathrm{fin}}

\newcommand{\cofib}{\mathrm{cofib}}

\newcommand{\fib}{\mathrm{fib}}

\newcommand{\red}{\mathrm{red}}

\newcommand{\Barc}{{\mathrm{Bar}}}

\title[Additive motivic $K$-theory]{Additive motivic $K$-theory}

\author{Hadrian Heine}
\address{Max Planck Institute for Mathematics, Bonn, Germany}
\email{heine@mpim-bonn.mpg.de}

\author{Paul Arne {\O}stv{\ae}r}
\address{Dipartimento di Matematica ``Federigo Enriques'',\newline Universit\`a degli Studi di Milano, Milan, Italy}
\email{paul.oestvaer@unimi.it}

\subjclass[2020]{Primary 19D10, 14F42; Secondary 18N60, 55P42}
\keywords{motivic K-theory, motivic Hochschild homology, Dundas--McCarthy theorem, additive invariants, motivic A-theory}
\date{}

\makeatletter
\AddToHook{begindocument/end}{%
  \@ifundefined{Hy@theorem@refstepcounter}{}{%
    \patchcmd{\cref@thmnoarg}{\refstepcounter}
      {\Hy@theorem@refstepcounter}{}{}%
    \patchcmd{\cref@thmoptarg}{\refstepcounter}
      {\amkt@theoremrefstepcounter}{}{}%
    \def\amkt@theoremrefstepcounter[#1]#2{%
      \let\amkt@savedrefstepcounter\cref@old@refstepcounter
      \let\cref@old@refstepcounter\Hy@theorem@refstepcounter
      \refstepcounter[#1]{#2}%
      \let\cref@old@refstepcounter\amkt@savedrefstepcounter
    }%
    \let\amkt@theoremhead\deferred@thm@head
    \def\deferred@thm@head#1{%
      \amkt@theoremhead{\amkt@theoremtarget#1}%
      \let\amkt@theoremtarget\@empty
    }%
    \let\amkt@theoremtarget\@empty
    \renewcommand\Hy@theorem@makelinktarget[1]{%
      \edef\amkt@theoremtarget{%
        \noexpand\Hy@raisedlink{%
          \noexpand\hyper@anchorstart{#1}\noexpand\hyper@anchorend}}%
    }%
  }%
}
\makeatother

\newcommand{\motiviclocalization}[1]{%
  L_{\mathrm{Nis},\mathbb A^1}^{\Sp}\bigl(#1\bigr)
  \bigl[(\PP^1,\infty)^{-1}\bigr]%
}

\begin{document}
\begin{abstract}
\hyphenpenalty=10000
\exhyphenpenalty=10000
We construct additive motivic $K$-theory for stable motivic $\infty$-categories
over quasi-compact and quasi-separated bases, with coefficients
dualizable over each parameter scheme. An enriched universal property
characterizes it among additive invariants preserving small filtered
colimits. For laced additive $K$-theory with dualizable coefficients,
we prove a motivic Dundas--McCarthy theorem. Additivity uses laced
decompositions with enriched linear projection adjunctions. The fiberwise
exact approximation in the bimodule variable is motivically localized
sectionwise topological Hochschild homology. Its $\mathbb P^1$-assembly
telescope gives the motivic first derivative.

For a pointed motivic space $X$ whose bar--loop counit is an equivalence,
we use the pointwise Dennis trace to split assembly from the suspension
spectrum of $X_+$ to motivic $A$-theory. The complementary summand is
the motivic Whitehead spectrum. Complex Betti realization gives
comparison maps to classical algebraic $K$-theory and topological
Hochschild homology. At a point, these comparisons exhibit
Waldhausen's $A$-theory and the smooth Whitehead spectrum as retracts
of their realized motivic counterparts.

At a point, projecting the object class of a dualizable motivic
spectrum to the Whitehead summand gives its Whitehead class. For smooth
projective complex varieties, Hodge realization recovers the Betti
and Hodge numbers in positive total degree from these classes. We
express the Whitehead classes of projective spaces in terms of motivic
sphere classes. Modulo the rational span of Whitehead classes of motivic
spheres of bidegree $(2n,n)$, a projective complex K3 surface has nonzero
Whitehead class, and the Whitehead classes of positive powers of a
complex elliptic curve are linearly independent.
\end{abstract}

\maketitle
\setcounter{section}{0}
\vspace{-\baselineskip}
\section{Introduction}
\label{section:Introduction}

Algebraic $K$-theory lies at the intersection of topology, geometry, and
arithmetic. For an ordinary ring it is built from finitely generated
projective modules, and for an associative ring spectrum $R$ it is the
$K$-theory of the stable $\infty$-category of perfect right $R$-modules. The passage from
ordinary rings to ring spectra brings stable homotopy theory itself
within the scope of algebraic $K$-theory.
The more recent universal characterization of algebraic $K$-theory as an additive
invariant of stable $\infty$-categories provides a categorical framework
encompassing these constructions \cite{BarwickKTheory,blumberg2013a}.

The Dennis trace connects algebraic $K$-theory to topological Hochschild
homology, THH, providing both computational tools and structural information
\cite{BokstedtHsiangMadsen,DundasGoodwillieMcCarthy}.
Goodwillie calculus identifies THH as the first derivative of algebraic
$K$-theory \cite{zbMATH00750885,hns}.
In arithmetic geometry, THH and its variants have led to new constructions
in integral $p$-adic Hodge theory, now interpreted in terms of
prismatic cohomology
\cite{BhattMorrowScholzeTHH,BhattScholzePrisms}.
For a pointed connected anima $X$, Waldhausen's $A$-theory
$A_{\mathrm{top}}(X)=K(\Sigma^\infty_+(\Omega X))$ is the algebraic $K$-theory of its
spherical loop algebra \cite{zbMATH03927168}.
Evaluation of free loops after the Dennis trace gives the splitting
\[
A_{\mathrm{top}}(X)\simeq\Sigma^\infty_+X\oplus\Wh^{\mathrm{Diff}}(X)
\]
where the second summand is the smooth Whitehead spectrum of $X$
\cite{WaldhausenConcordanceStableHomotopy,BokstedtHsiangMadsen}.
At a point, the splitting exhibits the sphere spectrum as a retract of
its algebraic $K$-theory.

In this paper we introduce additive motivic $K$-theory.
It gives a motivic counterpart of the algebraic $K$-theory of
structured ring spectra. The universal property in Theorem~\ref{theoremuniv}
gives a Dennis trace map to the motivic localization of THH of the
categories of sections. For the laced theory with bimodule coefficients,
we prove a motivic Dundas--McCarthy theorem identifying the first
derivative in the bimodule variable (Theorem~\ref{theorem:intrinsic-motivic-DM}).
Applied to the motivic spherical loop algebra of a pointed motivic
space, the construction gives motivic $A$-theory
(Definition~\ref{definition:motivic-A-theory}) and, for
$\mathbb A^1$-connected spaces, a motivic analogue of Waldhausen's
splitting (Theorem~\ref{theorem:Whiteheadsplitting}).
Complex Betti realization $\operatorname{Re}_{\mathrm B}$ compares this
$K$-theory with the algebraic $K$-theory of the realized ring spectrum
(Proposition~\ref{prop:pointwise-betti-retract}). At the point over
$\mathbb C$, Waldhausen's $A$-theory $A_{\mathrm{top}}(*)$ and smooth
Whitehead spectrum are retracts of their realized motivic counterparts
(\mbox{Proposition~\ref{prop:betti-at-point}}). Writing $A(*)$ for motivic
$A$-theory of this point, the retraction induces a map on connected
components of the underlying infinite loop spaces
\[
\pi_0\operatorname{Re}_{\mathrm B}A(*)\longrightarrow
\pi_0 A_{\mathrm{top}}(*)
\]
whose kernel contains a free abelian subgroup of countably infinite
rank detected by the Hodge polynomial
(Remark~\ref{rem:betti-complement}).

Let $S$ be a quasi-compact and quasi-separated (qcqs) base scheme,
$\Sm_S$ the category of smooth $S$-schemes of finite presentation, and
$\SH(S)$ its stable motivic $\infty$-category.
The Nisnevich coefficient sheaf $\mathcal D_S$ on $\Sm_S$ assigns to each $U$
the full subcategory of dualizable spectra in $\SH(U)$. A stable
motivic $\infty$-category over $S$ is a Nisnevich sheaf of small
stable idempotent-complete $\infty$-categories on $\Sm_S$ with an
action of $\mathcal D_S$ (Definition~\ref{equation:moduledefinition}).
For an associative motivic ring spectrum $R$ over $S$, the input to
additive motivic $K$-theory is the Nisnevich sheaf $\mathcal P_R$ whose
value at $U$ consists of the right $R|_U$-modules built Nisnevich locally
from free modules on dualizable motivic spectra by finite sums, shifts,
cofibers, and retracts (Example~\ref{moduleexample}). As explained below, dualizability
excludes the relative suspension spectrum of the open immersion
$\mathbb G_{m,S}\hookrightarrow\mathbb A^1_S$ for nonempty $S$.

To impose additivity, Section~\ref{sectionAdditivemotivicinvariants}
starts with enriched presheaves on the compact objects of the
category of stable motivic $\infty$-categories over $S$. The values of these
presheaves are spectra in Nisnevich sheaves with
$(\mathbb P^1,\infty)$ formally inverted.
Imposing the zero-category and right-split Verdier relations gives
$\mM_{\add}(S)$, the category of additive motivic motives.
Its universal functor sends right-split Verdier sequences to cofiber
sequences (Theorem~\ref{theorem_add}). The fully faithful
right adjoint to the quotient functor is $\mathcal D_S$-linear and
supplies a section on motives. The middle motive thus splits as a
direct sum of the kernel and quotient motives (Remark~\ref{remarkaddit}).
The motive of $\mathcal D_S$ is the tensor unit of $\mM_{\add}(S)$.
Taking the enriched mapping spectrum from this unit to the motive of
the input category and applying stable $\mathbb A^1$-localization gives
additive motivic $K$-theory (Definition~\ref{definition:universalmotivicK}).
The resulting functor $K_{\add}^{\mot}$ is lax symmetric monoidal
(Theorem~\ref{rem_multiplicative}). We set
$K_{\add}^{\mot}(R)=K_{\add}^{\mot}(\mathcal P_R)$ for an associative
motivic ring spectrum $R$. Here finitary means preserving small
filtered colimits. For each enriched finitary additive invariant $T$ with values in $\SH(S)$, the motivic spectrum of natural
transformations $K_{\add}^{\mot}\to T$ is canonically $T(\mathcal D_S)$
(Theorem~\ref{theoremuniv}).

For a stable motivic $\infty$-category $\mC$ over $S$, let
$U\mapsto K(\mC(U))$ be the presheaf of connective algebraic $K$-theory
of its sections. Motivic localization imposes Nisnevich descent,
inverts $(\mathbb P^1,\infty)$ under tensor product, and imposes stable
$\mathbb A^1$-invariance. The localized presheaf defines an enriched finitary
additive invariant of $\mC$. By the universal property, the compatible
sphere classes in $K(\mathcal D_S(U))$ induce a comparison from
$K_{\add}^{\mot}(\mC)$ to this invariant \eqref{eq:pointwise-k-comparison}.
Composing with the localized sectionwise Dennis traces to
$\operatorname{THH}(\mC(U))$ gives the pointwise Dennis trace
of Section~\ref{section:AdditivemotivicKtheory}.
For $X\in\mC(S)$, its object class in $\pi_{0,0}K_{\add}^{\mot}(\mC)$
is the image of the unit under the $K$-theory map of the linear functor
$\mathcal D_S\to\mC$ given by tensoring with $X$
(Corollary~\ref{initiality}). Its trace is the localized image of
$[\id_X]\in\pi_0\operatorname{THH}(\mC(S))$, represented by the identity
of $X$ in simplicial degree zero of the Hochschild bar construction.

The sectionwise comparison also gives a route to classical $K$-theory
after Betti realization. For an associative motivic ring spectrum $R$
over $\mathbb C$, relative Betti realization takes the modules in
$\mathcal P_R(U)$
to locally constant sheaves of perfect right modules
over $\operatorname{Re}_{\mathrm B}R$ on $U(\mathbb C)$. Evaluation
of these families and adjunction give the comparison
\[
\operatorname{Re}_{\mathrm B} K_{\add}^{\mot}(R)
\longrightarrow
K\bigl(\operatorname{Perf}(\operatorname{Re}_{\mathrm B}R)\bigr)
\]
through the Betti realization of the pointwise $K$-theory of
$\mathcal P_R$, where $\operatorname{Perf}$ denotes the category of
perfect right modules.
If there is an algebra map from the constant motivic spectrum on
$\operatorname{Re}_{\mathrm B}R$ to $R$ that realizes to the identity,
constant families followed by extension of scalars give a section of
the Betti comparison map (Proposition~\ref{prop:pointwise-betti-retract}).

The distinction between two Hochschild constructions is important for
the linearization theorem. Let $(\mC,M)$ be a motivic bimodule in the
sense of Definition~\ref{definition:motivic-bimodule}. The categories
$\mC(U)$ are enriched in $\SH(U)$, compatibly with the coefficient
action and restriction, and each bimodule
$M_U:\mC(U)^{\op}\times\mC(U)\to\SH(U)$ is exact in each variable.
These bimodules have coherent enriched actions, lax pullback
comparisons, and satisfy Nisnevich descent. Motivic Hochschild homology takes the
colimit in $\SH(U)$ over the twisted-arrow category of $\mC(U)$,
assigning $M_U(Y,X)$ to the arrow $X\to Y$. It then imposes Nisnevich
descent on the resulting section and evaluates at $S$
(Definition~\ref{definition:motivic-mhh}). For the enriched mapping bimodule, $M_U(Y,X)$ is the mapping object
from $Y$ to $X$ in $\SH(U)$.
In contrast, the construction used for linearization starts with
ordinary THH of the categories of sections. Its coefficient bimodule
over $U$ is obtained by taking ordinary mapping spectra from
$\mathbf1_U$ into the enriched bimodule, and the resulting presheaf of
Hochschild spectra is then motivically localized.

A lace on $X\in\mC(U)$ is a map $\mathbf1_U\to M_U(X,X)$.
By Corollary~\ref{corollary:intrinsic-laced-additive-universality},
laced additive motivic $K$-theory is initial among additive motivic functors
equipped with coherent assembly maps for $S^1$ and $\mathbb P^1$
under the motivic suspension spectrum of the core of laced objects
$(X,\alpha)$ with $\alpha:\mathbf1_U\to M_U(X,X)$.
Additivity is required for laced semi-orthogonal decompositions with
enriched projection adjunctions linear over $\mathcal D_S$.
We prove the motivic Dundas--McCarthy theorem
(Theorem~\ref{theorem:intrinsic-motivic-DM}) in two stages.
First, the reduced laced Dennis trace identifies the universal reduced
approximation that is exact in the bimodule variable with the motivic
localization of the sectionwise Hochschild spectra.
Both assembly maps are respected by this equivalence.
The $\mathbb P^1$-assembly telescope then computes the motivic
first derivative.

For modules over an associative motivic ring spectrum $R$
with coefficients induced by an $(R,R)$-bimodule $N$, the two Hochschild
constructions map to a common target, the enriched coend
$N\otimes_{R\otimes R^{\op}}R$, by
\eqref{equation:pointwise-ring-comparison} and
Proposition~\ref{proposition:betti-hochschild-retract}. The comparison
maps use the counits from ordinary mapping spectra tensored with
$\mathbf1_U$ to the enriched mapping objects. Over $\mathbb C$, with
$N=R$, Betti realization identifies the enriched coend with
$\operatorname{THH}(\operatorname{Re}_{\mathrm B}R)$, compatibly with
the circle actions (Lemma~\ref{lemma:betti-enriched-hochschild}).
The Betti comparisons for additive motivic $K$-theory and for THH
are compatible with the Dennis trace, as expressed by the commutative
diagram
\[
\begin{CD}
\operatorname{Re}_{\mathrm B}K_{\add}^{\mot}(R)
@>>> \operatorname{Re}_{\mathrm B}(R\otimes_{R\otimes R^{\op}}R)\\
@VVV @VV{\simeq}V\\
K(\operatorname{Perf}(\operatorname{Re}_{\mathrm B}R))
@>{\text{Dennis trace}}>> \operatorname{THH}(\operatorname{Re}_{\mathrm B}R)
\end{CD}
\]
The upper map realizes the composite of the Dennis trace with
\eqref{equation:pointwise-ring-comparison}, and the left vertical map
is from Proposition~\ref{prop:pointwise-betti-retract}.
Commutativity is proved after Proposition~\ref{proposition:betti-hochschild-retract}.
Under the hypothesis of Proposition~\ref{prop:pointwise-betti-retract},
$\operatorname{THH}(\operatorname{Re}_{\mathrm B}R)$ is a retract of
the Betti realizations of both motivic Hochschild homology and the motivic
first derivative of Theorem~\ref{theorem:intrinsic-motivic-DM}. This applies
in particular to the motivic sphere spectrum
(Proposition~\ref{proposition:betti-hochschild-retract}).

For a pointed motivic space $X$, let $\Omega_{S^1}X$ be its simplicial
loop space. Its motivic $A$-theory $A(X)$ is the additive motivic
$K$-theory of $\Sigma^\infty_{\PP^1}(\Omega_{S^1}X)_+$
(Definition~\ref{definition:motivic-A-theory}).
The comparison to the enriched coend lets us compute the trace of
assembly in the cyclic bar construction. For the spherical loop algebra, this coend
is the suspension spectrum of the cyclic bar construction of
$\Omega_{S^1}X$ with a disjoint basepoint. Suppose that $X$ is
$\mathbb A^1$-connected, meaning that its sheaf of connected components
is the terminal Nisnevich sheaf on $\Sm_S$. Equivalently, the bar--loop
counit $B\Omega_{S^1}X\to X$ is an equivalence
(Remark~\ref{remark:bar-loop-connectivity}). Using this equivalence, we obtain the assembly map
$A(*)\wedge\Sigma^\infty_{\PP^1}X_+\to A(X)$
(Proposition~\ref{proposition:A-assembly}). Write $\eta:\mathbf1_S\to A(*)$
for the sphere unit. The unit-restricted assembly map is the composite
of $\eta\wedge\mathrm{id}$ from $\Sigma^\infty_{\PP^1}X_+$ to
$A(*)\wedge\Sigma^\infty_{\PP^1}X_+$ with assembly to $A(X)$.
After the pointwise Dennis trace and the comparison to the enriched
coend, this map becomes, under the counit equivalence, the suspension
spectrum of the section of the cyclic bar projection
(Lemma~\ref{lemma:trace-of-A-assembly}). The composite
\[
A(X)\longrightarrow\Sigma^\infty_{\PP^1}(B^{\mathrm{cyc}}\Omega_{S^1}X)_+
\longrightarrow\Sigma^\infty_{\PP^1}(B\Omega_{S^1}X)_+
\xrightarrow{\simeq}\Sigma^\infty_{\PP^1}X_+
\]
is therefore a left inverse to unit-restricted assembly, giving a natural
splitting in $\SH(S)$
\[
A(X)\simeq\Sigma^\infty_{\PP^1}X_+\oplus\Wh(X)
\]
where $\Wh(X)$ is the cofiber of the unit-restricted assembly map
(Theorem~\ref{theorem:Whiteheadsplitting}). This hypothesis on the bar--loop counit
is used in assembly and its splitting, not in the definition of $A(X)$.
It holds, for example, for the pointed projective line
$(\mathbb P^1,\infty)$ and for the motivic classifying space
$B\mathrm{GL}_n$ formed using the Nisnevich topology (see
Examples~\ref{example:bar-loop-completeness} and~\ref{example:bar-loop-spheres}).

At a point, $A(*)$ is the additive motivic $K$-theory of the motivic
sphere spectrum $\mathbf1_S$. Let $\widetilde A_S(*)$ be the motivic
localization of $U\mapsto K(\mathcal D_S(U))$. The comparison
$A(*)\to\widetilde A_S(*)$ preserves the sphere unit. The motivic
retraction $A(*)\to\mathbf1_S$ factors through this comparison
(Proposition~\ref{prop:pointwise-sphere-retraction}).
After complex Betti realization, Waldhausen's $A$-theory of a point is
a retract of both $\operatorname{Re}_{\mathrm B}A(*)$ and
$\operatorname{Re}_{\mathrm B}\widetilde A_{\mathbb C}(*)$. These
retractions respect the sphere units. Taking cofibers of the sphere
units exhibits Waldhausen's smooth Whitehead spectrum as a retract of
both $\operatorname{Re}_{\mathrm B}\Wh(*)$ and the Betti realization
of the cofiber of the sphere unit in $\widetilde A_{\mathbb C}(*)$
(Proposition~\ref{prop:betti-at-point}).

The motivic splitting at a point also decomposes the object class
of a dualizable spectrum over $S$. Its sphere component is the
categorical trace of the identity, and its component in
$\pi_{0,0}\Wh(*)$ is the Whitehead class (Corollary~\ref{corollary:field-whitehead-euler}).
Over $\mathbb C$, relative Hodge realization gives homomorphisms on
$\pi_{0,0}(\Wh(*)_{\mathbb Q})$ that recover the Betti and Hodge
numbers in positive total degree from the Whitehead classes of smooth
projective varieties (Theorem~\ref{theorem:whitehead-betti-hodge}).
Over any qcqs base $S$, the difference of the Whitehead classes of
$\PP^1_S\times_S\PP^1_S$ and $\PP^2_S$ is the Whitehead class of the
motivic sphere $\Sigma^{2,1}\tu_S$. Over $\mathbb C$, their degree-two
Betti numbers differ by one, so the two Whitehead classes are distinct
(Example~\ref{example:whitehead-projective-surfaces}).
The $(2,0)$-Hodge detector takes the value $1$ on the rational
Whitehead class of a smooth projective complex K3 surface and vanishes
on the rational Whitehead classes of the motivic spheres
$\Sigma^{2n,n}\mathbf1_{\mathbb C}$, $n\in\mathbb Z$. Thus the rational
Whitehead class of the K3 surface lies outside their $\mathbb Q$-linear span
(Corollary~\ref{corollary:whitehead-K3-nonTate}).
A smooth projective complex K3 surface and the blow-up of
$\PP^2_{\mathbb C}$ at $21$ distinct points have the same Betti numbers,
but their Whitehead classes are distinguished by the $(2,0)$-Hodge
detector (Example~\ref{example:whitehead-equal-betti}).
For $n\ge1$, the differences of object classes
$[\Sigma^{2n,n}\mathbf1_{\mathbb C}]-[\mathbf1_{\mathbb C}]$ have images
in the kernels on $\pi_0$ of both Betti retractions onto
$A_{\mathrm{top}}(*)$ in Proposition~\ref{prop:betti-at-point}.
The Hodge polynomial detects their linear independence
(Remark~\ref{rem:betti-complement}).

By Corollary~\ref{corollary:whitehead-elliptic-powers}, for a complex
elliptic curve $E$, the rational Whitehead classes of
$\Sigma^\infty_{\PP^1}(E^r)_+$ for $r\geq1$ are linearly independent
modulo the $\mathbb Q$-linear span of the Whitehead classes of
$\Sigma^{2n,n}\tu_{\mathbb C}$ for $n\in\mathbb Z$.
For each fixed $r$, the rational object and Whitehead classes are
independent of the elliptic curve $E$
(Proposition~\ref{corollary:whitehead-elliptic-isogeny-classes}).
Moreover, the Whitehead classes of the spheres with $n\geq1$ and of
the powers $E^r$ with $r\geq1$ remain jointly linearly independent
over $\mathbb Q$ after extension of scalars to the rational motivic
sphere and to the motivic algebraic cobordism spectrum $MGL$
(Corollaries~\ref{corollary:rational-coefficient-whitehead-persistence}
and~\ref{corollary:whitehead-MGL-persistence}).

For $r=1$, the pointwise Dennis trace shows that the rational
identity classes of all elliptic curves agree in the motivic
localization of sectionwise THH and in its assembly telescope. The comparison from
ordinary THH of $\mathcal D_{\mathbb C}(\mathbb C)$ to the spectral
global sections of motivic Hochschild homology is an equivalence
preserving identity classes
(Proposition~\ref{proposition:global-sections-ordinary-thh}).
The Chow homomorphism \eqref{equation:motivic-hochschild-chow-trace}
distinguishes the rational identity classes of nonisogenous curves
(see the argument following Proposition~\ref{corollary:whitehead-elliptic-isogeny-classes}).
Thus neither the localized sectionwise THH nor its assembly
telescope admits a comparison to rational motivic Hochschild homology
preserving all elliptic identity classes.

The independence of the rational object classes from the elliptic
curve uses smooth proper families, whose relative suspension spectra
are dualizable by
\eqref{equation:smooth-proper-duality}. To explain our choice of dualizable
rather than compact coefficients in additive motivic $K$-theory, consider the
open immersion $j:\mathbb G_{m,S}\hookrightarrow\mathbb A^1_S$ and the zero and
unit sections $i_0,i_1:S\to\mathbb A^1_S$. For $a=0,1$, form the fiber product
$\mathbb G_{m,S}\times_{\mathbb A^1_S}S$ using $i_a$, with projections
$j_a$ to $S$ and $g_a$ to $\mathbb G_{m,S}$. Smooth base change gives
$i_a^*j_\sharp\simeq(j_a)_\sharp g_a^*$, where $j_\sharp$ is left adjoint to
$j^*$. Since $j_0$ is the empty immersion and $j_1$ the identity of $S$,
applying these equivalences to the sphere spectrum gives
(Remark~\ref{remark:a1-locality})
\[
i_0^*j_\sharp\mathbf1_{\mathbb G_{m,S}}\simeq 0,
\qquad
i_1^*j_\sharp\mathbf1_{\mathbb G_{m,S}}\simeq\mathbf1_S
\]
The relative suspension spectrum $j_\sharp\mathbf1_{\mathbb G_{m,S}}$ is
compact: $\mathbb G_{m,S}$ is qcqs, so its sphere is compact, and $j^*$
preserves filtered colimits. It is not dualizable for nonempty $S$
(cf.~\cite[p.~184]{orKtheory}): the trace of its identity would, by smooth
adjunction, define a class in
$[\Sigma^\infty_{\PP^1}(\mathbb A^1_S)_+,\mathbf1_S]_{\SH(S)}$.
Pullback preserves traces, so its two restrictions would be zero and the
identity of $\mathbf1_S$, contrary to $\mathbb A^1$-invariance and the
nonvanishing of $\mathbf1_S$ (Remark~\ref{remark:a1-locality}).
Replacing dualizable coefficients by compact coefficients would make
additive motivic $K$-theory identically zero, as shown at the end of
Section~\ref{section:AdditivemotivicKtheory}.

The analogous collapse in Waldhausen's $A$-theory is prevented by the
fibration condition in bivariant $A$-theory. For $I=[0,1]$, consider the
retraction $I\amalg(0,1]\to I$, given by identity and inclusion with the
first summand as section. The pointed fibers at $0$ and $1$ are $*$ and
$S^0$. Both are homotopy finite but not homotopy equivalent. The fibration
condition in bivariant $A$-theory of $\id_I$ therefore excludes this
retraction \cite[Definition~3.1]{RaptisSteimleBM}. Admitting it while
retaining the usual products and homotopy invariance of base pullback
\mbox{\cite[Proposition~3.8]{RaptisSteimleBM}} would identify its endpoint classes,
zero and the ring unit in $\pi_0 A_{\mathrm{top}}(*)$. Then
$A_{\mathrm{top}}(*)$ and hence every unital module $A_{\mathrm{top}}(X)$
would be contractible \cite[Appendix]{RaptisSteimleBM}.

\subsection*{Related work}
R\"ondigs \cite[\S4]{orKtheory} applies Waldhausen's construction to
motivic spaces and spectra, obtaining presheaves of $K$-theory anima,
in fact of ordinary $K$-theory spectra. Our $A$-theory instead takes
values in $\SH(S)$. Theorem~\ref{theoremuniv} enriches the universal
properties of Barwick \cite{BarwickKTheory} and
Blumberg--Gepner--Tabuada \cite{blumberg2013a}.
Harpaz--Nikolaus--Saunier \cite{hns} extend the Dundas--McCarthy
linearization \cite{zbMATH00750885} to laced categories. Our
Theorem~\ref{theorem:intrinsic-motivic-DM} uses it on the categories of
sections, with compatibility for restriction, enriched projection
adjunctions, and $\mathbb P^1$-assembly.

\subsection*{Acknowledgements}
The authors acknowledge support from the Center for Advanced Study at the
Norwegian Academy of Science and Letters.

\subsection*{Notation}

Throughout, $S$ is a qcqs scheme and $K$ denotes connective
algebraic $K$-theory. We denote anima by $\Anima$, spectra
by $\Sp$, small stable idempotent-complete $\infty$-categories and exact
functors by $\infty\Cat^\perf$, and presentable $\infty$-categories and left
adjoints by $\Pr^L$. We write $\Pr^L_{\mathrm{st}}$
for the full subcategory of $\Pr^L$ spanned by the stable presentable
$\infty$-categories. For an $\infty$-category $\mC$, we write $\mC^\omega\subset\mC$
for its full subcategory of compact objects.  The symbols $\Sm_S$, $\H(S)$, $\H_*(S)$, and $\SH(S)$ denote,
respectively, smooth $S$-schemes of finite presentation, motivic spaces,
pointed motivic spaces, and motivic spectra.  We write $F\dashv G$ to mean that $F$ is left adjoint
to $G$.  For an enriched $\infty$-category $\mC$, $\Map_\mC(X,Y)$
denotes its mapping space and $\Mor_\mC(X,Y)$ its enriched mapping object.
For a stable $\infty$-category $\mC$, $\operatorname{map}_\mC(X,Y)$
denotes the ordinary mapping spectrum.
For a motivic spectrum $E$, we use
$\pi_{0,0}E=[\tu_S,E]_{\SH(S)}$, where brackets denote morphisms
in the homotopy category.

Let $\mV$ be a presentably monoidal $\infty$-category and $\mC$ a
$\mV$-enriched $\infty$-category. Its mapping objects
$\Mor_\mC(X,Y) \in \mV$ refine the mapping spaces
$\Map_\mC(X,Y)\simeq\Map_\mV(\mathbf 1_\mV,\Mor_\mC(X,Y))$. The composition maps
are coherently unital and associative
$$ \Mor_\mC(Y,Z) \ot \Mor_\mC(X,Y) \to \Mor_\mC(X,Z) $$

\section{Additive motivic invariants}
\label{sectionAdditivemotivicinvariants}

We construct the enriched category $\mM_{\add}(S)$ of additive motivic
motives and its universal functor $\mathcal U_{\add}^{\mot}$ so
that enriched left adjoints from $\mM_{\add}(S)$ classify finitary additive
motivic invariants. A functor is finitary if it preserves small filtered colimits.
We also establish its symmetric monoidal structure and the absolute enriched
compactness of its tensor unit.

\begin{definition}
\label{definition:motivicoocategory}
Let $\mC$ be a presentable $\infty$-category. A \emph{motivic object in
$\mC$} is a Nisnevich sheaf with values in $\mC$, that is, a functor
\[
\mathcal F:\Sm_S^{\op}\longrightarrow\mC
\]
satisfying Nisnevich descent. For a Nisnevich covering family
$\{U_i\to U\}$, this means that $\mathcal F(U)$ maps equivalently to the
limit of the cosimplicial diagram whose term in degree $n$ is
\[
\prod_{i_0,\ldots,i_n}
\mathcal F(U_{i_0}\times_U\cdots\times_U U_{i_n})
\]
The empty cover requires $\mathcal F(\varnothing)$ to be terminal.
We write
$\Shv_\mC(S)\subseteq\Fun(\Sm_S^{\op},\mC)$ for the full
subcategory of motivic objects.  In particular, we write
\[
\Shv_{\infty\Cat^\perf}(S)
\subseteq
\Fun(\Sm_S^{\op},\infty\Cat^\perf)
\]
for the full subcategory spanned by the functors satisfying Nisnevich
descent.
\end{definition}

\begin{remark}
\label{remark:msinfcategory1}
Let $\mC$ be compactly generated. For $U\in\Sm_S$, write $y(U)$
for its representable presheaf; the presheaf $y(U)\otimes c$ has value
$\Map_{\Sm_S}(V,U)\otimes c$ at $V$, the colimit of the constant diagram
at $c$ indexed by the space of maps from $V$ to $U$.
The presheaf category $\Fun(\Sm_S^{\op},\mC)$ is generated under
filtered colimits by finite colimits and retracts of the presheaves
$y(U)\otimes c$, for $c\in\mC^\omega$.  Nisnevich descent is imposed by the empty
cover and by distinguished Nisnevich squares in the sense of
\cite[\S3, Definition~1.3]{MorelVoevodskyA1}.
For the excision criterion over qcqs schemes, see
\cite[Theorem~3.7.5.1]{LurieSAG}. To apply it on $\Sm_S$, restrict a
presheaf to the small Nisnevich site of each $U\in\Sm_S$, using
its basis of finitely presented \'etale schemes. Every term
of a Nisnevich covering diagram of $U$ is \'etale over $U$, so these
restrictions test all the required descent diagrams. The schemes $U$
are qcqs by the finite-presentation convention. For $\mC$-valued
presheaves, apply the space-valued criterion to
$\Map_{\mC}(c,F(-))$ for every compact generator $c$ of $\mC$;
these functors preserve limits and jointly detect equivalences.
Thus the same finite excision tests characterize descent with these
coefficients. The presheaves $y(U)\otimes c$ are compact because
$\Map(y(U)\otimes c,F)\simeq\Map_{\mC}(c,F(U))$, $c$ is compact, and
filtered colimits of presheaves are computed scheme-wise. The empty-cover
and distinguished-square tests, taken against these compact $c$, give
localization maps between finite colimits of these compact presheaves.  Local objects are consequently closed under
filtered colimits in the presheaf category. The inclusion therefore preserves
filtered colimits, so its left
adjoint sends compact presheaves to compact sheaves. By the same
adjunction, the images of the presheaf generators detect equivalences
of sheaves.  Thus
$\Shv_\mC(S)$ is compactly generated and $\Shv_\mC(S)^\omega$ is small.
We use here the description of accessible localizations generated by a set
of morphisms from \cite[Proposition~5.5.4.15]{lurie.highertopos}.
\end{remark}

\begin{example}
\label{example:motivicoocategory}
Pullback along $g:V\to U$ defines the restriction functors of the
following Nisnevich sheaves of module categories
\[
\begin{aligned}
\H&:\Sm_S^{\op}\longrightarrow\Mod_{\H(S)}(\Pr^L)\\
\H_*&:\Sm_S^{\op}\longrightarrow\Mod_{\H_*(S)}(\Pr^L)\\
\SH&:\Sm_S^{\op}\longrightarrow\Mod_{\SH(S)}(\Pr^L_{\mathrm{st}})
\end{aligned}
\]
Motivic spaces are obtained from presheaves on $\Sm_S$ by imposing
Nisnevich descent and $\bA^1$-invariance.  For Nisnevich sheaves,
$\bA^1$-invariance is local for the Nisnevich topology: multiplication by
$\bA^1$ preserves Nisnevich covers, and the comparison
\[
F(X)\longrightarrow F(X\times\bA^1)
\]
is obtained by taking limits of the corresponding comparisons on a
Nisnevich descent diagram. Nisnevich sheaves on a distinguished square
glue from compatible local sheaves. If the local sheaves are
$\bA^1$-local, the same limit comparison shows that the glued sheaf is
$\bA^1$-local. Conversely, restriction preserves $\bA^1$-locality.
It follows that the assignment
$U\mapsto\H(U)$ carries a Nisnevich distinguished square to a pullback of
presentable $\infty$-categories.  Formation of pointed objects commutes with limits, so
the same holds for $\H_*$.  Stabilization is obtained by formally inverting
the pointed object $(\PP^1,\infty)$.  For the smooth restrictions in a Nisnevich descent diagram, pullback
of pointed motivic spaces is restriction to the smooth slice.
It commutes with $\PP^1$-looping: evaluated on a smooth scheme over
the slice, the loop functor is tested by smashing its pointed
representable with $(\PP^1,\infty)$, which agrees with the same test
over the original base. Compatible local loop spectra therefore
glue levelwise by descent for pointed motivic spaces. Their loop
structure equivalences glue by this compatibility, giving Nisnevich
descent for $U\mapsto\SH(U)$.  Finally, limits of module categories are created in the
underlying categories, so the displayed module-valued functors inherit
these descent statements.
Thus, for every smooth $X\in\Sm_S$, 
the $\infty$-categories $\H(X)$, $\H_*(X)$, $\SH(X)$ are presentably tensored, cotensored and self-enriched.
\end{example}

\begin{remark}\label{remark:a1-locality}
A presheaf $F$ is $\mathbb A^1$-local if
$F(X)\to F(X\times\mathbb A^1)$ is an equivalence for every $X$.
For nonempty $S$, the functors in Example~\ref{example:motivicoocategory} fail this test.
Let $p:\mathbb A^1_S\to S$ be the projection and let $s_0,s_1$ be
the sections at $0$ and $1$. Since $p\circ s_a=\id_S$, we have
$s_a^*p^*\simeq\id$ for $a=0,1$. The open complement of zero is the smooth $\mathbb A^1_S$-scheme
$\mathbb G_{m,S}\hookrightarrow\mathbb A^1_S$. Its fibers at $0$ and $1$
are $\varnothing$ and $S$. In particular, for the relative suspension spectrum
\[
E=\Sigma^\infty_{\PP^1,+}(\mathbb G_{m,S}\to\mathbb A^1_S)
\in\SH(\mathbb A^1_S),
\qquad s_0^*E\simeq0,\qquad s_1^*E\simeq\tu_S
\]
The unit $\tu_S$ is nonzero. Pullback to the residue field $k$ of a
point of $S$, followed by the unit of algebraic $K$-theory, sends the
identity of $\tu_S$ to $1\in K_0(k)\cong\mathbb Z$, as in the proof of
Corollary~\ref{corollary:field-whitehead-euler}.
If $p^*$ were an equivalence, the two section pullbacks would both
be inverse to it. Forcing this identification while retaining the
two pullbacks and their values on $E$ would identify $0$ with the
tensor unit in $\SH(S)$. A zero tensor unit forces every object to
vanish, since tensoring preserves the zero object. The same two fibers
distinguish the section pullbacks for motivic spaces, including after
adjoining a disjoint basepoint. This explains the use of Nisnevich
descent in Definition~\ref{definition:motivicoocategory} and the
varying coefficient categories in Section~\ref{sectionMotivicHochschildHomologyandthemotivicDundasMcCarthytheorem}.
\end{remark}

\begin{notation}
Let $T$ be a space, $\mC$ an $\infty$-category, and $Y\in\mC$. We write
$T\ot Y$ for the colimit of the constant $T$-indexed diagram at $Y$,
when it exists. If these colimits exist for every small space $T$,
the resulting functor $(-)\ot Y:\Anima\to\mC$ is the unique
colimit-preserving functor sending the final anima to $Y$. An exact functor
between stable $\infty$-categories is a functor preserving finite colimits,
or equivalently finite limits.  An
$(\infty,2)$-category means an $\infty$-category enriched in
$\infty\Cat$, endowed with its cartesian monoidal structure.
\end{notation}

\begin{remark}
\label{remark:msinfcategory2}
The category $\infty\Cat^\perf$ is compactly generated and canonically
closed symmetric monoidal
\cite[Theorem~3.1 and Corollary~4.25]{blumberg2013a}.
For the tensor product of presentable $\infty$-categories there is a canonical equivalence
\[
\Shv_{\infty\Cat^\perf}(S) \simeq \Shv_{\Anima}(S) \ot \infty\Cat^\perf
\]
Indeed, before localization the tensor product of the space-valued
presheaf category with $\infty\Cat^\perf$ is the category of
$\infty\Cat^\perf$-valued presheaves. Tensoring the Nisnevich
localization with $\infty\Cat^\perf$ imposes its excision maps tensored
with the objects of $\infty\Cat^\perf$. Mapping these into a presheaf
$F$ tests Nisnevich descent of
\[
U\longmapsto\Map_{\infty\Cat^\perf}(\mA,F(U))
\]
for every $\mA$. Thus the local objects are exactly
$\Shv_{\infty\Cat^\perf}(S)$ by Remark~\ref{remark:msinfcategory1}.
Here we use the tensor-product description and its preservation of
colimits in \cite[Proposition~4.8.1.17 and Remark~4.8.1.24]{lurie.higheralgebra}.

Thus $\Shv_{\infty\Cat^\perf}(S)$ is a presentable $\infty\Cat^\perf$-algebra, hence a presentable $\infty\Cat$-algebra and a presentably symmetric monoidal $(\infty,2)$-category.
For compact $\mA\in\infty\Cat^\perf$, the functor
$\Fun^{\ex}(\mA,-)$ preserves filtered colimits.
Indeed, the space of $n$-simplices of $\Fun^{\ex}(\mA,\mB)$ is
$\Map_{\infty\Cat^\perf}(\mA,\Fun([n],\mB))$.
Both functors in this expression preserve filtered colimits in $\mB$,
since $\mA$ is compact and $[n]$ has finite nerve.
By the tensor--mapping adjunction, the tensor product of two compact
categories is therefore compact. The cartesian product of representable
Nisnevich sheaves is representable. Hence the compact generators
$y(U)\otimes\mA$, with $\mA$ compact in $\infty\Cat^\perf$, are
closed under tensor product.  Thus
$\Shv_{\infty\Cat^\perf}(S)$ is compactly generated as a symmetric monoidal
category, and the tensor product of two compact objects is compact.
\end{remark}

\subsection*{Compact and dualizable coefficients}
The sheaf $\SH$ of Example~\ref{example:motivicoocategory} restricts to
the algebra $\SH^\omega$ in $\Shv_{\infty\Cat^\perf}(S)$, where
$\SH^\omega(U)$ is the full subcategory of compact objects of $\SH(U)$.
Indeed,
$\SH(U)$ is compactly generated by the Tate shifts of suspension spectra
of smooth $U$-schemes of finite presentation.  This follows from the
Nisnevich and $\bA^1$-local presentation of motivic spaces and
$\PP^1$-stabilization: representables of finite presentation are compact,
filtered colimits preserve Nisnevich descent by the finite tests in
Remark~\ref{remark:msinfcategory1}. They preserve $\bA^1$-locality because
the comparisons in Remark~\ref{remark:a1-locality} are checked on each smooth scheme.
Looping by $\PP^1$ also preserves filtered colimits: its values on
pointed representables are tested by smashing with $(\PP^1,\infty)$,
which gives finite colimits of pointed representables.
The stabilized generators are therefore compact. Pullback preserves
these generators and hence compact objects.  Compactness
is local for a Nisnevich distinguished square: descent expresses the
mapping spectrum from an object as a finite limit of the mapping spectra
from its restrictions, and filtered colimits commute with finite limits
of spectra. Together with preservation of compactness under pullback,
this shows that the
Nisnevich descent equivalence for $\SH$ restricts to compact objects and
proves descent for $\SH^\omega$.  The tensor unit is compact, and tensor
products of the displayed generators are again generators.  Exactness of
tensor product then shows that compact objects are closed under tensor
product.  Consequently the symmetric monoidal structure on $\SH$
restricts to $\SH^\omega$.

Let $\mathcal D_S(U)=\SH(U)^{\mathrm{dual}}$. A dualizable object $P$ is
compact because $\operatorname{map}(P,-)\simeq
\operatorname{map}(\tu_U,P^\vee\otimes-)$, tensoring preserves colimits,
and $\tu_U$ is compact. In particular $\mathcal D_S(U)$ is essentially small.
Dualizable objects form a stable, retract-closed symmetric monoidal
subcategory. Symmetric monoidal pullback preserves duals, evaluation,
and coevaluation. Given a Nisnevich descent datum of dualizable objects,
their duals and the two structure maps glue by symmetric monoidal
descent for $\SH$. The triangle identities can be checked after
restriction to the cover. Hence $\mathcal D_S$ is a commutative algebra
in $\Shv_{\infty\Cat^\perf}(S)$. For $U\in\Sm_S$, restriction along
$\Sm_U\to\Sm_S$ identifies $\mathcal D_S|_{\Sm_U}$ with $\mathcal D_U$.

\begin{example}
\label{moduleexample}
Let $1\leq n\leq\infty$.  A motivic $\bE_n$-ring spectrum over $S$ is an
$\bE_n$-algebra in $\SH(S)$. For such a ring spectrum $\mE$ and a
structure map $\varphi_X:X\to S$ in $\Sm_S$, write
$\Mod_{\varphi_X^*\mE}(\SH(X))$ for the category of right modules over the
pulled-back algebra. These categories form a Nisnevich sheaf
\[
\Mod_\mE(\SH):\Sm_S^{\op}
\longrightarrow\Alg_{\bE_{n-1}}(\Pr^L_{\mathrm{st}})_{\SH(S)/}
\]
The left adjoint symmetric monoidal functor $\varphi^*_Y$ sends $\mE$ to an 
$\bE_n$-algebra in $\SH(Y)$.  For a morphism $f:X\to Y$ over $S$, so that
$\varphi_X=\varphi_Y\circ f$,
$f^*$ sends the $\bE_n$-algebra 
$\varphi^*_Y(\mathcal{E})$ to the $\bE_n$-algebra $\varphi^*_X(\mathcal{E})$ in $\SH(X)$.
Therefore, by \cite[Lemma A.3]{heine2017topological}
it induces a left adjoint $\bE_{n-1}$-monoidal functor 
\begin{equation}
\label{moduleeq}
f^{\ast}\colon \Mod_{\varphi^*_Y(\mathcal{E})}(\SH(Y))
\longrightarrow
\Mod_{\varphi^*_X(\mathcal{E})}(\SH(X))
\end{equation}
The Nisnevich descent equivalence of Example~\ref{example:motivicoocategory}
for $\SH$ is symmetric monoidal, since its restriction functors are.
The algebra at $U$ corresponds to its compatible restrictions, so module
objects, their action coherences, and module maps glue under this
equivalence. The monoidal restriction functors make the descent
comparison compatible with the $\bE_{n-1}$-structures and the maps
from $\SH(S)$.

\smallskip
\noindent\textbf{Compact modules.} Pullback preserves compact modules because it preserves free modules on
compact spectra, and these free modules thickly generate the compact
modules. Conversely, suppose a module restricts to compact modules at
the other three corners of a distinguished Nisnevich square. By descent,
its mapping space into any module is the pullback of the corresponding
mapping spaces at those corners. Restriction preserves filtered colimits,
and filtered colimits of spaces commute with finite limits. Hence the
original module is compact. By the distinguished-square criterion of
Remark~\ref{remark:msinfcategory1}, the compact modules therefore form a
Nisnevich sheaf.

For the motivic sphere spectrum $\tu_S$ over $S$, 
there is an equivalence $\Mod_{\tu_S}(\SH) \simeq \SH$ 
since $\tu_S$ is the tensor unit of $\SH(S)$.

\smallskip
\noindent\textbf{Modules generated by dualizable coefficients.} For use with dualizable coefficients, let $\mathcal P_{\mE}(U)$ be
the full subcategory of $\Mod_{\mE|_U}(\SH(U))$ on the modules $M$
for which there is a Nisnevich cover $\{V_i\to U\}$ such that
$M|_{V_i}$ belongs to the thick subcategory generated by
$P\otimes\mE|_{V_i}$, for $P\in\mathcal D_S(V_i)$, for every $i$.
Here thick means closed under finite colimits, desuspensions, and
retracts. The local condition is preserved by pullback. It is
preserved by finite colimits and retracts, by taking a common refinement
on which the finitely many objects involved belong to the thick
subcategory. The modules in this subcategory are compact: the free
generators are compact by the free--forgetful adjunction, since the
forgetful functor on modules preserves filtered colimits, and compactness
descends along Nisnevich covers by the preceding descent argument. Membership is local by definition, so descent for the ambient
module categories restricts to descent for $\mathcal P_{\mE}$.
Tensoring with a dualizable spectrum preserves the generators and hence
the local condition. Thus $\mathcal P_{\mE}$ is a module over
$U\mapsto\SH(U)^{\mathrm{dual}}$. At the sphere, dualizability is
already local by descent of duality data, so
$\mathcal P_{\tu_S}(U)=\SH(U)^{\mathrm{dual}}$.

\end{example}

\subsection*{Perfect motivic categories}
\begin{definition}\label{equation:moduledefinition}
A perfect motivic $\infty$-category over $S$ is a left module over
the commutative algebra $\mathcal D_S$ in $\Shv_{\infty\Cat^\perf}(S)$,
with the symmetric monoidal structure of Remark~\ref{remark:msinfcategory2}.
We write
\[
\infty\Cat^{\mot}(S):=\Mod_{\mathcal D_S}(\Shv_{\infty\Cat^\perf}(S))
\]
for the resulting presentable $\infty$-category.
\end{definition}

\begin{remark}

An object of $\infty\Cat^{\mot}(S)$ is a Nisnevich sheaf $F:\Sm_S^{\op} \longrightarrow \infty\Cat^\perf$ equipped with a coherently associative and unital action $\mathcal D_S \ot F \longrightarrow F$.
Since the sheaf tensor product is obtained by sheafifying the
pointwise tensor product (as shown in the proof of
Proposition~\ref{proposition:stable-monoidal-motivic-categories}),
this is equivalently a coherently associative and unital action of
$\mathcal D_S(U)$ on $F(U)$ for every $U\in\Sm_S$, exact in both
variables and compatible with restriction. Let $A\in\mathcal D_S(U)$ and $X\in F(U)$.
For $g:V\to U$, restriction identifies
$g^*(A\otimes X)$ with $g^*A\otimes g^*X$ compatibly with composition and
with the unit and associativity of the action. The mapping sheaves
of such categories are defined using $\mathcal D_S$-linear functors.
For the laced comparison in
Section~\ref{sectionMotivicHochschildHomologyandthemotivicDundasMcCarthytheorem}
we specify in addition an $\SH(U)$-enrichment on each $F(U)$
compatible with restriction and with tensors by $\mathcal D_S(U)$.
\end{remark}

\begin{proposition}\label{proposition:compact-generation-motivic-categories}
The presentable $\infty$-category $\infty\Cat^{\mot}(S)$ is compactly
generated.  Its symmetric-monoidal structure restricts to its full
subcategory of compact objects.
\end{proposition}

\begin{proof}
By Remark~\ref{remark:msinfcategory1},
$\Shv_{\infty\Cat^\perf}(S)$ is compactly generated.  Let $\mathcal G$ be
the set of compact generators of Remark~\ref{remark:msinfcategory2},
which is closed under tensor product.  The forgetful functor
\[
U\colon\Mod_{\mathcal D_S}
\bigl(\Shv_{\infty\Cat^\perf}(S)\bigr)
\longrightarrow\Shv_{\infty\Cat^\perf}(S)
\]
is conservative and preserves filtered colimits
\cite[Corollary~4.2.3.5]{lurie.higheralgebra}. Hence its left adjoint
$F$ carries every member of $\mathcal G$ to a compact object.  The adjunction
\[
\Map(Fg,M)\simeq\Map(g,UM)
\]
identifies the tests by $Fg$ with the tests by $g$ after forgetting
the module structure. The latter detect equivalences of underlying
objects, and $U$ is conservative. Thus the $Fg$ generate the module
category.

Let $\mD$ be the full subcategory generated under finite colimits by
the $Fg$, for $g\in\mathcal G$. Its objects are compact because filtered
colimits of spaces commute with finite limits. Compactness makes the
filtered-colimit extension $\Ind(\mD)\to\infty\Cat^{\mot}(S)$ fully faithful.
This extension preserves finite and filtered colimits, hence arbitrary
coproducts by finite partial sums and geometric realizations by the
skeletal filtration. Since coproducts and geometric realizations suffice
to form all small colimits, its essential image is closed under colimits
by full faithfulness and contains the generators.
Thus every object is a filtered colimit of objects of $\mD$. For a
compact object, its identity factors through a term of such a filtered
colimit, exhibiting it as a retract of a finite colimit of the $Fg$.  Since $\mathcal G$ is closed under
tensor product and
\[
F(g)\otimes_{\mathcal D_S}F(h)\simeq F(g\otimes h),
\]
the tensor product of two free generators is again a free generator.
Separate preservation of finite colimits and retracts extends this
compactness assertion to all compact motivic categories.
\end{proof}

\begin{remark}\label{enri}
The underlying $\infty$-category $$ \Shv_{\infty\Cat^\perf}(S) \simeq \Shv_{\Anima}(S) \ot \infty\Cat^\perf $$ is a presentably symmetric monoidal category under 
$\Shv_{\Anima}(S)$.
Hence the module category
\[
\infty\Cat^{\mot}(S) =\Mod_{\mathcal D_S} \Shv_{\infty\Cat^\perf}(S)
\]
is presentably symmetric monoidal under $\Shv_{\Anima}(S)$
and is therefore enriched in $\Shv_{\Anima}(S)$.
Taking global sections of its Nisnevich-enriched mapping object gives
the ordinary mapping space. In the $(\infty,2)$-category description,
the same space is the maximal subgroupoid of the mapping category.
\end{remark}

We call an $(\infty,2)$-category \emph{linear} if its mapping
$\infty$-categories are stable and composition is exact separately in each
variable.  For motivic categories, these mapping categories consist of
exact $\mathcal D_S$-linear functors and compatible natural transformations.
Their stability allows cofiber sequences of functors, whose arrows are
natural transformations, and composition preserves these sequences.

\begin{proposition}\label{proposition:stable-monoidal-motivic-categories}
The symmetric-monoidal $(\infty,2)$-category
$\infty\Cat^{\mot}(S)$ is linearly symmetric monoidal: its mapping
$\infty$-categories are stable, and composition and tensor product of
$1$-morphisms are exact separately in each variable.
\end{proposition}

\begin{proof}
Functor categories with stable target are stable, with limits and
colimits computed pointwise
\cite[Proposition~1.1.3.1]{lurie.higheralgebra}. For small stable
$\infty$-categories, the full subcategory of exact functors is stable. Its zero functor and cofibers are computed pointwise,
and pointwise cofibers of exact functors are exact because finite
colimits commute with finite colimits. Composition and tensor product
of exact functors are exact in each variable. Mapping categories
between presheaves of stable categories are limits of the categories
of exact functors expressing compatibility with restriction. The
transition functors are exact, so these limits are stable.

For a Nisnevich sheaf $\mB$ of stable categories, the pointwise
cotensor $\Fun([n],\mB)$ is again a Nisnevich sheaf because the
cotensor preserves limits. Applying the sheafification adjunction
to these cotensors gives the adjunction on mapping categories.
Under this adjunction, restriction along the source unit identifies
sheafification of transformations with postcomposition by the target
unit, which is pointwise exact. Thus sheafification is exact on mapping
categories.

Tensoring a generating Nisnevich excision relation with a presheaf
$y(V)\otimes A$, with $A$ a small idempotent-complete stable category,
gives the relation for the square after product with $V$, with the
stable-category coefficient tensored by $A$. The empty relation is
preserved as well. These presheaves generate under colimits and tensor
product preserves colimits separately, so the sheaf tensor product is
obtained by sheafifying the pointwise tensor product. It is therefore
separately exact on mapping categories.

Cofibers of $\mathcal D_S$-linear natural transformations inherit their
linearity coherences from exactness of the action. Composition preserves
these cofibers. For the relative tensor product, the two-sided bar in
Nisnevich sheaves is a colimit on mapping categories: the colimit
universal property on mapping spaces applied to the cotensors
$\Fun([n],\mB)$ gives the mapping-category universal property. Each
term of the bar is separately exact on transformations in the two
module variables, and finite colimits in the resulting limit of
mapping categories are computed termwise. Thus relative tensor
product is separately exact on mapping categories.
\end{proof}

\begin{lemma}\label{lemmacomp}
The tensor units in $\infty\Cat^\perf$,
$\Shv_{\infty\Cat^\perf}(S)$, and $\infty\Cat^{\mot}(S)$ are compact.  They are, respectively, $\Sp^\omega$, the constant Nisnevich
sheaf on $\Sp^\omega$, and $\mathcal D_S$.
\end{lemma}

\begin{proof}
Evaluation at the sphere identifies the category of exact functors
$\Sp^\omega\to\mC$ with $\mC$. Passing to maximal subgroupoids shows
that the tensor unit $\Sp^\omega$ corepresents the functor
\[
\infty\Cat^\perf\longrightarrow\Anima,
\qquad
\mC\longmapsto\mC^\simeq,
\]
which preserves filtered colimits.  Hence $\Sp^\omega$ is compact.

Let
\[
c:\infty\Cat^\perf\longrightarrow\Shv_{\infty\Cat^\perf}(S)
\]
be the constant presheaf functor followed by Nisnevich sheafification.
It is symmetric monoidal and left adjoint to global sections.  By Remark~\ref{remark:msinfcategory1}, filtered
colimits of $\infty\Cat^\perf$-valued Nisnevich sheaves are computed in
$\Fun(\Sm_S^{\op},\infty\Cat^\perf)$.
Thus global sections, given by evaluation at $S$, preserve filtered
colimits. Their left adjoint $c$ therefore preserves compact objects.  Thus the tensor unit
$c(\Sp^\omega)$ of $\Shv_{\infty\Cat^\perf}(S)$ is compact.

Finally, write
\[
U:\infty\Cat^{\mot}(S)
=\Mod_{\mathcal D_S}\bigl(\Shv_{\infty\Cat^\perf}(S)\bigr)
\longrightarrow\Shv_{\infty\Cat^\perf}(S)
\]
for the forgetful functor.  By the free--forgetful adjunction, mapping out of a free module is
mapping out of its generator after applying $U$. As recalled in the proof of
Proposition~\ref{proposition:compact-generation-motivic-categories},
$U$ preserves filtered colimits. Hence the free module on a compact object
is compact.
The free module on the tensor unit is $\mathcal D_S$, which is therefore
compact in $\infty\Cat^{\mot}(S)$.
\end{proof}

\subsection*{Right-split Verdier sequences}
We formulate additivity using right-split Verdier sequences.

\begin{definition}\label{definition:intrinsic-exact-sequence}
A \emph{Verdier sequence} in
$\infty\Cat^{\mot}(S)$ is a sequence
\[
\mA\xlongrightarrow{i}\mB\xlongrightarrow{p}\mC
\]
equipped with a nullhomotopy of $pi$, such that $i(U)$ is fully
faithful for every $U\in\Sm_S$, $\mA$ is the kernel of $p$, and
the canonical morphism
\[
\mB\amalg_{\mA}0\longrightarrow\mC
\]
induced by $p$ and the nullhomotopy of $pi$ is an equivalence.
It is \emph{right-split Verdier} if, in addition, $i$ and $p$ admit
$\mathcal D_S$-linear right adjoints $i^r$ and $p^r$ and
\[
ii^r\longrightarrow\id_{\mB}\longrightarrow p^rp
\]
is a cofiber sequence in $\Fun_{\mathcal D_S}(\mB,\mB)$.
The arrows are the counit of $i\dashv i^r$ and the unit of $p\dashv p^r$.
Under $p\dashv p^r$, their composite corresponds to $pii^r\to p$,
which is null since $pi\simeq0$.
\end{definition}

\subsection*{Consequences of right-split Verdier sequences}
The pushout in Definition~\ref{definition:intrinsic-exact-sequence}
is formed in $\infty\Cat^{\mot}(S)$, so its values are
idempotent-complete. Its universal property identifies maps into a
perfect motivic category $\mD$ with exact $\mathcal D_S$-linear
functors $\mB\to\mD$ equipped with a trivialization of their restriction
to $\mA$. For the Verdier quotient condition, see
\cite[Definition~5.12 and Proposition~5.13]{blumberg2013a}.
The linear right adjoints and the cofiber sequence of endofunctors
express split exactness in the linear $(\infty,2)$-category
$\infty\Cat^{\mot}(S)$, as in \cite[Definition~5.18]{blumberg2013a}
and \cite[Proposition~5.4]{hoyois2017higher}.

\smallskip
\noindent\textbf{Criterion for a right-split Verdier sequence.}
In a right-split Verdier sequence, $p^r$ is fully faithful. Applying
$p$ to the defining cofiber sequence gives an equivalence $p\to pp^rp$
since $pi\simeq0$. At $B\in\mB$, the triangle identity says that $pB\to pp^rpB\to pB$
is the identity. The first arrow is an equivalence by the projection
triangle, so the counit becomes an equivalence after precomposition
with $p$. Its cofiber is an exact $\mathcal D_S$-linear endofunctor of
$\mC$ which becomes zero after precomposition with $p$. The universal
property of the pushout therefore makes the cofiber zero on $\mC$.
Thus the counit is an equivalence.

Conversely, suppose $i\dashv i^r$ and $p\dashv p^r$ are internal
adjunctions, $pi\simeq0$, the unit $\id_{\mA}\to i^ri$ and counit
$pp^r\to\id_{\mC}$ are equivalences, and
$ii^r\to\id_{\mB}\to p^rp$ is a cofiber sequence. The unit identifies
$\mA$ with the essential image of $i$, and the cofiber sequence
identifies this image with the kernel of $p$ on each smooth scheme.
For an exact $\mathcal D_S$-linear functor $F:\mB\to\mD$ with
$Fi\simeq0$, the cofiber sequence gives $F\simeq Fp^rp$.
Since $pp^r\simeq\id_{\mC}$, precomposition with $p$ and $p^r$
therefore identifies functors out of $\mC$ with functors out of
$\mB$ trivial on $\mA$. These identifications are natural in the
functors, proving the pushout condition. This is the intrinsic
localization-sequence criterion we use below.

\begin{proposition}
\label{proposition:tensor-right-split}
The tensor product in $\infty\Cat^{\mot}(S)$ preserves right-split Verdier
sequences separately in each variable.
\end{proposition}

\begin{proof}
Let
\[
\mA\xrightarrow{i}\mB\xrightarrow{p}\mC
\]
be right-split Verdier and fix $\mD\in\infty\Cat^{\mot}(S)$.  By the
preceding characterization, this is a localization sequence in the linear
$(\infty,2)$-category $\infty\Cat^{\mot}(S)$.  Tensoring with $\mD$ is a
linear $2$-functor by
Proposition~\ref{proposition:stable-monoidal-motivic-categories}.  It carries
the adjunctions $i\dashv i^r$ and $p\dashv p^r$ to the corresponding
adjunctions after tensoring and, by exactness on mapping
$\infty$-categories, carries
\[
ii^r\longrightarrow\id_{\mB}\longrightarrow p^rp
\]
to a cofiber sequence.  The equivalences $\id_{\mA}\simeq i^ri$ and $pp^r\simeq\id_{\mC}$
are preserved, as is $pi\simeq0$ by exactness. The preceding
criterion applies to the tensored adjunctions and cofiber sequence.  Thus
\[
\mA\otimes\mD\longrightarrow
\mB\otimes\mD\longrightarrow
\mC\otimes\mD
\]
is right-split Verdier. Symmetry gives preservation in the other variable.
\end{proof}

\begin{lemma}
\label{lemma:L-limits-modules}
Let $\operatorname{Verd}^{\mathrm{rs}}(\mV)$ denote the $\infty$-category of right-split Verdier
sequences in a linear $(\infty,2)$-category $\mV$, understood in the
sense of the intrinsic criterion above
(\cite[Definition~3.2]{hoyois2017higher}). The morphisms are diagrams
of sequences for which the squares with $i$ and $p$ have invertible
right-adjoint mates.
\begin{enumerate}
\item The construction $\operatorname{Verd}^{\mathrm{rs}}(-)$ commutes with limits of linear
$(\infty,2)$-categories.
\item Suppose a symmetric monoidal linear $(\infty,2)$-category $\mW$
acts on $\mV$ through linear $2$-functors preserving right-split Verdier
sequences.  If $\mA\in\Alg(\mW)$, then the termwise action on
$\operatorname{Verd}^{\mathrm{rs}}(\mV)$ induces a canonical equivalence
\[
\operatorname{Verd}^{\mathrm{rs}}(\Mod_{\mA}(\mV))
\simeq
\Mod_{\mA}(\operatorname{Verd}^{\mathrm{rs}}(\mV))
\]
\end{enumerate}
\end{lemma}

\begin{proof}
For (1), limits of linear $(\infty,2)$-categories are computed on objects
and mapping $\infty$-categories.  Adjunctions and right-adjointable squares
are preserved and detected under such limits: a chosen right adjoint,
together with its unit and counit, is compatible with the limiting diagram
if and only if the corresponding adjunction data are compatible in every
component.  The same is true of the triangle identities and the conditions
$pi\simeq0$, $\id_{\mA}\simeq i^ri$, and $pp^r\simeq\id_{\mC}$.
Finally, the localization-sequence condition
\[
ii^r\longrightarrow\id_{\mB}\longrightarrow p^rp
\]
is a cofiber condition in the stable endomorphism $\infty$-category
of $\mB$. The projections from its limit description preserve finite
colimits and jointly detect whether the map from the cofiber of
$ii^r\to\id_{\mB}$ to $p^rp$ is an equivalence.  Thus the data defining $\operatorname{Verd}^{\mathrm{rs}}$ may be imposed
before or after taking a limit.

For (2), an $\mA$-module object of $\operatorname{Verd}^{\mathrm{rs}}(\mV)$ consists of
$\mA$-module structures on the three terms of a right-split Verdier
sequence, compatible $\mA$-linear structures on its maps and chosen right
adjoints, and the same right-adjointability and cofiber data.  This is
because the action-compatibility squares have invertible right-adjoint
mates. For a linear left adjoint $L$ with right adjoint $R$, the mate
$A\otimes RY\to R(A\otimes Y)$ is adjoint to the composite
\mbox{$L(A\otimes RY)\simeq A\otimes LRY\to A\otimes Y$} using the counit.
In the right-adjointable squares here these mates supply the linearity
equivalences for the right adjoints. Their coherences follow because taking mates respects pasting. Applying this to the unit and multiplication diagrams gives the corresponding diagrams for the right adjoints.  These data are
precisely a right-split Verdier sequence in $\Mod_{\mA}(\mV)$.  The
identification is compatible with morphisms and composition, giving the
stated equivalence.
\end{proof}

\begin{proposition}
\label{proposition:compact-right-split}
Every right-split Verdier sequence in $\infty\Cat^{\mot}(S)$ is a filtered
colimit of right-split Verdier sequences
\[
\mA_\alpha\longrightarrow\mB_\alpha\longrightarrow\mC_\alpha
\]
whose three terms are compact.
\end{proposition}

\begin{proof}
The proof of \cite[Proposition~5.5(2)]{hoyois2017higher} gives compact
generation of $\operatorname{Verd}^{\mathrm{rs}}(\infty\Cat^\perf)$ and
identifies the right adjoints to evaluation at the three terms.

By Lemma~\ref{lemma:L-limits-modules}(1), limits in $\operatorname{Verd}^{\mathrm{rs}}$ are
computed on the underlying three terms and their adjunction data.  Thus a
$\operatorname{Verd}^{\mathrm{rs}}(\infty\Cat^\perf)$-valued Nisnevich sheaf is exactly a
Nisnevich sheaf of three stable $\infty$-categories equipped with compatible
right-split Verdier data. The adjunction data commute with restriction,
so one can check scheme-wise whether the mate transformations are equivalences. Consequently
\[
\operatorname{Verd}^{\mathrm{rs}}\bigl(\Shv_{\infty\Cat^\perf}(S)\bigr)
\simeq
\Shv_{\operatorname{Verd}^{\mathrm{rs}}(\infty\Cat^\perf)}(S)
\]
Remark~\ref{remark:msinfcategory1} therefore implies that this category is
compactly generated. The right adjoints to its evaluation functors act scheme-wise. The first and third use
identity and zero diagrams. The middle one uses the arrow category
$\Fun([1],\mA)$, which commutes with filtered colimits because the
nerve of $[1]$ has finitely many nondegenerate simplices. Thus the three
right adjoints preserve filtered colimits, so the evaluation
functors preserve compact objects.

Tensoring in $\Shv_{\infty\Cat^\perf}(S)$ preserves right-split Verdier
sequences by the linearity of the sheaf tensor product proved in
Proposition~\ref{proposition:stable-monoidal-motivic-categories}:
it preserves the adjunctions and the cofiber sequence of projection
endofunctors.
Thus Lemma~\ref{lemma:L-limits-modules}(2) applies and gives
\[
\begin{aligned}
\operatorname{Verd}^{\mathrm{rs}}\bigl(\infty\Cat^{\mot}(S)\bigr)
&=\operatorname{Verd}^{\mathrm{rs}}\bigl(
\Mod_{\mathcal D_S}(\Shv_{\infty\Cat^\perf}(S))\bigr)\\
&\simeq\Mod_{\mathcal D_S}\bigl(
\operatorname{Verd}^{\mathrm{rs}}(\Shv_{\infty\Cat^\perf}(S))\bigr)
\end{aligned}
\]
The category on the right is compactly generated.  Indeed, its forgetful
functor is conservative and preserves filtered colimits, so its left
adjoint sends compact generators of
$\operatorname{Verd}^{\mathrm{rs}}(\Shv_{\infty\Cat^\perf}(S))$ to compact objects,
and these free modules generate, exactly as in the proof of
Proposition~\ref{proposition:compact-generation-motivic-categories}.

Finally, the three evaluation functors at the first, middle, and last terms
\[
\operatorname{Verd}^{\mathrm{rs}}\bigl(\infty\Cat^{\mot}(S)\bigr)
\longrightarrow
\infty\Cat^{\mot}(S)
\]
are linear for the termwise action. Each underlying right adjoint
acquires a lax linear structure by adjunction, which lifts it to module
objects. After forgetting the module action, the lifted functor is the
original right adjoint. Since the forgetful functors create filtered
colimits, the lifted right adjoints preserve them. Thus the evaluation
functors preserve compact objects. Write the given sequence as a
filtered colimit of compact objects in
$\operatorname{Verd}^{\mathrm{rs}}(\infty\Cat^{\mot}(S))$.
The evaluation functors preserve filtered colimits as left adjoints,
so this is a filtered colimit at all three terms. They also preserve
compactness, so the presentation consists of right-split Verdier
sequences with compact terms.
\end{proof}

\begin{remark}\label{split}
For comparison, let $\mD$ be a stable $\infty$-category. A cofiber sequence
\[
A\longrightarrow B\longrightarrow C
\]
is \emph{split exact} if $A\to B$ admits a left inverse.  Equivalently,
$B\to C$ admits a right inverse, and in either case the sequence is
equivalent to
\[
A\longrightarrow A\oplus C\longrightarrow C
\]
Indeed, a retraction $r:B\to A$ of $A\to B$ gives a map
$(r,p):B\to A\oplus C$ over $C$, where $p:B\to C$ is the given map.
It induces the identity on the fiber $A$ and hence is an equivalence.
A section of $p$ gives the dual argument.  See \cite[Proposition~1.1.3.4]{lurie.higheralgebra} for the
bicartesian-square characterization used here.
\end{remark}

\begin{remark}
Let $\mC$ be a stable presentable $\infty$-category.  Recall that an
additive invariant with values in $\mC$ is a functor
\[
\infty\Cat^\perf\longrightarrow\mC
\]
that preserves small filtered colimits and sends split exact sequences to
exact sequences.  This is equivalent to the formulation of
\cite[Definition~6.1]{blumberg2013a} on $\infty\Cat^\ex$, where Morita
invariance is imposed explicitly, by passage to idempotent completion.
\end{remark}

Additivity on $\infty\Cat^{\mot}(S)$ refers to right-split Verdier
sequences (Definition~\ref{definition:intrinsic-exact-sequence}).

\begin{definition}
Write $\iota_1$ for the underlying $\infty$-category construction,
which discards the noninvertible $2$-morphisms by taking the maximal
subgroupoid of each mapping $\infty$-category. If $\mD$ is a stable
$\infty$-category, a functor
\[
H:\iota_1(\infty\Cat^{\mot}(S))\longrightarrow\mD
\]
is \emph{additive} if it sends right-split Verdier sequences to
cofiber sequences in $\mD$. The same terminology applies to any linear
$(\infty,2)$-category $\mC$ with a zero object. Write
$\Fun^{\mathrm{add}}(\mC,\mD)$ for the full subcategory of
$\Fun(\iota_1(\mC),\mD)$ spanned by the additive functors.
\end{definition}

\begin{remark}
An additive functor is reduced: the right-split Verdier sequence
$0\to0\to0$ implies $H(0)\simeq0$, since its first image map is an
identity. The $(\infty,2)$-structure specifies the right-split Verdier
sequences to which the additivity condition applies.  Each such sequence determines a
diagram in $\iota_1(\infty\Cat^{\mot}(S))$, retaining its nullhomotopy
$pi\simeq0$.  Additivity requires $H$ to carry this underlying diagram to
a cofiber sequence in $\mD$; it does not require $H$ to act on the
noninvertible natural transformations in the adjunction data.
\end{remark}

\begin{remark}\label{remarkaddit}
If $H:\iota_1(\mC)\to\mD$ is additive and $\alpha:\mD\to\mE$ is exact, then
$\alpha H$ is additive.  If $H$ is reduced, then $H$ is additive if and only
if, for every right-split Verdier sequence
\[
\mA\xrightarrow{i}\mB\xrightarrow{p}\mC,
\]
the map with components $H(i)$ and $H(p^r)$
\[
H(\mA)\oplus H(\mC)\longrightarrow H(\mB)
\]
is an equivalence. Indeed, $pp^r\simeq\id$ gives a section of $H(p)$.
The nullhomotopy of $pi$ gives a nullhomotopy of $H(p)H(i)$ since $H$ is
reduced. Thus the displayed map compares the split sequence with
the image under $H$ of the given sequence, by the identity on both
end terms.
\end{remark}

\begin{remark}[Classical additivity]
\label{remark:additivityprinciple}
Let $\mathcal{C}\in\infty\Cat^\perf$.  There is a split exact sequence
\[
\mathcal{C} \xlongrightarrow{\delta} \mathcal{C}^{[1]} \xlongrightarrow{\fib} \mathcal{C},
\]
where $\delta$ is induced by the functor $[1] \longrightarrow [0]$, and $\fib$ sends a morphism to its fiber.
There are adjunctions
\[
\delta : \mathcal{C} \adjunctionarrows \mathcal{C}^{[1]} : \mathrm{ev}_0,
\qquad
\fib : \mathcal{C}^{[1]} \adjunctionarrows \mathcal{C} : \mathcal{R},
\]
where $\mathrm{ev}_0$ is induced by the inclusion $[0] \simeq \{0\} \subset [1]$,
and $\mathcal{R}$ sends $X \in \mathcal{C}$ to the morphism $0 \longrightarrow X[1]$.
For an arrow $f:Y_0\to Y_1$, restriction to the source gives
$\Map(\id_X,f)\simeq\Map(X,Y_0)$ in the first adjunction.
For the second, a map from $f$ to $(0\to X[1])$ is a map
$\operatorname{cofib}(f)\to X[1]$, equivalently a map $\fib(f)\to X$.
The first adjunction has invertible unit and the second has invertible
counit. Also $\fib\delta\simeq0$. The projection sequence evaluated
at $f:X\to Y$ is the cofiber sequence of arrows
\[
\id_X\longrightarrow f\longrightarrow(0\to\operatorname{cofib}(f))
\]
where the last arrow is $\mathcal R\fib(f)$. This verifies split
exactness by the localization-sequence criterion for $\infty\Cat^\perf$
\cite[Proposition~5.4]{hoyois2017higher}.

For every additive invariant
$H:\infty\Cat^\perf\to\Sp$,
this induces a split cofiber sequence
\[
H(\mathcal{C}) \xlongrightarrow{H(\delta)} H(\mathcal{C}^{[1]})
\xlongrightarrow{H(\fib)} H(\mathcal{C}),
\]
and hence an equivalence
\[
H(\mathcal{C}^{[1]}) \simeq H(\mathcal{C}) \times H(\mathcal{C})
\]
For algebraic $K$-theory, this splitting is a consequence of Waldhausen's
additivity theorem \cite[Theorem~1.4.2]{zbMATH03927168}.
For a general additive invariant, it follows directly from the requirement
that right-split Verdier sequences be sent to cofiber sequences.
\end{remark}

The following is the motivic analogue of Remark~\ref{remark:additivityprinciple}.

\begin{remark}[Motivic additivity]
\label{remark:additivityprinciple-motivic}
Let $\mathcal{C}\in\infty\Cat^{\mot}(S)$. 
There is a right-split Verdier sequence
\[
\mathcal{C} \xlongrightarrow{\delta} \mathcal{C}^{[1]} \xlongrightarrow{\fib} \mathcal{C}
\]
in $\infty\Cat^{\mot}(S)$, where $\delta$ and $\fib$ are the
functors of Remark~\ref{remark:additivityprinciple} applied on each
smooth scheme. The arrow categories satisfy Nisnevich descent since
formation of $\Fun([1],-)$ preserves limits. The adjunctions in
Remark~\ref{remark:additivityprinciple} are internal to
$\infty\Cat^{\mot}(S)$: the functors, units and counits commute
with exact restriction functors and are compatible with the
$\mathcal D_S$-actions. The projection cofiber sequence of
Remark~\ref{remark:additivityprinciple} thus holds in the category
of $\mathcal D_S$-linear endofunctors of $\mathcal C^{[1]}$.
The criterion following Definition~\ref{definition:intrinsic-exact-sequence}
proves that the sequence is right-split Verdier.

For every additive functor
$H:\iota_1(\infty\Cat^{\mot}(S))\to\SH(S)$,
this induces a split cofiber sequence
\[
H(\mathcal{C}) \xlongrightarrow{H(\delta)} H(\mathcal{C}^{[1]})
\xlongrightarrow{H(\fib)} H(\mathcal{C}),
\]
and hence an equivalence
\[
H(\mathcal{C}^{[1]}) \simeq H(\mathcal{C}) \times H(\mathcal{C})
\]
\end{remark}

\subsection*{Formal inversion of the projective line}
Write $\Sp_{\PP^1}(\Shv_{\Anima}(S))$ for the category obtained by
formally inverting the suspension spectrum of $(\PP^1,\infty)$ under
tensor product in ordinary spectra in Nisnevich sheaves. We use the
following construction to retain compact generators before imposing
$\mathbb A^1$-invariance.

Ordinary Nisnevich spectra are compactly generated by the suspension
spectra of representable sheaves with a disjoint basepoint and their
ordinary shifts, by the finite descent tests of
Remark~\ref{remark:msinfcategory1} with coefficients in spectra.
Products of representables are representable, so their compact
objects are closed under tensor products and contain the tensor
unit. The spectrum of $(\PP^1,\infty)$ is compact, since it is the
cofiber of the map from the tensor unit to the suspension spectrum of
$\PP^1$ with a disjoint basepoint.

Perform the inversion in the small symmetric monoidal category of
compact Nisnevich spectra, using exact symmetric monoidal functors.
For the construction, take the free symmetric monoidal groupoid on
one object and its group completion as an $\bE_\infty$-space.
Take compact objects in the
categories of spectrum-valued presheaves on these two groupoids with
Day convolution. They are the free idempotent-complete stable
symmetric monoidal categories on an object and on a tensor-invertible
object, respectively. Indeed, the enriched presheaf universal
property extends the functor on representables, and finite colimits,
ordinary shifts, and retracts give its restriction to compact
objects. Form the pushout of the small symmetric monoidal categories,
sending the generator of the first free category to the suspension
spectrum of $(\PP^1,\infty)$. Mapping out of this pushout gives the
universal property of the desired inversion. This is the pushout
description of formal tensor inversion in
\cite[Proposition~2.9]{robalo}, applied using the free stable
categories.

Taking $\Ind$ gives the presentable stable symmetric monoidal
category $\Sp_{\PP^1}(\Shv_{\Anima}(S))$. Indeed, symmetric monoidal
$\Ind$-extension identifies colimit-preserving symmetric monoidal
functors out of this category with exact symmetric monoidal functors
out of the small inversion. Its compact objects are the objects of
the small inversion, so they contain the unit and are closed under
tensor products. They are generated under finite colimits, ordinary
shifts, and retracts by the suspension spectra of smooth representables
with a disjoint basepoint and their tensor shifts by
$(\PP^1,\infty)$. To see generation, the thick tensor subcategory
generated by the images of the original compact objects and the
adjoined inverse itself satisfies the inversion condition. The
universal property factors the identity of the inversion through
this full subcategory. The generators for ordinary Nisnevich spectra
are closed under tensor products up to ordinary shifts, which gives
the stated generating family.

In this notation $\Sigma^\infty_{\PP^1}$ on pointed Nisnevich
sheaves is ordinary suspension followed by formal tensor inversion.
The construction uses no identification with sequential stabilization
before $\mathbb A^1$-localization.

\begin{lemma}\label{lemma:enriched-day-unit}
\label{lemma:additivelocalization}
There is an exact accessible localization, linear over
$\Sp_{\PP^1}(\Shv_{\Anima}(S))$,
\[
L_{\add}:
\Shv_{\Anima}(S)\mathrm{-}\Fun
\bigl((\infty\Cat^{\mot}(S)^\omega)^{\op},
\Sp_{\PP^1}(\Shv_{\Anima}(S))\bigr)
\longrightarrow\mM_{\add}(S)
\]
whose local objects are precisely the functors $F$ such that $F(0)\simeq0$
and, for every right-split Verdier sequence
\[
\mA\xrightarrow{i}\mB\xrightarrow{p}\mC'
\]
in $\infty\Cat^{\mot}(S)$ whose three terms are compact, the map with
components $F(i)$ and $F(p^r)$
\[
F(\mB)\longrightarrow F(\mA)\oplus F(\mC')
\]
is an equivalence. In particular, $\mM_{\add}(S)$ is presentable and stable,
and it is closed under filtered colimits in
\[
\Shv_{\Anima}(S)\mathrm{-}\Fun
\bigl((\infty\Cat^{\mot}(S)^\omega)^{\op},
\Sp_{\PP^1}(\Shv_{\Anima}(S))\bigr)
\]
\end{lemma}

\begin{proof}
Let
\[
y:\infty\Cat^{\mot}(S)^\omega\longrightarrow
\Shv_{\Anima}(S)\mathrm{-}\Fun
\bigl((\infty\Cat^{\mot}(S)^\omega)^{\op},
\Sp_{\PP^1}(\Shv_{\Anima}(S))\bigr)
\]
be the enriched Yoneda embedding, and let $\mathcal K$ be a small skeleton
of
$\Sp_{\PP^1}(\Shv_{\Anima}(S))^\omega$. The formal inversion
construction above supplies compact generation and closure of compact
objects under tensor products. Since
$\infty\Cat^{\mot}(S)^\omega$ is small,
the collection of right-split Verdier sequences in
$\infty\Cat^{\mot}(S)^\omega$ is small.
For each $K\in\mathcal K$, let $S_{\add}$ contain all suspensions of
\[
K\otimes(0\longrightarrow y(0))
\]
and, for every right-split Verdier sequence
\[
\mA\xrightarrow{i}\mB\xrightarrow{p}\mC',
\]
all suspensions of
\[
K\otimes
\bigl(y(\mA)\oplus y(\mC')\longrightarrow y(\mB)\bigr)
\]
The map between representables in this generator has components $y(i)$
and $y(p^r)$. The accessible localization at the small set $S_{\add}$ exists by
\cite[Proposition~5.5.4.15]{lurie.highertopos}.

By tensor--Yoneda, locality of $F$ with respect to the displayed
generator is tested by applying $\Map(K,-)$ to
\[
(F(i),F(p^r))\colon F(\mB)\longrightarrow F(\mA)\oplus F(\mC')
\]
Since the compact generators $K\in\mathcal K$ detect equivalences,
locality for all these generators is equivalent to this comparison
being an equivalence. Similarly, locality with respect to
$K\otimes(0\to y(0))$ for all $K$ is equivalent to $F(0)\simeq0$.
Thus the local objects are precisely the functors described in the
statement.

By compact generation and closure under tensor products, we have
\[
\Sp_{\PP^1}(\Shv_{\Anima}(S))
\simeq
\Ind\bigl(\Sp_{\PP^1}(\Shv_{\Anima}(S))^\omega\bigr)
\]  Hence tensoring a generating localization map
by a compact object of
$\Sp_{\PP^1}(\Shv_{\Anima}(S))$ again belongs to the strongly saturated class
generated by $S_{\add}$, and tensoring by an arbitrary object follows by
filtered colimits.  Thus the localization is
$\Sp_{\PP^1}(\Shv_{\Anima}(S))$-linear.  The tests include all integer shifts, so local objects are closed under
suspension and desuspension. They are also closed under limits. Finite
colimits can be formed from finite limits and suspension, so the local
objects form a stable full subcategory. Its reflector is exact as a left
adjoint between stable categories.
Finally, the defining conditions are preserved under filtered colimits
because colimits in the enriched presheaf category are formed objectwise and
filtered colimits are exact in the stable presentable category
$\Sp_{\PP^1}(\Shv_{\Anima}(S))$.
\end{proof}

The relations of Lemma~\ref{lemma:additivelocalization} encode
additivity on compact inputs, with the contravariant direction dictated
by enriched Yoneda. We use the resulting category of local objects
to construct the universal additive invariant.

\begin{definition}\label{definition:additivemotives}
The $\infty$-category of additive motives over a qcqs base scheme $S$ is the
presentable stable
$\Sp_{\PP^1}(\Shv_{\Anima}(S))$-enriched $\infty$-category 
\[
\mM_{\add}(S) \; := \; 
\Shv_{\Anima}(S)\mathrm{-}\Fun^{\mathrm{add}}
((\infty\Cat^{\mot}(S)^\omega)^\op,
\Sp_{\PP^1}(\Shv_{\Anima}(S)))
\]
\end{definition}

The enrichment base in this definition is deliberate.  The category
$\infty\Cat^{\mot}(S)$ is naturally enriched in Nisnevich sheaves of spaces,
so its enriched Yoneda embedding lands in presheaves enriched over
$\Sp_{\PP^1}(\Shv_{\Anima}(S))$.  It is not naturally enriched in
$\bA^1$-local motivic spaces at this stage.  Starting directly with
$\SH(S)$-enriched presheaves would therefore assume the compatibility that
the subsequent stable $\bA^1$-localization is meant to impose.  We therefore
retain the $\Sp_{\PP^1}(\Shv_{\Anima}(S))$-enrichment at this stage and
pass to $\SH(S)$ only later, after applying stable $\bA^1$-localization.

\subsection*{The motivic additivization functor}
The motivic additivization functor $\mathcal U_{\add}^{\mot}$
is the composite
\[
\infty\Cat^{\mot}(S) \xrightarrow{\text{restricted Yoneda}} 
\Shv_{\Anima}(S)\mathrm{-}\Fun((\infty\Cat^{\mot}(S)^\omega)^\op,\Shv_{\Anima}(S))
\]
\[
\xrightarrow{\Sigma^\infty_{\PP^1}(-)_+} 
\Shv_{\Anima}(S)\mathrm{-}\Fun((\infty\Cat^{\mot}(S)^\omega)^\op,\Sp_{\PP^1}(\Shv_{\Anima}(S))) 
\xrightarrow{L_{\add}} 
\mM_{\add}(S)
\]
of $\Shv_{\Anima}(S)$-enriched functors.
The suspension-spectrum functor is applied objectwise, and $L_{\add}$
is the reflector of Lemma~\ref{lemma:additivelocalization}.

By Proposition~\ref{proposition:compact-generation-motivic-categories},
$\infty\Cat^{\mot}(S)$ is compactly generated, so a finitary functor is the
left Kan extension of its restriction to
$\infty\Cat^{\mot}(S)^\omega$.  By
Proposition~\ref{proposition:compact-right-split}, a finitary functor is
additive if and only if its restriction to compact objects is additive.
Thus the restricted Yoneda construction records precisely the information
detected by finitary additive invariants.

\begin{theorem}\label{theorem_add}
Let $\mE$ be a presentable stable $\infty$-category enriched and
tensored over $\Sp_{\PP^1}(\Shv_{\Anima}(S))$, with tensors preserving
colimits separately.
On the right below, the mapping objects of $\mE$ are regarded as Nisnevich
sheaves of spaces via the right adjoint to $\PP^1$-suspension with a
disjoint basepoint. Its lax monoidal structure supplies composition.
Precomposition with $\mathcal U_{\add}^{\mot}$ induces the equivalence
\[
\Sp_{\PP^1}(\Shv_{\Anima}(S))\mathrm{-}\Fun^{L}(\mM_{\add}(S),\mE)
\overset{\simeq}{\longrightarrow}
\Shv_{\Anima}(S)\mathrm{-}\Fun^{\mathrm{add},\fin}
(\infty\Cat^{\mot}(S),\mE)
\]
\end{theorem}

\begin{proof}
Consider the enriched presheaf category
\[
\Shv_{\Anima}(S)\mathrm{-}\Fun
\bigl((\infty\Cat^{\mot}(S)^\omega)^{\op},
\Sp_{\PP^1}(\Shv_{\Anima}(S))\bigr)
\]
By the enriched presheaf universal property
\cite[Theorem~6.4.4]{HinichDay}, applied after extending coefficients
along the $\PP^1$-suspension-spectrum functor, restriction along Yoneda
identifies left adjoints from this presheaf category enriched over
$\Sp_{\PP^1}(\Shv_{\Anima}(S))$ with enriched functors
\[
\infty\Cat^{\mot}(S)^\omega\longrightarrow\mE
\]
Let $G$ denote such an enriched functor.  The corresponding left adjoint
factors through the localization of
Lemma~\ref{lemma:additivelocalization} exactly when it inverts its
generating relations. Since it preserves colimits and coefficient
tensors, it suffices to test the unshifted maps without coefficient
tensors. Under enriched Yoneda these become
\[
0\longrightarrow G(0),
\qquad
G(\mA)\oplus G(\mC')\longrightarrow G(\mB)
\]
for right-split Verdier sequences
$\mA\xrightarrow{i}\mB\xrightarrow{p}\mC'$. By
Lemma~\ref{lemma:additivelocalization}, the second map has components
$G(i)$ and $G(p^r)$. Inverting $0\to G(0)$ makes $G$ reduced, and
Remark~\ref{remarkaddit} identifies the second condition with additivity.  Hence
\[
\Sp_{\PP^1}(\Shv_{\Anima}(S))\mathrm{-}\Fun^L
(\mM_{\add}(S),\mE)
\simeq
\Shv_{\Anima}(S)\mathrm{-}\Fun^{\mathrm{add}}
(\infty\Cat^{\mot}(S)^\omega,\mE)
\]

For compact $\mC\in\infty\Cat^{\mot}(S)$, the mapping sheaf
$\Mor(\mC,-)$ preserves filtered colimits. Indeed, its value at $U$ is
$\Map(y(U)\otimes\mC,-)$ by the tensor--mapping adjunction. Tensoring by
$y(U)$ carries the free generator on $y(V)\otimes\mA$ to the free
generator on $y(U\times_S V)\otimes\mA$. It therefore preserves compact
objects by the finite-colimit and retract description in
Proposition~\ref{proposition:compact-generation-motivic-categories}.
Since filtered colimits of Nisnevich sheaves are computed scheme-wise,
this proves the claim. In the enriched left Kan extension formula, the
restricted mapping presheaf of a filtered colimit of compact objects is
therefore the filtered colimit of their representables. The formula and
enriched Yoneda identify the value of the extension with the filtered
colimit of the given functor's values on those objects. Thus the extension
is finitary by the Ind-completion property
\cite[Proposition~5.3.5.10]{lurie.highertopos}. The unit is an equivalence
by enriched Yoneda, and the counit is an equivalence for finitary functors
because it is so on compact objects. Hence restriction gives an equivalence
\[
\Shv_{\Anima}(S)\mathrm{-}\Fun^{\mathrm{fin}}
(\infty\Cat^{\mot}(S),\mE)
\simeq
\Shv_{\Anima}(S)\mathrm{-}\Fun(\infty\Cat^{\mot}(S)^\omega,\mE)
\]
By Proposition~\ref{proposition:compact-right-split}, every right-split
Verdier sequence is a filtered colimit of such sequences with compact
terms.  Since filtered colimits are exact in the stable target $\mE$, a
finitary functor is additive if and only if its restriction to
$\infty\Cat^{\mot}(S)^\omega$ is
additive.  Therefore the preceding equivalence restricts to
\[
\Shv_{\Anima}(S)\mathrm{-}\Fun^{\mathrm{add},\fin}
(\infty\Cat^{\mot}(S),\mE)
\simeq
\Shv_{\Anima}(S)\mathrm{-}\Fun^{\mathrm{add}}
(\infty\Cat^{\mot}(S)^\omega,\mE),
\]
which proves the theorem.
\end{proof}

\begin{proposition}
\label{proposition:additive-day-localization}
The additive localization
\[
L_{\add}:
\Shv_{\Anima}(S)\mathrm{-}\Fun
\bigl((\infty\Cat^{\mot}(S)^\omega)^\op,
\Sp_{\PP^1}(\Shv_{\Anima}(S))\bigr)
\longrightarrow
\mM_{\add}(S)
\]
is compatible with Day convolution.  Consequently $\mM_{\add}(S)$ carries
the induced symmetric monoidal structure and $L_{\add}$ is symmetric
monoidal.
\end{proposition}

\begin{proof}
Let
\[
y:\infty\Cat^{\mot}(S)^\omega\longrightarrow
\Shv_{\Anima}(S)\mathrm{-}\Fun
\bigl((\infty\Cat^{\mot}(S)^\omega)^\op,
\Sp_{\PP^1}(\Shv_{\Anima}(S))\bigr)
\]
be the enriched Yoneda embedding.  By Lemma~\ref{lemma:additivelocalization},
$L_{\add}$ is the localization at all suspensions and left tensors, by
compact objects of $\Sp_{\PP^1}(\Shv_{\Anima}(S))$, of the following maps:
\[
0\longrightarrow y(0)
\]
and
\[
y(\mA)\oplus y(\mC')\longrightarrow y(\mB)
\]
for right-split Verdier sequences
\[
\mA\xrightarrow{i}\mB\xrightarrow{p}\mC'
\]
in $\infty\Cat^{\mot}(S)^\omega$. The components are $y(i)$ and $y(p^r)$
as in Lemma~\ref{lemma:additivelocalization}.

Enriched representables generate the presheaf category under colimits
and tensors by the coefficient category $\Sp_{\PP^1}(\Shv_{\Anima}(S))$.
By the linearity in Lemma~\ref{lemma:additivelocalization}, it suffices
to check compatibility after Day tensoring a generating
localization map with $y(\mD)$, for
$\mD\in\infty\Cat^{\mot}(S)^\omega$.  Day convolution and enriched
Yoneda give
\[
y(\mX)\otimes_{\mathrm{Day}}y(\mD)
\simeq
y(\mX\otimes\mD)
\]
Day tensoring $0\to y(0)$ with $y(\mD)$ gives
$0\to y(0\otimes\mD)\simeq y(0)$, since Day convolution preserves
colimits separately and $0\otimes\mD\simeq0$.  For a right-split Verdier sequence as above, the
second map becomes
\[
y(\mA\otimes\mD)\oplus y(\mC'\otimes\mD)
\longrightarrow
y(\mB\otimes\mD)
\]
Its components are $y(i\otimes\id_{\mD})$ and
$y(p^r\otimes\id_{\mD})$. By Proposition~\ref{proposition:tensor-right-split}, the tensor product
sequence is again right-split Verdier, and by
Proposition~\ref{proposition:compact-generation-motivic-categories} its
three terms are compact.  Hence this is again a generating localization
map. For a fixed generating map, the tensor factors that carry it
to a local equivalence are closed under colimits and coefficient
tensors, by colimit preservation of Day convolution and linearity of
the localization. Since these tensor factors include the enriched
representables, they include every presheaf. For each fixed tensor
factor, the maps it carries to local equivalences form a strongly
saturated class containing the generating maps. Hence tensoring
with any presheaf preserves local equivalences. The localization
therefore descends to the asserted symmetric monoidal structure
by \cite[Proposition~2.2.1.9]{lurie.higheralgebra}.
\end{proof}

\begin{corollary}
\label{corollary_monoidal}
The motivic additivization functor
\[
\mathcal U_{\add}^{\mot}:
\infty\Cat^{\mot}(S)\longrightarrow\mM_{\add}(S)
\]
is symmetric monoidal.
\end{corollary}

\begin{proof}
The functor $\mathcal U_{\add}^{\mot}$ is the composite of the restricted
enriched Yoneda functor with $L_{\add}$.  The latter is symmetric monoidal by
Proposition~\ref{proposition:additive-day-localization}. The compact
motivic categories contain the tensor unit by Lemma~\ref{lemmacomp}
and are closed under tensor products by
Proposition~\ref{proposition:compact-generation-motivic-categories}.
On this symmetric monoidal subcategory, the restricted enriched Yoneda functor is symmetric monoidal for Day
convolution \cite[Proposition~8.4.3]{HinichDay}.  Both its source tensor product and Day convolution preserve
filtered colimits separately in each variable.  Since
$\infty\Cat^{\mot}(S)$ is compactly generated
(Proposition~\ref{proposition:compact-generation-motivic-categories})
and $\mathcal U_{\add}^{\mot}$ preserves filtered colimits by its construction
in Theorem~\ref{theorem_add}, the tensor comparisons and their coherence diagrams extend uniquely
from compact inputs to all inputs.
\end{proof}

\begin{remark}
By Corollary~\ref{corollary_monoidal},
$\mathcal U_{\add}^{\mot}$ is symmetric monoidal.  Since $\mathcal D_S$ is
the tensor unit of $\infty\Cat^{\mot}(S)$ by Lemma~\ref{lemmacomp}, its
image $\mathcal U_{\add}^{\mot}(\mathcal D_S)$ is the tensor unit of
$\mM_{\add}(S)$.
\end{remark}

\begin{proposition}\label{proposition_compact}
The tensor unit of $\mM_{\add}(S)$ is absolutely compact.
More precisely, the functor
\[
\begin{gathered}
\Mor_{\mM_{\add}(S)}(\mathcal U_{\add}^{\mot}\mathcal D_S,-)\\
\mM_{\add}(S)\longrightarrow\Sp_{\PP^1}(\Shv_{\Anima}(S))
\end{gathered}
\]
is $\Sp_{\PP^1}(\Shv_{\Anima}(S))$-linear and preserves small colimits.
\end{proposition}
\begin{proof}
Write $\iota$ for the inclusion of additive local objects into
\[
\Shv_{\Anima}(S)\mathrm{-}\Fun
\bigl((\infty\Cat^{\mot}(S)^\omega)^\op,
\Sp_{\PP^1}(\Shv_{\Anima}(S))\bigr)
\]
The conditions in Lemma~\ref{lemma:additivelocalization} are
$F(0)\simeq0$ and equivalences
$F(\mB)\simeq F(\mA)\oplus F(\mC')$ given by the specified maps.
Since colimits in the enriched presheaf category are computed
pointwise and commute with finite direct sums, both conditions
are preserved by arbitrary small colimits. They are likewise
preserved by tensoring pointwise with a coefficient spectrum.
Thus the inclusion preserves small colimits and is linear over
$\Sp_{\PP^1}(\Shv_{\Anima}(S))$.

For an additive local object $F$, the
$\Sp_{\PP^1}(\Shv_{\Anima}(S))$-linear localization
adjunction of Lemma~\ref{lemma:additivelocalization} followed by enriched
Yoneda gives an equivalence in $\Sp_{\PP^1}(\Shv_{\Anima}(S))$
\[
\Mor_{\mM_{\add}(S)}
\bigl(\mathcal U_{\add}^{\mot}(\mathcal D_S),F\bigr)
\simeq
\Mor_{\Shv_{\Anima}(S)\mathrm{-}\Fun}
\bigl(y(\mathcal D_S),\iota F\bigr)
\simeq
F(\mathcal D_S)
\]
The displayed mapping functor is evaluation at $\mathcal D_S$ after
inclusion into enriched presheaves. The inclusion is linear and preserves
small colimits by the preceding argument. Evaluation has the same
properties because colimits and the coefficient action are computed
pointwise. Thus the unit is absolutely compact.
\end{proof}

\section{Additive motivic \texorpdfstring{$K$}{K}-theory}
\label{section:AdditivemotivicKtheory}

Additive motivic $K$-theory first takes the enriched mapping spectrum
from the tensor unit of $\mM_{\add}(S)$ to the universal additive motive.
This spectrum lies in $\Sp_{\PP^1}(\Shv_{\Anima}(S))$, the formal
tensor inversion constructed in Section~\ref{sectionAdditivemotivicinvariants}.
Stable $\bA^1$-localization is the functor
\[
L_{\bA^1}^{\mathrm{st}}:\Sp_{\PP^1}(\Shv_{\Anima}(S))\longrightarrow\SH(S)
\]
that inverts the stabilized projections
$U\times_S\mathbb A^1_S\to U$ for $U\in\Sm_S$ and their
$\PP^1$-shifts. To identify its target, a colimit-preserving symmetric
monoidal functor out of the localized category is the same as a
functor out of ordinary Nisnevich spectra that inverts the
$\mathbb A^1$-projections and sends the spectrum of
$(\PP^1,\infty)$ to a tensor-invertible object. Applying the two
universal properties in the other order gives $\SH(S)$
\cite[Corollary~2.39]{robalo}. The localization is symmetric monoidal
because tensoring the projections with representables gives projections
for their products, and their suspension spectra and tensor shifts
generate the coefficient category. We establish the universal property
and multiplicativity of the resulting functor, compare it with the
localized presheaf of ordinary $K$-theories and its Betti realization,
and construct the Dennis trace.

\begin{definition}
\label{definition:universalmotivicK}
The additive motivic $K$-theory functor $K_{\add}^{\mot}$ is the composite
\[
\infty\Cat^{\mot}(S)
\xrightarrow{\mathcal U_{\add}^{\mot}}\mM_{\add}(S)
\xrightarrow{\Mor_{\mM_{\add}(S)}(\mathcal U_{\add}^{\mot}\mathcal D_S,-)}
\Sp_{\PP^1}(\Shv_{\Anima}(S))
\xrightarrow{L_{\bA^1}^{\mathrm{st}}}\SH(S)
\]
\end{definition}

\begin{remark}
Stable $\mathbb A^1$-localization in
Definition~\ref{definition:universalmotivicK} is applied to the enriched
mapping spectrum, not to the underlying categories. No
$\mathbb A^1$-invariance of $U\mapsto\mathcal D_S(U)$ is required.
The relative object of Remark~\ref{remark:a1-locality}, for instance,
is excluded from $\mathcal D_S(\mathbb A^1_S)$ by the trace calculation
in the introduction.
\end{remark}

\begin{remark}
The universal additive motive preserves small filtered colimits by
Theorem~\ref{theorem_add}. Corepresentation by the unit and stable
motivic localization preserve small colimits by
Proposition~\ref{proposition_compact} and the localization adjunction.
Thus their composite $K_{\add}^{\mot}$ is finitary.  Before stable $\bA^1$-localization, the
$\Sp_{\PP^1}(\Shv_{\Anima}(S))$-valued functor is corepresented by
$\mathcal U_{\add}^{\mot}(\mathcal D_S)$.  For the comparison after localization, put
\begin{equation}\label{eq:additive-motives-base-change}
\mM_{\add}^{\bA^1}(S)
=
\mM_{\add}(S)
\otimes_{\Sp_{\PP^1}(\Shv_{\Anima}(S))}
\SH(S),
\end{equation}
Corepresentation by the image of
$\mathcal U_{\add}^{\mot}(\mathcal D_S)$, followed by precomposition with
the localized universal functor, recovers $K_{\add}^{\mot}$, as shown
in the proof of Theorem~\ref{theoremuniv}.
\end{remark}

\begin{definition}
\label{definition:motivic-invariant}
A \emph{motivic invariant} is a finitary
$\Sp_{\PP^1}(\Shv_{\Anima}(S))$-enriched functor
\[
T:\infty\Cat^{\mot}(S)\longrightarrow\SH(S),
\]
where the $\Sp_{\PP^1}(\Shv_{\Anima}(S))$-valued mapping objects
of the target are obtained by applying the fully faithful right adjoint of
$L_{\bA^1}^{\mathrm{st}}$ to the $\SH(S)$-valued mapping objects.
The lax monoidal structure of the right adjoint supplies composition.
The source has the spectral enrichment
obtained by applying suspension spectra with a disjoint base point
to its Nisnevich mapping sheaves. By change of enrichment along
this suspension adjunction, one can equivalently use the
Nisnevich-space enrichment on the source and the induced
Nisnevich-space enrichment on the target. The invariant is \emph{additive} if it sends right-split
Verdier sequences to cofiber sequences.
\end{definition}

Pointwise tensoring with a motivic spectrum preserves finitarity
and additivity. The additive motivic invariants thus form the
$\SH(S)$-enriched $\infty$-category
\[
\Fun^{\add,\fin}
\bigl(\infty\Cat^{\mot}(S),\SH(S)\bigr)
\]

\begin{theorem}\label{theoremuniv}
For every additive motivic invariant $T$, there is a canonical equivalence
in $\SH(S)$
$$
\Mor_{\Fun^{\add,\fin}(\infty\Cat^{\mot}(S),\SH(S))}
(K_{\add}^{\mot},T)
\simeq
T(\mathcal D_S)
$$
\end{theorem}

\begin{proof}
The universal property of the relative tensor product in
\eqref{eq:additive-motives-base-change} gives
\[
\SH(S)\mathrm{-}\Fun^L
\bigl(\mM_{\add}^{\bA^1}(S),\SH(S)\bigr)
\simeq
\Sp_{\PP^1}(\Shv_{\Anima}(S))\mathrm{-}\Fun^L
\bigl(\mM_{\add}(S),\SH(S)\bigr),
\]
where $\SH(S)$ on the right is regarded as a
$\Sp_{\PP^1}(\Shv_{\Anima}(S))$-module through
$L_{\bA^1}^{\mathrm{st}}$.  By Theorem~\ref{theorem_add}, the right-hand side classifies the additive
finitary $\Sp_{\PP^1}(\Shv_{\Anima}(S))$-enriched functors
\[
\infty\Cat^{\mot}(S)\longrightarrow\SH(S),
\]
that is, the additive motivic invariants of
Definition~\ref{definition:motivic-invariant}.
These equivalences respect the pointwise $\SH(S)$-action, since
they are given by precomposition with the universal functors.

Let $J=\mathcal U_{\add}^{\mot}(\mathcal D_S)$. Before extension of scalars,
the tensor--mapping adjunction has left adjoint $A\mapsto A\otimes J$
and right adjoint $E\mapsto\Mor_{\mM_{\add}(S)}(J,E)$.
The tensor functor is linear and preserves colimits by the module
structure. Proposition~\ref{proposition_compact} gives the same
properties for the enriched mapping functor. Extension of scalars
along \eqref{eq:additive-motives-base-change} therefore transports the
unit and counit of the adjunction. The extended left adjoint tensors
with the image of $J$, so its right adjoint is corepresented by that
image. Under the preceding equivalence of
functor categories, the resulting corepresentable functor is precisely
$K_{\add}^{\mot}$ of Definition~\ref{definition:universalmotivicK}.

The enriched Yoneda lemma now gives, for every additive motivic
invariant $T$, an equivalence
\[
\Mor_{\Fun^{\add,\fin}
(\infty\Cat^{\mot}(S),\SH(S))}
(K_{\add}^{\mot},T)
\simeq
T(\mathcal D_S)
\]
in $\SH(S)$.
\end{proof}

\begin{corollary}\label{initiality}
There is a canonical natural transformation
\[
L_{\bA^1}^{\mathrm{st}}\Sigma^\infty_{\PP^1}
\Mor_{\infty\Cat^{\mot}(S)}
(\mathcal D_S,-)_+
\longrightarrow
K_{\add}^{\mot},
\]
and $K_{\add}^{\mot}$ is initial in the category of enriched finitary
additive motivic invariants equipped with a natural transformation from the
functor on the left.
\end{corollary}

\begin{proof}
Write $F$ for the source functor in the statement. For every additive
motivic invariant $T$, Theorem~\ref{theoremuniv} and the enriched
Yoneda lemma give natural equivalences of spaces
\[
\Map(K_{\add}^{\mot},T)
\simeq \Map_{\SH(S)}(\tu_S,T(\mathcal D_S))
\simeq \Map(F,T)
\]
The first follows by taking maps from $\tu_S$ in the equivalence of
Theorem~\ref{theoremuniv}. The second uses the suspension-spectrum and
localization adjunctions: maps from $\tu_S$ are the global sections of
$\Omega^\infty_{\PP^1}T(\mathcal D_S)$.
The mapping spaces are taken in the category of Nisnevich-space-enriched
functors to $\SH(S)$, using Definition~\ref{definition:motivic-invariant}
for the change of enrichment.

Let $\eta:F\to K_{\add}^{\mot}$ correspond to the identity of
$K_{\add}^{\mot}$ under this comparison. By naturality,
precomposition with $\eta$ induces the equivalence
\begin{equation}\label{eq:additive-k-initiality-precomposition}
\eta^*:\Map(K_{\add}^{\mot},T)\xrightarrow{\simeq}\Map(F,T)
\end{equation}
For a transformation $\alpha:F\to T$, the space of maps from
$(K_{\add}^{\mot},\eta)$ to $(T,\alpha)$ is the homotopy fiber
of \eqref{eq:additive-k-initiality-precomposition} over $\alpha$.
It is contractible, proving initiality.
\end{proof}

For motivic stable $\infty$-categories $\mC$ and $\mD$, recall that
\[
\Mor_{\infty\Cat^{\mot}(S)}
(\mC,\mD)
\in \Shv_{\Anima}(S)
\]
denotes their internal Nisnevich mapping sheaf for the enrichment of
Remark~\ref{enri}.  Its value on
$U\in\Sm_S$ is the core of the category of
$\mathcal D_S|_{\Sm_U}$-linear exact morphisms between the restrictions
$\mC|_U$ and $\mD|_U$.  This is a Nisnevich sheaf of spaces; it is not
asserted to be $\bA^1$-local.

\begin{lemma}
\label{lemma:parametrized-functor-pairing}
Let $\mC$ and $\mD$ be small idempotent-complete motivic stable
$\infty$-categories and let $T\in\Shv_{\Anima}(S)$. A $T$-parametrized
family of exact linear functors from $\mC$ to $\mD$ is a map of
Nisnevich sheaves
\[
T\longrightarrow
\Mor_{\infty\Cat^{\mot}(S)}
(\mC,\mD)
\]
Such a family determines a map of motivic spectra
\[
K_{\add}^{\mot}(\mC)\wedge
L_{\bA^1}^{\mathrm{st}}\Sigma^\infty_{\PP^1}T_+
\longrightarrow
K_{\add}^{\mot}(\mD)
\]
This construction is natural in $T$ and in the given parametrized family,
and is compatible with precomposition and postcomposition by exact
motivic linear functors.
\end{lemma}

\begin{proof}
By Theorem~\ref{theorem_add} and Proposition~\ref{proposition_compact},
the composite of the first two functors in
Definition~\ref{definition:universalmotivicK} is enriched over
$\Sp_{\PP^1}(\Shv_{\Anima}(S))$ after change of enrichment along
$\Sigma^\infty_{\PP^1}(-)_+$.
Thus the given family induces a map from
$\Sigma^\infty_{\PP^1}T_+$ into the mapping spectrum between the
additive $K$-theory values before stable $\bA^1$-localization.
By the tensor--mapping adjunction, this gives a pairing on those
values. Applying the symmetric monoidal localization
$L_{\bA^1}^{\mathrm{st}}$ gives the asserted pairing in $\SH(S)$.
The enrichment respects composition and identities, as does
symmetric monoidal localization, giving the stated naturality and
compatibility with precomposition and postcomposition.
\end{proof}

\subsection*{The additive reflection of the core}\label{paragraph:core-map-enriched-inputs}
\begin{lemma}
\label{lemma:motivic-unit-category}
For $\mC\in\infty\Cat^{\mot}(S)$, let $\mC^\simeq$ denote
its Nisnevich sheaf of maximal subgroupoids. Evaluation at the tensor
unit induces an equivalence
\[
\Mor_{\infty\Cat^{\mot}(S)}(\mathcal D_S,\mC)
\xrightarrow{\ \simeq\ }
\mC^\simeq
\]
Consequently, evaluation at the tensor unit induces a natural equivalence
of functors
\[
L_{\bA^1}^{\mathrm{st}}\Sigma^\infty_{\PP^1}
\Mor_{\infty\Cat^{\mot}(S)}(\mathcal D_S,-)_+
\simeq
L_{\bA^1}^{\mathrm{st}}\Sigma^\infty_{\PP^1}((-)^\simeq)_+
\]
In the compact-coefficient variant the corresponding statements use
$\SH^\omega$ in place of $\mathcal D_S$.
\end{lemma}

\begin{proof}
Over $U\in\Sm_S$, evaluation at the tensor unit $\tu_U$ gives an
equivalence
\[
\Fun^{\ex}_{\mathcal D_S(U)}
\bigl(\mathcal D_S(U),\mC(U)\bigr)
\simeq\mC(U)
\]
whose inverse is $X\mapsto(E\mapsto E\otimes X)$. On the slice
over $U$, the inverse uses $E\mapsto E\otimes g^*X$ at $g:V\to U$,
compatibly with restriction by linearity. For a compatible family
$F_V$, linearity gives $F_V(E)\simeq E\otimes F_V(\tu_V)$, and
compatibility with restriction identifies $F_V(\tu_V)$ with
$g^*F_U(\tu_U)$. Passing to maximal
subgroupoids gives the asserted equivalence on the slice, naturally
in $U$.
Applying the $\PP^1$-suspension spectrum functor with a disjoint
basepoint, followed by stable $\bA^1$-localization, gives the final
equivalence. In the compact-coefficient variant the same evaluation
and tensoring constructions use $\SH(U)^\omega$.
\end{proof}

By Lemma~\ref{lemma:motivic-unit-category}, evaluation at $\tu_U$
identifies the Nisnevich mapping sheaf out of $\mathcal D_S$ with the
core. Thus the source of the map in Corollary~\ref{initiality} is
the motivically localized suspension spectrum of the core.
It is finitary: the core over $U$ is represented by the free
$\mathcal D_S$-module on $y(U)\otimes\Sp^\omega$, by the free--forgetful
adjunction and evaluation on the sphere of $\Sp^\omega$. This object
is compact by Remark~\ref{remark:msinfcategory1} and
Proposition~\ref{proposition:compact-generation-motivic-categories},
and suspension and localization preserve colimits.

The ordinary additive reflection of this source is finitary and
inherits the Nisnevich enrichment by
Lemmas~\ref{lemma:underlying-additive-finitary}
and~\ref{lemma:underlying-additive-enrichment}, proved in
Section~\ref{sectionMotivicHochschildHomologyandthemotivicDundasMcCarthytheorem}
for use also in the zero-bimodule comparison. The reflection unit
has the enriched universal property of Corollary~\ref{initiality},
which identifies its target with $K_{\add}^{\mot}$ under the core map.
Lemma~\ref{lemma:underlying-additive-finitary} gives the ordinary
additive universal property even for targets that are not finitary.

\subsection*{Comparison with the presheaf of ordinary \texorpdfstring{$K$}{K}-theories}
Write $L_{\mathrm{Nis},\mathbb A^1}^{\Sp}$ for the Nisnevich and
stable $\mathbb A^1$-localization of presheaves of spectra on $\Sm_S$.
Motivic localization then inverts the suspension spectrum of
$(\PP^1,\infty)$ under tensor product, denoted by $[(\PP^1,\infty)^{-1}]$.

Motivic localization preserves colimits and takes $\Sigma^\infty_+y(U)$ to
$\Sigma^\infty_{\PP^1}U_+$. It is symmetric monoidal for
pointwise smash on presheaves, since the product of representables
is represented by $U\times_S V$ and both smash products preserve
colimits separately. By spectral Yoneda, its right adjoint,
evaluated at a motivic spectrum $E$, is the presheaf
\[
U\longmapsto
\operatorname{map}_{\SH(S)}(\Sigma^\infty_{\PP^1}U_+,E)
\]
For a motivic category $\mC$, put
\[
K_{\mathrm{pt}}(\mC):=\motiviclocalization{U\mapsto K(\mC(U))}
\]
This functor is finitary since evaluation of a Nisnevich sheaf of
categories preserves filtered colimits and ordinary connective
$K$-theory is finitary. Right-split Verdier sequences restrict to
right-split sequences over every $U$, so additivity of ordinary
$K$-theory and exactness of motivic localization give additivity of $K_{\mathrm{pt}}$.
A family of linear exact functors over $U$ acts on $K(\mC(U))$ by
evaluation at $U$ and functoriality of ordinary $K$-theory.
This gives a pairing of presheaves from the suspension spectrum of
the Nisnevich mapping sheaf and $U\mapsto K(\mC(U))$. Its composition
and unit coherences are those of evaluation and of the $K$-theory
functor. Applying motivic localization shows that $K_{\mathrm{pt}}$ is enriched in
the sense of Definition~\ref{definition:motivic-invariant}.
The classes of $\tu_U$ determine a map
$\tu_S\to K_{\mathrm{pt}}(\mathcal D_S)$. By Theorem~\ref{theoremuniv}
this gives a natural transformation
\begin{equation}\label{eq:pointwise-k-comparison}
K_{\add}^{\mot}(\mC)\longrightarrow K_{\mathrm{pt}}(\mC)
\end{equation}
At $\mC=\mathcal D_S$ it sends the enriched unit to the tensor-unit class,
by the evaluation formula in the proof of Theorem~\ref{theoremuniv}.

\subsection*{Motivic ring spectra and Betti realization}
Recall from Example~\ref{moduleexample} the Nisnevich sheaf $\mathcal P_{\mE}$ of modules which locally belong to the thick subcategory generated by free modules on dualizable spectra.

\begin{definition}
For an associative motivic ring spectrum $\mE$ over $S$, its additive
motivic $K$-theory is defined by
$K_{\add}^{\mot}(\mE):=K_{\add}^{\mot}(\mathcal P_{\mE})$.
\end{definition}

\begin{corollary}
The enriched endomorphism spectrum of additive motivic $K$-theory satisfies
\[
\Mor_{\Fun^{\add,\fin}(\infty\Cat^{\mot}(S),\SH(S))}
(K_{\add}^{\mot},K_{\add}^{\mot})
\simeq
K_{\add}^{\mot}(\tu_S)
\]
\end{corollary}

\begin{proof}
By Theorem~\ref{theoremuniv}, the left-hand side is
$K_{\add}^{\mot}(\mathcal D_S)$. Since
$\mathcal P_{\tu_S}\simeq\mathcal D_S$,
the definition of $K_{\add}^{\mot}(\tu_S)$ gives
$K_{\add}^{\mot}(\mathcal D_S)\simeq K_{\add}^{\mot}(\tu_S)$.
\end{proof}

\begin{example}[Products of motivic ring spectra]\label{example:ring-products}
Let $R_1$ and $R_2$ be associative motivic ring spectra over $S$.
The two factor idempotents split a module over $R_1\times R_2$ into
modules over $R_1$ and $R_2$, compatibly with pullback. Over
$u:U\to S$, a free module on a dualizable spectrum $T$ corresponds
to $(T\otimes u^*R_1,T\otimes u^*R_2)$. The free module in either
factor alone is a retract of this pair. Taking the thick
subcategories generated locally by these modules therefore gives
$\mathcal P_{R_1\times R_2}\simeq\mathcal P_{R_1}\times\mathcal P_{R_2}$.
The inclusion of the first factor and the projection to the second
form a right-split Verdier sequence. Their linear right adjoints
are the first projection and the second inclusion, and the
projection cofiber sequence is the direct-sum decomposition.
Additivity gives
\[
K_{\add}^{\mot}(R_1\times R_2)
\simeq K_{\add}^{\mot}(R_1)\oplus K_{\add}^{\mot}(R_2)
\]
\end{example}

For a spectrum $B\in\Sp$ and $Z\in\SH(S)$, write $B\odot Z$
for the canonical action of spectra on the presentable stable
$\infty$-category $\SH(S)$. In particular, $B\odot\tu_S$ is the
constant motivic spectrum on $B$. For an associative ordinary ring
spectrum $B$, write $\operatorname{Perf}(B)$ for the stable
$\infty$-category of perfect right $B$-modules.

\begin{proposition}\label{prop:pointwise-betti-retract}
Let $R$ be an associative motivic ring spectrum over a qcqs scheme $S$.
An algebra map $B\odot\tu_S\to R$ from the constant motivic spectrum
of an associative ring spectrum $B$ induces a map
\[
K(\operatorname{Perf}(B))\odot\tu_S\longrightarrow K_{\add}^{\mot}(R)
\]

Let $R$ be an associative motivic ring spectrum over $\bC$ and let
$\operatorname{Re}_{\mathrm B}:\SH(\bC)\to\Sp$ be complex Betti realization.
There are natural maps
\[
\operatorname{Re}_{\mathrm B}K_{\add}^{\mot}(R)
\longrightarrow
\operatorname{Re}_{\mathrm B}K_{\mathrm{pt}}(\mathcal P_R)
\longrightarrow K\bigl(\operatorname{Perf}(\operatorname{Re}_{\mathrm B}R)\bigr)
\]
Write $c:\Sp\to\SH(\bC)$ for the constant-spectrum functor.
Suppose that an algebra map $c(\operatorname{Re}_{\mathrm B}R)\to R$
realizes to the identity under $\operatorname{Re}_{\mathrm B}c\simeq\id$.
Then the second map and the composite have sections.
\end{proposition}

\begin{proof}
For a small idempotent-complete stable $\infty$-category $\mathcal B$,
form the free $\mathcal D_S$-linear category
$\mathcal D_S\otimes\underline{\mathcal B}$ on its constant Nisnevich
sheaf. This construction preserves filtered colimits and right-split
Verdier sequences: tensoring preserves the adjunctions and projection
cofiber sequences specifying the splittings, as in
Proposition~\ref{proposition:compact-right-split}.
Applying $K_{\add}^{\mot}$ and then $\operatorname{map}_{\SH(S)}(\tu_S,-)$
gives a spectrum-valued additive invariant. Spectral global sections
are exact and preserve filtered colimits by compactness of $\tu_S$.
On small stable categories the invariant factors through idempotent
completion, hence inverts Morita equivalences. By
\cite[Theorem~10.3]{blumberg2013a}, the class of the unit in the
spectral global sections of $K_{\add}^{\mot}(\mathcal D_S)$ (the
value of the invariant at $\mathcal B=\Sp^\omega$) classifies a
transformation from ordinary connective $K$-theory to this invariant.
At $\mathcal B=\operatorname{Perf}(B)$,
the adjunction between $(-)\odot\tu_S$ and
$\operatorname{map}_{\SH(S)}(\tu_S,-)$ gives a map from
$K(\mathcal B)\odot\tu_S$ to
$K_{\add}^{\mot}(\mathcal D_S\otimes\underline{\mathcal B})$.
Taking constant modules and extending scalars along $B\odot\tu_S\to R$ carries $B$ to $R$ and
preserves finite colimits and retracts. Over each smooth $U$ its image
therefore lies in $\mathcal P_R(U)$, compatibly with restriction.
The induced functor from the free $\mathcal D_S$-linear category to
$\mathcal P_R$ gives the claimed map.

Relative Betti realization for smooth $U$ over $\bC$ gives a
pullback-compatible symmetric monoidal functor to sheaves of spectra on
$U(\bC)$ \cite[Remark~11.7]{BachmannHoyoisNorms}. A dualizable sheaf on
the analytic space $U(\bC)$ is locally constant with finite stalks. Indeed, its
stalk is dualizable. A map from a constant finite spectrum realizing
an equivalence at a stalk extends to an open neighborhood by compactness
of that finite spectrum. Its cofiber is dualizable. The identity
of the cofiber has zero germ at the chosen point in its internal
endomorphism sheaf, since the stalk of that cofiber is zero and
internal endomorphisms are computed using its dual. The identity
therefore vanishes on a smaller neighborhood, where the original
map is an equivalence.

By compatibility with pullback, the algebra $R|_U$ realizes to the
constant sheaf of algebras with value $\operatorname{Re}_{\mathrm B}R$.
A free module on a dualizable spectrum therefore realizes to a
locally constant sheaf of perfect right $\operatorname{Re}_{\mathrm B}R$-modules.
These sheaves are closed under finite colimits and retracts. A
Nisnevich cover gives local sections in the analytic topology, so the
same conclusion holds for every module of $\mathcal P_R(U)$.
Write $\Pi_\infty(U(\bC))$ for the singular anima of the analytic
space. Monodromy identifies these locally constant module sheaves with
functors from $\Pi_\infty(U(\bC))$ to
$\operatorname{Perf}(\operatorname{Re}_{\mathrm B}R)$.
Indeed, the space-valued monodromy equivalence
\cite[Theorem~A.1.15]{lurie.higheralgebra} on the locally contractible
analytic space extends to spectrum objects and then to modules over
the constant algebra; the condition of perfect stalks restricts the
values to the perfect modules.
Applying $K$ to the evaluations of this diagram of categories gives
a natural map
\[
K(\mathcal P_R(U))\longrightarrow
\lim_{\Pi_\infty(U(\bC))}K(\operatorname{Perf}(\operatorname{Re}_{\mathrm B}R))
\simeq
\operatorname{map}_{\Sp}\bigl(\Sigma^\infty_+U(\bC),
 K(\operatorname{Perf}(\operatorname{Re}_{\mathrm B}R))\bigr)
\]
where the limit is of the constant diagram. Monodromy and evaluation
are natural under pullback.
The right adjoint to motivic localization followed by Betti
realization has the displayed cochain formula, since the composite
takes the suspension spectrum of the representable $U$ to
$\Sigma^\infty_+U(\bC)$. The adjunction gives the second comparison.
The first is the Betti realization of \eqref{eq:pointwise-k-comparison}.

Given the algebra lift in the statement, taking constant spectra
and extending scalars along the lift defines exact functors from
$\operatorname{Perf}(\operatorname{Re}_{\mathrm B}R)$ to
$\mathcal P_R(U)$ compatible with restriction. They take the rank-one free
$\operatorname{Re}_{\mathrm B}R$-module to $R|_U$ and preserve finite
colimits and retracts, so their images satisfy the defining condition of
$\mathcal P_R(U)$. Motivic localization followed by Betti realization takes a constant
presheaf of ordinary spectra to its value, since it preserves colimits
and takes the suspension spectrum of the terminal representable to the
sphere. The functors just constructed therefore give a map from
$K(\operatorname{Perf}(\operatorname{Re}_{\mathrm B}R))$ to
$\operatorname{Re}_{\mathrm B}K_{\mathrm{pt}}(\mathcal P_R)$.
Under relative realization they are the constant families of the
original perfect modules. The composite with the second comparison
is thus the identity by adjunction.

The general-base map constructed above, applied to the algebra lift,
gives the section of the composite after Betti realization. Indeed,
after the pointwise comparison its realization and the constant-family
construction agree: on the free $\mathcal D_{\mathbb C}$-linear category on an
ordinary stable category both transformations are classified by the
tensor-unit class at $\Sp^\omega$, by \cite[Theorem~10.3]{blumberg2013a}
and \eqref{eq:pointwise-k-comparison}. Extension to $\mathcal P_R$
preserves the agreement.
\end{proof}

\subsection*{Multiplicativity of additive motivic \texorpdfstring{$K$}{K}-theory}
\begin{theorem}
\label{rem_multiplicative}
The functor
$$
K_{\add}^{\mot}:
\infty\Cat^{\mot}(S)
\longrightarrow
\SH(S)
$$
is lax symmetric monoidal.
\end{theorem}

\begin{proof}
By Corollary~\ref{corollary_monoidal},
$\mathcal U_{\add}^{\mot}$ is symmetric monoidal and
$J=\mathcal U_{\add}^{\mot}(\mathcal D_S)$ is the tensor unit of
$\mM_{\add}(S)$. The enriched functor corepresented by $J$ is lax
symmetric monoidal by the enriched Yoneda construction
\cite[Lemma~9.1 and Section~9]{HeineEnrichedWeakAction}.
Its product is induced by the enriched tensor product:
\[
\begin{aligned}
\Mor_{\mM_{\add}(S)}(J,X)\otimes\Mor_{\mM_{\add}(S)}(J,Y)
&\longrightarrow \Mor_{\mM_{\add}(S)}(J\otimes J,X\otimes Y)\\
&\simeq \Mor_{\mM_{\add}(S)}(J,X\otimes Y)
\end{aligned}
\]
The second map uses the inverse of $J\otimes J\simeq J$.
The unit represents $\id_J$, and the associativity, symmetry, and
unit coherences are those of the symmetric monoidal enrichment.

The functor $L_{\bA^1}^{\mathrm{st}}$ is symmetric monoidal by the
localization argument at the beginning of the section. More explicitly,
the kernel is generated as a localizing subcategory by cofibers of the
stabilized $\mathbb A^1$-projections and their $\PP^1$-shifts; tensoring
with suspended representables gives cofibers of the projections for
their products. The generating family of the formal inversion in
Section~\ref{sectionAdditivemotivicinvariants} therefore makes the kernel
a tensor ideal. The three functors of
Definition~\ref{definition:universalmotivicK} consequently compose to a
lax symmetric monoidal functor.
\end{proof}

\begin{proposition}
Let $n\geq1$ and let $\mE$ be a motivic $\bE_{n+1}$-ring spectrum over $S$.
Then $K_{\add}^{\mot}(\mE)$ is a motivic $\bE_n$-ring spectrum over $S$.
\end{proposition}

\begin{proof}
The Nisnevich sheaf
\[
\Mod_\mE(\SH):\Sm_S^{\op}\longrightarrow\Pr^L
\]
canonically lifts to $\bE_n$-algebras in $\Pr^L$; see
\cite[Corollary~5.1.2.6]{lurie.higheralgebra}. Over each $U$ this
construction takes place in presentable $\SH(U)$-module categories, so
the $\bE_n$-operations are $\SH(U)$-linear in each variable.
The free-module functor is $\bE_n$-monoidal. The monoidal operations
preserve free modules on dualizable spectra because the tensor product of
dualizable spectra is dualizable. The unit is free on $\tu_U$.
Exactness in each variable and preservation of retracts give the same
assertion on the thick subcategories generated by these free modules.
For objects of $\mathcal P_{\mE}(U)$ we may check this after a common
Nisnevich refinement. The operations are $\mathcal D_S(U)$-linear and
commute with restriction, so $\mathcal P_{\mE}$ is an $\bE_n$-algebra in
$\infty\Cat^{\mot}(S)$. By Theorem~\ref{rem_multiplicative},
$K_{\add}^{\mot}$ is lax symmetric monoidal and therefore carries
$\bE_n$-algebras to $\bE_n$-algebras. Thus $K_{\add}^{\mot}(\mE)$ is a motivic
$\bE_n$-ring spectrum.
\end{proof}

\subsection*{The pointwise Dennis trace}\label{paragraph:pointwise-dennis-trace}
For a motivic stable $\infty$-category $\mC$, the ordinary Dennis
traces $K(\mC(U))\to\operatorname{THH}(\mC(U))$ are natural in the
exact restriction functors. Applying motivic localization to the resulting map of
presheaves of spectra and precomposing with \eqref{eq:pointwise-k-comparison}
gives
\[
K_{\add}^{\mot}(\mC)\longrightarrow K_{\mathrm{pt}}(\mC)
\longrightarrow
\motiviclocalization{U\mapsto\operatorname{THH}(\mC(U))}
\]
Here $\operatorname{THH}$ denotes ordinary topological Hochschild
homology. It is Morita invariant and localizing
\cite[Lemma~10.1 and Proposition~10.2]{blumberg2013a}. The target is finitary and additive by the same evaluation and
motivic localization argument as for $K_{\mathrm{pt}}$.

The transformation respects the enrichment over Nisnevich sheaves of
spaces. Indeed, for a family of exact linear functors as in
Lemma~\ref{lemma:parametrized-functor-pairing}, evaluation over $U$
gives a family of exact functors on the categories of sections over $U$.
Naturality of the ordinary Dennis trace with
respect to that family intertwines the two pairings before applying
motivic localization.

For $X\in\mC(S)$, tensoring with its restrictions gives an exact
$\mathcal D_S$-linear functor $\mathcal D_S\to\mC$, given on $U$ by
$T\mapsto T\otimes X|_U$. The action is compatible with restriction,
and the functor sends $\tu_S$ to $X$. By Corollary~\ref{initiality},
the object class of $X$ is the image of the unit of
$K_{\add}^{\mot}(\mathcal D_S)$ under $K_{\add}^{\mot}$ of this functor.
The pointwise comparison carries it to the image of $[X]$ in
$\pi_{0,0}K_{\mathrm{pt}}(\mC)$ under the canonical map from
$\pi_0K(\mC(S))$.
The ordinary Dennis trace carries $[X]$ to the degree-zero cyclic
class of $\id_X$. This follows by naturality from the calculation
on the sphere object in the category of finite spectra
\cite[Theorem~10.6]{blumberg2013a}, using the exact functor taking the
sphere to $X$. By spectral Yoneda, the identity class over $S$
defines a map from the suspension spectrum of $y(S)$ to the
presheaf of Hochschild spectra. Its image under motivic localization is therefore
the trace of the object class in $\SH(S)$. In particular, the
trace of the enriched unit at $\mC=\mathcal D_S$ is the image of
$\id_{\tu_S}$.

Elmanto's $\mathbb A^1$-vanishing theorem
\cite[Theorem~2.2.1]{ElmantoTHH} concerns the presheaf with value
$\operatorname{THH}(A)\simeq\operatorname{THH}(\operatorname{Perf}(A))$
on an affine scheme $\operatorname{Spec}A$. Here the input to ordinary
$\operatorname{THH}$ is the category of sections $\mC(U)$. For
$\mC=\mathcal D_S$, the comparison used to construct
\eqref{equation:pointwise-ring-comparison} is a map from
$U\mapsto\operatorname{THH}(\SH(U)^{\mathrm{dual}})$ to the presheaf of
sphere sections
\[
U\longmapsto
\operatorname{map}_{\SH(S)}
  \bigl(\Sigma^\infty_{\PP^1}U_+,\tu_S\bigr)
\]
The projection $U\times\mathbb A^1\to U$ induces an equivalence on
motivic suspension spectra, so the target is already $\mathbb A^1$-local
and the comparison factors through $\mathbb A^1$-localization. At $S$, the degree-zero class of $\id_{\tu_S}$ just described maps
to its categorical trace, $\id_{\tu_S}$. The factored comparison
therefore sends the localized class to $[\id_{\tu_S}]$, which is nonzero
for nonempty $S$ by Remark~\ref{remark:a1-locality}. Remark~\ref{remark:pointwise-thh-sphere-retract}
gives the sphere retraction in $\SH(S)$ and its extension to the
assembly telescope.

\subsection*{Multiplicativity of the pointwise trace}
Evaluation over $U$ takes the relative tensor product of motivic
categories to a lax symmetric monoidal comparison. On two inputs the
map from the tensor product of the categories of sections is induced
by the balanced tensor pairing followed by the Nisnevich localization
unit. On the monoidal unit it uses the exact symmetric monoidal
functor from finite spectra to $\mathcal D_S(U)$ taking the sphere to
$\tu_U$. For finite families the comparisons are tensor pairings
commuting with restriction.

Ordinary connective
$K$-theory and its Dennis trace to ordinary topological Hochschild
homology are lax symmetric monoidal
\cite[Corollary~7.2 and Theorem~7.3]{BlumbergGepnerTabuadaMultiplicative}.
Consequently their pointwise presheaves and the map between them
have these structures. Motivic localization preserves the structures
because it is symmetric monoidal for pointwise smash. The products
are compatible with the Nisnevich enrichment, since evaluation of
parametrized functors and tensoring commute before applying localization.

For \eqref{eq:pointwise-k-comparison}, use Day convolution on the
finitary Nisnevich-enriched functors to $\SH(S)$. The proof of
Theorem~\ref{theorem_add} identifies these with enriched functors on
the compact motivic categories. For a compact $\mX$, write
\[
h_\mX=L_{\bA^1}^{\mathrm{st}}\Sigma^\infty_{\PP^1}
\Mor_{\infty\Cat^{\mot}(S)}(\mX,-)_+
\]
for the covariant representable with localized spectral coefficients.
In particular $h_{\mathcal D_S}$ is the Day unit.
By enriched Yoneda, the additive relations are generated by
$0\to h_0$ and
\[
h_\mB\longrightarrow h_\mA\oplus h_\mC
\]
for compact right-split Verdier sequences
$\mA\xrightarrow{i}\mB\xrightarrow{p}\mC$, with components induced
by $i$ and $p^r$, after tensoring with a set of generators of $\SH(S)$
closed under suspension and desuspension.
Restriction to compact sequences suffices by
Proposition~\ref{proposition:compact-right-split}.
Day convolution with $h_\mD$ takes the latter relation to the one
for the sequence tensored by $\mD$, using
$h_\mX\otimes_{\mathrm{Day}}h_\mD\simeq h_{\mX\otimes\mD}$.
These sequences remain right-split with compact terms by
Propositions~\ref{proposition:tensor-right-split}
and~\ref{proposition:compact-generation-motivic-categories};
the zero relation is preserved as well. The colimit and tensor
argument of Proposition~\ref{proposition:additive-day-localization}
therefore gives a symmetric monoidal additive localization. The new unit is $K_{\add}^{\mot}$
by Corollary~\ref{initiality}. Its multiplication corresponds to
Theorem~\ref{rem_multiplicative}, since the map from the suspended
representable is defined by the tensor unit and the pairings on
enriched maps from it. The unit of the algebra $K_{\mathrm{pt}}$ in
this functor category is classified by the compatible classes of
$\tu_U$. Its underlying natural transformation is therefore
\eqref{eq:pointwise-k-comparison}. Composing with the localized
ordinary Dennis trace proves that the pointwise trace is lax
symmetric monoidal.

\subsection*{Failure of compact coefficients}\label{passage:compact-core-contraction}
Replacing $\mathcal D_S$ by $\SH^\omega$ in the object-class construction
would give a trivial additive theory. Indeed, let $E$ be the compact
relative suspension spectrum of Remark~\ref{remark:a1-locality}.
For any $\SH^\omega$-linear motivic category $\mC$, the assignment
$(t,X)\mapsto t^*E\otimes X$, for $t:U\to\mathbb A^1_S$ and
$X\in\mC(U)^\simeq$, defines a map
$y(\mathbb A^1_S)\times\mC^\simeq\to\mC^\simeq$ of Nisnevich
sheaves. Its restrictions at zero and one are the constant zero
object and the identity, respectively. Motivic localization preserves
products and makes the affine line contractible, so the localized
core is contractible, naturally in $\mC$. Its localized
suspension spectrum with a disjoint basepoint is the constant functor
with value $\tu_S$. The constant source is the localized suspension spectrum of the
mapping sheaf out of the zero category, since that sheaf is terminal.
By Yoneda, in either the ordinary or the Nisnevich-enriched
functor category the space of transformations to an additive functor
$F$ is $\Map_{\SH(S)}(\tu_S,F(0))$, which is contractible.
The additive reflection is therefore zero.

The formal replacement of $\mathcal D_S$ by $\SH^\omega$ in
Definition~\ref{definition:universalmotivicK} would also yield the zero
functor. Evaluation at the unit identifies the identity and zero
endofunctors with the unit and zero objects (Lemma~\ref{lemma:motivic-unit-category}).
By the contraction and functoriality of the enriched universal
additive functor, the identity and zero classes agree in the localized
endomorphism spectrum of the unit motive. Since stable motivic localization is symmetric monoidal,
composition makes every localized mapping spectrum out of that motive
a module over this endomorphism spectrum, whose unit is zero.
Thus all these mapping spectra vanish. In contrast, indexed motivic
Hochschild homology retains the varying categories of spectra and
imposes only Nisnevich localization (Definition~\ref{definition:motivic-mhh}).

\section{Motivic Hochschild homology and the motivic Dundas--McCarthy theorem}
\label{sectionMotivicHochschildHomologyandthemotivicDundasMcCarthytheorem}

We introduce motivic bimodules with values over $U\in\Sm_S$ in
$\SH(U)$. Motivic Hochschild homology is defined by twisted-arrow
colimits in each $\SH(U)$, followed by Nisnevich localization and
evaluation at $S$ (Definition~\ref{definition:motivic-mhh}). We prove its fiberwise
exactness and additivity (Lemma~\ref{lemmafibex},
Proposition~\ref{propositionMHHadd}, and Theorem~\ref{theoremMadd}).
Its unstable analogue admits a cyclic bar description
(Proposition~\ref{cycbar-realization}).

For dualizable coefficients, we construct laced additive motivic
$K$-theory by the universal property of Corollary~\ref{corollary:intrinsic-laced-additive-universality};
at the zero bimodule it recovers additive motivic $K$-theory
(Corollary~\ref{corollary:intrinsic-laced-K-zero}).
The motivic Dundas--McCarthy theorem identifies the universal
fiberwise exact approximation of the reduced theory, via the Dennis
trace, with motivically localized sectionwise topological Hochschild
homology with coefficients in the ordinary mapping spectra from
the motivic unit to the bimodule values. This sectionwise construction
is distinct from the indexed construction of motivic Hochschild
homology above. The trace comparison respects
the assembly maps for $S^1$ and $\PP^1$; inverting the latter gives
the first motivic derivative (Theorem~\ref{theorem:intrinsic-motivic-DM}).
Here dualizability is a condition on the spectra acting on
the underlying categories, not on the values of the bimodules.

\begin{definition}\label{definition:motivic-bimodule}
\textbf{The underlying category.} A motivic bimodule has an underlying small
$\mathcal D_S$-linear motivic stable $\infty$-category whose fibers
$\mC(U)$ have compatible $\SH(U)$-enrichments admitting tensors by
$\mathcal D_S(U)$ with the given action. The restriction functors
are enriched after change of enrichment along pullback, compatibly
with these tensors and the restriction coherences. Functors between
such categories are enriched $\mathcal D_S$-linear exact motivic
functors whose linearity comparisons agree with those of the
enriched tensors.

\smallskip
\noindent\textbf{The bimodule and its restriction maps.} A \emph{motivic bimodule} is a pair $(\mC,M)$ with $\mC$ such a
category and, for every $U\in\Sm_S$, a functor
\[
M_U:\mC(U)^\op\times\mC(U)\longrightarrow\SH(U)
\]
exact in each variable and equipped with coherent unital and
associative actions
\[
\Mor_{\mC(U)}(X',X)\otimes M_U(X,Y)\otimes
\Mor_{\mC(U)}(Y,Y')\longrightarrow M_U(X',Y')
\]
For each $g:V\to U$, there are coherent base-change morphisms
\[
g^*M_U(X,Y)\longrightarrow M_V(g^*X,g^*Y)
\]
compatible with both actions via the enriched restriction maps
$g^*\Mor_{\mC(U)}(X,Y)\to\Mor_{\mC(V)}(g^*X,g^*Y)$.
For $W\xrightarrow{h}V\xrightarrow{g}U$, the map for $gh$
agrees coherently with the composite of the maps for $g$ and $h$
under $(gh)^*\simeq h^*g^*$; the identity map acts as the identity,
with all higher coherences. We call this structure \emph{lax}.

\smallskip
\noindent\textbf{Nisnevich descent.} For each Nisnevich cover with \v{C}ech nerve
$p_\bullet:U_\bullet\to U$ and $X,Y\in\mC(U)$, the induced map
\[
M_U(X,Y)\longrightarrow
\lim_{[n]\in\Delta}(p_n)_*M_{U_n}(p_n^*X,p_n^*Y)
\]
must be an equivalence in $\SH(U)$. The maps from $M_U(X,Y)$
to the terms of this limit are adjoint to the lax pullback maps
along $p_n$. Their compatibility under maps of the \v{C}ech nerve
follows from the composition coherences of the lax pullback maps.

\smallskip
\noindent\textbf{Morphisms.} A morphism $(\mC,M)\to(\mD,N)$ consists of an enriched exact
functor $f:\mC\to\mD$ linear over the chosen coefficients, as
specified above, and coherent morphisms
\[
M_U(X,Y)\longrightarrow N_U(fX,fY)
\]
respecting both actions and compatible with the lax restriction
maps. For $g:V\to U$, this compatibility identifies the two composites
from $g^*M_U(X,Y)$ to $N_V(fg^*X,fg^*Y)$, using $g^*f\simeq fg^*$,
with the corresponding higher coherences.
These morphisms compose homotopy coherently. We write
$\BiMod^{\mot}(S)$ for the resulting $\infty$-category.
\end{definition}

For the comparisons with compact coefficients below, the same
bimodule definition applies with $\SH^\omega$ in place of
$\mathcal D_S$, using $\SH^\omega$-modules in
$\Shv_{\infty\Cat^\perf}(S)$.

\subsection*{The indexed structure of motivic bimodules}
In either coefficient setting the forgetful functor retains the
underlying category with its specified $\SH(U)$-enrichments and
forgets the bimodule. For dualizable coefficients, forgetting the
enrichments also gives a functor to $\infty\Cat^{\mot}(S)$ of
Section~\ref{sectionAdditivemotivicinvariants}.

For a fixed $\mC$, the lax restriction data in
Definition~\ref{definition:motivic-bimodule} are the data of a section
of the cartesian fibration over $\Sm_S^{\op}$ whose right transport
along $g^{\op}$, for $g:V\to U$, is
\[
N\longmapsto g_*N(g^*-,g^*-)
\]
The enriched actions on this transport use enriched restriction
and the lax monoidal structure of $g_*$. The maps of a section are
adjoint to the lax base-change maps in the definition. Varying
$\mC$, restriction along its enriched functors gives the cartesian
fibration that forgets the bimodule. Its morphisms over
$f:\mC\to\mD$ are the coefficient maps $M\to f^*N$
\cite[\S3.2]{lurie.highertopos}.

\begin{remark}[Enriched mapping bimodules]\label{remark:mapping-bimodule-descent}
\textbf{Exactness.} The enriched mapping objects are exact in both variables. Applying
$\operatorname{map}_{\SH(U)}(\tu_U,-)$ recovers the canonical spectral
enrichment of $\mC(U)$ because the tensor
adjunction for finite spectra acting through the sphere unit identifies
the spectral mapping objects and their composition. The enriched
composition, by the same tensor--mapping adjunction, makes each
mapping-object functor a spectral functor with values in $\SH(U)$.
Spectral co-Yoneda expresses $\Mor_{\mC(U)}(X,Y)$, as a functor of
$X$, as the coend of $\operatorname{map}_{\mC(U)}(X,Z)$ acting on
$\Mor_{\mC(U)}(Z,Y)$. The ordinary mapping spectrum is exact in $X$
as a contravariant functor, and the action of spectra and the coend
preserve finite colimits. For exactness in $Y$, use the coend of
$\operatorname{map}_{\mC(U)}(Z,Y)$ acting on
$\Mor_{\mC(U)}(X,Z)$ and exactness of the ordinary mapping spectrum
in $Y$.

\smallskip
\noindent\textbf{Nisnevich descent.} Enriched restriction supplies the base-change morphisms
\[
g^*\Mor_{\mC(U)}(X,Y)\longrightarrow\Mor_{\mC(V)}(g^*X,g^*Y)
\]
For $\Mor_\mC$ to be a motivic bimodule as in
Definition~\ref{definition:motivic-bimodule}, we also require Nisnevich
descent. In the compact-coefficient
variant, test descent against a compact $T\in\SH(U)$. By tensor--mapping
adjunction and $p_n^*\dashv(p_n)_*$ the test on the $n$-th term is
$\Map_{\mC(U_n)}(p_n^*(T\otimes X),p_n^*Y)$. Descent for $\mC$ gives the
limit $\Map_{\mC(U)}(T\otimes X,Y)$, and compact tests detect equivalences.
For $\mathcal D_S$ and $\mathcal P_R$ with their ambient enrichments, use
the same argument in the presentable categories of spectra and right
modules, respectively. Their Nisnevich descent applies to $T\otimes X$
in the ambient category, where pullback commutes with the tensor. The
mapping objects of the small categories are those of the ambient
categories on their objects.
Example~\ref{example:failure-of-mapping-base-change}
shows that the enriched restriction maps need not be equivalences.
\end{remark}

\begin{example}[Failure of base change for mapping objects]
\label{example:failure-of-mapping-base-change}
In the compact-coefficient variant, let $S$ be nonempty and set $\mC(U)=\SH(U)^\omega$.
Write $j:\mathbb G_{m,S}\hookrightarrow\mathbb A^1_S$ for the complement
of the zero section $i:S\hookrightarrow\mathbb A^1_S$.
For $X=j_\#\mathbf 1_{\mathbb G_{m,S}}$ and
$Y=\mathbf 1_{\mathbb A^1_S}$, the adjunctions for $j$ and the projection
formula for $j_\#$ \cite[Theorem~2.4.50]{WhiteheadCD} give $\Mor(X,Y)\simeq j_*j^*Y$.
Indeed, for each compact test $T$, the projection formula gives
$T\otimes X\simeq j_\#j^*T$. Maps from $j_\#j^*T$ to $Y$ are maps from
$j^*T$ to $j^*Y$ by $j_\#\dashv j^*$, hence maps from $T$ to $j_*j^*Y$
by $j^*\dashv j_*$.
Thus the mapping-object base-change map along
$i$ is $i^*j_*\mathbf 1_{\mathbb G_{m,S}}\to 0$: the target vanishes
since $i^*j_\#\mathbf 1_{\mathbb G_{m,S}}=0$.
The localization triangle \cite[Theorem~2.4.50]{WhiteheadCD}
is
\[
i_*i^!\mathbf 1_{\mathbb A^1_S}\longrightarrow\mathbf 1_{\mathbb A^1_S}
\longrightarrow j_*j^*\mathbf 1_{\mathbb A^1_S}
\]
Let $p:\mathbb A^1_S\to S$ be the projection and $q=pj$. Applying
$i^*$ to the counit $p^*p_*\to\id$ gives a natural transformation
$p_*\to i^*$, since $pi=\id_S$. Apply this transformation to the
localization triangle. On the first term it identifies with the identity
under $p_*i_*\simeq\id\simeq i^*i_*$. On the middle term it is an
equivalence since $p^*$ is fully faithful: the projection formula and
$\mathbb A^1$-invariance give the counit equivalence
$p_\#p^*T\simeq T\otimes p_\#\tu_{\mathbb A^1_S}\simeq T$.
Since $p_*$ and $i^*$ are exact, the comparison on the third term gives
\[
q_*\tu_{\mathbb G_{m,S}}\simeq i^*j_*\tu_{\mathbb G_{m,S}}
\]
By adjunction and the projection formula for $q_\#$, the left-hand
side is the internal Hom from $q_\#\tu_{\mathbb G_{m,S}}$ to $\tu_S$.
The section at $1$ splits $q_\#\tu_{\mathbb G_{m,S}}$ as
$\tu_S\oplus\Sigma^\infty_{\PP^1}(\mathbb G_{m,S},1)
\simeq\tu_S\oplus\Sigma^{1,1}\tu_S$. Dualizing gives
\[
i^*j_*\mathbf 1_{\mathbb G_{m,S}}
\simeq \mathbf 1_S\oplus\Sigma^{-1,-1}\mathbf 1_S
\]
The source of the base-change map is thus nonzero by
Remark~\ref{remark:a1-locality}, whereas its target is zero.
\end{example}

\begin{definition}\label{definition:internal-lace}

Let $(\mC,M)$ be a motivic bimodule and let $U\in\Sm_S$. A laced object
over $U$ is a pair $(X,\alpha)$ with $X\in\mC(U)$ and
$\alpha:\tu_U\to M_U(X,X)$.

\smallskip
\noindent\textbf{The enriched laced category.} To construct the enriched mapping objects
and composition for these pairs, form the $\SH(U)$-enriched collage of $M_U$. It has two copies
$\mC(U)_-$ and $\mC(U)_+$. Within each copy, use the mapping
objects of $\mC(U)$. From $X_-$ to $Y_+$, use $M_U(X,Y)$, and
from the plus copy to the minus copy use the zero object. Composition is
supplied by the coherent bimodule actions. A string of arrows in the
collage that crosses from the minus copy to the plus copy uses the
iterated bimodule action. Strings with a reverse crossing have zero
tensor product of mapping objects.
To form the enriched arrow category of the collage, take enriched
functors from the $\SH(U)$-enriched category freely generated by one
arrow $0\to1$. Its endomorphism objects at $0$ and $1$ and its mapping
object from $0$ to $1$ are $\tu_U$. Its mapping object from $1$ to $0$
is zero. An enriched functor from this category specifies two objects
and a morphism from the first to the second. For the enriched functor category and its mapping objects, see
\cite[Theorems~4.102 and 4.119]{heine2024bienrichedinftycategories}.
In this arrow category, restrict the endpoints to these two copies, and pull back
the endpoint functor along the diagonal
$\mC(U)\to\mC(U)\times\mC(U)$. Define $\Lace_U(\mC,M)$ to be
this pullback in enriched $\infty$-categories. Its composition and
all higher coherences are inherited from this construction.

The \hyperref[passage:laced-mapping-objects]{mapping objects} and \hyperref[passage:laced-restriction]{restriction functors} are described below.
\end{definition}

\subsection*{Mapping objects of laced objects}\label{passage:laced-mapping-objects}
A map from $(X,\alpha)$ to $(Y,\beta)$ consists of $f:X\to Y$
and a homotopy between $M_U(X,f)\alpha$ and $M_U(f,Y)\beta$ in
$\Map_{\SH(U)}(\tu_U,M_U(X,Y))$.
In the enriched arrow category, a map between two arrows consists of
maps between their sources and between their targets, together with a
homotopy making the square commute. The enriched mapping object is
the pullback of the two composition maps from the endpoint mapping
objects to $M_U(X,Y)$. Restricting along the diagonal identifies the
source and target maps, giving the homotopy equalizer
\[
\Mor_{\Lace_U(\mC,M)}((X,\alpha),(Y,\beta))
\longrightarrow \Mor_{\mC(U)}(X,Y)
\mathrel{\substack{\displaystyle\longrightarrow\\[-0.6ex]
                    \displaystyle\longrightarrow}} M_U(X,Y)
\]
The two arrows are induced by composition with $\alpha$ and $\beta$,
respectively. Applying $\Map_{\SH(U)}(\tu_U,-)$ recovers the mapping
space described above. Enriched composition is induced by
composition in $\mC(U)$ and the two actions on $M_U$.

\subsection*{Restriction of laced objects}\label{passage:laced-restriction}
The lax base-change maps of $M$ induce enriched exact functors
\[
g^*\Lace_U(\mC,M)\longrightarrow\Lace_V(\mC,M)
\]
On the source, $g^*$ denotes change of enrichment along
$g^*:\SH(U)\to\SH(V)$, applied to the mapping objects.
On objects, the restriction functor for $g:V\to U$ sends $(X,\alpha)$ to $g^*X$
with structure map
\[
\tu_V\simeq g^*\tu_U\xrightarrow{g^*\alpha}g^*M_U(X,X)
\longrightarrow M_V(g^*X,g^*X)
\]
Write $\Lace^{\mot}(\mC,M)$ for the resulting indexed enriched
category. Its core is described in Proposition~\ref{proposition:lace-core}.
\subsection*{Laces on endomorphisms}
With coefficients in the enriched mapping bimodule, a lace on $X$ over
$U$ is an endomorphism $\alpha:X\to X$. A morphism to $(Y,\beta)$ is a
map $f:X\to Y$ together with a homotopy $f\alpha\simeq\beta f$.
\begin{example}[Laces on free modules]\label{example:free-module-laces}
Let $u:U\to S$ and let $R$ be an associative motivic ring
spectrum over $S$. A map $\tu_U\to u^*R$ defines a lace on the free
rank-one right $u^*R$-module by left multiplication. For the unit map
this is the identity endomorphism, whose Hochschild class is the
image of the free module's object class under the pointwise Dennis
trace of Section~\ref{section:AdditivemotivicKtheory}.
\end{example}

\begin{example}[Mapping objects for zero and identity laces]
\label{example:zero-and-identity-laces}
Use the enriched mapping bimodule as coefficients. Over $U$, both
arrows in the defining homotopy equalizer for maps from $(X,0)$ to
$(Y,0)$ are zero. The enriched mapping object is therefore
\[
\Mor_{\mC(U)}(X,Y)\oplus\Omega_{S^1}\Mor_{\mC(U)}(X,Y)
\]
The second summand records the homotopy from zero to itself. For maps
from $(X,\id_X)$ to $(Y,0)$ the two arrows are the identity and zero.
Their homotopy equalizer is the fiber of the identity and hence is zero.
\end{example}

\begin{lemma}\label{lemma:internal-lace-stable}
The indexed enriched category $\Lace^{\mot}(\mC,M)$ is a Nisnevich
sheaf of small stable idempotent-complete $\infty$-categories.  Its
restriction functors are exact, and its fiber over $U\in\Sm_S$ is
enriched in $\SH(U)$. For dualizable coefficients the fibers admit
tensors by $\mathcal D_S(U)$ compatible with restriction.
\end{lemma}

\begin{proof}
Exactness of $g^*$ gives the comparison on mapping objects by
applying it to the homotopy equalizers. The iterated bimodule actions
make these comparisons compatible with composition. The restriction
coherences in Definition~\ref{definition:motivic-bimodule} assemble
the fibers contravariantly on $\Sm_S$.

\smallskip
\noindent\textbf{Nisnevich descent.} Let $p_\bullet:U_\bullet\to U$ be the \v{C}ech nerve of a Nisnevich cover.
A compatible family of underlying objects descends to an object
$X\in\mC(U)$ by descent for $\mC$. Applying
$\Map_{\SH(U)}(\tu_U,-)$ to the descent equivalence for $M_U(X,X)$
of Definition~\ref{definition:motivic-bimodule}, and using
$p_n^*\dashv(p_n)_*$ and $p_n^*\tu_U\simeq\tu_{U_n}$, identifies the space
of lacing maps on $X$ with the limit of the spaces of lacing maps on
$p_n^*X$. This proves essential surjectivity of the descent functor.
For two laced objects the ordinary mapping space is the homotopy
equalizer in the \hyperref[passage:laced-mapping-objects]{description of mapping objects} after mapping
out of $\tu_U$. Its underlying mapping-space term satisfies descent
by descent for $\mC$. The coefficient term satisfies descent by the
descent comparison for $M_U(X,Y)$ and $p_n^*\dashv(p_n)_*$. The two
arrows commute with restriction, so the equalizer satisfies descent
and the descent functor is fully faithful.
Thus the underlying categories of laced objects form a Nisnevich sheaf.

\smallskip
\noindent\textbf{Stability.} For each $U$, the functor $\operatorname{map}_{\SH(U)}(\tu_U,-)$ preserves
limits and is therefore exact between stable categories. Spectral Yoneda
identifies exact spectral presheaves on $\mC(U)$ with objects of
$\Ind(\mC(U))$ \cite[Proposition~3.2]{blumberg2013a}. Under this
identification, the presheaves
$\operatorname{map}_{\SH(U)}(\tu_U,M_U(-,Y))$ define a functor
$\widehat M_U:\mC(U)\to\Ind(\mC(U))$. It is exact since $M_U$ is exact
in its second variable and finite colimits of exact spectral presheaves
are computed objectwise. If $j_U$ is the Yoneda embedding, a lacing on
$X$ is equivalently a map $j_UX\to\widehat M_UX$. The underlying laced
category is the pullback
\[
\mC(U)\mathbin{\times}_{\Ind(\mC(U))\times\Ind(\mC(U))}
\Fun(\Delta^1,\Ind(\mC(U)))
\]
along $(j_U,\widehat M_U)$ and endpoint evaluation
\cite[Construction~2.5]{hns}. Finite limits and colimits in this
pullback are computed componentwise because both functors are exact.
The componentwise suspension is invertible, so the pullback is stable.
Idempotents split componentwise because the categories in the
pullback are idempotent complete. It is small since $\mC(U)$ is small
and the space of lacings over each object is small.

The pullback description computes a finite colimit of laced objects by
taking the colimit of the underlying objects and the colimit of the
lacing arrows under $j_U$ and $\widehat M_U$. Restriction preserves
the colimit of the underlying objects by exactness of restriction in
$\mC$. The lax coefficient maps of Definition~\ref{definition:motivic-bimodule}
send the colimit lacing to a lacing on the restricted underlying
object. Naturality makes its composites with the legs of the restricted
cocone agree coherently with the composites prescribed by the restricted
lacings. The universal property of the colimit identifies the two
lacings. Hence restriction preserves
finite colimits and is exact. The $\SH(U)$-enrichment of each fiber
is the one constructed in Definition~\ref{definition:internal-lace}.

\smallskip
\noindent\textbf{Linearity.} To see the $\mathcal D_S(U)$-linearity, let $T\in\mathcal D_S(U)$.
The bimodule actions and duality induce equivalences
\[
M_U(X,T\otimes Y)\simeq T\otimes M_U(X,Y)
\simeq M_U(T^\vee\otimes X,Y)
\]
For the covariant variable, the map from $T\otimes M_U(X,Y)$
uses the tensor map from $T$ to the enriched mapping object
from $Y$ to $T\otimes Y$. Its inverse is adjoint to the action of
$T^\vee$ followed by $T^\vee\otimes T\otimes Y\to Y$. The triangle
identities verify the inverse formulas. The contravariant variable
uses the same argument with the dual tensor in the first variable.
These equivalences are compatible with tensor products and pullback
by the bimodule action coherences and preservation of duals.
Extend the action of every $T$ on $\mC(U)$ to $\Ind(\mC(U))$ by
colimits. On spectral presheaves it is precomposition with
$T^\vee\otimes(-)$ by adjunction. The displayed equivalences therefore
make the functor $\widehat M_U$ constructed above linear. The Yoneda embedding
is linear for the extended action. The componentwise action in the
arrow-category pullback gives the required action on laced objects.
Equivalently, on a lace one tensors its structure map with $T$ and
uses the two enriched actions to obtain a lace on $T\otimes X$.
The lax pullback maps commute with these actions, so this action
defines a motivic $\mathcal D_S$-linear category.
The mapping-object equalizer for maps out of a lace tensored by $T$
is the original equalizer tensored by $T^\vee$. The two identifications
of its terms come from the enriched tensor adjunction and the
contravariant bimodule equivalence above. Under these identifications the
composition maps agree by the bimodule actions. Tensoring by $T^\vee$
preserves the equalizer, which proves the enriched tensor adjunction.
\end{proof}

\subsection*{The motivic space of laced objects}
Taking the maximal subgroupoid over each smooth scheme gives a Nisnevich sheaf of spaces
\[
\bigl(\Lace^{\mot}(\mC,M)\bigr)^\simeq
\in\Shv_{\Anima}(S)
\]
Write
$L_{\bA^1}^{\mathrm{spc}}:\Shv_{\Anima}(S)\to\H(S)$ for unstable
motivic localization.  We define the \emph{motivic space of laced
objects} by
\[
\lace(\mC,M):=
L_{\bA^1}^{\mathrm{spc}}
\left(\bigl(\Lace^{\mot}(\mC,M)\bigr)^\simeq\right)
\in\H(S)
\]

Write $\mC^\simeq$ for the internal core of $\mC$,
\[
\mC^\simeq(U):=\mC(U)^\simeq,
\qquad
\mC^\simeq\in\Shv_{\Anima}(S)
\]

For $X,Y\in\mC(U)$, the assignment on $\Sm_S/U$
\[
(g:V\to U)\longmapsto
\Map_{\SH(V)}(\tu_V,M_V(g^*X,g^*Y))
\]
is a Nisnevich sheaf. Its restriction maps use the lax base-change
maps of $M$. To see descent over $V$, apply $\Map_{\SH(V)}(\tu_V,-)$
to the descent equivalence of Definition~\ref{definition:motivic-bimodule}
for $g^*X,g^*Y$. This functor preserves limits, and at each level $p_n$
of the \v{C}ech nerve the adjunction $p_n^*\dashv(p_n)_*$ identifies
the resulting term with maps from $p_n^*\tu_V\simeq\tu_{V_n}$.
For $Y=X$, denote this sheaf by $F_X$. For $h:W\to U$ there is
a canonical equivalence $F_X|_W\simeq F_{h^*X}$ of sheaves on
$\Sm_S/W$. Indeed, on $k:V\to W$ both sides use $M_V$ evaluated
on the diagonal at $(hk)^*X\simeq k^*h^*X$, and their restriction
maps agree by the composition coherence of the bimodule.
An equivalence $u:X\simeq Y$ transports $\alpha$ to
$M_U(u^{-1},u)\circ\alpha$. The bimodule actions give the coherence of
transport, and the base-change maps make it compatible with restriction.
In the Nisnevich infinity topos, the internal Grothendieck construction
takes a space-valued functor to its classified left fibration
\cite[Theorem~2.11.2]{MartiniWolfColimits}.
By \cite[Proposition~2.11.1]{MartiniWolfColimits}, the
initial-vertex square of the classified left fibration is a pullback.
Since its base is an internal groupoid, the initial-vertex map of the
base is an equivalence. The corresponding map of the total category
is therefore an equivalence, so the total category is an internal
groupoid as well. Thus the left fibration gives a map of sheaves of spaces. Pulling
it back along $X:U\to\mC^\simeq$ recovers the lacing family on
$\Sm_S/U$ described above.

\begin{proposition}\label{proposition:lace-core}
The projection
\[
\bigl(\Lace^{\mot}(\mC,M)\bigr)^\simeq\longrightarrow\mC^\simeq
\]
is the internal Grothendieck construction of the diagonal family
just described. This construction takes place in Nisnevich sheaves of spaces.
Over an object $X\in\mC(U)$, its fiber on $\Sm_S/U$ is the sheaf $F_X$,
whose value at $g:V\to U$ is
$\Map_{\SH(V)}(\tu_V,M_V(g^*X,g^*X))$. Its restriction maps are induced
by the lax pullback maps of $M$.
\end{proposition}

\begin{proof}
By Definition~\ref{definition:internal-lace}, the fiber over
$X\in\mC(U)$ consists of maps $\tu_U\to M_U(X,X)$, and the same
description over $V$ identifies the fiber over $g^*X$ with $F_X(g)$.
The mapping-object equalizer and the
\hyperref[passage:laced-restriction]{restriction of laced objects}
identify transport along equivalences with the conjugation and
base-change maps of the diagonal family. Hence the projection
classifies this family. Its source localizes to $\lace(\mC,M)$.
\end{proof}

\subsection*{Indexed colimits in varying categories of motivic spectra}
To construct motivic Hochschild homology, we first develop a colimit
construction that retains the varying coefficient categories $\SH(U)$
and accommodates the lax restriction maps of
Definition~\ref{definition:motivic-bimodule}.
Let
\[
\pi_{\SH}:\int_{U\in\Sm_S^{\op}}\SH(U)\longrightarrow\Sm_S^{\op}
\]
be the cocartesian fibration classified by pullback.  Write
$\operatorname{Sect}^{\mathrm{lax}}(\SH)$ for its $\infty$-category of
sections.  Thus a section $E$ consists of objects $E_U\in\SH(U)$ and
coherent maps
\[
g^*E_U\longrightarrow E_V
\]
for morphisms $g:V\to U$. For a Nisnevich cover with
\v{C}ech nerve $p_\bullet:U_\bullet\to U$, the lax restriction
$p_n^*E_U\to E_{U_n}$ gives a map $E_U\to(p_n)_*E_{U_n}$ by
the adjunction $p_n^*\dashv(p_n)_*$. A map $r:U_n\to U_m$ in
the \v{C}ech nerve similarly gives $E_{U_m}\to r_*E_{U_n}$.
Applying $(p_m)_*$ and using $p_mr=p_n$ yields the transition map
$(p_m)_*E_{U_m}\to(p_n)_*E_{U_n}$. The composition coherences of
lax restriction ensure that composing $E_U\to(p_m)_*E_{U_m}$
with this transition map coherently agrees with
$E_U\to(p_n)_*E_{U_n}$.
The section satisfies Nisnevich descent if, for every such cover,
the resulting map to the limit in $\SH(U)$
\[
E_U\longrightarrow
\lim_{[n]\in\Delta}(p_n)_*E_{U_n}
\]
is an equivalence.

\medskip
\begin{lemma}\label{lemma:indexed-nisnevich-localization}
The $\infty$-category $\operatorname{Sect}^{\mathrm{lax}}(\SH)$ is
presentable and stable.  The full subcategory
$\operatorname{Sect}^{\mathrm{lax}}_{\mathrm{Nis}}(\SH)$ of sections
satisfying Nisnevich descent is an accessible reflective stable
subcategory.  Its localization
\[
L_{\mathrm{Nis}}^{\SH}:\operatorname{Sect}^{\mathrm{lax}}(\SH)
\longrightarrow\operatorname{Sect}^{\mathrm{lax}}_{\mathrm{Nis}}(\SH)
\]
is exact.  It preserves colimits as a functor to the localized category,
and the inclusion of local sections preserves filtered colimits.  Tensoring a Nisnevich local equivalence with any lax section
preserves local equivalences. Hence the pointwise symmetric monoidal
structure descends to the localized category.  Moreover,
$L_{\mathrm{Nis}}^{\SH}$ commutes with pointwise tensoring by invertible
objects pulled back from $\SH(S)$, in particular by $S^1$ and $\PP^1$.
Evaluation at $S$ on local sections preserves filtered colimits and geometric
realizations.
\end{lemma}

\begin{proof}
\textbf{Presentability.} Before imposing Nisnevich descent, colimits and finite limits of lax
sections are computed at each $U$ in $\SH(U)$, since pullback preserves
colimits and is exact. The zero section has value zero at every $U$.
Evaluation at all $U$ jointly detects equivalences, so a square is a
pullback if and only if it is a pushout, since this holds in every
$\SH(U)$. Thus the section category is stable.
For $U\in\Sm_S$, evaluation sends a lax section $E$ before imposing
Nisnevich descent to $E_U\in\SH(U)$. It has a left adjoint $F_U$, given by
\[
(F_UK)_V=\coprod_{g:V\to U}g^*K,
\qquad K\in\SH(U)
\]
The structure maps are induced by composition of morphisms of smooth
schemes. Restrict a map $F_UK\to E$ to the summand indexed by $\id_U$.
Conversely, a map $K\to E_U$ gives the component on the summand
indexed by $g:V\to U$ by pullback and the structure map
$g^*E_U\to E_V$. These constructions are inverse by the coherences
of the section, giving
\[
\Map(F_UK,E)\simeq\Map_{\SH(U)}(K,E_U)
\]
Filtered colimits of lax sections are computed scheme-wise, so the
evaluation adjunction shows that $F_UK$ is compact if $K$ is compact in
$\SH(U)$. For each $U$, choose compact generators $K$ of $\SH(U)$. If mapping
out of all the resulting $F_UK$ takes a map of sections to
equivalences, the evaluation adjunction detects an equivalence in each
$\SH(U)$. Hence the map is an equivalence of sections.
All indexing schemes can be taken in a small skeleton. Since the
section category admits small colimits and has this small set of compact
generators, it is compactly generated and presentable.

\smallskip
\noindent\textbf{Nisnevich localization.} For a distinguished Nisnevich square
\[
\begin{CD}
W @>>> V\\
@VVV @VVV\\
U' @>>> U
\end{CD}
\]
and $K\in\SH(U)^\omega$, let $K_T$ be the pullback of $K$ to a
corner $T$. Restriction and the preceding adjunction give a map
\[
F_{U'}K_{U'}\amalg_{F_WK_W}F_VK_V\longrightarrow F_UK
\]
Localize at these maps, at the empty-cover maps, and at all their
integer suspensions. The objects of $\Sm_S$ are qcqs, since they are of
finite presentation over the qcqs scheme $S$. Mapping the localization
maps into $E$ tests Nisnevich excision
for the presheaves
$p:V\to U\mapsto\Map_{\SH(V)}(p^*K,E_V)$ on $(\Sm_S)_{/U}$,
where $K\in\SH(U)^\omega$. Pullback preserves compact objects, so all
square and empty-cover tests for these presheaves are among the
localization tests. By the distinguished-square criterion of
Remark~\ref{remark:msinfcategory1}, the excision tests characterize descent
for these presheaves. By pullback--direct-image adjunction, their \v{C}ech
comparisons are the indexed descent comparisons tested against $K$.
Compact objects detect equivalences in $\SH(U)$, so these tests
characterize the sections satisfying Nisnevich descent.

The generating maps form a small set after choosing a small skeleton
of $\Sm_S$ and representatives for the compact test objects of $\SH(U)$.
They therefore define an accessible localization by
\cite[Proposition~5.5.4.15]{lurie.highertopos}. Their sources and
targets are compact, since free evaluation preserves compact objects
and finite colimits of compact objects are compact. Locality with
respect to these maps is preserved under filtered colimits, so the
inclusion of local sections preserves filtered colimits.

The local objects form a stable subcategory. Indeed, zero satisfies
descent, and each descent comparison is a comparison of exact functors:
direct image preserves finite limits, hence is exact between stable
categories, and limits of exact functors are exact. The inclusion of
local objects is exact, and its left adjoint is exact as a functor
between stable categories. This proves exactness of
$L_{\mathrm{Nis}}^{\SH}$. As a left adjoint, it preserves colimits
with values in the localized category.

\smallskip
\noindent\textbf{Monoidal compatibility.} For completeness, the localization is monoidal for the pointwise tensor
product. The free evaluation objects satisfy
\[
F_UK\otimes F_TL\simeq
F_{U\times_ST}\bigl(\operatorname{pr}_U^*K\otimes
\operatorname{pr}_T^*L\bigr)
\]
At $V$, tensoring distributes over the two coproducts, and pairs of
maps $V\to U$ and $V\to T$ over $S$ correspond to maps $V\to U\times_ST$.
Each tensor factor is the pullback of the coefficient on the product.
Tensoring a distinguished-square localization map by $F_TL$ gives
the map for the square base changed along $U\times_ST\to U$, with
coefficient $\operatorname{pr}_U^*K\otimes\operatorname{pr}_T^*L$.
This coefficient is compact when $K,L$ are compact, since pullback
preserves compact objects and these are closed under tensor products
as explained in Section~\ref{sectionAdditivemotivicinvariants}.
Hence this tensor of the localization map with $F_TL$ is a local
equivalence. Tensoring an empty-cover map
$0\to F_\varnothing K$ with $F_TL$ gives another empty-cover map
because $\varnothing\times_ST=\varnothing$. Tensoring commutes
with the integer suspensions of these relations. For a fixed generating localization map, the sections whose tensor
product with that map is a local equivalence are closed under colimits,
since both tensoring and the reflector preserve colimits. Since the free
evaluation objects generate the section category, this holds for every
lax section. For a fixed lax section, the maps carried to local
equivalences by tensoring with it form a strongly saturated class.
This class contains the generating maps and hence all local equivalences.
The pointwise symmetric monoidal structure therefore descends by
\cite[Proposition~2.2.1.9]{lurie.higheralgebra}.

For invertible $A\in\SH(S)$, tensoring a section by its
pullbacks and tensoring by $A^{-1}$ both preserve descent. The
projection formula gives
$A_U\otimes g_*E_V\simeq g_*(g^*A_U\otimes E_V)$ for $g:V\to U$,
where $A_U$ is the pullback of $A$ to $U$. The resulting autoequivalence
preserves local objects and local equivalences, and hence gives
\[
A\otimes L_{\mathrm{Nis}}^{\SH}E
\simeq L_{\mathrm{Nis}}^{\SH}(A\otimes E)
\]
Finally, evaluation at $S$ preserves filtered colimits of local sections
because the inclusion preserves them and colimits of lax sections are
computed scheme-wise. The inclusion is also exact, so evaluation on local
sections preserves finite colimits. A geometric realization is the sequential
colimit of its skeleta, whose realizations are built from finite colimits.
Thus evaluation at $S$ preserves geometric realizations.
\end{proof}

\begin{proposition}\label{proposition:lax-relative-kan}
Let $I:\Sm_S^{\op}\to\operatorname{Cat}_\infty$ be a diagram of small
$\infty$-categories and let $q:\int I\to\Sm_S^{\op}$ be its cocartesian
Grothendieck construction. Pullback of sections along $q$ has a left
adjoint $q_!$. For a section $D$ of $q^*\pi_{\SH}$, write $D_U$ for its
restriction to $I(U)$. Then
\[
(q_!D)_U\simeq\operatorname*{colim}_{i\in I(U)}D_U(i)
\]
The coefficient comparisons of $D$ may be noninvertible. The functor
$q_!$ is exact.
\end{proposition}

\begin{proof}
Put $B=\Sm_S^{\op}$. At $U\in B$ the pointwise
index is $(\int_B I)\times_B B_{/U}$. An object of this index is a pair
$(i,h^{\op}:V\to U)$, where $i\in I(V)$ and $h:U\to V$ is a morphism
of schemes. Its coefficient in $\SH(U)$ is $h^*D_V(i)$.
Cocartesian transport sends $(i,h^{\op})$ to $I(h^{\op})(i)$. The
cocartesian lift gives a map from $(i,h^{\op})$ to the image of this
object in the fiber at $\id_U$. By its universal property, this lift
induces an equivalence on mapping spaces into objects of that fiber.
Thus transport is left adjoint to the fiber inclusion, which is final.
The pointwise colimit is therefore the stated colimit in $\SH(U)$.

For $g:V\to U$, the structure map of $q_!D$ is induced on each
term of the colimit cocone by the lax comparison
$g^*D_U(i)\to D_V(I(g^{\op})(i))$ followed by the cocone at
$I(g^{\op})(i)$. Pullback commutes with the colimit, and the coherent
comparisons of $D$ induce the coherences of these restriction maps.
Here $q^*E$ is constant with value $E_U$ on $I(U)$, with restriction
maps induced by those of $E$.
A cocone from $D_U$ to $E_U$ gives a map $(q_!D)_U\to E_U$.
For $g:V\to U$, compatibility at $i\in I(U)$ compares two maps
$g^*D_U(i)\to E_V$. One uses the cocone over $U$ and the restriction
of $E$. The other uses the lax comparison
$g^*D_U(i)\to D_V(I(g^{\op})(i))$ and the cocone over $V$.
The colimit universal property identifies these compatibility
conditions on mapping spaces, since pullback preserves the colimits.
Applying it along composable strings identifies the higher
compatibility data as well. Hence
\[
\Map_{\operatorname{Sect}^{\mathrm{lax}}(\SH)}(q_!D,E)
\simeq\Map_{\operatorname{Sect}(q^*\pi_{\SH})}(D,q^*E)
\]
This proves the relative adjunction and its fiberwise formula directly
for lax diagrams, with no invertibility assumption on coefficient
base-change maps. For the general internal formulations
of colimit cocones and Kan extensions, see
\cite[Definition~4.1.5, Remark~4.1.7 and Definition~6.3.1]{MartiniWolfColimits}.
On the diagram side finite limits and colimits are computed at each
$i\in I(U)$ in $\SH(U)$. On the section side they are computed at $U$
in $\SH(U)$. These operations respect the structure maps because
pullback is exact. Both categories are therefore stable, and $q_!$
is exact as a left adjoint between them.
\end{proof}

\subsection*{Motivic Hochschild homology}\label{passage:twisted-arrow-coefficients}
Let $(\mC,M)$ be a motivic bimodule. Over $U$, the twisted-arrow
projection sends $f:X\to Y$ to $(Y,X)$ in
$\mC(U)^\op\times\mC(U)$. A morphism from $f$ to $f':X'\to Y'$
is represented by $a:X\to X'$, $b:Y'\to Y$, and a homotopy
$f\simeq bf'a$. Thus the coefficient at $f$ is $M_U(Y,X)$.
The internal twisted-arrow category is obtained by precomposing the
complete Segal object of $\mC$ with the functor
$\Delta^{\op}\to\Delta^{\op}$ opposite to
$[n]\mapsto[n]\star[n]^{\op}$, where $\star$ denotes the join. With this join order the internal twisted-arrow category is opposite
to that of \cite[Definition~2.13.1 and Proposition~2.13.2]{MartiniWolfColimits}.
Exchanging the factors of the opposite projection gives the projection
$f\mapsto(Y,X)$ used here.
Limits of complete Segal objects are computed degreewise, and
precomposition with the subdivision functor preserves such limits.
Thus the twisted-arrow construction preserves limits. Since $\mC$
satisfies Nisnevich descent, so does the assignment
$U\mapsto\operatorname{TwAr}(\mC(U))$, with restrictions induced
by those of $\mC$.

Let
\[
q:\int_{U\in\Sm_S^{\op}}\operatorname{TwAr}(\mC(U))
\longrightarrow\Sm_S^{\op}
\]
be the cocartesian Grothendieck construction of the restriction
functors \cite[\S3.2]{lurie.highertopos}. Its fibers are the twisted-arrow
categories of the underlying $\infty$-categories $\mC(U)$.
Put $I(U)=\operatorname{TwAr}(\mC(U))$. For $g:V\to U$, a morphism
$(U,i)\to(V,j)$ over $g^{\op}$ is specified by a morphism
$I(g^{\op})(i)\to j$ in $I(V)$.
The $\SH(U)$-enriched bimodule actions define the coefficient functors
\[
D_{M,U}:\operatorname{TwAr}(\mC(U))\longrightarrow\SH(U),
\qquad
(X\to Y)\longmapsto M_U(Y,X)
\]
For $f=b\circ f'\circ a$, the
coefficient map $M_U(Y,X)\to M_U(Y',X')$ uses $b$ contravariantly
in the first variable and $a$ covariantly in the second.
For $g:V\to U$, the coefficient
comparison gives a natural transformation $g^*D_{M,U}\to D_{M,V}I(g^{\op})$.
The coherent lax comparisons of Definition~\ref{definition:motivic-bimodule}
assemble the coefficient functors into a section $D_M$ of $q^*\pi_{\SH}$
over the twisted-arrow total category as follows.
On an arrow over $g^{\op}$ represented by $u:I(g^{\op})i\to j$,
the coefficient map is
\[
g^*D_{M,U}(i)\longrightarrow D_{M,V}(I(g^{\op})i)
\xrightarrow{D_{M,V}(u)}D_{M,V}(j)
\]
For a composable string, transport its fiber maps to the terminal fiber
and compose them there. Naturality moves each fiber map past the
subsequent coefficient comparisons. The composition coherence in
Definition~\ref{definition:motivic-bimodule} identifies the successive
comparisons with the comparison for the composite base arrow. This
identifies the composite coefficient map with the map assigned to the
composite indexing arrow. The unit and higher coherences are those of the lax restriction
maps and the enriched actions in Definition~\ref{definition:motivic-bimodule}.
\begin{definition}\label{definition:motivic-mhh}
By Proposition~\ref{proposition:lax-relative-kan}, the relative left Kan
extension $q_!D_M$ of the \hyperref[passage:twisted-arrow-coefficients]{coefficient diagram}
$D_M$ computes the twisted-arrow colimit in each fiber. We define motivic
Hochschild homology by
\[
\MHH(\mC,M):=
\bigl(L_{\mathrm{Nis}}^{\SH}q_!D_M\bigr)(S)
=:
\operatorname*{colim}_{(f:X\to Y)\in\operatorname{TwAr}(\mC)}M(Y,X)
\]
The colimit notation on the right includes Nisnevich localization of
the resulting section before evaluation at $S$.
The same stable convention applies to later colimits indexed by internal
cores, twisted-arrow categories, and functor categories.
The stable construction retains the varying coefficient categories of Remark~\ref{remark:a1-locality} through the indexed colimit.
\end{definition}

\begin{remark}\label{remark:internal-colimit}
For a Nisnevich-local lax section $E$, the localization adjunction and
Proposition~\ref{proposition:lax-relative-kan} give
\[
\Map(L_{\mathrm{Nis}}^{\SH}q_!D_M,E)
\simeq \Map(q_!D_M,E)
\simeq \Map(D_M,q^*E)
\]
The last space consists of cocones from $D_{M,U}$ to $E_U$ over each
smooth scheme $U$, coherently compatible with restriction through the
lax coefficient maps of $D_M$ and the structure maps of $E$.
\end{remark}

\subsection*{Motivic Hochschild homology of motivic categories and motivic ring spectra}
If the enriched mapping objects of a motivic category $\mC$ satisfy
Nisnevich descent, they form a motivic bimodule by
Remark~\ref{remark:mapping-bimodule-descent}. We write
\[
\MHH(\mC):=\MHH(\mC,\Mor_\mC)
\]
and, for a motivic $\bE_n$-ring spectrum $\mE$, $n\geq1$,
\[
\MHH(\mE):=\MHH(\mathcal P_\mE,\Mor_{\mathcal P_\mE})
\]

Here $\mathcal P_\mE$ is the module category of
Example~\ref{moduleexample}, and its mapping bimodule satisfies descent
by Remark~\ref{remark:mapping-bimodule-descent}. In the compact-coefficient
variant we write $\MHH(\Mod_\mE(\SH)^\omega)$ for the corresponding
compact-module construction.

\subsection*{The identity class of the sphere}
To describe the identity class in $\MHH(\tu_S)$, take $(\mathcal D_S,M)$ with
$M=\Mor_{\mathcal D_S}$. In the twisted-arrow diagram of
Definition~\ref{definition:motivic-mhh}, an arrow $f:X\to Y$ in
$\mathcal D_S(U)$ indexes the spectrum $M_U(Y,X)$. Dualizability of
$Y$ identifies this mapping object with $Y^\vee\otimes X$ by the
tensor--mapping adjunction. In particular, $f=\id_{\tu_U}$
indexes $\tu_U$. The identity of this spectrum followed by the
colimit cocone gives a map from $\tu_U$ to the twisted-arrow
colimit over $U$. At $U=S$, composing with the unit of Nisnevich
localization gives a map $\tu_S\to\MHH(\tu_S)$ whose homotopy class
is the identity class of the sphere in $\pi_{0,0}\MHH(\tu_S)$.

\subsection*{Unstable motivic Hochschild homology}
\begin{definition}\label{definition:unstable-mhh}
Unstable motivic Hochschild homology is the motivic localization of the
internal twisted-arrow colimit in Nisnevich sheaves
\[
\u\MHH(\mC,M)
:=L_{\bA^1}^{\mathrm{spc}}
\left(\int^{X\in\mC}_{\Shv_{\Anima}(S)}
\Omega^\infty_{\PP^1}M(X,X)\right)
\]
The subscript $\Shv_{\Anima}(S)$ indicates that the internal coend
is formed in Nisnevich sheaves of spaces, before applying
$\bA^1$-localization. It is the Nisnevich sheafification of the
presheaf obtained by taking, at each $U$, the colimit of
\[
(X\to Y)\longmapsto
\Map_{\SH(U)}(\tu_U,M_U(Y,X))
\]
over $\operatorname{TwAr}(\mC(U))$.
For an arrow $f:X\to Y$ in
$\operatorname{TwAr}(\mC(U))$, a point $\alpha:\tu_U\to M_U(Y,X)$
restricts along $g:V\to U$ to the composite
\[
\tu_V\simeq g^*\tu_U\xrightarrow{g^*\alpha}g^*M_U(Y,X)
\longrightarrow M_V(g^*Y,g^*X)
\]
These are the restrictions used in Proposition~\ref{cycbar-realization}.
If $\mC$ has the chosen enrichment and its mapping bimodule
satisfies Definition~\ref{definition:motivic-bimodule}, we write
\[
\u\MHH(\mC):=\u\MHH(\mC,\Mor_\mC)
\]
\end{definition}

\subsection*{Cotensors and the cyclic bar construction}
We next introduce the finite cotensors that give the cyclic-bar
presentation of $\u\MHH$ and are used in the trace construction.  For a
finite category $I$, the symbol $*$ denotes the terminal space-valued
bimodule $I^\op\times I\to\Anima$; it is not a choice of base point.

\begin{definition}\label{definition:hns-cotensor}
For every motivic bimodule $(\mC,M)$ and every finite category $I$, let
\[
(\mC,M)^{(I,*)}
\]
be the motivic bimodule whose underlying category is $\Fun(I,\mC)$ and whose
bimodule is
\[
M^{(I,*)}(\varphi,\psi)
:=
\lim_{(i,j)\in I^{\op}\times I}M(\varphi(i),\psi(j)),
\qquad \varphi,\psi:I\longrightarrow\mC
\]
For objects $\varphi,\psi$ over $U$, this is the indicated limit of the
values $M_U(\varphi(i),\psi(j))$ in $\SH(U)$. For $g:V\to U$,
the restriction on coefficients is the composite
\[
\begin{aligned}
g^*\!\lim_{i,j}M_U(\varphi(i),\psi(j))
&\longrightarrow \lim_{i,j}g^*M_U(\varphi(i),\psi(j))\\
&\longrightarrow \lim_{i,j}M_V(g^*\varphi(i),g^*\psi(j))
\end{aligned}
\]
Applying $g^*$ to the original limit cone gives the first map. The
lax comparisons of $M$ at each $(i,j)$ give the second by functoriality
of the limit.
Restriction along a functor $J\to I$
defines
\[
(\mC,M)^{(I,*)}\longrightarrow(\mC,M)^{(J,*)}
\]
by restricting diagrams and their coefficient cones along $J\to I$
and $J^{\op}\times J\to I^{\op}\times I$, respectively. Limits give
canonical equivalences
\[
\bigl((\mC,M)^{(I,*)}\bigr)^{(J,*)}
\simeq
(\mC,M)^{(I\times J,*)}
\]
On underlying categories this is currying. On coefficients, the
successive limits over $I^{\op}\times I$ and $J^{\op}\times J$ give
the limit over their product, which is identified with
$(I\times J)^{\op}\times(I\times J)$ by reordering the factors.
In particular we use
\[
(\mC,M)^{([n],*)}
\qquad\text{and}\qquad
(\mC,M)^{([1]\times[n],*)}
\]
in the cyclic and trace constructions.

\end{definition}

\subsection*{Cotensors of simplices and endpoint maps}\label{passage:cotensor-endpoints}
For $I=[n]$, the initial object $(n,0)$ of
$[n]^{\op}\times[n]$ gives
\[
M^{([n],*)}(\varphi,\psi)\simeq M(\varphi(n),\psi(0))
\]

For $I=[1]$, the underlying motivic stable $\infty$-category is the
enriched arrow category $\mC^{[1]}$, and its bimodule on a pair of arrows
$(X_0\to X_1,Y_0\to Y_1)$ is $M(X_1,Y_0)$.
The endpoint maps
\[
d_0,d_1:(\mC,M)^{([1],*)}\longrightarrow(\mC,M)
\]
are induced by evaluation at $0$ and $1$. For arrows $f:X_0\to X_1$
and $g:Y_0\to Y_1$, their coefficient maps are, respectively,
\[
\begin{aligned}
M(f,Y_0)&:M(X_1,Y_0)\longrightarrow M(X_0,Y_0)\\
M(X_1,g)&:M(X_1,Y_0)\longrightarrow M(X_1,Y_1)
\end{aligned}
\]
The degeneracy
\[
s:(\mC,M)\longrightarrow(\mC,M)^{([1],*)}
\]
is induced by the identity-arrow embedding.  Thus
\[
d_0s\simeq d_1s\simeq\id
\]
\begin{example}[Endpoints of a laced arrow]\label{example:laced-arrow-endpoints}
Let $f:X\to Y$ be an arrow in $\mC(U)$ and use coefficients in the
enriched mapping bimodule. In the cotensor by $([1],*)$, a lace on
$f$ is a map $g:Y\to X$. The endpoint functor $d_0$ sends this
laced arrow to $(X,g\circ f)$ by precomposition with $f$, and
$d_1$ sends it to $(Y,f\circ g)$ by postcomposition with $f$.
\end{example}

\begin{lemma}\label{lemma:hns-cotensor-exists}
For every finite category $I$, $(\mC,M)^{(I,*)}$ is the cotensor of $(\mC,M)$ by
the unstable laced category $(I,*)$.  It is functorial in $(\mC,M)$ and
contravariantly functorial in $I$, and it is compatible with restriction
along morphisms in $\Sm_S$.
\end{lemma}

\begin{proof}
The internal functor category is the internal Hom in the cartesian
closed $\infty$-category $\Cat(\Shv_{\Anima}(S))$ of category objects
in Nisnevich sheaves. Regard $I$ as the constant internal category.
The internal Hom $\Fun(I,\mC)$ has value $\Fun(I,\mC(U))$ over
$U$; restriction is induced by that of $\mC$. The action is pointwise.
Its enriched mapping objects are ends of the enriched mapping objects
of $\mC(U)$. For a spectrum allowed as a tensor, the internal Hom out of that
spectrum in $\SH(U)$ commutes with the ends and gives the enriched
tensor adjunction pointwise. The internal functor category $\Fun(I,\mC)$ is stable and
idempotent-complete.  Since $\Fun(I,-)$ preserves limits, it carries the
Nisnevich descent diagrams for $\mC$ to descent diagrams and is therefore a
motivic stable $\infty$-category.  Evaluation at an object of $I$ is exact.
Limits of exact functors with stable target are exact. Hence the
displayed limit in Definition~\ref{definition:hns-cotensor} is exact
in both variables.  The lax pullback maps of $M$ induce the corresponding
maps on these limits and retain all their coherences. For each $(i,j)$, apply the descent equivalence for $M$ to the pair
$(\varphi(i),\psi(j))$. Taking the limit over $I^{\op}\times I$ gives
the descent equivalence for the cotensor coefficient, since the
\v{C}ech direct images preserve limits and the two indexing limits
commute. Thus $M^{(I,*)}$ is a motivic bimodule.

To verify the enriched cotensor property, fix a source motivic
bimodule $(\mA,N)$. Over $U$, an enriched linear functor from
$\mA(U)$ to $\Fun(I,\mC(U))$ gives an $I$-diagram of enriched linear
functors by the end description of its mapping objects. For such a
functor $F$, a coefficient map from $N_U(X,Y)$ to
$M_U^{(I,*)}(FX,FY)$ is a cone of maps
\[
N_U(X,Y)\longrightarrow M_U(FX(i),FY(j)),
\qquad (i,j)\in I^{\op}\times I
\]
The two bimodule actions on the limit are defined by the
projections and the actions of $M_U$. Compatibility of the maps
with these actions is therefore tested on the same cone. This is
the tensor--cotensor correspondence with the terminal coefficient
on $I$ in \cite[Corollary~2.27 and Example~2.28]{hns}, with the
ordinary mapping spectra replaced by the specified enriched mapping objects. The
limit correspondence concerns mapping spaces and hence includes
the homotopies and higher compatibilities. It commutes with the
lax restriction squares because the restriction map of the limit
is defined by restricting its cone. Taking these compatibilities
over $\Sm_S$ gives the asserted correspondence for motivic
bimodules. Postcomposition
on internal functor categories and the induced maps of coefficient
limits give functoriality in $(\mC,M)$.  Precomposition gives contravariant functoriality
in $I$. Combining the successive limits over $I^{\op}\times I$ and
$J^{\op}\times J$ by Fubini gives
\[
\bigl((\mC,M)^{(I,*)}\bigr)^{(J,*)}
\simeq(\mC,M)^{(I\times J,*)}
\]
The underlying functor categories restrict pointwise. Compatibility on
coefficients uses the lax comparison of Definition~\ref{definition:hns-cotensor}
from the pullback of the coefficient limit to the restricted limit.
\end{proof}

\begin{definition}\label{definition:cyclic-bar}
Let $(\mC,M)$ be a motivic bimodule.  We write $\Barc(\mC,M)$ for the
simplicial motivic space whose $n$-th level, for $n\geq0$, is
\[
\lace\bigl((\mC,M)^{([n],*)}\bigr)
\]
where $(\mC,M)^{([n],*)}$ is the cotensor of
Definition~\ref{definition:hns-cotensor}.  An order-preserving map $[m]\to[n]$ induces the simplicial operator
from degree $n$ to degree $m$ by restriction of the cotensor followed by
application of $\lace$.
\end{definition}

\begin{proposition}\label{cycbar-realization}
For every motivic bimodule $(\mC,M)$ there is a canonical equivalence
\[
\bigl|\Barc(\mC,M)\bigr|\simeq\u\MHH(\mC,M)
\]
of motivic spaces, natural in $(\mC,M)$.

\end{proposition}

\begin{proof}
Over $U$, the coefficient diagram of Definition~\ref{definition:unstable-mhh}
has colimit given, before sheafification, by the realization of its
Bousfield--Kan simplicial replacement.

For a functor $a:[n]\to\operatorname{TwAr}(\mC(U))$ with first vertex
$X\to Y$, the replacement uses the coefficient
$\Map_{\SH(U)}(\tu_U,M_U(Y,X))$. Thus its degree $n$ term is
\[
V_n(U):=
\operatorname*{colim}_{a\in
\Fun([n],\operatorname{TwAr}(\mC(U)))^\simeq}
\Map_{\SH(U)}\bigl(\tu_U,M_U(p(\operatorname{ev}_0a))\bigr)
\]
Here $p:\operatorname{TwAr}(\mC(U))\to\mC(U)^\op\times\mC(U)$
is the twisted-arrow projection and $\operatorname{ev}_0$ evaluates
a chain at its first vertex.
This formula is natural for maps of indexed coefficient systems
and hence respects lax base change without requiring invertible
coefficient comparisons. Thus $V_\bullet$ is a simplicial
presheaf of spaces whose geometric realization is the presheaf of
twisted-arrow colimits.

Write $L_{\mathrm{Nis}}^{\mathrm{spc}}$ for Nisnevich sheafification
of presheaves of spaces. This functor and unstable
$\bA^1$-localization preserve geometric realizations because they
are left adjoints. Hence Definition~\ref{definition:unstable-mhh}
identifies $\u\MHH(\mC,M)$ with the geometric realization in
$\H(S)$ of the simplicial motivic space
$[n]\mapsto L_{\bA^1}^{\mathrm{spc}}L_{\mathrm{Nis}}^{\mathrm{spc}}V_n$.
For the \hyperref[passage:twisted-arrow-coefficients]{reversed twisted-arrow convention}, the subdivision is induced by
\[
[n]\longmapsto[n]\star[n]^{\op}
\]
At the level of maximal subgroupoids there is a natural equivalence
\[
\Fun([n]\star[n]^{\op},\mC)^\simeq
\simeq\Fun([n],\operatorname{TwAr}(\mC))^\simeq
\]
A diagram $\varphi:[n]\star[n]^{\op}\to\mC$ gives nested arrows
\[
f_i:\varphi(i)\longrightarrow\varphi(i^{\op}),
\qquad 0\leq i\leq n
\]
The morphism $f_i\to f_{i+1}$ expresses the factorization of the
outer arrow through the next inner arrow. For example, a chain
$x_0\to x_1\to x_2\to x_3$ gives
$(x_0\to x_3)\to(x_1\to x_2)$. Thus $f_0$ is the outermost
arrow. Ordering the join as $[2n+1]$, its coefficient is
\[
M(\varphi(2n+1),\varphi(0))
\]
The first face applies the coefficient map along $f_0\to f_1$.
In the example above this is $M(x_3,x_0)\to M(x_2,x_1)$, induced
by the two outer arrows. Each face of positive index shortens the
chain while retaining $f_0$ and its coefficient. Degeneracies insert
identities. Under the join construction these are the operators
of the indicated subdivision of the bar.

The coefficient therefore agrees with that of
$(\mC,M)^{([n]\star[n]^{\op},*)}$. Definition~\ref{definition:hns-cotensor}
and the coefficient-family description in
Proposition~\ref{proposition:lace-core} identify the corresponding
localized terms:
\[
L_{\bA^1}^{\mathrm{spc}}L_{\mathrm{Nis}}^{\mathrm{spc}}V_n
\simeq\Barc_{2n+1}(\mC,M)
\]
Naturality of the join construction and compatibility of the
coefficient maps make these equivalences simplicial. The subdivision
functor $\epsilon:\Delta\to\Delta$, $[n]\mapsto[n]\star[n]^{\op}$,
has cofinal opposite. Indeed, for $[r]\in\Delta$, the comma category
testing cofinality is the opposite of the simplex category of the
nerve of the poset of nonempty intervals in $[r]$, ordered by
reverse inclusion. Its classifying space therefore has the homotopy
type of that nerve.
This poset has initial object $[0,r]$, so its nerve is contractible.
The cofinality criterion \cite[Theorem~4.1.3.1]{lurie.highertopos}
therefore applies. Consequently a simplicial object and this
edgewise subdivision have equivalent realizations. Together with
the preceding description of $\u\MHH(\mC,M)$, the degreewise
comparison identifies it with $|\Barc(\mC,M)|$. This adapts the
simplicial replacement in
\cite[\S4]{hns} to the indexed lacing spaces, with
Nisnevich and $\bA^1$-localization applied degreewise before realization.
\end{proof}

\begin{proposition}\label{proposition:stable-lace-bar}
For a motivic bimodule $(\mC,M)$, there is a natural equivalence
\begin{equation}\label{equation:stable-cyclic-bar}
\MHH(\mC,M)\simeq
\left|[n]\longmapsto
\operatorname*{colim}_{\varphi\in\Fun([n],\mC)^\simeq}
M(\varphi(n),\varphi(0))\right|
\end{equation}
The degreewise colimits are formed over each parameter scheme, then
Nisnevich localized and evaluated at $S$. The realization is formed in
$\SH(S)$.
\end{proposition}

\begin{proof}
Apply the Bousfield--Kan simplicial replacement to $q_!D_M$ and the
edgewise subdivision argument of Proposition~\ref{cycbar-realization},
using spectra rather than their underlying spaces. The degree $n$
term of the replacement is the colimit over chains
$\varphi:[2n+1]\to\mC(U)$ of $M_U(\varphi(2n+1),\varphi(0))$.
It is the degree $n$ term of the edgewise subdivision of the bar in
\eqref{equation:stable-cyclic-bar}.
In degree $r$ of the unsubdivided bar, the first face acts covariantly
along $\varphi(0)\to\varphi(1)$, the last contravariantly along
$\varphi(r-1)\to\varphi(r)$. Inner faces compose adjacent arrows,
and degeneracies insert identities.
The relative left Kan extension is computed at each $U$ in $\SH(U)$.
The simplicial replacement is realized as a lax section, then Nisnevich
localized and evaluated at $S$, as in Definition~\ref{definition:motivic-mhh}.
By Lemma~\ref{lemma:indexed-nisnevich-localization}, localization and
evaluation on local sections preserve geometric realizations, so this is
equivalent to localizing and evaluating each term before realization.
Naturality follows from the functoriality of the simplicial replacement
in the indexing categories and coefficient diagrams.
\end{proof}

\subsection*{Fiberwise exactness and trace equivalences}
\begin{notation}
Let $\pi$ be the functor from $\BiMod^{\mot}(S)$ that forgets the
bimodule and retains the underlying enriched category of
Definition~\ref{definition:motivic-bimodule}.  For such an enriched motivic category $\mC$, we write
$\BiMod^{\mot}_\mC(S)$ for the fiber of $\pi$ over $\mC$.
If $p_U:U\to S$, $T\in\SH(S)$ is invertible, and $M$ is a motivic
$\mC$-bimodule, we
write $T\otimes M$ for the motivic $\mC$-bimodule defined by
\[
(T\otimes M)_U(X,Y)
:=p_U^*T\otimes M_U(X,Y)
\]
The projection formula moves $p_U^*T$ through each direct image in the
descent comparison. Since tensoring by $p_U^*T$ is an equivalence, it
commutes with the \v{C}ech limit. The descent comparison for
$T\otimes M$ is therefore that for $M$ tensored by $p_U^*T$.
The invertible objects of $\SH(S)$ act on every fiber
$\BiMod^{\mot}_\mC(S)$.
\end{notation}

\subsection*{Stability of the bimodule categories}\label{stability:motivic-bimodule-fibers}
Fix the underlying enriched category $\mC$. Before imposing Nisnevich
descent, exact enriched $\mC$-bimodules with lax base-change maps form a
stable category: they contain the zero bimodule, and finite limits and
colimits are computed at each pair of objects over each smooth scheme.
Exactness of tensoring and pullback gives the induced enriched actions
and lax restriction maps. For each Nisnevich cover and pair of objects,
both sides of the descent comparison are exact in the bimodule, since
evaluation is exact and the direct images and the \v{C}ech limit preserve
finite limits. Thus $\BiMod^{\mot}_\mC(S)$ is a stable full subcategory,
and its finite limits and colimits are computed in the same way.

\begin{definition}
Let $\mD$ be a stable $\infty$-category.  A functor
\[
F:\BiMod^{\mot}(S)\longrightarrow\mD
\]
is \emph{fiberwise exact} if, for every underlying enriched motivic
category $\mC$, the restriction
\[
F_\mC:\BiMod^{\mot}_\mC(S)\longrightarrow\mD
\]
is exact.
\end{definition}

\begin{lemma}\label{lemmafibex}
Motivic Hochschild homology
$\MHH:\BiMod^{\mot}(S)\to\SH(S)$ is fiberwise exact and is equipped
with coherent assembly equivalences for $S^1$ and $\PP^1$.
\end{lemma}

\begin{proof}
Fix $\mC$. By the \hyperref[stability:motivic-bimodule-fibers]{stability
of the bimodule categories}, finite limits and colimits of motivic
$\mC$-bimodules are computed at each pair of objects over each smooth
scheme. Finite limits and colimits of the indexed diagrams are likewise
computed at each arrow over each scheme, by
Proposition~\ref{proposition:lax-relative-kan}. Thus $M\mapsto D_M$ is
exact, since its coefficient at $X\to Y$ over $U$ is $M_U(Y,X)$.
The same proposition gives exactness of $q_!$, and
Lemma~\ref{lemma:indexed-nisnevich-localization} gives exactness of
$L_{\mathrm{Nis}}^{\SH}$.
Evaluation at $S$ on local sections is exact, since the inclusion of
local sections is exact and finite limits and colimits of lax sections
are computed scheme-wise.
It follows that the composite
\[
M\longmapsto D_M\longmapsto q_!D_M\longmapsto
L_{\mathrm{Nis}}^{\SH}q_!D_M\longmapsto
\bigl(L_{\mathrm{Nis}}^{\SH}q_!D_M\bigr)(S)
\]
is exact.  By Definition~\ref{definition:motivic-mhh}, this composite is
$\MHH_\mC$.

Let $A\in\{S^1,\PP^1\}$.  Both objects are invertible in $\SH(S)$, so
the preceding notation defines $A\otimes M$ and gives a natural equivalence of
indexed coefficient diagrams
\[
A\otimes D_M\simeq D_{A\otimes M}
\]
Tensoring by the pullback of $A$ commutes with the colimits defining
$q_!$ in each fiber. Since pullback is symmetric monoidal, these
equivalences respect the lax restriction maps.
Together with
the compatibility of Nisnevich localization with tensoring by invertible
objects in Lemma~\ref{lemma:indexed-nisnevich-localization}, this gives
the natural chain of equivalences
\begin{align*}
A\otimes\MHH(\mC,M)
&\simeq
\bigl(L_{\mathrm{Nis}}^{\SH}(A\otimes q_!D_M)\bigr)(S)\\
&\simeq
\bigl(L_{\mathrm{Nis}}^{\SH}q_!(A\otimes D_M)\bigr)(S)\\
&\simeq
\bigl(L_{\mathrm{Nis}}^{\SH}q_!D_{A\otimes M}\bigr)(S)\\
&=\MHH(\mC,A\otimes M)
\end{align*}
These are the asserted assembly equivalences.

Each equivalence in this chain is natural in the indexed coefficient
diagram.  If $(f,\beta):(\mC,M)\to(\mE,N)$ is a morphism of motivic
bimodules, the functor $\operatorname{TwAr}(f)$ and $\beta$ define the
morphism
\[
D_M\longrightarrow\operatorname{TwAr}(f)^*D_N
\]
whose value at $a:X\to Y$ over $U$ is
$\beta_U:M_U(Y,X)\to N_U(fY,fX)$. For $g:V\to U$, its
compatibility with restriction is the specified square with rows
$g^*M_U(Y,X)\to g^*N_U(fY,fX)$ and
$M_V(g^*Y,g^*X)\to N_V(fg^*Y,fg^*X)$; the right vertical
map uses the restriction equivalence $g^*f\simeq fg^*$.
The square gives compatibility over $g$, and the coherences of
$(f,\beta)$ give compatibility over composable restrictions.
Naturality of relative left
Kan extension and of the projection formula makes the assembly square
commute. The natural projection-formula and localization equivalences
preserve the unit, iteration, and interchange coherences of the
$\SH(S)$-action.
\end{proof}

\begin{definition}
For $Y\in\BiMod^{\mot}(S)$, the cotensor $Y^{([1],*)}$ has endpoint
maps $d_0,d_1:Y^{([1],*)}\to Y$ given by evaluation at $0$ and $1$,
as in the \hyperref[passage:cotensor-endpoints]{description of endpoint maps}.
A trace homotopy between morphisms $f,g:X\to Y$ in $\BiMod^{\mot}(S)$
is a morphism
$H:X\to Y^{([1],*)}$ with endpoint homotopies $d_0H\simeq f$ and
$d_1H\simeq g$. A morphism in $\BiMod^{\mot}(S)$ is a trace
equivalence if it admits an inverse up to trace homotopy.
A functor $\BiMod^{\mot}(S)\to\mD$ to an $\infty$-category is
tracelike if it inverts trace equivalences.
\end{definition}

\subsection*{Trace invariance of cyclic realization}\label{passage:cyclic-trace-invariance}
For every functor $F:\BiMod^{\mot}(S)\to\mD$ with target admitting
colimits of simplicial objects, write
\[
\operatorname{cyc}(F)(\mC,M)
:=
\left|[n]\longmapsto F\bigl((\mC,M)^{([n],*)}\bigr)\right|
\]

Write $T_n Z=Z^{([n],*)}$ for a motivic bimodule $Z$.
Definition~\ref{definition:hns-cotensor} and
Lemma~\ref{lemma:hns-cotensor-exists} give $T_0Z\simeq Z$ and
$T_mT_nZ\simeq Z^{([n]\times[m],*)}$, coherently in the simplicial variables.
The functor $\operatorname{cyc}(F)$ is tracelike by the following
adaptation of \cite[Proposition~4.19]{hns}.
The map
$\operatorname{cyc}(F)(T_1Z)\to\operatorname{cyc}(F)(Z)$ induced by
either endpoint $T_1Z\to Z$ is the realization of
\[
F\bigl(Z^{([1]\times[n],*)}\bigr)
\longrightarrow F\bigl(Z^{([n],*)}\bigr)
\]
By contravariance of the cotensor, the projection $[1]\times[n]\to[n]$
gives a common section. Its composite with either endpoint map is the
identity because the projection composed with either endpoint inclusion
is the identity on $[n]$.
On the larger simplicial object, each endpoint retraction followed by
the common section is simplicially homotopic to the identity.
For $0\le i\le n$, use the prism maps
$h_i^0,h_i^1:[1]\times[n+1]\to[1]\times[n]$ given by
\[
h_i^0(\epsilon,k)=
\begin{cases}
(0,k)&k\le i\\
(\epsilon,k-1)&k>i
\end{cases}
\qquad
h_i^1(\epsilon,k)=
\begin{cases}
(\epsilon,k)&k\le i\\
(1,k-1)&k>i
\end{cases}
\]
These formulas satisfy the simplicial homotopy identities.
After realization, both endpoint maps are inverses to the common
section. They are therefore equivalences and are homotopic.
If $H:X\to T_1Y$ is a trace homotopy, composing
$\operatorname{cyc}(F)(H)$ with these two homotopic endpoint maps
shows that $\operatorname{cyc}(F)$ takes trace homotopies to
homotopies, and hence trace equivalences to equivalences.

\begin{lemma}\label{lemmatracelike}
The functors $\MHH:\BiMod^{\mot}(S)\to\SH(S)$ and
$\u\MHH:\BiMod^{\mot}(S)\to\H(S)$ are tracelike.
\end{lemma}

\begin{proof}
For the stable functor, put
\[
G(\mC,M)=\operatorname*{colim}_{X\in\mC^\simeq}M(X,X)
\]
using the relative colimit, Nisnevich localization, and evaluation
convention of Definition~\ref{definition:motivic-mhh}.
The \hyperref[passage:cotensor-endpoints]{cotensor formula for simplices}
identifies $G(T_n(\mC,M))$ with the degree $n$ term in
\eqref{equation:stable-cyclic-bar}, compatibly with the simplicial
operators. Proposition~\ref{proposition:stable-lace-bar} therefore
identifies $\MHH$ with $\operatorname{cyc}(G)$.
For the unstable functor, Proposition~\ref{cycbar-realization} identifies $\u\MHH$
with $\operatorname{cyc}(\lace)$. Both are tracelike by the preceding
\hyperref[passage:cyclic-trace-invariance]{prism argument}.
\end{proof}

\begin{lemma}\label{lacedlemma}
Let $L:\mC\adjunctionarrows\mD:R$ be an adjunction of
enriched linear functors over the chosen coefficients between stable
motivic $\infty$-categories, with enriched unit and counit compatible
with restriction.
Let $M$ be a mixed motivic bimodule with values
\[
M_U:\mD(U)^\op\times\mC(U)\longrightarrow\SH(U)
\]
for $U\in\Sm_S$, exact in each variable and equipped with the
enriched actions and coherent lax pullback maps satisfying Nisnevich
descent in these two variables.
The unit $\eta$ and counit $\epsilon$ promote $L$ and $R$ to laced
functors that are trace-inverses to one another
\[
\begin{gathered}
L'=(L,\, M\circ(\id\times \eta)):\ (\mC,\, M\circ(L^\op\times \id)) \longrightarrow (\mD,\, M\circ(\id\times R))\\
R'=(R,\, M\circ(\epsilon^\op\times \id)):\ (\mD,\, M\circ(\id\times R)) \longrightarrow (\mC,\, M\circ(L^\op\times \id))
\end{gathered}
\]
\end{lemma}

\begin{proof}
Precomposing $M$ in the indicated variable with $L$ or $R$ gives a
motivic bimodule because these functors are exact, linear, and natural
under restriction. In particular, the descent comparison for the
precomposed bimodule is that for $M$ at the corresponding pair of
objects. In the fiber over $U$, suppress the subscript on $M$. For
$X,Y\in\mC(U)$, the coefficient map of $L'$ is
\[
M(LX,Y)\xrightarrow{M(LX,\eta_Y)}M(LX,RLY)
\]
For $Z,W\in\mD(U)$, the coefficient map of $R'$ is
\[
M(Z,RW)\xrightarrow{M(\epsilon_Z,RW)}M(LRZ,RW)
\]
This map uses contravariance in the first variable. Enriched naturality makes them compatible with the two
bimodule actions. Naturality of the unit and counit under restriction,
together with naturality of the lax comparisons for $M$, makes them
compatible with pullback. The coherences for iterated pullback are
those of the internal adjunction and
Definition~\ref{definition:motivic-bimodule}. Thus $L'$ and $R'$ are
morphisms of motivic bimodules.

On underlying categories the unit $\eta:\id_{\mC}\to RL$ determines an
exact functor
\[
H_\eta:\mC\longrightarrow\mC^{[1]},
\qquad X\longmapsto(X\xrightarrow{\eta_X}RLX)
\]
By Definition~\ref{definition:hns-cotensor}, the coefficient diagram for
the cotensor is indexed by $[1]^\op\times[1]$, whose initial object is
$(1,0)$. Evaluating the diagram at this pair identifies its limit with
$M(LRLX,Y)$. The coefficient map promoting $H_\eta$ to a laced functor
is therefore
\[
M(LX,Y)\longrightarrow M(LRLX,Y)
\]
obtained by contravariant functoriality from the counit
$\epsilon_{LX}:LRLX\to LX$.  At the initial and final endpoints, respectively, the coefficient maps are
\[
\begin{aligned}
M(LX,Y)&\longrightarrow M(LRLX,Y)\xrightarrow{M(L\eta_X,Y)}M(LX,Y)\\
M(LX,Y)&\longrightarrow M(LRLX,Y)\xrightarrow{M(LRLX,\eta_Y)}M(LRLX,RLY)
\end{aligned}
\]
The first composite is the identity by
$\epsilon_{LX}\circ L\eta_X\simeq\id_{LX}$. The second is the coefficient
map of $R'L'$ by compatibility of the two actions.  Hence $H_\eta$ is a trace
homotopy from $\id$ to $R'L'$.

Dually, the counit $\epsilon:LR\to\id_{\mD}$ gives
\[
H_\epsilon:\mD\longrightarrow\mD^{[1]},
\qquad Z\longmapsto(LRZ\xrightarrow{\epsilon_Z}Z)
\]
For $P(Z,W):=M(Z,RW)$, evaluation at $(1,0)$ identifies the
cotensor coefficient on $H_\epsilon(Z),H_\epsilon(W)$ with
$P(Z,LRW)=M(Z,RLRW)$. The lacing transformation is therefore the map
\[
M(Z,RW)\longrightarrow M(Z,RLRW)
\]
induced by covariant functoriality from the unit
$\eta_{RW}:RW\to RLRW$. From $M(Z,RLRW)$, restriction to the initial
endpoint applies
contravariance along $\epsilon_Z:LRZ\to Z$ and gives the bimodule map
of $L'R'$.  Restriction to the final endpoint applies
$M(Z,R\epsilon_W)$ and is the identity by the triangle identity
\[
R(\epsilon_W)\circ\eta_{RW}\simeq\id_{RW}
\]
Thus $H_\epsilon$ is a trace
homotopy from $L'R'$ to $\id$, and $L'$ and $R'$ are mutually inverse up
to trace homotopy.  This is the enriched internal
form of the adjunction argument in \cite[\S4.2]{hns}.
The coefficient maps of the two homotopies use the same unit and
counit, so enriched naturality and the coherent lax comparisons above
also give compatibility with the bimodule actions and restriction for
both homotopies.
\end{proof}

\subsection*{Laced semi-orthogonal decompositions and additivity}
We use the laced semi-orthogonal decompositions of
\cite[Definition~3.2]{hns} in the linear motivic setting.
\begin{definition}\label{definition:laced-sod}
A \emph{laced semi-orthogonal decomposition}
\[
(\mA,N)\xrightarrow{(i,\alpha)}(\mC,M)
\xleftarrow{(j,\beta)}(\mB,P)
\]
consists of morphisms of motivic bimodules for which $i$ and $j$ are fully
faithful, $\alpha$ and $\beta$ are equivalences, and the underlying stable
motivic $\infty$-categories form a semi-orthogonal decomposition
\[
\mA\xrightarrow{i}\mC\xleftarrow{j}\mB
\]
For each $U\in\Sm_S$, the laced semi-orthogonality condition is
\[
M_U(i_U A,j_U B)\simeq0
\qquad
(A\in\mA(U),\ B\in\mB(U))
\]
The projections $q:\mC\to\mA$ and $p:\mC\to\mB$ are required to
give enriched adjunctions $i\dashv q$ and $p\dashv j$ among motivic
functors linear over the chosen coefficients. The unit and counit are compatible with restriction and
give the projection cofiber sequence
\[
iq\longrightarrow\id_{\mC}\longrightarrow jp
\]
\end{definition}

\begin{example}[Product decomposition]\label{example:laced-product-decomposition}
Let $(\mA,N)$ and $(\mB,P)$ be motivic bimodules in the same
coefficient setting. On $\mA\times\mB$ take the bimodule $M$ with
$M_U((X,Y),(X',Y'))=N_U(X,X')\oplus P_U(Y,Y')$.
The actions and restriction maps are defined on each factor.
Exactness and Nisnevich descent hold because finite direct sums are
finite products in $\SH(U)$. The two inclusions recover $N$ and $P$,
and the mixed coefficient vanishes since $N$ and $P$ are exact in each
variable. The coordinate projections give the required enriched linear
adjunctions. Their projection cofiber sequence over $U$ is
$(X,0)\to(X,Y)\to(0,Y)$, compatibly with restriction.
\end{example}

A functor
\[
F:\BiMod^{\mot}(S)\longrightarrow\mD
\]
with values in a stable $\infty$-category is \emph{additive} if
$F(0)\simeq0$ and every laced semi-orthogonal decomposition induces an
equivalence
\[
F(\mA,N)\oplus F(\mB,P)\xrightarrow{\simeq}F(\mC,M)
\]

\begin{lemma}\label{lemma:laced-sod-projection}
Let
\[
(\mA,N)\longrightarrow(\mC,M)\longleftarrow(\mB,P)
\]
be a laced semi-orthogonal decomposition.  The projection functor
$p:\mC\to\mB$ admits a canonical laced refinement
\[
(\mC,M)\longrightarrow(\mB,P)
\]
which is right split by the laced inclusion
$(j,\beta):(\mB,P)\to(\mC,M)$.  Moreover, the adjunctions give trace
equivalences
\[
(\mA,N)\simeq_{\mathrm{tr}}
(\mC,M\circ(\id\times iq)),
\qquad
(\mC,M\circ(\id\times jp))
\simeq_{\mathrm{tr}}(\mB,P)
\]
\end{lemma}

\begin{proof}
Put $u:\id_{\mC}\to jp$ for the projection map.  For $X,Y\in\mC$,
exactness in the first variable and the projection triangle give a
cofiber sequence
\[
M(jpX,jpY)\longrightarrow M(X,jpY)
\longrightarrow M(iqX,jpY)
\]
The two maps are induced contravariantly in the first variable by
$X\to jpX$ and $iqX\to X$, respectively. The source and target of
the first map inherit descent from $M$ because $jp$ commutes with
restriction. Enriched naturality of $u$ and naturality of the lax
comparisons for $M$ make this a morphism of motivic bimodules.
The last term vanishes by laced semi-orthogonality, so the first map is an
equivalence on every coefficient and therefore an equivalence of motivic
bimodules. Compose the map induced by $u_Y$ with the inverse of
this equivalence and then with $\beta^{-1}$ to obtain
\[
M(X,Y)\longrightarrow M(X,jpY)
\xrightarrow{\ \simeq\ }M(jpX,jpY)
\xrightarrow{\ \simeq\ }P(pX,pY)
\]
This gives the laced refinement of $p$. Precomposing its coefficient
comparison with $j$ gives $\beta^{-1}$ under $pj\simeq\id_{\mB}$,
so $(j,\beta)$ is a right inverse to the laced projection.

Put $M_A=M\circ(\id\times iq)$ and $M_B=M\circ(\id\times jp)$.
Lemma~\ref{lacedlemma} for $i\dashv q$, applied to
$(X,A)\mapsto M(X,iA)$, gives a trace equivalence
$a:(\mA,N)\to(\mC,M_A)$.  Its coefficient map is induced by the unit
$A'\to qiA'$ and the restriction equivalence $\alpha$.  If
$c:(\mC,M_A)\to(\mC,M)$ is induced by the counit $iq\to\id$, the
triangle identity gives
\[
ca\simeq(i,\alpha)
\]
For the projection $p:\mC\to\mB$ left adjoint to the inclusion $j$,
apply Lemma~\ref{lacedlemma} to $(B,X)\mapsto M(jB,jpX)$.
Over $\mC$ this gives $M(jpX,jpY)\simeq M(X,jpY)$ by the
equivalence above. Over $\mB$ it gives
\[
M(jB,jpjB')\simeq M(jB,jB')\simeq P(B,B')
\]
using $pj\simeq\id_{\mB}$ and $\beta$. Under these identifications
the resulting trace equivalence is $b:(\mC,M_B)\to(\mB,P)$.  Writing
$d:(\mC,M)\to(\mC,M_B)$ for the map induced by the unit $\id\to jp$,
the constructed laced projection is $bd$.  Its section satisfies
\[
bd(j,\beta)\simeq\id_{(\mB,P)}
\]
All substituted bimodules satisfy Nisnevich descent because their arguments
are obtained by internal motivic functors commuting with restriction.
The coefficient maps above respect the enriched actions and lax pullback
maps by naturality of the internal units and counits.
\end{proof}

\begin{lemma}\label{lemma:laced-sod-exact}
For a laced semi-orthogonal decomposition, the projection triangle induces
a cofiber sequence of $\mC$-bimodules
\[
M\circ(\id\times iq)\longrightarrow M
\longrightarrow M\circ(\id\times jp)
\]
in
\[
\BiMod^{\mot}_{\mC}(S)
\]
\end{lemma}

\begin{proof}
Fix $U\in\Sm_S$ and $X,Y\in\mC(U)$. The projection triangle gives
\[
iqY\longrightarrow Y\longrightarrow jpY
\]
Exactness of $M_U$ in its second variable gives a cofiber sequence
\[
M_U(X,iqY)\longrightarrow M_U(X,Y)\longrightarrow M_U(X,jpY)
\]
The internal functors $iq$ and $jp$ commute with restriction, so the two
substituted bimodules inherit Nisnevich descent from $M$.  Naturality of the
projection triangle makes these maps compatible with the enriched actions
and lax pullback maps.  They therefore define a sequence in the motivic bimodule fiber.
Cofibers in the motivic bimodule fiber are computed at each pair of
objects over each smooth scheme.
\end{proof}

\begin{lemma}\label{lemma:exact-trace-additive}
Let $\mD$ be a stable $\infty$-category. Every fiberwise exact tracelike
functor $F:\BiMod^{\mot}(S)\to\mD$ is additive.
\end{lemma}

\begin{proof}
The fiber over the zero motivic category has only the zero bimodule:
exactness in either variable forces its value to vanish.  Since the
restriction of $F$ to this stable fiber is exact, $F(0)\simeq0$.

Let
\[
(\mA,N)\longrightarrow(\mC,M)\longleftarrow(\mB,P)
\]
be a laced semi-orthogonal decomposition.  By
Lemma~\ref{lemma:laced-sod-projection}, the outer terms are trace equivalent to
\[
(\mC,M\circ(\id\times iq))
\qquad\text{and}\qquad
(\mC,M\circ(\id\times jp))
\]
By Lemma~\ref{lemma:laced-sod-exact} these form with $(\mC,M)$ a
fiberwise exact sequence
\[
(\mC,M\circ(\id\times iq))
\longrightarrow(\mC,M)
\longrightarrow(\mC,M\circ(\id\times jp))
\]
Applying $F$ gives a cofiber sequence. Use the maps $a,b,c,d$
from Lemma~\ref{lemma:laced-sod-projection}: the trace equivalences
$a$ and $b$ identify its outer terms with $F(\mA,N)$ and $F(\mB,P)$. In these coordinates
the inclusion is $F(c)\circ F(a)\simeq F(i,\alpha)$ and the projection
is $F(b)\circ F(d)$. The homotopy $bd(j,\beta)\simeq\id_{(\mB,P)}$
makes $F(j,\beta)$ a section of that projection.
The split cofiber sequence therefore gives the additivity equivalence
with components $F(i,\alpha)$ and $F(j,\beta)$
\[
F(\mA,N)\oplus F(\mB,P)\xrightarrow{\ \simeq\ }F(\mC,M)\qedhere
\]
\end{proof}

\begin{proposition}\label{propositionMHHadd}
The functor
\[
\MHH:\BiMod^{\mot}(S)\longrightarrow\SH(S)
\]
is additive.
\end{proposition}

\begin{proof}
Lemmas~\ref{lemmafibex} and~\ref{lemmatracelike} give fiberwise exactness
and trace invariance, respectively. Apply Lemma~\ref{lemma:exact-trace-additive}.
\end{proof}

\begin{theorem}\label{theoremMadd}
Motivic Hochschild homology $\mC\mapsto\MHH(\mC,\Mor_\mC)$
is additive on motivic stable $\infty$-categories whose enriched
mapping objects form a motivic bimodule.
The additivity assertion is for right-split
Verdier sequences with enriched projection adjunctions linear over
the chosen coefficients.
\end{theorem}

\begin{proof}
The assignment $\mC\mapsto(\mC,\Mor_\mC)$ defines a functor to
$\BiMod^{\mot}(S)$: an enriched exact linear functor induces the coefficient map
on enriched mapping objects. In this notation
$\MHH(\mC)=\MHH(\mC,\Mor_\mC)$. The assignment sends the zero
category to the zero pair, so Proposition~\ref{propositionMHHadd}
gives $\MHH(0)\simeq0$.

Let $\mA\xrightarrow{i}\mB\xrightarrow{p}\mC$ be a right-split Verdier
sequence.  Its internal adjunctions $i\dashv i^r$ and $p\dashv p^r$
give the projection triangle
\[
ii^r\longrightarrow\id_{\mB}\longrightarrow p^rp
\]
The functors $i$ and $p^r$ are fully faithful, and enriched adjunction gives
\[
\Mor_\mB(iA,p^rC)\simeq\Mor_\mC(piA,C)\simeq0
\]
Consequently
\[
(\mA,\Mor_\mA)\longrightarrow(\mB,\Mor_\mB)
\longleftarrow(\mC,\Mor_\mC)
\]
is a laced semi-orthogonal decomposition in the sense of
Definition~\ref{definition:laced-sod}. The enriched adjunctions
identify the coefficient maps with the equivalences supplied by the
unit $\id_{\mA}\simeq i^r i$ and the counit $pp^r\simeq\id_{\mC}$.  Proposition~\ref{propositionMHHadd}
therefore gives the canonical equivalence
\[
\MHH(\mA)\oplus\MHH(\mC)\xrightarrow{\ \simeq\ }\MHH(\mB)
\]
with components $\MHH(i)$ and $\MHH(p^r)$. Under this splitting, $\MHH(i)$ is the first-summand inclusion.
Since $\MHH(0)\simeq0$, the homotopies $pi\simeq0$ and
$pp^r\simeq\id_{\mC}$ identify $\MHH(p)$ with the second-summand
projection, compatibly with the nullhomotopy induced by $pi\simeq0$.
Thus the given sequence is carried to the split cofiber sequence
\[
\MHH(\mA)\xrightarrow{\MHH(i)}\MHH(\mB)
\xrightarrow{\MHH(p)}\MHH(\mC)
\]
as required.
\end{proof}

\begin{proposition}\label{proposition:MHH-multiplicative}
On motivic categories with compact coefficients, compatible enriched
tensor pairings, and motivic mapping bimodules, the twisted-arrow
construction has coherent external products.
The unit $\tu_S\to\MHH(\SH^\omega)$ is represented by the identity of
the tensor unit.
\end{proposition}

\begin{proof}
For motivic stable $\infty$-categories $\mC$ and $\mD$, the canonical
underlying internal tensor bifunctor $\mC\times\mD\to\mC\otimes\mD$,
together with its enriched bilinear maps on mapping objects, induces a functor
of internal twisted-arrow categories
\[
\operatorname{TwAr}(\mC)\times\operatorname{TwAr}(\mD)
\longrightarrow\operatorname{TwAr}(\mC\otimes\mD)
\]
Indeed, the twisted-arrow construction preserves products and is
functorial in internal functors. For the reversed convention used here,
a morphism is a coherent factorization $f=bf^{\prime}a$. Applying the
tensor bifunctor to two such factorizations gives
\[
f\otimes g=(b\otimes d)(f^{\prime}\otimes g^{\prime})(a\otimes c)
\]
whenever $g=dg^{\prime}c$. Functoriality supplies the same compatibility
for all higher simplices and for restriction in $\Sm_S$.
It sends a pair of arrows $X\to X'$ and $Y\to Y'$ to
$X\otimes Y\to X'\otimes Y'$.  On the diagrams defining $\MHH$, the maps
\[
\Mor_\mC(X',X)\otimes\Mor_\mD(Y',Y)
\longrightarrow
\Mor_{\mC\otimes\mD}(X'\otimes Y',X\otimes Y)
\]
commute with the transition maps by enriched functoriality.  Write
$E_\mC=(q_\mC)_!D_{\Mor_\mC}$ for the lax section before Nisnevich
localization, with $q_\mC$ the indexed twisted-arrow projection for $\mC$. At each $U$, distribute the tensor product over the
two coefficient colimits in $\SH(U)$. The enriched pairing takes
each pair of coefficients to the coefficient at the tensor arrow,
which maps to the target colimit by its cocone. These maps assemble
to $E_\mC\otimes E_\mD\to E_{\mC\otimes\mD}$ by compatibility of
the coefficient maps with restriction and symmetric monoidality of
pullback. Applying $L_{\mathrm{Nis}}^{\SH}$ gives the map for the
localized tensor product. For local sections $E,F$, the comparison
for evaluation at $S$ is
$E(S)\otimes F(S)\to\bigl(L_{\mathrm{Nis}}^{\SH}(E\otimes F)\bigr)(S)$.
This is the localization unit at $S$, since the tensor before
localization is pointwise.  We thus obtain coherent maps
\[
\MHH(\mC)\otimes\MHH(\mD)
\longrightarrow
\MHH(\mC\otimes\mD)
\]
and the unit map $\tu_S\to\MHH(\SH^\omega)$ represented by the identity
of the tensor unit.  The product indexing and the enriched tensor
bifunctor are compatible with permutations, units, and iterated products;
their coherences induce the global lax symmetric monoidal structure
on these inputs through the internal colimits.
\end{proof}

\subsection*{Assembly maps and exact approximation}
For stable categories, the Dennis trace identifies topological
Hochschild homology with bimodule coefficients as the fiberwise exact
approximation of laced $K$-theory
\cite[Theorem~4.45]{hns}. In the motivic setting, we
take the reduced fiberwise exact approximation and then invert the
$\PP^1$-assembly map. We write $\partial_1^{\mot}=L_{\PP^1}P_1^{\mathrm{fib}}$
for the composite. To perform both steps in one functor category,
we specify coherent assembly maps for $S^1$ and $\PP^1$.

\begin{remark}
Between $\SH(S)$-enriched categories tensored over $\SH(S)$, an
enriched functor $F$ has an assembly map
$T\otimes F(X)\to F(T\otimes X)$. If $T$ is invertible, the inverse
is obtained by inserting $T\otimes T^{-1}$ and applying
$T\otimes(-)$ to the assembly for $T^{-1}$ at $T\otimes X$.
The unit and iteration coherences give the two inverse identities.
\end{remark}

For motivic bimodules, tensoring acts on the coefficient bimodule while
keeping the underlying category fixed.  The assembly maps on $\BiMod^{\mot}(S)$ are required to be natural
also under changes of the underlying category. They are specified as additional data.

\begin{definition}[Coherent assembly maps]\label{definition:assembly-maps}
Let $\mD$ be a stable $\SH(S)$-module category. For $A=S^1$ or
$\PP^1$, an assembly map for $F:\BiMod^{\mot}(S)\to\mD$ is a natural map
\[
A\otimes F(\mC,M)\longrightarrow F(\mC,A\otimes M)
\]
\smallskip
\noindent\textbf{The coherent sphere action.} To encode the unit, iteration,
and interchange coherences of assembly maps, the indexing category must
retain the permutations of tensor factors. Let
$\operatorname{Sym}(\{s,t\})$ be the free symmetric monoidal
$\infty$-groupoid on two generators. A model is the nerve of the groupoid
of finite words in $s,t$ with bijections of their positions preserving
the labels as morphisms. Concatenation is the tensor product.
A word with $m$ occurrences of $s$ and $n$ occurrences of $t$ has
automorphism group $\Sigma_m\times\Sigma_n$, where $\Sigma_k$ is the
symmetric group on $k$ letters. This is the free commutative monoid in
spaces on $\{s,t\}$ \cite[Proposition~3.1.3.13]{lurie.higheralgebra};
its monoid of components $\mathbb N^2$ records only the letter counts.

Regard $\operatorname{Sym}(\{s,t\})$ as an associative monoid in spaces.
Write $B\operatorname{Sym}(\{s,t\})$ for its associated one-object
$\infty$-category, with this monoid as its endomorphism space,
concatenation as composition, and the empty word as identity
\cite[Remark~4.1.2.3, Construction~4.1.2.4, and Definition~4.1.2.5]{lurie.higheralgebra}.
Its Segal object in degree $n$ is
$\operatorname{Sym}(\{s,t\})^{\times n}$. It is complete since the
empty word is the only invertible word and has trivial automorphism
group. We use this category rather than its geometric realization
as a space: in the latter all words become invertible, and a section
would have to send them to equivalences.

The symmetric monoidal functor to the groupoid of tensor-invertible
objects of $\SH(S)$ sends $s$ to $S^1$ and $t$ to $\PP^1$.
For a specified word, write $A$ for its associated motivic spectrum
and $A^{-1}$ for its tensor inverse. The empty word gives $\tu_S$.
The indexing category remembers the word and its permutation maps,
not just its image in $\SH(S)$. These spectra act on $\mD$ by its
module structure and on motivic bimodules by
\[
\tau_A(\mC,M)=(\mC,A\otimes M),
\qquad \tau_A(f,\beta)=(f,A\otimes\beta)
\]
The source action and its permutation equivalences are induced by
tensoring the coefficient bimodule. On $\Fun(\BiMod^{\mot}(S),\mD)$ define
\[
\Theta_A(F)=A^{-1}\otimes F\circ\tau_A
\]
Precomposition reverses the order of composition, and the inverse of
$B\otimes A$ is $A^{-1}\otimes B^{-1}$. Thus the composition comparison is
\[
\Theta_A\Theta_B(F)
\simeq A^{-1}\otimes B^{-1}\otimes F\circ\tau_B\tau_A
\simeq\Theta_{B\otimes A}(F)
\]
For an equivalence $\alpha:A\simeq A'$ induced by a permutation of words,
the comparison $\Theta_A(F)\to\Theta_{A'}(F)$ uses
$(\alpha^{-1})^\vee:A^{-1}\to(A')^{-1}$ on the target factor and
$F\circ\tau_\alpha$ on the source factor. Here $\tau_\alpha$ applies
$\alpha$ to the sphere factor of the coefficient. Precomposition with
the source action commutes with tensoring in the target. Consequently
the module coherences and the coherent duality on invertible objects
give the unit, all higher comparisons, and the contravariant functor
\[
\bigl(B\operatorname{Sym}(\{s,t\})\bigr)^{\op}
\longrightarrow\Cat_\infty
\]
whose value at the unique object is $\Fun(\BiMod^{\mot}(S),\mD)$ and
whose transport along the word $A$ is $\Theta_A$.

\smallskip
\noindent\textbf{The section category.} Unstraightening
\cite[\S3.2]{lurie.highertopos} gives a cartesian fibration over
$B\operatorname{Sym}(\{s,t\})$. Write
$\Fun^a_{S^1,\PP^1}(\BiMod^{\mot}(S),\mD)$ for its category of ordinary
sections. A section selects a functor $F$ at the unique object. Its
morphism over a word $A$ factors through the cartesian lift with
target $F$ and hence corresponds to a map $F\to\Theta_AF$ in the
fiber. Tensoring with $A$ gives precisely the assembly map
\[
a_A:A\otimes F\longrightarrow F\circ\tau_A
\]
For two words, the section supplies a homotopy comparing
$a_{A\otimes B}$ with the composite
\[
A\otimes B\otimes F
\xrightarrow{A\otimes a_B} A\otimes F\circ\tau_B
\xrightarrow{a_A\circ\tau_B} F\circ\tau_A\tau_B
\simeq F\circ\tau_{A\otimes B}
\]
The degeneracy at the selected object supplies the unit, permutations
give interchange coherences, and the higher section simplices give
their higher compatibilities. A morphism of sections is a natural
transformation $F\to G$ compatible with the assembly maps and these
coherences. Naturality includes every morphism $(f,\beta)$ of motivic
bimodules, also those changing the underlying category. Cartesian
sections would require all assembly maps to be equivalences; ordinary
sections impose no such requirement.

\smallskip
\noindent\textbf{Exact sections.} Restricting the source of the functor category to $\BiMod^{\mot}_{\mC}(S)$
gives the section category
$\Fun^a_{S^1,\PP^1}(\BiMod^{\mot}_{\mC}(S),\mD)$ over the same base.
The superscript $\ex$ denotes the full subcategory whose underlying
functors are reduced and fiberwise exact. Such a section is
\emph{fiberwise motivic exact} if its $\PP^1$-assembly is an equivalence.
The specified $S^1$-assembly remains additional data and can differ
from the suspension comparison of the underlying exact functor.
\end{definition}

\begin{example}[Laces with shifted coefficients]\label{example:shifted-laces}
Use the enriched mapping bimodule on $\mathcal D_S$ and tensor it with
$(\PP^1,\infty)$. Tensoring by this invertible spectrum preserves
Nisnevich descent by the projection formula and preservation of
limits. Over $U$, for $X\in\mathcal D_S(U)$, duality identifies a map
from $\tu_U$ to $(\PP^1_U,\infty)\otimes X^\vee\otimes X$ with a map
\[
X\longrightarrow(\PP^1_U,\infty)\otimes X
\]
Thus tensoring the coefficient bimodule changes the target of the
lace while the underlying object is still $X$.
\end{example}

\subsection*{Colimits of functors with assembly maps}\label{passage:assembly-colimits}
When $\mD$ admits small colimits, so does the section category.
Evaluating a small colimit at a motivic bimodule gives the colimit of
the corresponding values in $\mD$. Each transport $\Theta_A$ preserves
small colimits, so these colimits inherit the structure maps and all
coherence simplices.
\begin{construction}[Motivic exact approximation]\label{construction:motivic-exact-approximation}
Fix an underlying category $\mA$ as in
Definition~\ref{definition:motivic-bimodule}, with its specified enrichment.
Let $\mD$ be a stable presentable $\SH(S)$-module category.
The section category over the stable fiber at $\mA$ in
Definition~\ref{definition:assembly-maps} admits small colimits
by the preceding pointwise colimit description.

\smallskip
\noindent\textbf{Fiberwise exact approximation.} For
$F\in\Fun^{a}_{S^1,\PP^1}
(\BiMod^{\mot}_{\mA}(S),\mD)$, write
\[
F_{\red}(M):=\cofib\bigl(F(0)\longrightarrow F(M)\bigr),
\qquad 0\text{ the zero }\mA\text{-bimodule}
\]
The splitting induced by $M\to0$ identifies this as the reduced
approximation of $F$ \cite[Lemma~4.31]{hns}. The suspension
$\Sigma_{S^1}M$ is formed in the stable category of $\mA$-bimodules,
while $\Sigma_{S^1}F_{\red}(M)$ is formed in $\mD$. Let
\[
\sigma_F:F_{\red}\longrightarrow
\Omega_{S^1}F_{\red}\Sigma_{S^1}
\]
be the adjoint of the suspension comparison. Applying $F_{\red}$ to
the square defining $\Sigma_{S^1}M$ gives a cocone from
$0\leftarrow F_{\red}(M)\to0$ to $F_{\red}(\Sigma_{S^1}M)$.
The pushout of the span in $\mD$ is $\Sigma_{S^1}F_{\red}(M)$, so
the cocone induces $\Sigma_{S^1}F_{\red}(M)\to
F_{\red}(\Sigma_{S^1}M)$. Form
\[
P_1^{\mathrm{fib}}F(M)
\simeq
\operatorname*{colim}_{n\geq0}
\Omega_{S^1}^{n}F_{\red}(\Sigma_{S^1}^{n}M)
\]
with transition at term $n$ given by
$\Omega_{S^1}^{n}\sigma_F(\Sigma_{S^1}^{n}M)$. The approximation map
$F(M)\to P_1^{\mathrm{fib}}F(M)$ is the reduction map followed by the
colimit structure map from the zeroth term. This is the
ordinary fiberwise exact approximation: see
\cite[Lemma~4.32, Corollary~4.33, and Remark~4.34]{hns}, whose pointwise
suspension--loop formula for reduced functors is given in
\cite[Example~6.1.1.28]{lurie.higheralgebra}.

\smallskip
\noindent\textbf{Inverting the projective-line assembly map.} Let
\[
E\in\Fun^{\ex,a}_{S^1,\PP^1}
(\BiMod^{\mot}_{\mA}(S),\mD)
\]
be reduced and exact, and put
\[
L_{\PP^1}E(M)
\simeq
\operatorname*{colim}_{m\geq0}
\Omega_{\PP^1}^{m}E(\Sigma_{\PP^1}^{m}M)
\]
On this functor category put
$\Theta(E):=\Omega_{\PP^1}E\Sigma_{\PP^1}$.  The component at $M$ of the
$\PP^1$-assembly map is
\[
\PP^1\otimes E(M)\longrightarrow E(\PP^1\otimes M)
\]
Since tensoring with $\PP^1$ is an autoequivalence of $\mD$, it corresponds
to the natural transformation
\[
\eta_E\colon E\longrightarrow\Theta E
\]
Use the transitions $\Theta^m(\eta_E)$ in this telescope.
By the assembly-invertibility assertion of
Lemma~\ref{lemma:two-sphere-localization}, the $\PP^1$-assembly map
of $L_{\PP^1}E$ is an equivalence. This assertion applies to $\mD$:
its proof uses stability, sequential colimits, and the invertible
sphere action in the category of functors with assembly data.
Each term of
the telescope is exact, and filtered colimits are exact in the stable
presentable category $\mD$, so the telescope remains reduced and
exact.  We define
\[
\partial_1^{\mot}F:=L_{\PP^1}P_1^{\mathrm{fib}}F
\]
The first stage gives a reduced fiberwise exact functor, and the second
makes its $\PP^1$-assembly map invertible.
Proposition~\ref{proposition:global-assembly} globalizes the two formulas,
and Lemma~\ref{lemma:two-sphere-localization} proves their successive
reflective universal properties for functors from motivic bimodules to
$\SH(S)$ with coherent $S^1$- and $\PP^1$-assembly maps.
\end{construction}

\begin{lemma}\label{lemma:bimod-filtered-colimits}
For $A\in\{S^1,\PP^1\}$, fiberwise tensoring defines an autoequivalence
over the identity for the functor $\pi$ forgetting the bimodule, namely
\[
\tau_A(\mC,M):=(\mC,A\otimes M)
\]
Write $z(\mC)=(\mC,0)$ for the zero section of $\pi$. Then $z\circ\pi$,
$\tau_{S^1}$, and $\tau_{\PP^1}$ preserve all existing colimits in
$\BiMod^{\mot}(S)$.
\end{lemma}

\begin{proof}
Tensoring the bimodule values and structure maps by $A$ defines $\tau_A$.
This operation is compatible with restriction because pullback is
$\SH(S)$-linear. The projection formula moves tensoring by $A$ through
the direct images in the descent diagram, as in
Lemma~\ref{lemma:indexed-nisnevich-localization}, and invertibility lets it
commute with the limit.  Tensoring by $A^{-1}$ is an
inverse to $\tau_A$, so $\tau_A$ preserves every existing colimit.

Since zero is both initial and terminal in each stable
bimodule fiber, a morphism over a fixed functor of underlying categories
has a contractible space of coefficient maps whenever its source or
target bimodule is zero.  Consequently
\[
z\dashv \pi\dashv z
\]
Here $z$ preserves colimits because it is a left adjoint, and $\pi$
preserves colimits because it is also a left adjoint.  Therefore
$z\circ\pi$ preserves existing colimits.
\end{proof}

\begin{proposition}\label{proposition:global-assembly}
Let $\mD$ be a stable presentable $\SH(S)$-module category, and let
\[
F:\BiMod^{\mot}(S)\longrightarrow\mD
\]
be equipped with coherent assembly maps for $S^1$ and $\PP^1$.
The fiberwise functors $P_1^{\mathrm{fib}}F$ and
$L_{\PP^1}P_1^{\mathrm{fib}}F$ assemble canonically to functors on
$\BiMod^{\mot}(S)$ equipped with induced assembly maps. On the fiber
over $\mC$, these are the $S^1$ suspension--loop telescope of the
reduced functor and its subsequent $\PP^1$-assembly telescope,
respectively. If $F$ is
accessible, then both assembled functors are accessible; if $F$ is
finitary, then both are finitary.
\end{proposition}

\begin{proof}
\textbf{Fiberwise exact approximation.} We use the transition maps of Construction~\ref{construction:motivic-exact-approximation}.
By Lemma~\ref{lemma:bimod-filtered-colimits}, the zero-section and the
fiberwise sphere-tensor endofunctors preserve the Nisnevich-local category
of motivic bimodules.  Hence every source endofunctor used below is defined
on $\BiMod^{\mot}(S)$.
The zero maps $0\to M$ give a natural transformation $z\circ\pi\to\id$ over the
base.  Hence
\[
F_{\red}:=\cofib(F\circ z\circ\pi\longrightarrow F)
\]
is a globally defined functor equipped with the assembly maps.  For
$A\in\{S^1,\PP^1\}$ put $\Theta_A(E):=\Omega_A\circ E\circ\tau_A$,
where $\Omega_A$ is tensoring with $A^{-1}$ in $\mD$.
For a word $B$ in Definition~\ref{definition:assembly-maps}, the
$B$-assembly map for $\Theta_A E$ is the composite
\[
\begin{aligned}
B\otimes A^{-1}\otimes E(\mC,A\otimes M)
&\simeq A^{-1}\otimes B\otimes E(\mC,A\otimes M)\\
&\longrightarrow A^{-1}\otimes E(\mC,B\otimes A\otimes M)\\
&\simeq A^{-1}\otimes E(\mC,A\otimes B\otimes M)
\end{aligned}
\]
Here the middle map is $A^{-1}\otimes a_B^E$ at $\tau_A(\mC,M)$.
For two words $B,B'$, the comparison between this construction for
$B\otimes B'$ and its two successive applications is obtained from
that of $E$ by tensoring with $A^{-1}$ and inserting these same
permutations. The hexagon for the symmetry identifies the permutation
for $B\otimes B'$ with the successive permutations for $B$ and $B'$.
The empty word gives the identity by the unit constraints. Permuting
$B,B'$ gives the interchange diagram by naturality of the symmetry.
For a morphism of motivic bimodules, naturality follows by applying
$A^{-1}\otimes(-)$ to the naturality diagram of $a_B^E$ and using
naturality of the source permutation. For any longer string the same
construction applies to its entire section simplex. The symmetric
monoidal coherences identify its faces and degeneracies with the
preceding constructions. Thus it defines a section of the fibration in
Definition~\ref{definition:assembly-maps}, including all higher
compatibilities. Tensoring with $A$ and precomposing with
$\tau_{A^{-1}}$ gives the inverse construction, so $\Theta_A$ is an
autoequivalence on this section category.

The suspension square in each stable bimodule fiber gives a canonical
natural transformation
\[
\sigma_F:F_{\red}\longrightarrow
\Omega_{S^1}F_{\red}\tau_{S^1}
\]
This comparison is natural for changes of the underlying category
because restriction of bimodules preserves zero and the suspension
square. Define
\[
P_1^{\mathrm{fib}}F
:=
\operatorname*{colim}_{n\geq0}
\Omega_{S^1}^{n}F_{\red}\tau_{S^1}^{n}
\]
where the transition from the $n$-th to the $(n+1)$-st term is
\[
\Omega_{S^1}^{n}\sigma_F\tau_{S^1}^{n}
\]
For $A\in\{S^1,\PP^1\}$, the functor $\tau_A$ preserves zero
bimodules and tensoring by $A$ preserves cofibers in the target.
Taking cofibers gives the reduced assembly
$A\otimes F_{\red}\to F_{\red}\tau_A$.
Fiberwise exactification, together with the canonical equivalences
\[
P_1^{\mathrm{fib}}(A\otimes F_{\red})
\simeq A\otimes P_1^{\mathrm{fib}}F,
\qquad
P_1^{\mathrm{fib}}(F_{\red}\tau_A)
\simeq(P_1^{\mathrm{fib}}F)\tau_A
\]
gives the $A$-assembly map
\[
A\otimes P_1^{\mathrm{fib}}F\longrightarrow
(P_1^{\mathrm{fib}}F)\circ\tau_A
\]  Here the first equivalence uses exactness and
colimit preservation of tensoring by $A$. For the second equivalence,
the transitions agree because $\tau_A$ carries the suspension square
defining $\sigma_F$ to the suspension square at the shifted coefficient.
In particular, $\tau_A$
is exact and commutes with $\tau_{S^1}$.  Functoriality of
$P_1^{\mathrm{fib}}$ carries the unit, iteration, interchange, and
naturality coherences to the exactification.

\smallskip
\noindent\textbf{Assembly localization.} For a reduced fiberwise exact section $E$, the
$\PP^1$-assembly map gives a coherent natural transformation
\[
\eta_E^{\PP^1}:E\longrightarrow\Theta_{\PP^1}E
\]
compatible with morphisms that change the underlying category.  The
iteration and interchange coherences make this a morphism in
$\Fun^a_{S^1,\PP^1}(\BiMod^{\mot}(S),\mD)$ of
Definition~\ref{definition:assembly-maps}.  Define
\[
L_{\PP^1}E
:=
\operatorname*{colim}_{m\geq0}
\Theta_{\PP^1}^{m}E
\]
with transition $\Theta_{\PP^1}^{m}(\eta_E^{\PP^1})$ at stage $m$.
Pointwise sequential colimits inherit the assembly maps because
tensoring in $\mD$ preserves colimits.  The two displays therefore
define functors on the total category equipped with these maps.  Restriction
to the fiber over $\mC$ gives respectively
\[
M\longmapsto
\operatorname*{colim}_{n\geq0}
\Omega_{S^1}^{n}F_{\red}(\mC,\Sigma_{S^1}^{n}M)
\]
and
\[
M\longmapsto
\operatorname*{colim}_{m\geq0}
\Omega_{\PP^1}^{m}
E(\mC,\Sigma_{\PP^1}^{m}M)
\]
which are the desired fiberwise constructions.

If $F$ preserves $\kappa$-filtered colimits for a regular cardinal
$\kappa$, then so do $z\circ\pi$, $\tau_{S^1}$, and $\tau_{\PP^1}$ by
Lemma~\ref{lemma:bimod-filtered-colimits}.  Every term of the two displayed diagrams is
then $\kappa$-accessible, and pointwise sequential colimits preserve
$\kappa$-accessibility.  If $F$ is finitary,
Lemma~\ref{lemma:bimod-filtered-colimits} shows that $z\circ\pi$,
$\tau_{S^1}$, and $\tau_{\PP^1}$ preserve filtered colimits.  Looping
and tensoring by $S^1$ and $\PP^1$ are equivalences, reduction is
a finite colimit, and filtered colimits are exact in $\mD$.  Every term
of the two stabilization diagrams is therefore finitary.  Sequential
colimits commute with filtered colimits in $\mD$, proving the last
assertion.
\end{proof}

\begin{remark}\label{remark:relative-applicability}
Lemma~\ref{lemmafibex} equips $\MHH$ with coherent assembly equivalences
for $S^1$ and $\PP^1$. The functor $(\Sigma^\infty_{\PP^1})_+\circ\lace$
also has coherent assembly maps, which need not be equivalences.
We construct them using the family in Proposition~\ref{proposition:lace-core},
pointed by the zero lacing.
Let $A$ be a pointed motivic space and write $p_V:V\to S$.
For $X\in\mC(U)$ and $g:V\to U$, stabilization of sections and
tensor product in $\SH(V)$ give the pointed pairing
\[
\begin{aligned}
&A(V)\wedge\Map_{\SH(V)}(\tu_V,M_V(g^*X,g^*X))\\
&\qquad\longrightarrow
\Map_{\SH(V)}\bigl(\tu_V,
 p_V^*\Sigma^\infty_{\PP^1}A\otimes M_V(g^*X,g^*X)\bigr)
\end{aligned}
\]
Explicitly, a section of $A$ over $V$ stabilizes to a map
$\tu_V\to p_V^*\Sigma^\infty_{\PP^1}A$; tensoring it with a
lacing $\alpha:\tu_V\to M_V(g^*X,g^*X)$ gives the displayed map.
Either base point maps to zero, so the pairing factors through the
pointed smash product. It is compatible with arbitrary base change
and with conjugation in $X$, by the lax coefficient compatibilities.

Iteration for $A,B$ tensors the same three maps from $\tu_V$.
Associativity, the unit and permutations are therefore the coherent
ones of stabilization and tensor product. Applying this construction
to every string of pointed spaces gives all the higher compatibilities.
For $A=S^1$ and $A=(\PP^1,\infty)$ these are the source and target
sphere actions of Definition~\ref{definition:assembly-maps}.

The zero lacing is a section of the total family over $\mC^\simeq$.
The pointed pairing takes the base point of $A$ into this zero section.
After adjoining disjoint base points and collapsing the zero section,
it therefore induces the pairing on the corresponding pointed cofiber.
Suspension spectra and motivic localization preserve this cofiber and
commute with tensoring by $A$. Consequently the reduction
\[
\bigl((\Sigma^\infty_{\PP^1})_+\circ\lace\bigr)_{\red}(\mC,M)
=\cofib\left(
(\Sigma^\infty_{\PP^1})_+\lace(\mC,0)
\longrightarrow(\Sigma^\infty_{\PP^1})_+\lace(\mC,M)
\right)
\]
has coherent sphere assemblies, natural also in maps changing $\mC$.
The canonical splitting into this reduction and the zero-bimodule
summand extends the assemblies to the unreduced source. On the
zero-bimodule summand use the zero assembly map for every nonempty
word and the identity for the empty word. Permutations preserve word
length, and a concatenation is nonempty as soon as one factor is
nonempty. The resulting constraints are the canonical coherences of
zero maps and identities, giving a section as in
Definition~\ref{definition:assembly-maps}.
\end{remark}

\begin{lemma}\label{excadd}
Let $\mD$ be a stable presentable $\SH(S)$-module category.  The
fiberwise exact approximation $F\mapsto P_1^{\mathrm{fib}}F$ preserves
additive motivic functors.  Consequently
$\partial_1^{\mot}=L_{\PP^1}P_1^{\mathrm{fib}}$ preserves additive
motivic functors equipped with coherent assembly maps for
$S^1$ and $\PP^1$.
Fiberwise exact approximation preserves finitarity, and so does the
subsequent $\PP^1$-linearization for functors with the indicated
assembly maps.
\end{lemma}

\begin{proof}
Let $F:\BiMod^{\mot}(S)\to\mD$ be additive.  If
$(\mA,N)\subseteq(\mC,M)\supseteq(\mB,P)$ is a laced semi-orthogonal
decomposition, then so are the corresponding decompositions with zero
bimodules and with the bimodules suspended by $(S^1)^{\otimes n}$.
Additivity of $F$, followed by taking cofibers, therefore shows that
$F_{\red}$ is additive.  By
\cite[Lemma~4.32 and Remark~4.34]{hns}, fiberwise exactification is given by
\[
P_1^{\mathrm{fib}}F(\mC,M)
\simeq
\operatorname*{colim}_{n\geq0}
\Omega_{S^1}^{n}
F_{\red}(\mC,\Sigma_{S^1}^{n}M)
\]
with the transition maps defined above. The coefficient suspensions
preserve the decompositions as above, and $\Omega_{S^1}^n$ preserves
finite direct sums, so each term is additive. Sequential colimits
preserve these sums, so $P_1^{\mathrm{fib}}F$ is additive.  Proposition~\ref{proposition:global-assembly}
supplies its assembly maps on the total category.

If $E$ is additive, then every term of the telescope defining $L_{\PP^1}E$ in
Construction~\ref{construction:motivic-exact-approximation} is additive: $\tau_{\PP^1}$ preserves laced semi-orthogonal decompositions and
$\Omega_{\PP^1}$ is exact.  Hence $L_{\PP^1}E$ is additive, so
$\partial_1^{\mot}F$ is additive.  If $F$ is finitary,
the zero-bimodule endofunctor and sphere shifts preserve filtered
colimits by Lemma~\ref{lemma:bimod-filtered-colimits}. Reduction is a
cofiber, and looping is an inverse suspension in the stable target.
These operations preserve filtered colimits, and the sequential colimits
in the two telescopes commute with the filtered colimits in the input.
Thus both approximations are finitary.
\end{proof}

\begin{notation}
By Proposition~\ref{proposition:lace-core}, the functor
$\lace:\BiMod^{\mot}(S)\to\H(S)$ is the motivic localization of the
core of the laced category. The fiber of the projection from this core
over $X\in\mC(U)$ is the sheaf on $\Sm_S/U$ with value
$\Map_{\SH(V)}(\tu_V,M_V(g^*X,g^*X))$ at $g:V\to U$.
Transport along equivalences of $X$ is conjugation in $M$.
\end{notation}

\begin{remark}\label{lacecomp}
For dualizable coefficients, the projection $(X,\alpha)\mapsto X$
gives a natural transformation from $\lace$ to the composite
\[
\BiMod^{\mot}(S) \xlongrightarrow{\mathrm{forget}} \infty\Cat^{\mot}(S)
\xlongrightarrow{(-)^\simeq} \Shv_{\Anima}(S)
\xlongrightarrow{L_{\bA^1}^{\mathrm{spc}}} \H(S)
\]
The same projection in the compact-coefficient variant uses
$\Mod_{\SH^\omega}(\Shv_{\infty\Cat^\perf}(S))$ in place of
$\infty\Cat^{\mot}(S)$. After forgetting the specified spectral
enrichments, Lemma~\ref{lemma:motivic-unit-category} identifies the
core with the Nisnevich mapping sheaf out of the tensor unit in
the corresponding category of modules.
\end{remark}

\subsection*{Laced additive motivic \texorpdfstring{$K$}{K}-theory}
\begin{definition}\label{definition:lacedmotivicK}
For dualizable coefficients, the \emph{laced additive motivic $K$-theory}
is the functor
\[
K_{\add}^{\mot,\lace}:\BiMod^{\mot}(S)\longrightarrow\SH(S)
\]
obtained by applying the additive localization in
$\Fun(\BiMod^{\mot}(S),\SH(S))$ for the decompositions of
Definition~\ref{definition:laced-sod} to the composite
\[
\BiMod^{\mot}(S)
\xlongrightarrow{\lace}\H(S)
\xlongrightarrow{(\Sigma^\infty_{\PP^1})_+}\SH(S)
\]
The unit
\[
(\Sigma^\infty_{\PP^1})_+\circ\lace
\longrightarrow K_{\add}^{\mot,\lace}
\]
exhibits $K_{\add}^{\mot,\lace}$ as the initial additive functor under
$(\Sigma^\infty_{\PP^1})_+\circ\lace$. Corollary~\ref{corollary:intrinsic-laced-additive-universality}
gives the refinement with coherent assembly maps.
\end{definition}

In statements involving $K_{\add}^{\mot,\lace}$, we thus use
$\BiMod^{\mot}(S)$ with dualizable coefficients.

\begin{lemma}\label{lemma:two-sphere-localization}
The section category
\[
\Fun^a_{S^1,\PP^1}(\BiMod^{\mot}(S),\SH(S))
\]
has successive reflective localizations
\[
F\longmapsto P_1^{\mathrm{fib}}F
\longmapsto L_{\PP^1}P_1^{\mathrm{fib}}F
\]
whose local objects are, respectively, the reduced fiberwise exact functors
and the reduced fiberwise exact functors whose $\PP^1$-assembly map is an
equivalence.  Consequently
$\partial_1^{\mot}:=L_{\PP^1}P_1^{\mathrm{fib}}$ is left adjoint to the
inclusion of reduced fiberwise motivic exact functors equipped with these
assembly maps.
\end{lemma}

\begin{proof}
\textbf{Fiberwise exact approximation.}
Write $P_{\mC}$ for reduced exact approximation on the fiber
$\BiMod^{\mot}_{\mC}(S)$. It is the composite of reduction
$H\mapsto\cofib(H(0)\to H)$ and the $1$-excisive approximation of
Construction~\ref{construction:motivic-exact-approximation}. Reduction
is left adjoint to the inclusion of reduced functors. The $1$-excisive
approximation applies because filtered colimits commute with finite
limits in $\SH(S)$, and a reduced $1$-excisive functor between stable
categories is exact
\cite[Theorem~6.1.1.10 and Example~6.1.1.28]{lurie.higheralgebra}.

For an exact linear functor $f:\mC\to\mD$, restriction of bimodules
$f^*:\BiMod^{\mot}_{\mD}(S)\to\BiMod^{\mot}_{\mC}(S)$ is exact.
Indeed, it evaluates $N_U$ at $(fX,fY)$, so it preserves pointwise
finite limits, and its Nisnevich descent comparison is the one for
$N$ at $(fX,fY)$ by compatibility of $f$ with restriction.
Consequently $f^*$ preserves the zero bimodule and the suspension
squares. Comparing the reduction and suspension--loop telescopes
gives $P_{\mD}(H\circ f^*)\simeq(P_{\mC}H)\circ f^*$ compatibly with
the units.

The same comparisons give the global map
$\eta_F:F\to P_1^{\mathrm{fib}}F$ by reduction and inclusion of the
zeroth term. On the section category, the induced assembly maps of
Proposition~\ref{proposition:global-assembly} make $\eta_F$ a map of
sections. Indeed, for every word $A$ of
Definition~\ref{definition:assembly-maps}, tensoring by $A$ is exact
and preserves colimits, and $\tau_A$ preserves zero bimodules and
suspension squares. The comparisons with exact approximation commute with reduction
and inclusion of the zeroth term. Thus naturality of $\eta$ at the
assembly transformation $a_A^F:A\otimes F\to F\circ\tau_A$ gives
\[
a_A^{P_1^{\mathrm{fib}}F}\circ(A\otimes\eta_F)
\simeq (\eta_F\circ\tau_A)\circ a_A^F
\]
These are the components of the unit compatibility for the section:
the same comparisons are natural in the tensor action on every
composition, permutation, and higher simplex of the assembly data.

On each fiber the maps $P_1^{\mathrm{fib}}(\eta_F)$ and
$\eta_{P_1^{\mathrm{fib}}F}$ are the two unit maps associated to the
reflector $P_{\mC}$. They are therefore pointwise equivalences, which
detect equivalences in both the functor category and the section
category. The localization criterion
\cite[Proposition~5.2.7.4]{lurie.highertopos} thus applies both to
$\Fun(\BiMod^{\mot}(S),\SH(S))$ and to the section category. In either
case the essential image consists precisely of the functors that are
reduced and exact on every fiber, since these are precisely the ones
on which the unit is an equivalence.

For a reduced fiberwise exact $G$, the unit has the following two
mapping-space descriptions. Given a string
\[
\mC_0\xrightarrow{f_1}\cdots\xrightarrow{f_r}\mC_r,
\]
let $f^*=f_1^*\circ\cdots\circ f_r^*$ and write $F_{\mC}$ and
$G_{\mC}$ for the restrictions to the fiber over $\mC$. In the
functor category on $\BiMod^{\mot}_{\mC_r}(S)$, precomposition with
the restricted unit gives
\[
\Map\bigl((P_{\mC_0}F_{\mC_0})\circ f^*,G_{\mC_r}\bigr)
\xrightarrow{\ \simeq\ }
\Map\bigl(F_{\mC_0}\circ f^*,G_{\mC_r}\bigr)
\]
Indeed, the restriction comparison identifies this unit with the
$P_{\mC_r}$-unit of $F_{\mC_0}\circ f^*$. In
$\Fun(\BiMod^{\mot}(S),\SH(S))$, precomposition with
$A\otimes\eta_F$ gives
\[
\Map\bigl(A\otimes P_1^{\mathrm{fib}}F,G\circ\tau_A\bigr)
\xrightarrow{\ \simeq\ }
\Map\bigl(A\otimes F,G\circ\tau_A\bigr)
\]
Here $A\otimes\eta_F$ is the unit for $A\otimes F$, and
$G\circ\tau_A$ remains reduced and fiberwise exact. In particular,
taking $G=P_1^{\mathrm{fib}}F$ identifies its $A$-assembly as the
extension of $(\eta_F\circ\tau_A)a_A^F$ along $A\otimes\eta_F$.
The space of extensions together with a homotopy to the prescribed
restriction is contractible.

\textbf{Inverting the $\PP^1$-assembly.}
Use the full subcategory
$\Fun^{\ex,a}_{S^1,\PP^1}(\BiMod^{\mot}(S),\SH(S))$ of reduced
fiberwise exact sections. The exact transports give pointwise finite
limits and colimits of sections, and reduction and fiberwise exactness
are closed under these operations. The subcategory is therefore stable.
It also admits countable coproducts and sequential colimits by the
\hyperref[passage:assembly-colimits]{pointwise colimit description}, since colimits
in $\SH(S)$ commute with finite colimits. In this part of the proof, $\Map$ denotes
mapping spaces of sections in this full subcategory.

Let $E$ be such a section and write $\Theta=\Theta_{\PP^1}$.
By Proposition~\ref{proposition:global-assembly}, the $\PP^1$-assembly
induces a natural map of sections $\eta_E:E\to\Theta E$. The
autoequivalence $\Theta$ preserves reduction and fiberwise exactness.
Let $L_{\PP^1}E=\operatorname*{colim}_{m\geq0}\Theta^m E$, with
transitions $\Theta^m\eta_E$, and let
$\mu_E=(\Theta\eta_E)\eta_E:E\to\Theta^2E$ be the assembly for two
successive copies of $\PP^1$.
The even terms form a cofinal subsequence, so
\[
L_{\PP^1}E\simeq
\operatorname*{colim}_{n\geq0}\Theta^{2n}E,
\qquad
\Theta^{2n}E\xrightarrow{\ \Theta^{2n}\mu_E\ }
\Theta^{2n+2}E
\]
Passing to even terms makes the relevant block interchange homotopic
to the identity. To see this, put $T=\PP^1$. The permutation action
induces a homomorphism $\Sigma_4\to\pi_0\operatorname{Aut}(T^{\otimes4})$.
Tensoring with the inverse of $T^{\otimes4}$ identifies the target with
$\pi_0\operatorname{Aut}(\tu_S)$, which is abelian by the interchange
law for tensor product and composition. The homomorphism therefore
factors through the sign quotient of $\Sigma_4$. The block interchange
$\beta=(1\ 3)(2\ 4)$ is even, so its action on $T^{\otimes4}$ is
homotopic to the identity.

\textbf{Transport of assembly along equivalences.}
In the transport formulation of Definition~\ref{definition:assembly-maps},
the $B$-assembly on
$\Theta_AE$ is obtained by applying $\Theta_A$ to $a_B^E:E\to\Theta_B E$
and then using the symmetry
$\Theta_A\Theta_B\simeq\Theta_B\Theta_A$. This construction is natural
in equivalences $\alpha:A\to A'$ of invertible objects. On the
coefficient factor it uses $\alpha$ and on the inverse factor
$(\alpha^{-1})^\vee$. The hexagon identity and naturality of the
symmetry give compatibility with the section simplices, so a path
between such equivalences induces a path between the corresponding
maps of sections. 
For the word of two $\PP^1$-factors, the iteration
and interchange simplices compare $\mu_{\Theta^2E}$ and
$\Theta^2\mu_E$ by $\beta$ on the coefficient factor and
$(\beta^{-1})^\vee$ on the inverse factor. The path from $\beta$ to
the identity thus gives a natural homotopy of maps of sections
\[
\mu_{\Theta^2E}\simeq\Theta^2\mu_E
\]
Set $X_n=\Theta^{2n}E$ and $t_n=\Theta^{2n}\mu_E$.
The block comparison gives $t_n\simeq\mu_{X_n}$ for each $n$.
Naturality of $\mu$ gives a map from $(X_n)$ to its shifted diagram
$(X_{n+1})$. The components are $\mu_{X_n}$ and the naturality square
at stage $n$ uses $t_n$ and $t_{n+1}$ as the transitions.
Taking cofibers gives $C_n=\cofib(\mu_{X_n})$ with transition
$c_n:C_n\to C_{n+1}$.
Since $\Theta^2$ preserves sequential colimits,
$\cofib(\mu_{L_{\PP^1}E})\simeq\operatorname*{colim}_n C_n$.

In the homotopy category of reduced fiberwise exact sections, the
composite of $c_n$ with $C_{n+1}\to\Sigma X_{n+1}$ is zero.
Indeed, by naturality of the cofiber triangle it is the connecting
map of $C_n$ followed by $\Sigma t_n$, and $t_n\simeq\mu_{X_n}$.
Exactness of the Hom sequence for the cofiber triangle of
$\mu_{X_{n+1}}$ thus gives a factorization of $c_n$ through
$X_{n+2}\to C_{n+1}$. By naturality of the cofiber sequence, the
composite $X_{n+2}\to C_{n+1}\xrightarrow{c_{n+1}}C_{n+2}$ is
$X_{n+2}\xrightarrow{t_{n+2}}X_{n+3}\to C_{n+2}$. This is zero in
the homotopy category because $t_{n+2}\simeq\mu_{X_{n+2}}$ and
$C_{n+2}$ is its cofiber. Hence $c_{n+1}c_n=0$.
The shift on the coproduct of the even terms of $(C_n)$ is therefore
zero in the homotopy category. The colimit of this cofinal subsequence
is the cofiber of the identity minus that shift, hence is zero.
Consequently $\mu_{L_{\PP^1}E}$ is an equivalence. This implies that
$\eta_{L_{\PP^1}E}$ is an equivalence as well. Indeed, put
$a=\eta_{L_{\PP^1}E}$ and $b=\Theta(a)$. Since $ba$ is an
equivalence, $(ba)^{-1}b$ is a left inverse to $a$. Applying $\Theta$
gives a left inverse to $b$, and $a(ba)^{-1}$ is a right inverse to
$b$. Hence $b$, and then $a$, are equivalences.

We have shown that $L_{\PP^1}E$ has invertible $\PP^1$-assembly.
It remains to prove that precomposition with $E\to L_{\PP^1}E$ is an
equivalence on mapping spaces into every such section. Let $G$ be
such a section, so $\mu_G$ is an equivalence. For any reduced
fiberwise exact section $H$, the map
\[
\Map(\Theta^2H,G)\xrightarrow{\ \mu_H^*\ }\Map(H,G)
\]
has inverse $g\mapsto\mu_G^{-1}\Theta^2(g)$. Naturality of $\mu$ at
$g:H\to G$ gives $\mu_G^{-1}\Theta^2(g)\mu_H\simeq g$. For
$h:\Theta^2H\to G$, the block homotopy identifies
$\Theta^2\mu_H$ with $\mu_{\Theta^2H}$, so naturality at $h$ gives
$\mu_G^{-1}\Theta^2(h\mu_H)\simeq h$.

Taking mapping spaces out of the even telescope gives
\[
\Map(L_{\PP^1}E,G)\simeq\lim_n\Map(X_n,G)
\]
Each bonding map is precomposition with $t_n\simeq\mu_{X_n}$ and
hence is an equivalence. Projection to the zeroth term is therefore
an equivalence with $\Map(E,G)$, and this projection is precomposition
with $E\to L_{\PP^1}E$. This proves the second localization.
Composing the two adjunctions gives the claimed universal property
of $\partial_1^{\mot}$.
\end{proof}

\subsection*{Pointwise laced comparison for dualizable coefficients}\label{paragraph:dualizable-laced-comparison}
To construct the trace in Theorem~\ref{theorem:intrinsic-motivic-DM},
we compare laced additive motivic $K$-theory with the motivic localization
of ordinary laced $K$-theory, and then apply the ordinary laced Dennis trace.
Consider motivic bimodules with dualizable coefficients as in
Definition~\ref{definition:motivic-bimodule}, whose underlying categories
may be $\mathcal D_S$ or $\mathcal P_R$ with the enrichments of
Remark~\ref{remark:mapping-bimodule-descent}.
Over $U$, taking the mapping spectrum out of $\tu_U$ in $M_U$ gives
an exact ordinary bimodule with the induced actions. For $g:V\to U$,
restriction uses $g^*\tu_U\simeq\tu_V$ and the lax comparison for $M$.
The \hyperref[passage:laced-mapping-objects]{mapping-object equalizer}
and its composition identify the underlying laced category with that
of this ordinary bimodule.

We first check additivity of $K_{\add}^{\mot}(\Lace^{\mot}(\mC,M))$.
For a laced semi-orthogonal decomposition as in
Definition~\ref{definition:laced-sod}, the projection of
Lemma~\ref{lemma:laced-sod-projection} has the laced inclusion of $\mB$
as fully faithful right adjoint: for maps to a lace on $jB$, the
mapping-object equalizer has its underlying term identified by
$p\dashv j$ and its coefficient term by
$M_U(jpX,jB)\simeq M_U(X,jB)$. The latter equivalence follows from
the projection triangle and $M_U(iqX,jB)\simeq0$, as in that lemma.
The kernel is the full category of laces on objects in $\mA$, with
coefficients in $N$. The fiber of the unit of this adjunction
lands in the kernel by the counit equivalence. It is right adjoint
to the kernel inclusion since maps from the kernel to the image
of the right adjoint of the projection vanish. This gives the projection cofiber sequence
of endofunctors. The adjunctions and the sequence are compatible
with restriction and $\mathcal D_S$-linear. Applying an exact
$\mathcal D_S$-linear functor vanishing on the kernel to this sequence
identifies it naturally with the composite of the projection, its
fully faithful right adjoint, and the given functor, in that order.
Since the counit of the projection adjunction is an equivalence,
this gives the quotient universal property of
Definition~\ref{definition:intrinsic-exact-sequence}. Thus the laced
categories form a right-split Verdier sequence, as required for additivity.

By Lemma~\ref{lemma:motivic-unit-category} and Corollary~\ref{initiality},
evaluation at the tensor unit gives a map from the motivic suspension
spectrum of the laced core into
$K_{\add}^{\mot}(\Lace^{\mot}(\mC,M))$. The additivity just proved
makes it factor through the additive reflection of
Definition~\ref{definition:lacedmotivicK}. Composing with the
pointwise comparison of Section~\ref{section:AdditivemotivicKtheory}
gives
\[
\begin{aligned}
K_{\add}^{\mot,\lace}(\mC,M)&\longrightarrow
K_{\add}^{\mot}(\Lace^{\mot}(\mC,M))\\
&\longrightarrow \motiviclocalization{U\mapsto K(\Lace_U(\mC,M))}
\end{aligned}
\]
Both arrows are natural in the bimodule data. At the zero bimodule the
second arrow recovers the pointwise comparison for $\mC$, since zero
lacings form a contractible space over each object. Applying the ordinary
laced Dennis traces of \cite{hns} before motivic localization extends
this comparison to Hochschild homology.

\subsection*{Assembly for the pointwise laced comparison}\label{passage:pointwise-laced-assembly}
To apply both approximations of Lemma~\ref{lemma:two-sphere-localization}
in the section category, the reduced comparison must respect both assembly maps. As in
Remark~\ref{remark:relative-applicability}, a section over $U$ of a
pointed motivic space $A$ gives a stable map
$\tu_U\to(\Sigma^\infty_{\PP^1}A)|_U$. Tensoring with this map defines
a morphism of bimodules
$M|_U\to(\Sigma^\infty_{\PP^1}A\otimes M)|_U$ over the identity of
$\mC|_U$. The induced exact $\mathcal D_S|_U$-linear functor on laces
keeps the object fixed and composes its lacing with the coefficient
map. These functors commute with restriction, and the base point
gives the functor through the zero bimodule. After reduction,
the resulting pairing factors through the pointed smash with $A$.

Lemma~\ref{lemma:parametrized-functor-pairing} gives the assembly on
the reduced additive $K$-theory of the category of laces. Applying
ordinary $K$-theory to the same family over each $U$ and then
motivically localizing gives the assembly on the pointwise theory.
Naturality of the pointwise comparison intertwines these assemblies.
So does the ordinary laced trace, since the maps of ordinary
bimodules are obtained from the same coefficient maps by taking
mapping spectra out of $\tu_U$. The coherent tensor product of
the stable maps for strings of pointed spaces supplies the unit,
iteration, permutation, and higher coherences.

By Corollary~\ref{corollary:intrinsic-laced-additive-universality}
and Lemma~\ref{lemma:reduced-intrinsic-additive-localization}, the
reduced additive reflection of the suspended laced core has the
universal property among reduced additive sections of
Definition~\ref{definition:assembly-maps}. The core map into the reduced
additive $K$-theory of the category of laces respects the pairings by
construction. Its extension along the reduced additive reflection
is therefore a morphism of sections, giving the entire reduced
comparison and trace both coherent sphere assemblies.

\subsection*{Exactification of the pointwise comparison}\label{passage:pointwise-laced-exactification}
Taking $\operatorname{map}_{\SH(U)}(\tu_U,-)$ commutes with zero
and $S^1$-suspension. The ordinary laced trace of \cite{hns} identifies
the $S^1$-exactification of reduced ordinary laced $K$-theory with
ordinary Hochschild homology of this ordinary bimodule.
The $S^1$-pairing constructed above agrees with the suspension
comparison used in this exactification: both use the loop at the
zero coefficient corresponding to $\id_M$ by suspension--loop
adjunction, obtained from the suspension square $0\leftarrow M\to0$.
This identification is natural for pullback and the $\PP^1$-pairing.
Since motivic localization is exact and preserves colimits, it
commutes with reduction and the suspension--loop telescope of
Construction~\ref{construction:motivic-exact-approximation}.
Thus the $S^1$-exactification of the pointwise theory is the
motivically localized presheaf of ordinary Hochschild spectra.
Applying the $\PP^1$-assembly telescope gives its motivic exactification.
Theorem~\ref{theorem:intrinsic-motivic-DM} identifies these
approximations with those of laced additive motivic $K$-theory.

\begin{lemma}
\label{lemma:two-stage-spectrification}
Use the canonical equivalence
$\SH(S)\simeq\Sp_{\bG_m}(\Sp_{S^1}(\H_*(S)))$ obtained by
successively inverting $S^1$ and $\bG_m$. Let
\[
\Sigma^\infty_{\bG_m}:
\Sp_{S^1}(\H_*(S))
\adjunctionarrows
\SH(S):
\ev^{\bG_m}_0
\]
be the suspension--evaluation adjunction. Equip the endofunctor
$\Sigma^\infty_{\PP^1}\Omega^\infty_{\PP^1}$ of $\SH(S)$ with the
coherent $S^1$- and $\PP^1$-assembly maps induced by the
suspension--evaluation counit. Write $P_1^{\mathrm{fib}}$ for the
reduced fiberwise exact approximation in the stable coefficient
variable. Then
\[
P_1^{\mathrm{fib}}(\Sigma^\infty_{\PP^1}\Omega^\infty_{\PP^1})
\simeq
\Sigma^\infty_{\bG_m}\ev^{\bG_m}_0
\]
naturally, and the counit of $\Sigma^\infty_{\PP^1}\Omega^\infty_{\PP^1}$ induces a natural equivalence
\[
L_{\PP^1}P_1^{\mathrm{fib}}(\Sigma^\infty_{\PP^1}\Omega^\infty_{\PP^1})
\xrightarrow{\ \simeq\ }
\id_{\SH(S)}
\]
\end{lemma}

\begin{proof}
We use the suspension--loop telescope of
Construction~\ref{construction:motivic-exact-approximation}.
By the universal property of motivic stabilization
\cite[Corollaries~2.22 and 2.39]{robalo}, the equivalence
$\PP^1\simeq S^1\wedge\bG_m$ identifies $\PP^1$-stabilization with
successively inverting $S^1$ and $\bG_m$. The composite suspension
adjunction gives the canonical equivalence
\[
\Sigma^\infty_{\PP^1}\Omega^\infty_{\PP^1}
\simeq
\Sigma^\infty_{\bG_m}\,
\Sigma^\infty_{S^1}\Omega^\infty_{S^1}\,
\ev^{\bG_m}_0
\]

The endofunctor $\Sigma^\infty_{\PP^1}\Omega^\infty_{\PP^1}$ is reduced:
$\Omega^\infty_{\PP^1}(0)\simeq *$ and
$\Sigma^\infty_{\PP^1}(*)\simeq 0$.  Thus its exactification telescope
contains no additional reduction term.

The functor $\Sigma^\infty_{\bG_m}$ is exact and colimit preserving, hence commutes
with $S^1$-suspension and looping in the stable target, while
$\ev^{\bG_m}_0$ commutes with the $S^1$-action.  Therefore, for
$E\in\SH(S)$,
\[
\begin{aligned}
P_1^{\mathrm{fib}}(\Sigma^\infty_{\PP^1}\Omega^\infty_{\PP^1})(E)
&\simeq
\operatorname*{colim}_{n\ge0}
\Omega_{S^1}^n
\Sigma^\infty_{\PP^1}\Omega^\infty_{\PP^1}(\Sigma_{S^1}^nE)\\
&\simeq
\Sigma^\infty_{\bG_m}
\operatorname*{colim}_{n\ge0}
\Omega_{S^1}^n
\Sigma^\infty_{S^1}\Omega^\infty_{S^1}\!\left(
\Sigma_{S^1}^n\ev^{\bG_m}_0E
\right)
\end{aligned}
\]
For $F\in\Sp_{S^1}(\H_*(S))$, put
$F_n=\Omega^\infty_{S^1}\Sigma^n F$. The suspension-square comparison
for $\Sigma^\infty_{S^1}\Omega^\infty_{S^1}$ is induced by
$S^1\wedge F_n\to F_{n+1}$, adjoint to the loop-spectrum structure
equivalence $F_n\simeq\Omega F_{n+1}$. Indeed, applying
$\Omega^\infty_{S^1}$ to the suspension square gives the two zero
maps and the homotopy that defines this adjoint structure map.
Thus the inner telescope has terms
$\Sigma^{-n}\Sigma^\infty_{S^1} F_n$ and the reconstruction
transitions. Mapping it into an $S^1$-spectrum $Z$ gives the limit
of the spaces of maps $F_n\to Z_n$, with bonding maps induced by
looping and the structure equivalences. Precomposition with the
counit sends a spectrum map $F\to Z$ to its compatible family of
level maps. This is an equivalence by the description of spectra
as loop spectra, so the telescope counit is an equivalence.
Hence
$P_1^{\mathrm{fib}}(\Sigma^\infty_{\PP^1}\Omega^\infty_{\PP^1})(E)
\simeq\Sigma^\infty_{\bG_m}\ev^{\bG_m}_0(E)$.
The reconstruction counit identifies the induced map
\[
\Sigma^\infty_{\PP^1}\Omega^\infty_{\PP^1}
\longrightarrow\Sigma^\infty_{\bG_m}\ev^{\bG_m}_0
\]
with the universal $S^1$-exactification map.

It remains to make the $\PP^1$-assembly map invertible.  Since
$S^1$ is already invertible
in $\Sp_{S^1}(\H_*(S))$, the $\PP^1$-assembly telescope of
$\Sigma^\infty_{\bG_m}\ev^{\bG_m}_0$ is canonically the
$\bG_m$-spectrification telescope:
\[
\begin{aligned}
L_{\PP^1}
\bigl(\Sigma^\infty_{\bG_m}\ev^{\bG_m}_0\bigr)(E)
&\simeq
\operatorname*{colim}_{m\ge0}
\Omega_{\PP^1}^m
\Sigma^\infty_{\bG_m}\ev^{\bG_m}_0
(\Sigma_{\PP^1}^mE)\\
&\simeq
\operatorname*{colim}_{m\ge0}
\Omega_{\bG_m}^m
\Sigma^\infty_{\bG_m}\ev^{\bG_m}_0
(\Sigma_{\bG_m}^mE)
\end{aligned}
\]
To identify the transitions, write
$E_m=\ev^{\bG_m}_0(\Sigma_{\bG_m}^m E)$. Let $\epsilon_{S^1}$
be the counit of the $S^1$-suspension adjunction. The map to the first
approximation is obtained by evaluating this counit on
$\ev^{\bG_m}_0$ and applying $\Sigma^\infty_{\bG_m}$
\[
\Sigma^\infty_{\bG_m}\Sigma^\infty_{S^1}
\Omega^\infty_{S^1}\ev^{\bG_m}_0
\xrightarrow{\ \Sigma^\infty_{\bG_m}\epsilon_{S^1}\ev^{\bG_m}_0\ }
\Sigma^\infty_{\bG_m}\ev^{\bG_m}_0
\]
The sphere pairings are induced by the monoidal suspension adjunctions.
In the intermediate category of $S^1$-spectra, the monoidal counit
identity makes $\epsilon_{S^1}$ compatible with the sphere pairing.
Applying $\Sigma^\infty_{\bG_m}$ therefore identifies the transported
assembly with the counit-induced assembly on
$\Sigma^\infty_{\bG_m}\ev^{\bG_m}_0$. The counit of the composite
adjunction is the displayed map followed by the $\bG_m$-suspension
counit. After cancellation of the
$S^1$-shifts, it is obtained by applying $\Sigma^\infty_{\bG_m}$
to $\bG_m\wedge E_m\to E_{m+1}$, adjoint to the structure
equivalence $E_m\simeq\Omega_{\bG_m}E_{m+1}$. Desuspending gives
the reconstruction transition. To see that the counit induces an equivalence, for
$Z\in\SH(S)$ suspension--evaluation adjunction gives
\[
\begin{aligned}
&\Map_{\SH(S)}\!\left(
\operatorname*{colim}_{m\geq0}
\Sigma_{\bG_m}^{-m}\Sigma^\infty_{\bG_m}\ev^{\bG_m}_0(\Sigma_{\bG_m}^{m}E),Z\right)\\
&\qquad\simeq
\lim_m\Map_{\Sp_{S^1}(\H_*(S))}\bigl(
\ev^{\bG_m}_0(\Sigma_{\bG_m}^{m}E),
\ev^{\bG_m}_0(\Sigma_{\bG_m}^{m}Z)\bigr)
\end{aligned}
\]
with the compatibility maps coming from the spectrum structures.
The limit is the mapping space of $\bG_m$-spectra from $E$ to $Z$:
an object of this limit is a family of maps at every level, together
with the homotopies and higher compatibilities for the spectrum
structures. Explicitly, writing $E_m=\ev^{\bG_m}_0(\Sigma_{\bG_m}^mE)$
and similarly $Z_m$, the transition sends $h:E_{m+1}\to Z_{m+1}$ to
\[
E_m\simeq\Omega_{\bG_m}E_{m+1}
\xrightarrow{\ \Omega_{\bG_m}h\ }
\Omega_{\bG_m}Z_{m+1}\simeq Z_m
\]
The limit description of the category of $\bG_m$-spectra therefore
identifies this entire compatible family with a map $E\to Z$.
Precomposition with the telescope counit sends a map $E\to Z$ to its
family of level maps by the suspension--evaluation adjunctions. Thus
the counit from the displayed telescope to $E$
induces an equivalence on mapping spaces into every $Z$ and is itself
an equivalence.  Hence
$L_{\PP^1}P_1^{\mathrm{fib}}
(\Sigma^\infty_{\PP^1}\Omega^\infty_{\PP^1})(E)\simeq E$.
The original suspension--evaluation counit
$\Sigma^\infty_{\PP^1}\Omega^\infty_{\PP^1}(E)\to E$
factors through the unit of the composite approximation. The resulting
map from that approximation to $E$ is the reconstruction equivalence
just proved. All these
identifications are compatible with the coherent assembly maps because
they are induced by the same suspension--evaluation counits.
\end{proof}

\subsection*{Reduced and unreduced suspension spectra}
Put $Q(E):=(\Sigma^\infty_{\PP^1})_+\Omega^\infty_{\PP^1}E$ and
$\widetilde Q(E):=\cofib(Q(0)\to Q(E))$. Here
$\Omega^\infty_{\PP^1}E$ is pointed by its zero element. For a
pointed motivic space $A$, the pointed suspension spectrum adjunction
$\Sigma^\infty_{\PP^1}\dashv\Omega^\infty_{\PP^1}$ gives
\[
A\wedge\Omega^\infty_{\PP^1}E
\longrightarrow\Omega^\infty_{\PP^1}
(\Sigma^\infty_{\PP^1}A\otimes E)
\]
adjoint to the tensor product of $\Sigma^\infty_{\PP^1}A$ with the
pointed counit. Iteration is adjoint to tensoring that same counit
by successive suspension spectra, so its unit, iteration and
permutation coherences are inherited from the monoidal adjunction.

The zero point gives $Q(0)\to Q(E)$, and collapse to a point gives its
retraction. Since $Q(0)\simeq\tu_S$, these maps give a natural stable
splitting
\[
Q(E)\simeq\tu_S\oplus\widetilde Q(E),
\qquad
\widetilde Q(E)\simeq
\Sigma^\infty_{\PP^1}\Omega^\infty_{\PP^1}E
\]
Define sphere assemblies on the reduced summand by the pointed pairing
above and on $\tu_S$ by zero for every nonempty word, with the
identity for the empty word. This gives coherent sphere assemblies
on $Q$. The counit $Q(E)\to E$ vanishes on the first summand and
respects these assemblies. The same construction applies in every
coefficient fiber $\SH(U)$.

\begin{lemma}\label{lemma:motivic-spectrification}
The counit $\widetilde Q\to\id_{\SH(S)}$ induces a natural equivalence
\[
L_{\PP^1}P_1^{\mathrm{fib}}\widetilde Q
\xrightarrow{\ \simeq\ }
\id_{\SH(S)}
\]
\end{lemma}

\begin{proof}
For every pointed motivic space $X$, the canonical cofiber sequence
\[
(\Sigma^\infty_{\PP^1})_+(*)
\longrightarrow
(\Sigma^\infty_{\PP^1})_+(X)
\longrightarrow
\Sigma^\infty_{\PP^1}X
\]
identifies the reduction of the free-spectrum functor with pointed
suspension. The first arrow is induced by the chosen base point $*\to X$.  Under the stable splitting, the reduced assembly maps are exactly
those of the pointed composite
$\Sigma^\infty_{\PP^1}\Omega^\infty_{\PP^1}$.  Hence
$\widetilde Q(E)\simeq
\Sigma^\infty_{\PP^1}\Omega^\infty_{\PP^1}E$.
Lemma~\ref{lemma:two-stage-spectrification} therefore
gives the asserted equivalence, induced by the original counit
$\widetilde Q\to\id_{\SH(S)}$.
\end{proof}

\subsection*{Cyclic localization of the laced core}
\begin{remark}\label{remark:cyclicmodel}
Proposition~\ref{cycbar-realization} gives a natural equivalence
\[
\u\MHH(\mC,M)\simeq\bigl|\Barc(\mC,M)\bigr|
\]
Under this equivalence, inclusion of the $0$-simplices is the natural
transformation $\lace\to\u\MHH$.
\end{remark}

\begin{proposition}\label{approx}
The natural transformation
\[
\lace \longrightarrow \u\MHH
\]
exhibits $\u\MHH$ as the initial tracelike functor
$\BiMod^{\mot}(S)\to\H(S)$ equipped with a natural transformation from
$\lace$.
\end{proposition}
\begin{proof}
We adapt \cite[Theorem~4.21 and Corollary~4.22]{hns}.
For any $F:\BiMod^{\mot}(S)\to\H(S)$, the
\hyperref[passage:cyclic-trace-invariance]{prism argument}
shows that $\operatorname{cyc}(F)$ is tracelike.

If $G:\BiMod^{\mot}(S)\to\H(S)$ is tracelike, the constant-diagram inclusion
$Z=T_0Z\to T_nZ$ is a trace equivalence.  Evaluation at the last vertex
is its left inverse; the other composite is trace homotopic to the
identity by the monotone map $[n]\times[1]\to[n]$ from the identity
to the constant map at $n$.  Thus $G(Z)\to G(T_nZ)$ is an equivalence
in every degree, compatibly with the simplicial operators.  Its
realization is the unit
$\eta_G:G\to\operatorname{cyc}(G)$, which is therefore an equivalence.

The double cyclic construction is the iterated realization of the
bisimplicial object
\[
(m,n)\longmapsto F\bigl(Z^{([m]\times[n],*)}\bigr)
\]
The two units $\eta_{\operatorname{cyc}(F)}$ and
$\operatorname{cyc}(\eta_F)$ insert the constant diagram in different
simplicial directions. The flip $(m,n)\mapsto(n,m)$ exchanges the
insertions and identifies the units as arrows.  Since $\operatorname{cyc}(F)$ is
tracelike, the preceding paragraph shows that
$\eta_{\operatorname{cyc}(F)}$ is an equivalence; the flip therefore shows
that $\operatorname{cyc}(\eta_F)$ is also an equivalence.  The
idempotent-localization criterion
\cite[Proposition~5.2.7.4]{lurie.highertopos} now shows that
$\operatorname{cyc}$ is left adjoint to the inclusion of tracelike
functors, so that
\[
\Map(\operatorname{cyc}(F),G)
\xrightarrow{\simeq}\Map(F,G)
\]
for every tracelike $G$, where the mapping spaces are taken in
$\Fun(\BiMod^{\mot}(S),\H(S))$.  Taking $F=\lace$ and applying
Proposition~\ref{cycbar-realization} identifies
$\operatorname{cyc}(\lace)$ with $\u\MHH$ and its unit with
$\lace\to\u\MHH$, as asserted.
\end{proof}

\begin{lemma}\label{lemma:cyclic-strong-localization}
Let $\mD$ be a presentable $\SH(S)$-module category, and let
\[
F:\BiMod^{\mot}(S)\longrightarrow\mD
\]
be equipped with coherent assembly maps for $S^1$ and $\PP^1$.  Then
$\operatorname{cyc}(F)$ is canonically equipped with such maps, and the
natural transformation
\[
F\longrightarrow\operatorname{cyc}(F)
\]
is compatible with them.  For every tracelike functor $G$ equipped with
such maps,
precomposition induces an equivalence
\[
\Map\bigl(\operatorname{cyc}(F),G\bigr)
\xrightarrow{\simeq}
\Map(F,G)
\]
where the mapping spaces are taken in the section category
$\Fun^a_{S^1,\PP^1}(\BiMod^{\mot}(S),\mD)$.
If $F$ preserves small filtered colimits, then $\operatorname{cyc}(F)$
also preserves them.
\end{lemma}

\begin{proof}
\textbf{Assembly compatibility.} By Definition~\ref{definition:hns-cotensor}, for $A\in\{S^1,\PP^1\}$,
the symmetry and associativity of the tensor product give equivalences
natural in the simplicial variable and compatible with iterated sphere actions
\[
\tau_A\bigl((\mC,M)^{([n],*)}\bigr)
\simeq
\bigl(\tau_A(\mC,M)\bigr)^{([n],*)}
\]
The $A$-assembly map of $F$ therefore gives, in every simplicial degree, a
natural map
\[
A\otimes F\bigl((\mC,M)^{([n],*)}\bigr)
\longrightarrow
F\bigl((\tau_A(\mC,M))^{([n],*)}\bigr)
\]
These maps commute with the faces and degeneracies.  Tensoring by $A$ commutes with realization, so
$A\otimes|X_\bullet|\simeq|A\otimes X_\bullet|$ for a simplicial object
$X_\bullet$ of $\mD$. Realizing the degreewise maps therefore gives the
$A$-assembly map of $\operatorname{cyc}(F)$.  The unit,
iteration, and interchange coherences follow degreewise from those of
$F$, and the inclusion of the $0$-simplices gives a map
$F\to\operatorname{cyc}(F)$ compatible with the assembly maps.

\smallskip
\noindent\textbf{Localization.} Let $\eta:\id\to\operatorname{cyc}$ denote the inclusion of the
$0$-simplices.  The \hyperref[passage:cyclic-trace-invariance]{prism contractions} commute with the sphere-tensor endofunctors
as follows. For an indexing category $I$ and a word $A$ of
Definition~\ref{definition:assembly-maps}, invertibility of $A$ gives the
coefficient comparison
\[
A\otimes\lim_{(i,j)\in I^{\op}\times I}M(\varphi(i),\psi(j))
\simeq\lim_{(i,j)\in I^{\op}\times I}
A\otimes M(\varphi(i),\psi(j))
\]
It is natural in
restriction along every indexing functor $v:J\to I$, in coefficient
maps, and in morphisms changing $\mC$. Apply this natural comparison
to the endpoint inclusions, projections, faces, degeneracies and the
prism maps $[1]\times[n+1]\to[1]\times[n]$. Functorial restriction carries their
simplicial homotopy identities to the coefficient diagrams, together
with their assembly compatibilities. The comparison is also natural
in permutations of $A$ and in concatenation of words. Thus the prism
homotopies and the common inverse are defined on the full section
structure of Definition~\ref{definition:assembly-maps}. Realization
preserves these homotopies, since tensoring by $A$ preserves colimits.
Consequently $\operatorname{cyc}(F)$ is tracelike.  For a tracelike $G$, the
constant-diagram maps $G(Z)\to G(Z^{([n],*)})$ are equivalences
compatible with the assembly maps; hence $\eta_G$ is an equivalence
in the category of functors equipped with these maps.  The flip interchanging the two simplicial variables is natural in the
coefficient bimodule and compatible with the sphere actions. It therefore
identifies
$\eta_{\operatorname{cyc}(F)}$ with $\operatorname{cyc}(\eta_F)$
as arrows in that category. Since $\operatorname{cyc}(F)$ is tracelike,
the preceding unit argument applies to it. The flip then shows that
$\operatorname{cyc}(\eta_F)$ is also an equivalence.
The idempotent-localization criterion
\cite[Proposition~5.2.7.4]{lurie.highertopos} shows that
$\operatorname{cyc}$ is the reflective localization onto the tracelike
functors equipped with assembly maps, giving the stated equivalence of
mapping spaces.

\smallskip
\noindent\textbf{Preservation of filtered colimits.} For finitarity let $(\mC_i,M_i)$ be a filtered diagram. Form the
underlying linear category by the scheme-wise filtered colimit. Endow
it with enriched mapping objects given by the filtered colimits of the
enriched mapping objects at stages where the two objects are defined.
Composition and units are induced from the stages, since tensor
product preserves colimits separately and the filtered diagonal is
cofinal. Mapping out of the compact tensor unit recovers the mapping
spaces of the underlying colimit. For an allowed tensor spectrum, its
internal Hom functor in $\SH(U)$ commutes with filtered colimits.
Indeed, tensoring any compact test spectrum by that spectrum is compact,
so the tensor--mapping adjunction reduces the assertion to compactness
of those tensors. The stagewise enriched tensor adjunctions thus give
the tensor adjunction in the colimit. Exactness and idempotent
completeness of the underlying categories are preserved by filtered
colimits. Pullback preserves the coefficient colimits and tensor
product, giving coherent restrictions. To map this enriched category
into a specified target is to give compatible enriched functors at
the stages. The mapping-object colimits determine the functor on each
mapping object and the colimits of their finite tensors impose
composition, units, and their coherences. This gives the enriched
colimit with the stated underlying category.

For $X,Y\in\mC(U)$ represented at a common stage $i$, set
\[
M_U(X,Y)=\operatorname*{colim}_{(i\to j)}M_{j,U}(X_j,Y_j)
\]
Any finite diagram of representatives and comparisons lifts to a common
later stage, so the formula is independent of the representatives.
For each finite string of enriched mapping objects acting on a coefficient,
cofinality of the filtered diagonal identifies the tensor of the colimits
with the colimit of the stagewise tensors. The stagewise actions give the
actions on $M$ and their coherences. Pullback preserves colimits and tensor
products, so the stagewise lax restriction maps and their coherences also
pass to $M$. Cofiber sequences lift to a common stage, and filtered colimits
in $\SH(U)$ are exact, so $M$ is exact in each variable. The coefficient
sections on the slice over $U$ satisfy Nisnevich descent by
Lemma~\ref{lemma:indexed-nisnevich-localization}.
For a fixed $f:\mC\to\mD$ with restrictions $f_i$, the coefficient
formula identifies maps to $N_U(fX,fY)$ with compatible families of stagewise
maps. For instance, compatibility along $g:V\to U$ is tested by maps from
$g^*M_U(X,Y)$ to $N_V(g^*fX,g^*fY)$. The tests involving actions also
tensor the source with the relevant enriched mapping objects. In each
case the source is the filtered colimit of the stagewise sources by the
tensor and pullback comparisons above.
Taking the limits imposing these coherences gives
$\Map(M,f^*N)\simeq\lim_i\Map(M_i,f_i^*N)$ in the respective categories
of bimodules. Together with the colimit property of $\mC$, this proves the
colimit property of $(\mC,M)$.

The diagram category underlying the cotensor by $([n],*)$ commutes with
filtered colimits because $\Delta^n$ is finite. Its coefficient on
$(\varphi,\psi)$ is $M(\varphi(n),\psi(0))$, since $(n,0)$ is initial in
$[n]^{\op}\times[n]$. The coefficient formula thus shows that the cotensor
comparison is also an equivalence on coefficients. The comparison
on the enriched mapping objects of the diagram categories uses the
ends for $[n]$. These ends are finite limits and commute with
filtered colimits in $\SH(U)$. Each degree of the cyclic resolution of a finitary functor is therefore finitary, and so is
its realization.
\end{proof}

\begin{corollary}\label{tracelikemhh}
The natural transformation
\[
(\Sigma^\infty_{\PP^1})_+ \circ \lace \longrightarrow
(\Sigma^\infty_{\PP^1})_+ \circ \u\MHH
\]
exhibits its target as the initial tracelike motivic functor under its source
among functors equipped with coherent assembly maps for $S^1$ and $\PP^1$.
\end{corollary}

\begin{proof}
Termwise suspension and preservation of geometric realizations give
the canonical equivalence
\[
(\Sigma^\infty_{\PP^1})_+
\operatorname{cyc}(\lace)
\simeq
\operatorname{cyc}\bigl((\Sigma^\infty_{\PP^1})_+\circ\lace\bigr)
\]
which carries the suspension of the inclusion of degree zero to the
cyclic localization unit.  Because the
comparison is obtained termwise from the symmetric monoidal suspension
spectrum functor and then passed through geometric realization, it also
identifies the internal $S^1$- and $\PP^1$-assembly maps on the two
sides.

Proposition~\ref{cycbar-realization} identifies
$\u\MHH$ with $\operatorname{cyc}(\lace)$, so the transformation in
the statement is the cyclic localization unit.
Lemma~\ref{lemma:cyclic-strong-localization} gives its universal property
among functors from motivic bimodules to $\SH(S)$ equipped with coherent
$S^1$- and $\PP^1$-assembly maps.
\end{proof}

\subsection*{Comparison of the stable and unstable bars}
\begin{remark}\label{remark:indexed-trace-obstruction}
The bar constructions of Corollary~\ref{tracelikemhh} and
Proposition~\ref{proposition:stable-lace-bar} differ in an essential
respect. The former uses the spaces $\Map_{\SH(U)}(\tu_U,M_U(Y,X))$
over each parameter scheme, whereas the latter forms the coefficient
colimits in $\SH(U)$ before imposing Nisnevich descent and evaluating
at $S$. For a lax section with values $E_U\in\SH(U)$, smooth
adjunction identifies maps from $\Sigma^\infty_{\PP^1}U_+$ to $E_S$
with maps from $\tu_U$ to $u^*E_S$, where $u:U\to S$.
The restriction map $u^*E_S\to E_U$ compares these with maps from
$\tu_U$ to $E_U$. Indexed Nisnevich descent alone gives no
equivalence between these mapping spaces. Example~\ref{example:indexed-comparison-obstruction}
exhibits an obstruction to a comparison preserving identity classes.
\end{remark}

\begin{example}[Obstruction to a comparison preserving identity classes]\label{example:indexed-comparison-obstruction}
Let $S$ be a nonempty qcqs scheme and consider the mapping bimodule
of $\SH^\omega$ in the compact-coefficient variant. For the open immersion
$j:\mathbb G_{m,S}\hookrightarrow\mathbb A^1_S$, the spectrum
$j_\sharp\tu_{\mathbb G_{m,S}}$ is compact by adjunction, since
$j^*$ preserves filtered colimits and $\tu_{\mathbb G_{m,S}}$ is compact.
By Remark~\ref{remark:a1-locality}, its identity lacing restricts at
zero and one to the identity laces of $0$ and $\tu_S$, respectively.
These endpoints agree in the motivically localized laced core.
Relative dualizability excludes this family by the trace calculation
in the introduction.

To distinguish the corresponding classes in $\MHH(\SH^\omega)$,
choose a point $i:\operatorname{Spec}k\to S$ and denote by $E$ the Nisnevich-local
Hochschild section for compact coefficients over $k$. For
$U\in\Sm_S$, write $U_k=U\times_S\operatorname{Spec}k$ and $i_U:U_k\to U$.
The lax section $U\mapsto(i_U)_*E_{U_k}$ satisfies Nisnevich descent:
base change takes a Nisnevich cover to a Nisnevich cover, and direct
images preserve limits and compose along the maps of its \v{C}ech nerve.
Pullback along $i_U$ preserves compact objects and gives the
canonical comparison on enriched mapping objects. It therefore
induces a map from the pullback of the twisted-arrow coefficient
colimit over $U$ to $E_{U_k}$. These maps respect restriction by
functoriality of pullback and the mapping-object comparisons.
By adjunction and Remark~\ref{remark:internal-colimit},
the resulting morphism of lax sections factors through Nisnevich
localization. Evaluating at $S$ and using adjunction gives
\[
i^*\MHH_S(\SH^\omega)\longrightarrow\MHH_k(\SH^\omega)
\]
where the subscripts indicate the base schemes. This map preserves
identity classes. The class of the identity of zero vanishes by
exactness of the mapping bimodule. If $p$ is the exponential characteristic
of $k$, the retraction of Lemma~\ref{lemma:unit-trace-retraction}(ii)
sends the unit identity class after inverting $p$ to
$\id_{\tu_k[1/p]}$, whose image in $K_0(k)[1/p]$ is $1$.
Thus the two classes are distinct already over $S$ before inverting $p$.
Consequently no map from the suspended laced core to $\MHH(\SH^\omega)$
can carry both identity laces to their prescribed classes, and neither
can a map from the suspended unstable bar compatible with the
degree-zero inclusion. The same obstruction persists after reduction
of the suspended laced core in the bimodule variable, since the identity
lace of the zero object is itself a zero lace.
\end{example}

\subsection*{The universal property of laced additive motivic \texorpdfstring{$K$}{K}-theory}
\begin{corollary}\label{corollary:intrinsic-laced-additive-universality}
For dualizable coefficients, the additive localization defining
$K_{\add}^{\mot,\lace}$ exists and carries canonical coherent assembly
maps for $S^1$ and $\PP^1$. The natural map
$(\Sigma^\infty_{\PP^1})_+\circ\lace\to K_{\add}^{\mot,\lace}$
is initial among maps from $(\Sigma^\infty_{\PP^1})_+\circ\lace$ to
additive motivic functors equipped with these assembly maps.
\end{corollary}

\begin{proof}
Keep the universe defining the small motivic categories fixed.
Choose a larger universe in which $\BiMod^{\mot}(S)$ and the family
of laced semi-orthogonal decompositions are small. Form the target
$\SH(S)$ in this larger universe, so it admits colimits indexed by
these small diagrams. This is the target in the universal properties
of the laced additive reflector and its subsequent comparisons.
In those comparisons, functors formed in the original universe
are regarded in the enlarged target by the canonical inclusion,
which preserves colimits indexed in the original universe.
 
For $Z\in\BiMod^{\mot}(S)$, let
$h_Z(W)=\Sigma^\infty_+\Map_{\BiMod^{\mot}(S)}(Z,W)\otimes\tu_S$ be the covariant spectral representable, formed by acting on $\tu_S$ with
the ordinary suspension spectrum of the mapping space. For each laced semi-orthogonal decomposition
$A\to C\leftarrow D$, its two inclusions induce
\[
h_C\longrightarrow h_A\oplus h_D
\]
The components are precomposition with $A\to C$ and $D\to C$.
Let $\mathcal G$ be a set of generators of $\SH(S)$ closed under
ordinary suspensions and desuspensions.  In the presentable
functor category $\Fun(\BiMod^{\mot}(S),\SH(S))$, localize at these maps tensored with
every $T\in\mathcal G$, and at $0\to h_0\otimes T$ for all such $T$.
The covariant Yoneda lemma and the tensor--mapping adjunction give
$\Map(h_Z\otimes T,F)\simeq\Map_{\SH(S)}(T,F(Z))$.
Since mapping out of the objects of $\mathcal G$ detects equivalences,
the corresponding locality conditions on $F$ are
$F(A)\oplus F(D)\xrightarrow{\simeq}F(C)$ and $F(0)\simeq0$.
Thus the local objects are exactly the additive functors.  The
accessible localization exists by
\cite[Proposition~5.5.4.15]{lurie.highertopos}.  Applied to
$(\Sigma^\infty_{\PP^1})_+\circ\lace$, it has the defining universal
property of $K_{\add}^{\mot,\lace}$.

Write $L_{\add}$ for the underlying additive reflector just constructed.
For every word $A$, $\tau_A$ and its inverse preserve laced
semi-orthogonal decompositions, since tensoring by an invertible
coefficient preserves both the equivalences and the zero mixed term.
Tensoring the target by $A$ and $A^{-1}$ also preserves additive
functors. Thus $\Theta_A=A^{-1}\otimes(-)\circ\tau_A$ and its inverse preserve
additive functors. It follows that $\Theta_A$ preserves additive local
equivalences. Applying it to the reflection unit of $F$ gives the
additive reflection of $\Theta_A F$, and hence a natural equivalence
\[
L_{\add}\Theta_A\simeq\Theta_AL_{\add}
\]
These comparisons are the adjunction mates of the restrictions of
$\Theta_A$ to additive functors. Taking mates respects composition,
units and equivalences, so they respect the complete classifier of
Definition~\ref{definition:assembly-maps}, including its permutations.
Applying the reflector to sections therefore supplies coherent
assemblies on $L_{\add}F$ and a morphism of sections
$\eta:F\to L_{\add}F$ for every section $F$.

More explicitly, for every word $A$ and additive section $G$,
precomposition with $A\otimes\eta$ is the equivalence
\[
\Map(A\otimes L_{\add}F,G\tau_A)
\xrightarrow{\ \simeq\ }
\Map(A\otimes F,G\tau_A)
\]
of mapping spaces in the ordinary functor category above, after forgetting
the assembly maps. Here
$A\otimes\eta$ is an additive localization and $G\tau_A$ is
additive. Taking $G=L_{\add}F$, the space of extensions of the
source assembly, together with its specified restriction homotopy,
is the homotopy fiber over
$(\eta\tau_A)a_A^F$ of this equivalence. This fiber is contractible.

The iteration diagram compares $a_{A\otimes B}$ with
$(a_A\tau_B)(A\otimes a_B)$; the unit diagram compares $a_{\tu_S}$
with the identity. The interchange diagrams use the permutation
maps in Definition~\ref{definition:assembly-maps}. Naturality is the
square for each $(f,\beta)$, and longer strings supply the higher
simplices. The mate construction supplies these as a single coherent
section, rather than as independent lifts. Equivalently, restriction
is an equivalence on the mapping diagrams for all strings of words;
taking their limits gives
\[
\Map_{\Fun^a_{S^1,\PP^1}}(L_{\add}F,G)
\xrightarrow{\ \simeq\ }
\Map_{\Fun^a_{S^1,\PP^1}}(F,G)
\]
for every additive section $G$. Applying this to the lacing source
with the assemblies of Remark~\ref{remark:relative-applicability}
gives the stated assemblies and initiality of $K_{\add}^{\mot,\lace}$.
\end{proof}

The next two lemmas give formal properties of the additive reflector
on the linear motivic categories of Section~\ref{sectionAdditivemotivicinvariants},
before specifying the extra enrichments of Definition~\ref{definition:motivic-bimodule}.

\begin{lemma}\label{lemma:underlying-additive-enrichment}
The additive reflector on the underlying functor category
\[
\Fun(\infty\Cat^{\mot}(S),\SH(S))
\]
preserves enrichment over $\Shv_{\Anima}(S)$.
The coefficients are Nisnevich sheaves of spaces. The unit is enriched.
For an enriched source and an enriched additive target, the
universal factorization is enriched, with an equivalence of enriched
natural-transformation spaces.
\end{lemma}

\begin{proof}
\textbf{The additive reflector.} Let
\[
L_{\add}:\Fun(\infty\Cat^{\mot}(S),\SH(S))
\longrightarrow
\Fun^{\add}(\infty\Cat^{\mot}(S),\SH(S))
\]
be the additive reflector, where the target is the full subcategory of
additive functors. The localization construction of
Corollary~\ref{corollary:intrinsic-laced-additive-universality} supplies this
reflector by imposing the zero-object relation and the right-split Verdier
relations. Let $T$ be a Nisnevich sheaf of spaces.
On the target $\SH(S)$, the action of $T$ is tensoring with
$(\Sigma^\infty_{\PP^1})_+L_{\bA^1}^{\mathrm{spc}}T$.
This action has a right adjoint, the corresponding internal Hom. Both functors are exact: tensoring preserves colimits, and its right
adjoint preserves limits. In particular, the pointwise right
adjoint sends additive functors to additive functors, and exactness of
tensoring gives that $T\otimes L_{\add}F$ is additive. For every additive
$G$, the tensor--Hom adjunction and the universal property of
$L_{\add}$ give
\[
\begin{aligned}
\Map(T\otimes L_{\add}F,G)
&\simeq\Map(L_{\add}F,\Mor_{\SH(S)}((\Sigma^\infty_{\PP^1})_+L_{\bA^1}^{\mathrm{spc}}T,G))\\
&\simeq\Map(F,\Mor_{\SH(S)}((\Sigma^\infty_{\PP^1})_+L_{\bA^1}^{\mathrm{spc}}T,G))\\
&\simeq\Map(T\otimes F,G)
\end{aligned}
\]
Thus $T\otimes F\to T\otimes L_{\add}F$ is itself an additive localization.

On the source $\infty\Cat^{\mot}(S)$, the action of $T$ is given by
Remark~\ref{enri} as the relative tensor product with the tensor of
$T$ and the coefficient unit $\mathcal D_S$.
By Proposition~\ref{proposition:tensor-right-split}, this action preserves
right-split Verdier sequences. Consequently,
$(L_{\add}F)(T\otimes-)$ is additive.

\smallskip
\noindent\textbf{Coherent tensor comparisons.} If $F$ is enriched, compose its tensor comparison with the
reflection unit to obtain
\[
T\otimes F(\mC)\longrightarrow F(T\otimes\mC)
\longrightarrow L_{\add}F(T\otimes\mC)
\]
The preceding additive universal property extends this composite
through a contractible space of choices to
\[
T\otimes L_{\add}F(\mC)\longrightarrow L_{\add}F(T\otimes\mC)
\]
This extension has coherent naturality as well. Since precomposition by $T\otimes-$ preserves additive functors, the
reflection unit $F\to L_{\add}F$ induces a map from the additive reflection
of $F(T\otimes-)$
to $(L_{\add}F)(T\otimes-)$, namely
\[
L_{\add}(F(T\otimes-))\longrightarrow (L_{\add}F)(T\otimes-)
\]
Together with $T\otimes L_{\add}F\simeq L_{\add}(T\otimes F)$,
the extended tensor comparison is the reflection of the tensor
comparison for $F$ followed by this mate for precomposition by
$T\otimes-$. The mate construction is
natural in all morphisms of $T$, and respects composition of action
parameters and the unit. It therefore transports the full module
coherences, including their higher simplices. Each extension with its
prescribed restriction has a contractible homotopy fiber by the
mapping-space equivalence above. The tensor comparisons hence give
the enriched structure on $L_{\add}F$, and the unit respects that
structure by construction.

\smallskip
\noindent\textbf{Universal property.} We specify the mapping-space argument including its enriched coherences.
Let $\eta:F\to L_{\add}F$ be the unit and $u:F\to G$ an enriched
transformation with $G$ additive. Its underlying factorization is
$\overline u:L_{\add}F\to G$. For every Nisnevich sheaf of spaces $T$,
the two enriched-compatibility composites are
\[
a_T^G(T\otimes\overline u),
\qquad
(\overline u\circ(T\otimes-))a_T^{L_{\add}F}
\]
from $T\otimes L_{\add}F$ to $G(T\otimes-)$. The required restriction is
\[
\Map(T\otimes L_{\add}F,G(T\otimes-))
\xrightarrow{\ \simeq\ }
\Map(T\otimes F,G(T\otimes-))
\]
The preceding argument proves this equivalence: $T\otimes\eta$ is
an additive localization and $G(T\otimes-)$ is additive. The
specified compatibility homotopy for $u$ therefore lifts through a
contractible homotopy fiber.

Here is the coherent model used for all these lifts. Between tensored
enriched categories, enriched functors are equivalently functors with
coherent tensor comparisons $T\otimes F(X)\to F(T\otimes X)$,
natural in every parameter and its morphisms. Indeed, a map
$T\to\Mor(X,Y)$ is adjoint to $T\otimes X\to Y$; composing with
the tensor comparison gives $T\otimes F(X)\to F(Y)$. Yoneda in the
parameter $T$ gives the enriched mapping map. The unit and composition
coherences correspond under this adjunction, and evaluation gives the
inverse construction.

For these coherent comparisons use the cosimplicial end of strings
of action parameters. Its degree $n$ is the space of transformations,
jointly natural in $T_1,\ldots,T_n$ and $X$, from
\[
T_1\otimes\cdots\otimes T_n\otimes F(X)
\quad\text{to}\quad
G\bigl((T_1\times\cdots\times T_n)\otimes X\bigr)
\]
The outer cofaces use the tensor comparisons of $G$ and $F$,
respectively. An inner coface replaces adjacent parameters $T_i,T_{i+1}$
by $T_i\times T_{i+1}$, and
codegeneracies insert the unit. The module associativity and unit
coherences supply the cosimplicial identities. Degree zero is the space of underlying natural transformations.
The two cofaces into degree one are the compatibility composites for
a single parameter. Totalization supplies a homotopy between them
and coherent compatibilities for all longer strings.
This totalization is therefore the mapping space of lax module functors.
The adjunction correspondence above identifies these coherent action
comparisons with enriched natural transformations, so the same
cosimplicial end computes their mapping space. For background on module
objects and bar constructions, see
\cite[\S4.2 and \S4.7]{lurie.higheralgebra}.

Naturality here includes noninvertible morphisms of the $T_i$.
To check the corresponding ends, allow independent strings of source
parameters $R_i$ and target parameters $T_i$. Precomposition induces
an equivalence from
\[
\Map(R_1\otimes\cdots\otimes R_n\otimes L_{\add}F,
G((T_1\times\cdots\times T_n)\otimes-))
\]
to the same mapping space with $F$ in place of $L_{\add}F$:
the source unit is an additive localization and the target is additive.
The equivalence is natural in both strings and in the input object.
At each cosimplicial degree, the ends impose this naturality. The
resulting equivalences respect the cosimplicial operators, so totalization
imposes the action coherences and gives
\[
\Map_{\Fun_{\Shv_{\Anima}(S)}}(L_{\add}F,G)
\xrightarrow{\ \simeq\ }
\Map_{\Fun_{\Shv_{\Anima}(S)}}(F,G)
\]
where these are mapping spaces in the enriched functor category.
To test the comparison of enriched mapping objects, map out of an
arbitrary Nisnevich sheaf of spaces. The tensor--mapping adjunction
identifies this with the same mapping-space argument after tensoring
the source functor pointwise by that sheaf. Yoneda detects the equivalence of enriched
mapping objects.
\end{proof}

\begin{lemma}\label{lemma:underlying-additive-finitary}
For a finitary functor $F:\infty\Cat^{\mot}(S)\to\SH(S)$, its additive
reflection $L_{\add}F$ is finitary. In the ordinary functor category,
precomposition with the unit $F\to L_{\add}F$ induces an equivalence
\[
\Map(L_{\add}F,G)\xrightarrow{\simeq}\Map(F,G)
\]
for every additive functor $G:\infty\Cat^{\mot}(S)\to\SH(S)$.
\end{lemma}

\begin{proof}
By Proposition~\ref{proposition:compact-generation-motivic-categories},
$\infty\Cat^{\mot}(S)$ is compactly generated. Hence restriction to its
compact objects identifies finitary functors with functors on
$\infty\Cat^{\mot}(S)^\omega$; the inverse is left Kan extension along the
inclusion, by \cite[Proposition~5.3.5.10]{lurie.highertopos}. In particular,
a finitary functor $F$ is the left Kan extension of its restriction.

Apply the additive reflector on
$\Fun(\infty\Cat^{\mot}(S)^\omega,\SH(S))$ to this restriction, imposing
vanishing at zero and additivity for right-split Verdier sequences with
compact terms. This reflector exists by the representable localization
construction in the proof of
Corollary~\ref{corollary:intrinsic-laced-additive-universality} and
\cite[Proposition~5.5.4.15]{lurie.highertopos}. Left Kan extend the resulting
functor to $\infty\Cat^{\mot}(S)$. The extension is finitary by the first
paragraph. It vanishes at zero, since zero is compact. By
Proposition~\ref{proposition:compact-right-split}, a right-split Verdier
sequence is a filtered colimit of sequences with compact terms, including
their splitting data. The extension is finitary and finite direct sums
in $\SH(S)$ commute with filtered colimits, so its additivity map is
the filtered colimit of the additivity equivalences on those compact
sequences.

Let $G:\infty\Cat^{\mot}(S)\to\SH(S)$ be additive. Its restriction to compact motivic
categories satisfies the additive relations imposed in the preceding
paragraph. The left Kan extension adjunction identifies both mapping
spaces with maps on compact objects. There the additive reflection
unit gives the equivalence. Thus precomposition with the reflection
unit induces
\[
\Map(L_{\add}F,G)\xrightarrow{\simeq}\Map(F,G)
\]
where $L_{\add}F$ denotes the finitary functor constructed above.
This holds without assuming that $G$ is finitary, and proves that the
construction gives the underlying additive reflection of $F$.
\end{proof}

\subsection*{Forgetting the additional enrichment}
For either choice of coefficients in the bimodule construction,
the functor forgetting the $\SH(U)$-enrichments has a fully faithful
left adjoint. We describe it for dualizable coefficients. For compact
coefficients the same construction uses $\SH(U)^\omega$.

The inclusion of $\mathcal D_S(U)$ into the compact objects of $\SH(U)$
extends to a fully faithful symmetric monoidal colimit-preserving
functor from $\Ind(\mathcal D_S(U))$ to $\SH(U)$. Full faithfulness follows
by calculating maps between filtered colimits and using compactness of
the source generators. Monoidality follows by extending tensor product
separately by colimits. For a $\mathcal D_S(U)$-linear category $\mC(U)$,
extend the action to $\Ind(\mathcal D_S(U))$ on $\Ind(\mC(U))$, separately
by colimits. The right adjoint to tensoring with $X$ gives an internal
mapping object from $X$ to $Y$ in $\Ind(\mathcal D_S(U))$. Composition and
units are adjoint to iterated evaluation and the unit of the action.
This gives the enrichment of the presentable module
\cite[Theorem~1.1]{HeineEnrichedWeakAction}. Restrict to the objects of
$\mC(U)$ and use the fully faithful monoidal inclusion to regard the
mapping objects as spectra over $U$. For $T\in\mathcal D_S(U)$ their maps
out of $T$ are $\Map_{\mC(U)}(T\otimes X,Y)$. The tensor adjunction
for $T$ holds in $\SH(U)$ because its internal Hom out of $T$ is tensor
product with $T^\vee$. The underlying exact category is $\mC(U)$,
as one sees by testing at the unit.

For a restriction $g:V\to U$, pullback sends $\mathcal D_S(U)$ into
$\mathcal D_S(V)$ and preserves filtered colimits. To construct the
enriched restriction map, write the mapping object over $U$ as a
filtered colimit of $T\in\mathcal D_S(U)$. Each map from such a $T$
corresponds to a map $T\otimes X\to Y$. Its restriction gives a map
from $g^*T$ to the mapping object over $V$. Taking the colimit gives
the required comparison. Maps with source a tensor product of
mapping objects are determined, with their coherences, by their
restrictions to tensors of these generators. Hence the restriction
maps preserve composition and units and respect iterated pullback by
the coherences of the original linear category.

More generally, a linear functor from the underlying category to an
input with a specified enrichment has a unique compatible enriched
lift from this constructed enrichment, up to a contractible space of
choices. Indeed, maps from a generated mapping object to a target
mapping object are compatible families of maps out of the generators
$T$. The enriched tensor adjunction in the target identifies these
maps with the images of $T\otimes X\to Y$ under the linear functor.
The same description for tensors of generators checks the coherence
conditions on spaces of functors and on restriction diagrams.
This proves the claimed adjunction. The unit is the identity on the
underlying categories. The construction also takes right-split Verdier
sequences to sequences with enriched linear projection adjunctions.
For either projection adjunction, its comparison on constructed
mapping objects can be tested against the compact generators of the
ind-category. After testing against $T$ it is the ordinary adjunction
applied to the tensor by $T$, using linearity. This identifies the
enriched unit and counit, compatibly with restriction.

\subsection*{The zero-bimodule comparison}
For $\mathcal D_S$-linear categories with the additional enrichments of
Definition~\ref{definition:motivic-bimodule}, the core map on
page~\pageref{paragraph:core-map-enriched-inputs} pulls back along the
functor forgetting those enrichments.
If we impose additivity for the enriched split sequences on these
inputs, the additive universal property gives a comparison from
the corresponding additive reflection of the core to
$K_{\add}^{\mot}$ restricted along this forgetful functor. At the zero bimodule, the following corollary identifies this comparison
as an equivalence.

\begin{corollary}\label{corollary:intrinsic-laced-K-zero}
For dualizable coefficients, there is a canonical natural equivalence
$K_{\add}^{\mot,\lace}(\mC,0)\simeq K_{\add}^{\mot}(\mC)$ under
$L_{\bA^1}^{\mathrm{st}}\Sigma^\infty_{\PP^1}(\mC^\simeq)_+$,
where on the right the extra enrichments are forgotten.
\end{corollary}

\begin{proof}
Let $z$ denote the zero-bimodule section over the category of inputs
with the specified enrichments. The adjunction $\pi\dashv z$ of
Lemma~\ref{lemma:bimod-filtered-colimits} identifies left Kan extension
along $\pi$ with restriction along $z$. The projection $\pi$ and
the section $z$ preserve the split decompositions used for additivity,
where a decomposition of categories is given the zero bimodules.
For every additive functor on the category of enriched inputs, the
Kan extension adjunction followed by the additive reflection adjunction
of Corollary~\ref{corollary:intrinsic-laced-additive-universality}
therefore identifies maps from $K_{\add}^{\mot,\lace}\circ z$ with
maps from the suspended, motivically localized core. Here we use
that the laced core at zero is the ordinary core, since the space
of lacings into the zero bimodule is contractible. Thus
$K_{\add}^{\mot,\lace}\circ z$ is the ordinary additive reflection of
that core functor on the enriched inputs.

The suspended core and $K_{\add}^{\mot}$ on the enriched inputs
are pullbacks along the forgetful functor. Since that functor is right
adjoint, both pullbacks are left Kan extensions along its fully
faithful left adjoint. An additive target on the enriched inputs
restricts along this left adjoint to an additive target on the
underlying linear categories, by preservation of the split
decompositions proved above. The left Kan extension adjunction
therefore reduces the universal property of the pulled-back core map
to the ordinary additive universal property on the underlying linear
categories, the property proved on
page~\pageref{paragraph:core-map-enriched-inputs}.
The ordinary reflection argument also applies in the enlarged target
of Corollary~\ref{corollary:intrinsic-laced-additive-universality}, since
they use the same compact inputs and the same filtered colimits.
The two additive reflections are thus equivalent under the core, as
claimed.
\end{proof}

\begin{lemma}
\label{lemma:reduced-intrinsic-additive-localization}
Let $F:\BiMod^{\mot}(S)\to\SH(S)$ be a functor, and let $F_{\red}$ denote
its reduction in the bimodule variable.  There is a natural decomposition
\[
F(\mC,M)\simeq F(\mC,0)\oplus F_{\red}(\mC,M)
\]

If $F\to F'$ exhibits $F'$ as the additive localization of $F$, then
\[
F_{\red}\longrightarrow F'_{\red}
\]
exhibits $F'_{\red}$ as the additive localization of $F_{\red}$ among
functors reduced in the bimodule variable.  The same localization statement
holds for functors equipped with coherent assembly maps for $S^1$ and $\PP^1$.
\end{lemma}

\begin{proof}
By definition,
\[
F_{\red}(\mC,M)
=
\cofib\bigl(F(\mC,0)\longrightarrow F(\mC,M)\bigr)
\]
The map induced by $M\to0$ retracts the map
$F(\mC,0)\to F(\mC,M)$ induced by $0\to M$.  Since the target is stable, the resulting split cofiber
sequence gives the asserted natural decomposition. Write $Fz\pi$ for
the zero-bimodule summand, with $z$ the zero section and $\pi$ the
forgetful functor. Since $z\dashv\pi$, right Kan extension along $\pi$
is precomposition with $z$. Hence
$\Map(Fz\pi,G)\simeq\Map(Fz,Gz)$, and this space is contractible when $G$ is reduced.
Mapping the defining cofiber sequence into $G$ therefore shows that
precomposition with $F\to F_{\red}$ induces an equivalence
\[
\Map(F_{\red},G)\simeq\Map(F,G)
\]
Consequently, for every reduced additive functor $G$, there are equivalences
\[
\Map\bigl(F'_{\red},G\bigr)
\simeq\Map(F',G)
\simeq\Map(F,G)
\simeq\Map(F_{\red},G)
\]
The split sequence identifies the reduction with the fiber of the
retraction induced by $M\to0$. In particular, $F'_{\red}$ is the fiber
of $F'\to F'\circ z\circ\pi$. The functor $F'\circ z\circ\pi$ is additive because replacing the
bimodule by zero preserves the zero object and laced semi-orthogonal
decompositions. Since $F'$ is additive and fibers commute with finite
direct sums in the stable target, $F'_{\red}$ is additive. For $A=S^1,\PP^1$, tensoring by $A$ takes the maps $0\to M$ and
$M\to0$ to the corresponding maps for $A\otimes M$ and preserves the
cofiber defining reduction. The zero section and projection therefore
commute with sphere transport, and the unit and counit of their
adjunction respect these comparisons. Thus the adjunction and
reduction apply to functors equipped with assembly maps. The same
proof therefore gives the
localization in
$\Fun^a_{S^1,\PP^1}(\BiMod^{\mot}(S),\SH(S))$ of
Definition~\ref{definition:assembly-maps}, with local objects its
reduced additive sections. 
\end{proof}

\begin{corollary}\label{corollary:intrinsic-laced-K-splitting}
For a motivic bimodule $(\mC,M)$ with dualizable coefficients,
the maps $0\to M\to0$
over $\id_{\mC}$ induce
\[
K_{\add}^{\mot,\lace}(\mC,0)\longrightarrow
K_{\add}^{\mot,\lace}(\mC,M)\longrightarrow K_{\add}^{\mot,\lace}(\mC,0)
\]
whose composite is the identity because $0\to M\to0$ is the identity
of the zero bimodule up to canonical homotopy. Consequently, there
is a natural decomposition
\[
K_{\add}^{\mot,\lace}(\mC,M)
\simeq K_{\add}^{\mot,\lace}(\mC,0)\oplus
\bigl(K_{\add}^{\mot,\lace}\bigr)_{\red}(\mC,M)
\]
By Corollary~\ref{corollary:intrinsic-laced-K-zero}, the
zero-bimodule summand is $K_{\add}^{\mot}(\mC)$.
\end{corollary}

\begin{proof}
The composite is induced by $\id_0$. The decomposition is Lemma~\ref{lemma:reduced-intrinsic-additive-localization}
applied to $K_{\add}^{\mot,\lace}$.
\end{proof}

\subsection*{The motivic Dundas--McCarthy theorem}
We now identify the first motivic derivative of laced additive
$K$-theory. The semi-orthogonal decomposition of the arrow category
relates additivity to trace invariance, and the resulting universal
property identifies the fiberwise exact approximation with the
localized sectionwise Hochschild functor. Inverting the
$\PP^1$-assembly map then gives the motivic derivative.

\begin{lemma}\label{lemma:arrow-laced-sod}
For every motivic bimodule $(\mC,M)$, the cotensor
$(\mC,M)^{([1],*)}$ carries a canonical laced semi-orthogonal
decomposition
\[
(\mC,0)\longrightarrow
(\mC,M)^{([1],*)}
\longleftarrow
(\mC,M)
\]
whose right-hand functor is the degeneracy
\[
s:(\mC,M)\longrightarrow(\mC,M)^{([1],*)}
\]
The construction is natural in morphisms of motivic bimodules.
\end{lemma}

\begin{proof}
On underlying stable $\infty$-categories, the embeddings
\[
X\longmapsto(X\to0),
\qquad
Y\longmapsto(Y\xrightarrow{\id}Y)
\]
are semi-orthogonal.  Indeed, by the target-evaluation adjunction below, the mapping object from
$(X\to0)$ to $(Y\xrightarrow{\id}Y)$ is $\Mor_\mC(0,Y)\simeq0$.
Every arrow $f:X\to Y$ fits naturally
into a cofiber sequence
\[
(\fib(f)\to0)
\longrightarrow
(X\xrightarrow{f}Y)
\longrightarrow
(Y\xrightarrow{\id}Y)
\]
in $\mC^{[1]}$. Cofibers are computed at the two endpoints. The source
sequence is $\fib(f)\to X\xrightarrow{f}Y$, and the target sequence is
$0\to Y\xrightarrow{\id}Y$.
Write $i(Z)=(Z\to0)$ and
$j(Z)=(Z\xrightarrow{\id}Z)$.  The functors
$q(f)=\fib(f)$ and $p(f)=Y$ for $f:X\to Y$ give adjunctions
$i\dashv q$ and $p\dashv j$, since
\[
\Mor_{\mC^{[1]}}(iZ,f)\simeq\Mor_{\mC}(Z,\fib(f)),
\qquad
\Mor_{\mC^{[1]}}(f,jZ)\simeq\Mor_{\mC}(Y,Z)
\]
These are enriched adjunctions, linear over the chosen coefficients: they are
constructed using evaluation and finite limits in the stable motivic
category.  Their unit and counit give the displayed cofiber sequence.
The two embeddings lift canonically to morphisms of motivic bimodules.
Indeed, restricting $M^{([1],*)}$ along the zero-arrow embedding gives
$M(0,-)\simeq0$, whereas restricting it along the identity-arrow
embedding recovers $M$.

By Definition~\ref{definition:hns-cotensor}, the cotensor bimodule is
\[
M^{([1],*)}
\bigl((X_0\to X_1),(Y_0\to Y_1)\bigr)
\simeq M(X_1,Y_0)
\]
If the first arrow lies in the zero-arrow copy and the second in the
identity-arrow copy used in the displayed semi-orthogonal decomposition,
then the relevant pair is $(X\to0)$ and $(Y\xrightarrow{\id}Y)$, so the
mixed term is
\[
M(0,Y)\simeq0
\]
because $M$ is exact in its first variable.  Hence the laced
semi-orthogonality condition of Definition~\ref{definition:laced-sod}
holds.  Naturality follows because the construction is functorial in the
enriched arrow category and in the bimodule.
\end{proof}

\begin{proposition}
\label{proposition:internal-exact-trace-interchange}
For dualizable coefficients, $P_1^{\fib}K_{\add}^{\mot,\lace}$
is initial among reduced, fiberwise exact and tracelike functors
under $\bigl((\Sigma^\infty_{\PP^1})_+\circ\lace\bigr)_{\red}$ in the
section category
$\Fun^a_{S^1,\PP^1}(\BiMod^{\mot}(S),\SH(S))$.
\end{proposition}

\begin{proof}
By the exact--trace Lemma~\ref{lemma:exact-trace-additive}, every fiberwise exact tracelike
functor is additive.  Conversely, Lemma~\ref{lemma:arrow-laced-sod} gives the internal
laced semi-orthogonal decomposition
\[
(\mC,0)\subset(\mC,M)^{([1],*)}\supset(\mC,M)
\]
whose right-hand inclusion is the degeneracy
$s:(\mC,M)\to(\mC,M)^{([1],*)}$.  If $F$ is additive and reduced in the
bimodule variable, then the composite
\[
F(\mC,M)\longrightarrow
F(\mC,0)\oplus F(\mC,M)
\longrightarrow
F\bigl((\mC,M)^{([1],*)}\bigr)
\]
is an equivalence. The first arrow is an equivalence because $F(\mC,0)\simeq0$.
The second is an equivalence by additivity. The composite is $F(s)$,
since $s$ is the second inclusion in the laced semi-orthogonal
decomposition. Let
\[
d_0,d_1:(\mC,M)^{([1],*)}\longrightarrow(\mC,M)
\]
be the two endpoint maps.  Since $d_0s=d_1s=\id$, both $F(d_0)$ and $F(d_1)$ are inverses to
the equivalence $F(s)$.  The space of inverses to an equivalence is
contractible, so there is a canonical homotopy
\[
F(d_0)\simeq F(d_1)
\]
If $f,g:X\to Y$ are trace homotopic, a trace homotopy
$H:X\to Y^{([1],*)}$ has endpoint identifications $d_0H\simeq f$ and
$d_1H\simeq g$.  Applying $F$ gives $F(f)\simeq F(g)$.
If $f$ is a trace equivalence with trace inverse $g$, the two trace
homotopies give
\[
F(g)F(f)\simeq\id_{F(X)},\qquad
F(f)F(g)\simeq\id_{F(Y)}
\]
Thus $F(f)$ is an equivalence.  Therefore every additive functor reduced in
the bimodule variable is tracelike.

Thus, inside the full subcategory of reduced fiberwise exact
functors, additivity and trace invariance are equivalent conditions.
By Lemmas~\ref{lemma:reduced-intrinsic-additive-localization}
and~\ref{excadd},
\[
P_1^{\fib}K_{\add}^{\mot,\lace}
\]
is additive; by construction it is reduced and fiberwise exact.
The preceding equivalence therefore shows that it is also tracelike.

Let $G$ be reduced, fiberwise exact, and tracelike.  The
exact--trace lemma shows that $G$ is additive.  The exactification
adjunction of Lemma~\ref{lemma:two-sphere-localization} and the reduced
additive-localization adjunction supplied by
Corollary~\ref{corollary:intrinsic-laced-additive-universality} and
Lemma~\ref{lemma:reduced-intrinsic-additive-localization} consequently give
the following equivalences. All mapping spaces are taken in
\[
\Fun^a_{S^1,\PP^1}(\BiMod^{\mot}(S),\SH(S))
\]
We obtain
\[
\begin{aligned}
\Map\bigl(P_1^{\fib}K_{\add}^{\mot,\lace},G\bigr)
&\simeq \Map\bigl((K_{\add}^{\mot,\lace})_{\red},G\bigr)\\
&\simeq \Map\left(\bigl((\Sigma^\infty_{\PP^1})_+\circ\lace\bigr)_{\red},G\right)
\end{aligned}
\]
Here $P_1^{\fib}$ already includes reduction, so it has the same value
on $K_{\add}^{\mot,\lace}$ and on its reduction. The first localization
of Lemma~\ref{lemma:two-sphere-localization} gives the adjunction in
the section category.
\end{proof}

Write the motivically localized sectionwise Hochschild functor as
\[
H(\mC,M):=
\motiviclocalization{U\mapsto\operatorname{THH}
  \bigl(\mC(U);\operatorname{map}_{\SH(U)}(\tu_U,M_U)\bigr)}
\]
where the ordinary bimodule over $U$ takes $(X,Y)$ to
$\operatorname{map}_{\SH(U)}(\tu_U,M_U(X,Y))$ with the induced actions.

\begin{lemma}\label{lemma:dualizable-motivic-derivative}
For dualizable coefficients, with additivity imposed for the
decompositions of Definition~\ref{definition:laced-sod}, both
\[
H,\qquad P_1^{\fib}K_{\add}^{\mot,\lace}
\]
are initial under $\bigl((\Sigma^\infty_{\PP^1})_+\circ\lace\bigr)_{\red}$
among reduced, fiberwise exact, tracelike functors in
$\Fun^a_{S^1,\PP^1}(\BiMod^{\mot}(S),\SH(S))$.
\end{lemma}

\begin{proof}
By Lemma~\ref{lemma:hns-cotensor-exists}, the cotensors preserve
the motivic bimodules with these coefficients. Taking mapping spectra
out of $\tu_U$ preserves limits, so passage to ordinary bimodules over
$U$ commutes with the cotensors, including their restriction, endpoint,
and degeneracy maps.

Lemma~\ref{lemma:cyclic-strong-localization} identifies cyclic
realization as the tracelike reflection with both assembly maps. It preserves
reduction because cotensors preserve zero bimodules. Replacing the
coefficient by zero or tensoring by either sphere commutes with
the interval cotensor and its endpoint maps. Hence reduction and
the suspension--loop telescope preserve trace invariance.

By Lemmas~\ref{lemma:cyclic-strong-localization}
and~\ref{lemma:two-sphere-localization}, applying cyclic realization
and fiberwise exact approximation to the reduced suspended core is
initial under that core among reduced, fiberwise exact, tracelike
sections. The motivic suspension spectrum of the laced core is the
motivic localization of the presheaf of suspension spectra of ordinary
laced cores. This follows by adjunction since the right adjoint of
motivic localization in Section~\ref{section:AdditivemotivicKtheory}
takes values in presheaves with Nisnevich-local and $\mathbb A^1$-invariant
underlying spaces. Motivic localization is exact and preserves colimits,
so commutes with cyclic realization, reduction, and the $S^1$
suspension--loop telescope. The cotensor comparison identifies the
cyclic resolution before localization with the ordinary one over
each $U$. Its reduced exact approximation is ordinary Hochschild
homology under the map from the laced core
\cite[Corollary~4.37 and Remark~4.38]{hns}. These identifications are
natural for the coefficient maps defining both sphere assemblies and
their iterates, giving $H$ with its initial property in the section category.

Proposition~\ref{proposition:internal-exact-trace-interchange} gives
the same initial property for $P_1^{\fib}K_{\add}^{\mot,\lace}$.
The projection adjunctions are enriched and $\mathcal D_S$-linear by
Definition~\ref{definition:laced-sod} and the verification for the arrow
decomposition in Lemma~\ref{lemma:arrow-laced-sod}.
\end{proof}

\begin{theorem}\label{theorem:intrinsic-motivic-DM}
For motivic bimodules with dualizable coefficients, impose additivity
for laced semi-orthogonal decompositions with enriched $\mathcal D_S$-linear
projection adjunctions. The comparison to pointwise laced $K$-theory
followed by the pointwise laced Dennis trace induces a natural equivalence
\[
P_1^{\fib}K_{\add}^{\mot,\lace}(\mC,M)
\xrightarrow{\simeq}H(\mC,M)
\]
compatible with both coherent assembly maps. The $\PP^1$-assembly
localization of this equivalence identifies the first motivic derivative
with the telescope
\[
\partial_1^{\mot}K_{\add}^{\mot,\lace}(\mC,M)
\xrightarrow{\simeq}
\operatorname*{colim}_{n\geq0}
\Omega_{\PP^1}^{n}H(\mC,\Sigma_{\PP^1}^{n}M)
\]
whose transitions are obtained by desuspending the adjoints of the
$\PP^1$-assembly maps on $H$.
Both equivalences restrict to equivalences in the bimodule variable
over each $\mC$.
\end{theorem}

\begin{proof}
Use the coefficients and projection adjunctions of
Definitions~\ref{definition:motivic-bimodule} and~\ref{definition:laced-sod}.
Over $U$, the map from the suspended laced core sends $(X,\alpha)$
to the image of $\alpha:\tu_U\to M_U(X,X)$ under the inclusion of
simplicial degree zero into the realization of the ordinary Hochschild
bar. The ordinary laced Dennis trace extends this map along the
object-class map to ordinary laced $K$-theory. Naturality in the ordinary
laced inputs applies in particular to tensoring with sections of either
sphere and their iterates. The
\hyperref[passage:pointwise-laced-assembly]{assembly construction for the pointwise laced comparison}
therefore gives a map of sections with both assembly maps. Reduction and motivic localization give the map from the
reduced core in Lemma~\ref{lemma:dualizable-motivic-derivative}.

The target, computed by the
\hyperref[passage:pointwise-laced-exactification]{exactification of the pointwise theory},
is reduced and fiberwise exact by that lemma, so the trace factors through $P_1^{\fib}K_{\add}^{\mot,\lace}$ by the first
localization of Lemma~\ref{lemma:two-sphere-localization}. This
factorization is a map between the two initial objects under the
reduced laced core and hence is an equivalence. Applying the second
localization gives the assembly-telescope assertion. Restriction
over $\mC$ commutes with both localizations by
Proposition~\ref{proposition:global-assembly}.

The universal properties are taken in the enlarged target of
Corollary~\ref{corollary:intrinsic-laced-additive-universality}. The
sectionwise Hochschild functor and its telescope are formed in the
original universe, so the two equivalences identify the approximations
with functors valued in the image of the original target.
\end{proof}

\begin{remark}\label{remark:pointwise-thh-sphere-retract}
At $(\mathcal D_S,\Mor_{\mathcal D_S})$, the motivic localization of
$U\mapsto\operatorname{THH}(\mathcal D_S(U))$ contains $\tu_S$ as a retract.
Tensoring finite spectra with $\tu_U$ gives exact functors
$\Sp^\omega\to\mathcal D_S(U)$ compatible with pullback. Applying
$\operatorname{THH}$ gives a map from the constant sphere presheaf
$\operatorname{THH}(\Sp^\omega)\simeq\bS$ to
$U\mapsto\operatorname{THH}(\mathcal D_S(U))$.
Motivic localization sends the constant sphere presheaf to $\tu_S$.
For $R=N=\tu_S$, the composite with
\eqref{equation:pointwise-ring-comparison} is the identity since
the degree-zero class of $\tu_S$ maps to
$\operatorname{tr}(\id_{\tu_S})=\id_{\tu_S}$.
By the assembly compatibility following \eqref{equation:pointwise-ring-comparison},
the comparison map to $\tu_S$ factors through the $\PP^1$-assembly
telescope. Composing the section with the map to the telescope exhibits
$\tu_S$ as a retract of the target of Theorem~\ref{theorem:intrinsic-motivic-DM}.
\end{remark}

\subsection*{The multiplicative trace on \texorpdfstring{$\mathcal D_S$}{DS}-linear categories}
The telescope of the pointwise Hochschild functor can be formed
using the $\mathcal D_S$-linear category alone. For $A\in\SH(S)$
dualizable, put
\[
F(\mC,A):=\motiviclocalization{U\mapsto
\operatorname{THH}(\mC(U);M_{A,U})}
\]
where the ordinary bimodule is
\[
M_{A,U}(X,Y):=
\operatorname{map}_{\mC(U)}(A|_U^\vee\otimes X,Y)
\]
Duality and contravariant exactness of the mapping spectrum, followed
by exactness of Hochschild homology in its coefficients and motivic
localization, make $F$ reduced and exact in $A$. In a right-split Verdier
sequence, the projection adjunction identifies the mixed mapping
coefficient with a mapping spectrum out of zero. The inclusions
identify the restricted coefficients, so additivity follows from
\cite[Corollary~4.41]{hns}. The ordinary cyclic bar gives finitarity,
and evaluation of parametrized linear functors gives the Nisnevich
enrichment. Both constructions commute with the tensor action.

For $B=S^1,\PP^1$, a section of the pointed sphere over $U$ stabilizes
to $b:\tu_U\to B|_U$. The associated map of ordinary bimodules
$M_{A,U}\to M_{B\otimes A,U}$ takes a map $f:A|_U^\vee\otimes X\to Y$
to the composite
\[
A|_U^\vee\otimes B|_U^\vee\otimes X
\xrightarrow{\id\otimes b^\vee\otimes\id}
A|_U^\vee\otimes X\xrightarrow{f}Y
\]
Thus the pairing of the sphere with the ordinary bimodule induces
the assembly $B\otimes F(\mC,A)\to F(\mC,B\otimes A)$.
These pairings respect restriction, iteration and permutations by
duality and the coherent tensor product, as in
Definition~\ref{definition:assembly-maps}. The localization of
Lemma~\ref{lemma:two-sphere-localization} applies with the variable
$A$ in place of the bimodule, since tensoring by either sphere is an
exact autoequivalence of $\mathcal D_S(S)$.

\subsection*{A symmetric model for the assembly telescope}
Let $J$ range over finite sets and injections, and put
$T_J=(\PP^1)^{\otimes J}$. The stages of the symmetric model are
\[
F_J(\mC,A):=T_J^{-1}\otimes F(\mC,T_J\otimes A)
\]
For an injection $J\hookrightarrow K$ with complement $L$,
use assembly for $T_L$ followed by the identification
$T_L\otimes T_J\simeq T_K$ and its inverse dual on the desuspension
factors. The decomposition of the complement of a composite
injection gives its composition comparison. Iterated decompositions
and the permutation coherence of assembly give the higher coherences.

Write $G=\operatorname*{colim}_J F_J$ in the category with assembly
maps. To see that $G$ has invertible $\PP^1$-assembly, fix a two-element
set $I$. Adding $I$ at the front gives a diagram $F_{I\amalg J}$ whose
colimit is the twofold transport of $G$. The inclusions
$J\hookrightarrow I\amalg J$ induce twofold assembly, and the colimit
cocone gives a map back to $G$. The composite on $G$ is the identity by
naturality of the cocone. The other composite compares the two
orders of adjoining two fixed two-element sets. Their difference
is the even block permutation of four factors, homotopic to the
identity as in Lemma~\ref{lemma:two-sphere-localization}. The path
and its inverse dual act only on the fixed added blocks, so the
homotopy is natural in $J$. Thus twofold assembly is invertible,
and the same lemma's argument makes onefold assembly invertible.

For a section with invertible assembly, precomposition with any
stage transition is an equivalence on mapping spaces. This follows
for two factors from the proof of Lemma~\ref{lemma:two-sphere-localization}
and for one factor by comparing two consecutive such composites.
In particular, the maps from the empty stage give a comparison
with the constant diagram of mapping spaces out of $F_\varnothing$.
The injection category has an initial object, so taking the limit
of the mapping spaces identifies the colimit with the sequential
assembly localization under $F=F_\varnothing$.

\subsection*{Multiplicativity and the unit}
Tensor products of linear categories induce external products of
ordinary bimodules by tensoring maps
$A_i|_U^\vee\otimes X_i\to Y_i$ and collecting the dual factors.
The ordinary bar products followed by the diagonal for realization give
\[
\bigotimes_i F(\mC_i,A_i)
\longrightarrow F\Bigl(\bigotimes_i\mC_i,\bigotimes_i A_i\Bigr)
\]
Naturality for the coefficient maps defining assembly gives coherent
stage products
\[
\bigotimes_i F_{J_i}(\mC_i,A_i)
\longrightarrow F_{\amalg_i J_i}
\Bigl(\bigotimes_i\mC_i,\bigotimes_i A_i\Bigr)
\]
compatible with injections and permutations. Tensor product preserves
colimits separately. Taking colimits therefore makes $G(-,\tu_S)$
lax symmetric monoidal, with unit represented by the sphere identity
at the empty stage. The map from the empty stage is lax symmetric
monoidal, and composing with the multiplicative pointwise Dennis
trace gives the trace on the category of
Section~\ref{sectionAdditivemotivicinvariants}.

On an input with an enriched mapping bimodule the tensor adjunction gives
\[
M_{A,U}(X,Y)\simeq
\operatorname{map}_{\SH(U)}
(\tu_U,A|_U\otimes\Mor_{\mC(U)}(X,Y))
\]
This identification respects restriction and assembly. For
$A=\tu_S$ it identifies $G(\mC,\tu_S)$ with the telescope in
Theorem~\ref{theorem:intrinsic-motivic-DM} at the mapping bimodule.
It respects the products for enriched tensor pairings, in particular
on $\mathcal P_R$. The stagewise pairings with Nisnevich mapping
sheaves also respect the assembly transitions by linearity of the
parametrized functors. Since tensoring with their suspension spectra
preserves colimits, the pairings and their coherences pass to $G$.
Finitarity and additivity pass to $G$ by commutation of colimits
with filtered colimits and finite direct sums, respectively.
Thus $G(-,\tu_S)$ is an additive motivic invariant in the sense of
Definition~\ref{definition:motivic-invariant}, and by
Theorem~\ref{theoremuniv} the trace corresponds to its unit at
$\mathcal D_S$.

\begin{corollary}\label{proposition:application-linearization}
For an associative motivic ring spectrum $R$, the derivative at
$(\mathcal P_R,\Mor_{\mathcal P_R})$ is the $\PP^1$-assembly telescope
of motivically localized sectionwise topological Hochschild homology,
with the sphere shifts on the mapping bimodule. This equivalence is
natural under extension of scalars and induces an equivalence on
fibers for each map $R\to R'$.
\end{corollary}

\begin{proof}
The module categories have the enrichments and descent of
Remark~\ref{remark:mapping-bimodule-descent}. Extension of scalars
is exact and $\mathcal D_S$-linear. It takes free modules on dualizable
spectra to free modules on the same spectra, preserves retracts
and commutes with restriction. For a map $R\to R'$ the coefficient map over $U$ is
\[
\Mor_{R|_U}(X,Y)
\longrightarrow
\Mor_{R'|_U}
\bigl(X\otimes_{R|_U}R'|_U,\,
      Y\otimes_{R|_U}R'|_U\bigr),
\]
where the mapping objects are formed in the respective categories
of right modules. This map is induced by the unit of the enriched
extension--restriction adjunction and respects precomposition and
postcomposition by enriched functoriality. Pullback commutes with
relative tensor products and their unit maps, so the coefficient
maps commute with the lax restriction comparisons of
Definition~\ref{definition:motivic-bimodule}. Apply
Theorem~\ref{theorem:intrinsic-motivic-DM} and take fibers in
$\SH(S)$.
\end{proof}

\begin{corollary}\label{corollary:trace-fiber-linearization}
The fiber of the reduced laced trace to the telescope of
Theorem~\ref{theorem:intrinsic-motivic-DM} has zero first motivic
derivative. The fiber is taken in the stable category of functors
with coherent $S^1$- and $\PP^1$-assembly maps.
\end{corollary}

\begin{proof}
Reduction is exact because it is the cofiber of a map between exact
evaluations. The two telescopes use exact operations and pointwise
colimits, so $\partial_1^{\mot}$ is exact. The target is reduced,
fiberwise exact, and has invertible $\PP^1$-assembly. Applying
$\partial_1^{\mot}$ to the trace gives the equivalence of
Theorem~\ref{theorem:intrinsic-motivic-DM}.
\end{proof}

\section{Comparison with the enriched Hochschild coend}
\label{section:ring-cyclic-comparison}

We relate motivic Hochschild homology to Hochschild homology enriched
in motivic spectra. The comparison is useful for computations and
plays a central role in the motivic Whitehead splitting
(Theorem~\ref{theorem:Whiteheadsplitting}).

We first describe motivic Hochschild homology by a bar construction using
ordinary mapping spectra (Proposition~\ref{proposition:ordinary-cyclic-bar}).
Comparing it with the bar formed from motivic mapping objects gives a
natural map to the enriched Hochschild coend over a field
(Proposition~\ref{cycbar}). For motivic ring spectra the enriched coend
can be computed by a relative tensor product, which also facilitates
comparison with topological Hochschild homology under complex Betti
realization.

The two coend constructions agree on thick subcategories generated by a
single invertible motivic spectrum over an algebraically closed field
after inverting the exponential characteristic
(Corollary~\ref{corollary:invertible-generator-coefficients}), but differ
in general. We study this difference and describe the fiber of the trace
to the motivic sphere. The bar constructions apply to both the
dualizable and compact coefficient settings of Section~\ref{sectionMotivicHochschildHomologyandthemotivicDundasMcCarthytheorem}.

\subsection*{Nisnevich localization over a field}
\begin{lemma}\label{lemma:field-nisnevich-evaluation}
Let $S=\operatorname{Spec}(k)$ for a field $k$. For any lax section
$E$ of $U\mapsto\SH(U)$, write $E(k)$ for its value at $S$.
The Nisnevich localization unit induces an equivalence
\[
E(k)\xrightarrow{\sim}(L_{\mathrm{Nis}}^{\SH}E)(k)
\]
\end{lemma}

\begin{proof}
By Lemma~\ref{lemma:indexed-nisnevich-localization}, evaluation at $k$
before localization is exact and preserves colimits. It suffices to
check the localization generators of that lemma.

Recall that a distinguished Nisnevich square
\cite[\S3, Definition~1.3]{MorelVoevodskyA1} is a pullback square
\begin{equation}\label{eq:field-nisnevich-square}
\begin{CD}
W @>>> V\\
@VVV @VV{p}V\\
U' @>{j}>> U
\end{CD}
\end{equation}
in which $j$ is an open immersion, $p$ is \'etale, and $p$ restricts
to an isomorphism over the reduced closed complement of $U'$ in $U$.
For a compact spectrum $K\in\SH(U)^\omega$, write $K_T$ for its
pullback along $T\to U$ for $T=U',V,W$. The localization imposing
Nisnevich descent in Lemma~\ref{lemma:indexed-nisnevich-localization}
inverts the map $F_{U'}K_{U'}\amalg_{F_WK_W}F_VK_V\to F_UK$
associated with \eqref{eq:field-nisnevich-square}. Here $F_T$ is left
adjoint to evaluation at $T$ on lax sections. For
$A\in\SH(T)$, the formula for this adjoint in that lemma gives
$(F_T A)(k)\simeq\coprod_{t\in T(k)}t^*A$, where
$T(k)=\operatorname{Hom}_k(\operatorname{Spec}(k),T)$. Thus the
map evaluated at $k$ is
\begin{equation}\label{eq:field-evaluated-nisnevich-map}
\left(\coprod_{u'\in U'(k)}u'^*K_{U'}\right)
\amalg_{\displaystyle\coprod_{w\in W(k)}w^*K_W}
\left(\coprod_{v\in V(k)}v^*K_V\right)
\longrightarrow
\coprod_{x\in U(k)}x^*K
\end{equation}
By functoriality of pullback, the map of coproducts decomposes over
$x\in U(k)$, with every summand above $x$ canonically identified with
$x^*K$. If $x$ factors through $U'$, it has a unique lift to $U'$ and
the lifts to $W$ correspond bijectively to those to $V$. The pushout
of the terms above $x$ is therefore $x^*K$. Otherwise $x$ factors through
the reduced closed complement (since $k$ is a field), so it has a unique
lift to $V$ and none to $U'$ or $W$. Again the pushout above $x$ is
$x^*K$. Thus \eqref{eq:field-evaluated-nisnevich-map} is an equivalence.

The localization also inverts the empty-cover maps
$0\to F_{\varnothing}A$. At $k$ they become $0\to0$ because
$\varnothing(k)$ is empty. Exactness of $E\mapsto E(k)$ gives the
same conclusion for every suspension or desuspension of the square
maps and empty-cover maps. By the universal property of localization,
taking $E(k)$ therefore factors through the Nisnevich reflector.
Thus the localization unit induces an equivalence
$E(k)\simeq (L_{\mathrm{Nis}}^{\SH}E)(k)$ for every lax section $E$.
\end{proof}

Apply the lemma and Proposition~\ref{proposition:lax-relative-kan} to the twisted-arrow
diagram $D_M$ of the \hyperref[passage:twisted-arrow-coefficients]{indexed coefficient construction}. Its fiberwise
formula computes $(q_!D_M)(k)$, and the preceding calculation identifies
this value with $\MHH(\mC,M)$. Thus
\begin{equation}\label{equation:field-twisted-arrow-colimit}
\MHH(\mC,M)\simeq
\operatorname*{colim}_{(X\to Y)\in\operatorname{TwAr}(\mC(k))}M_k(Y,X)
\end{equation}

\subsection*{The bar description of motivic Hochschild homology}
\label{notation:spectrum-action}Recall that for a presentable stable
$\infty$-category $\mD$, $T\odot Z$ denotes the action of a spectrum
$T\in\Sp$ on $Z\in\mD$. Given a motivic bimodule $(\mC,M)$ and $X,Y\in\mC(S)$,
adjunction for this action in $\SH(S)$ gives
\[
\operatorname{map}_{\mC(S)}(X,Y)
\simeq\operatorname{map}_{\SH(S)}
(\tu_S,\Mor_{\mC(S)}(X,Y))
\]
and the natural counit maps
\[
\operatorname{map}_{\mC(S)}(X,Y)\odot\tu_S
\longrightarrow\Mor_{\mC(S)}(X,Y)
\]

\begin{lemma}\label{lemma:fixed-base-ordinary-cyclic-bar}
Let $\mA$ be a small stable $\infty$-category, $\mD$ a presentable stable
$\infty$-category, and $M:\mA^{\op}\times\mA\to\mD$ exact in each variable.
The ordinary twisted-arrow coend of $M$ is the geometric realization in $\mD$
of a simplicial object whose degree $n$ term is
\[
\operatorname*{colim}_{(X_0,\ldots,X_n)\in(\mA^\simeq)^{n+1}}
\operatorname{map}_{\mA}(X_0,X_1)\odot\cdots\odot
\operatorname{map}_{\mA}(X_{n-1},X_n)\odot M(X_n,X_0)
\]
The colimits are formed in $\mD$. In degree zero there are no mapping-spectrum
factors, so the term is $\operatorname*{colim}_{X\in\mA^\simeq}M(X,X)$.
The face maps use composition and the left and right bimodule actions
on $M$; the degeneracies use identity morphisms.
\end{lemma}

\begin{proof}
The ordinary mapping-space bar computes the twisted-arrow coend by
simplicial replacement and edgewise subdivision, as in
Proposition~\ref{cycbar-realization}. Its mapping factors act through
$\Sigma^\infty_+\operatorname{Map}_{\mA}(X,Y)$. The displayed bar uses
the canonical spectral enrichment of $\mA$. In degree $n$, the
comparison applies the counit $\Sigma^\infty_+\Omega^\infty P\to P$
with $P=\operatorname{map}_{\mA}(X_i,X_{i+1})$ for $0\le i<n$,
and the identity to $M(X_n,X_0)$.
The counit respects composition and units by the lax monoidal
structure of $\Omega^\infty$, and the ordinary bimodule actions are
the restrictions of the spectral actions along the counit. Thus the
map respects faces and degeneracies. It is natural for exact functors
of indexing categories and compatible coefficient maps, including
change of target by a colimit-preserving exact functor, which commutes
with the external action of spectra.

The twisted-arrow coend and the realization of the displayed bar both
preserve colimits in $M$: the former is a colimit, and the latter is
built from the colimit-preserving spectral action and geometric
realization. Since $\mD$ is stable, these colimits preserve
exactness in each bimodule variable. It therefore suffices to check
the comparison on generators of the category of exact bimodules.

An exact bimodule on $\mA$ is an exact functor on the stable
tensor product $\mA^\op\otimes\mA$. The spectral Yoneda
embedding of this tensor product generates its category of
$\mD$-valued exact functors under colimits: the generators, tensored
with $Z\in\mD$, are
\[
(X,Y)\longmapsto
\operatorname{map}_{\mA}(X,A)\odot
\operatorname{map}_{\mA}(B,Y)\odot Z
\]
for $A,B\in\mA$. Here exactness is built into the stable tensor
product; see
\cite[\S4.8.1]{lurie.higheralgebra}.

For the ordinary coend calculation, let
$H:\mA^\op\to\mD$ be exact. Consider the coend
\[
\int^{X\in\mA}\operatorname{map}_{\mA}(B,X)\odot H(X)
\]
By the coend universal property and the tensor--mapping adjunction, maps
from this coend to $Z'\in\mD$ are natural transformations from
$\operatorname{map}_{\mA}(B,-)$ to
$\operatorname{map}_{\mD}(H(-),Z')$. Since $\mA$ is stable and both functors are exact,
composition with $\Omega^\infty$ preserves their space of natural
transformations by \cite[Corollary~1.4.2.23]{lurie.higheralgebra}.
The source becomes $\Map_{\mA}(B,-)$, so evaluation at $\id_B$
identifies this space with $\Map_{\mD}(H(B),Z')$ by Yoneda. Thus the ordinary coend
evaluates to $H(B)$ by the action on $H$. Taking
$H(X)=\operatorname{map}_{\mA}(X,A)\odot Z$ computes the ordinary
coend on the generator as $\operatorname{map}_{\mA}(B,A)\odot Z$.

The two coefficient factors in the bar are
\[
\operatorname{map}_{\mA}(X_n,A)
\qquad\text{and}\qquad
\operatorname{map}_{\mA}(B,X_0)
\]
Compose the mapping-spectrum factors along
$B\to X_0\to\cdots\to X_n\to A$ and tensor the resulting map with
$Z$. This gives the augmentation to
$\operatorname{map}_{\mA}(B,A)\odot Z$.
The augmented two-sided spectral bar is a resolution of the
composition pairing: applying spectral co-Yoneda to its successive
representable factors identifies its realization with the target of
this augmentation; the relative-tensor-product bar construction is
\cite[Construction~4.4.2.7 and Theorem~4.4.2.8]{lurie.higheralgebra}.
On realization, the ordinary and spectral augmentations are equivalences
to this common target by the two calculations above. The counit
comparison commutes with them because it respects composition and the
bimodule actions. Hence the comparison is an equivalence on the
generators and, by colimit preservation, on every exact bimodule.
\end{proof}

\begin{proposition}\label{proposition:ordinary-cyclic-bar}
Let $S$ be a qcqs base scheme and $(\mC,M)$ a motivic bimodule over $S$.
For each $U\in\Sm_S$, form the ordinary bar of
Lemma~\ref{lemma:fixed-base-ordinary-cyclic-bar} for $\mA=\mC(U)$,
$\mD=\SH(U)$, and coefficient bimodule $M_U$. These bars form a
simplicial lax section. Its realization, followed by Nisnevich
localization and evaluation at $S$, gives $\MHH(\mC,M)$.
If $S=\operatorname{Spec}(k)$ for a field $k$, this is the
realization of the ordinary bar at $k$.
\end{proposition}
\begin{proof}
By Proposition~\ref{proposition:lax-relative-kan} the value $(q_!D_M)(U)$
is the ordinary twisted-arrow coend of $M_U$, which is the realization
of the bar by Lemma~\ref{lemma:fixed-base-ordinary-cyclic-bar}.
For $g:V\to U$, pullback preserves colimits and spectral tensors.
Restriction sends tuples over $U$ to tuples over $V$ and induces maps
on ordinary mapping spectra and on the coefficients
$g^*M_U\to M_V(g^*-,g^*-)$. Naturality of the bar equivalence identifies
these simplicial maps with those of the ordinary coends, with coherences
as in Definition~\ref{definition:motivic-bimodule}.
Realization of lax sections is computed scheme-wise by
Lemma~\ref{lemma:indexed-nisnevich-localization}, so the realized
section is $q_!D_M$. The definition of $\MHH$ gives the
assertion. Over a field, \eqref{equation:field-twisted-arrow-colimit}
identifies the localized value at $k$ with the ordinary coend there.
\end{proof}

\subsection*{Twisted-arrow colimits and enriched coends}
We compare the ordinary bar with the bar formed from the
$\SH(S)$-valued mapping objects of $\mC(S)$.

\begin{proposition}\label{cycbar}
Let $S$ be a qcqs scheme.
For a motivic bimodule $(\mC,M)$, the $\SH(S)$-enriched coend
\[
\int_{\SH(S)}^{X\in\mC(S)}M_S(X,X)
\]
is the geometric realization of the simplicial object in $\SH(S)$
whose degree $n$ term is
\[
\operatorname*{colim}_{(X_0,\ldots,X_n)\in(\mC(S)^\simeq)^{n+1}}
\Mor_{\mC(S)}(X_0,X_1)\otimes\cdots\otimes
\Mor_{\mC(S)}(X_{n-1},X_n)\otimes M_S(X_n,X_0)
\]
The colimits and tensor products are formed in $\SH(S)$.
For $M=\Mor_{\mC}$, this simplicial object admits a cyclic
structure, and its realization carries a natural $S^1$-action.
If $S=\operatorname{Spec}(k)$ for a field $k$,
there is a natural map in $\SH(S)$
\[
\lambda_{\mC,M}:\MHH(\mC,M)
\longrightarrow\int_{\SH(S)}^{X\in\mC(S)}M_S(X,X)
\]
induced on these bar presentations by the counit maps from spectral to
motivic mapping objects.
\end{proposition}

\begin{proof}
Apply the two-sided bar for relative tensor products of profunctors
\cite[Corollary~4.111]{heine2024bienrichedinftycategories}
to the tensor product of the mapping profunctor with $M_S$ over the
enveloping enriched category of $\mC(S)$. Enriched co-Yoneda in the two
variables identifies this tensor product with the enriched coend.
Pairing the end factors of the bar of representable bimodules with $M_S$
by enriched co-Yoneda leaves precisely the displayed mapping factors
and coefficient.
For the enriched mapping bimodule, the symmetry of the tensor product
defines the cyclic operators by cyclic permutation of the motivic mapping objects,
while composition and units define the faces and degeneracies.

When $S=\operatorname{Spec}(k)$ for a field $k$,
Proposition~\ref{proposition:ordinary-cyclic-bar} identifies $\MHH(\mC,M)$
with the realization of the bar using mapping spectra.
In each simplicial degree, apply the counit
$\operatorname{map}_{\mC(k)}(X_i,X_{i+1})\odot\tu_k
\to\Mor_{\mC(k)}(X_i,X_{i+1})$ to each mapping-spectrum factor
and the identity to $M_k(X_n,X_0)$. The counits commute with the inner faces by compatibility with
composition and with the two outer faces by compatibility with the
bimodule actions. They commute with the degeneracies because they
preserve units.
Realization gives $\lambda_{\mC,M}$.
\end{proof}

\begin{remark}
With coefficients in the enriched mapping bimodule, the simplicial
object in Proposition~\ref{proposition:ordinary-cyclic-bar} has
mapping-spectrum factors and a motivic mapping-object factor.
Cyclic rotation must interchange these roles, so permutation of the
factors does not directly define a cyclic structure.  In
Proposition~\ref{cycbar}, all the factors are motivic mapping objects,
and their cyclic permutation gives the $S^1$-action on realization.
\end{remark}

\subsection*{Spectral global sections}
For a motivic category $\mC$, spectral global sections of $\MHH(\mC)$
are related to the ordinary Hochschild homology of $\mC(S)$.
This does not identify $\MHH(\mC)$ with the motivically localized
sectionwise Hochschild homology in Theorem~\ref{theorem:intrinsic-motivic-DM}.
The elliptic curve calculation following
Proposition~\ref{corollary:whitehead-elliptic-isogeny-classes} shows
that a comparison from the latter theory to $\MHH(\mC)$ cannot in
general preserve all identity classes.

\begin{proposition}\label{proposition:global-sections-ordinary-thh}
Let $S$ be a qcqs base scheme and $\mC$ a stable motivic $\infty$-category
over $S$ whose enriched mapping objects form a motivic bimodule.
Write $\operatorname{THH}$
for topological Hochschild homology. There is a natural map of ordinary spectra
\[
\operatorname{THH}\bigl(\mC(S)\bigr)
\longrightarrow
\operatorname{map}_{\SH(S)}\bigl(\tu_S,\MHH(\mC)\bigr)
\]
For $X\in\mC(S)$, this map sends the class in
$\pi_0\operatorname{THH}(\mC(S))$ represented by the identity of
$X$ to the class in $\pi_{0,0}\MHH(\mC)$ represented by
$\id_X:\tu_S\to\Mor_{\mC(S)}(X,X)$ in the localized bar. If $S$ is the spectrum
of a field, the comparison is an equivalence.
\end{proposition}

\begin{proof}
Let $D_{\Mor}$ be the indexed coefficient diagram of the mapping
bimodule. In the proof of Proposition~\ref{proposition:ordinary-cyclic-bar},
$(q_!D_{\Mor})(S)$ is the realization of the ordinary bar before
Nisnevich localization. Spectral global sections
$\operatorname{map}_{\SH(S)}(\tu_S,-)$ are exact and preserve filtered
colimits by compactness of $\tu_S$, hence preserve all colimits
since arbitrary coproducts are filtered colimits of finite coproducts.

For $T\in\Sp$ and $E\in\SH(S)$, the comparison
\[
T\wedge\operatorname{map}_{\SH(S)}(\tu_S,E)
\longrightarrow\operatorname{map}_{\SH(S)}(\tu_S,T\odot E)
\]
is adjoint to the counit tensored with $T$. Since it is an
equivalence at the sphere and both sides preserve colimits in $T$,
it is an equivalence for all spectra $T$. Enriched adjunction identifies
the image of the mapping-object coefficient with the ordinary mapping spectrum:
\[
\operatorname{map}_{\SH(S)}(\tu_S,\Mor_{\mC(S)}(X,Y))
\simeq\operatorname{map}_{\mC(S)}(X,Y)
\]
Since enriched adjunction respects composition and identities, the
induced simplicial spectrum is the ordinary cyclic bar of $\mC(S)$.
Realization identifies $\operatorname{THH}(\mC(S))$ with the spectral
global sections of $(q_!D_{\Mor})(S)$. In degree zero, adjunction
takes the identity of $X$ to $\tu_S\to\Mor_{\mC(S)}(X,X)$.
Applying spectral global sections to the Nisnevich localization unit
gives the claimed map and carries this representative to the localized
bar. The unit at $S$ is an equivalence for a field by
Lemma~\ref{lemma:field-nisnevich-evaluation}.
\end{proof}

\subsection*{Comparison for dualizable coefficients}
We use the enriched bimodules of Section~\ref{sectionMotivicHochschildHomologyandthemotivicDundasMcCarthytheorem}.

\begin{proposition}\label{proposition:cartesian-coend-comparison}
Suppose that, for a motivic bimodule $(\mC,M)$, the relative enriched
coends
\[
\int_{\SH(U)}^{X\in\mC(U)}M_U(X,X)
\]
are coherently identified with the pullbacks $u^*E$ of an object
$E\in\SH(S)$ for $u:U\to S$ in $\Sm_S$, compatibly with the pullback
comparisons of the coends. Then there are natural maps
\[
\MHH(\mC,M)\longrightarrow E
\]
and
\[
\motiviclocalization{U\mapsto\operatorname{THH}
  (\mC(U);\operatorname{map}_{\SH(U)}(\tu_U,M_U))}
\longrightarrow E
\]
Here the mapping spectrum in the coefficient notation is formed at
each pair of objects of $\mC(U)$. For the enriched mapping bimodule,
both maps preserve the degree-zero identity classes.
\end{proposition}

\begin{proof}
For the first map, over each $U$ apply the mapping-object counits in
the proof of Proposition~\ref{cycbar} to the ordinary bar of
Proposition~\ref{proposition:ordinary-cyclic-bar}. Its closing
coefficient is already in $\SH(U)$. The counits respect composition,
units, bimodule actions, and restriction. They give a map from
$q_!D_M$ to the section $U\mapsto u^*E$. This section satisfies
Nisnevich descent: after testing against spectra over $U$,
pullback--direct-image adjunction reduces descent to descent for
mapping spaces in $\SH$. Remark~\ref{remark:internal-colimit} gives
the factorization through Nisnevich localization, and evaluation at $S$
gives the first map.

For the second map, tensor the ordinary Hochschild bar with coefficients
in mapping spectra out of $\tu_U$ with $\tu_U$. It maps to the same
enriched bar by applying in addition the counit on the closing
coefficient. For the mapping bimodule this ordinary bar is cyclic.
Adjunction for smooth pullback gives a presheaf map into
\[
U\longmapsto
\operatorname{map}_{\SH(S)}(\Sigma^\infty_{\PP^1}U_+,E)
\]
This is the value of the right adjoint of motivic localization at $E$,
giving the second map. Both bar maps send the representative of an
identity to the enriched identity by the counit identities. In
conjunction with the pointwise Dennis trace of
Section~\ref{section:AdditivemotivicKtheory}, the second map therefore
describes the image of each global object class.
\end{proof}

\subsection*{The relative ring bar}
\begin{proposition}\label{proposition:dualizable-relative-ring-bar}
Let $\mE$ be an associative algebra in $\SH(S)$ and $N$ an
$(\mE,\mE)$-bimodule. The coefficients
\[
(F_N)_U(X,Y)=
\underline{\operatorname{Hom}}_{u^*\mE}
(X,Y\otimes_{u^*\mE}u^*N)
\]
for $u:U\to S$ in $\Sm_S$ and $X,Y\in\mathcal P_{\mE}(U)$,
form a motivic bimodule on $\mathcal P_{\mE}$. The mapping object
is formed in the presentable module category; its second argument
need not belong to $\mathcal P_{\mE}(U)$.
For every $U$ there is an equivalence
\[
\int_{\SH(U)}^{X\in\mathcal P_{\mE}(U)}(F_N)_U(X,X)
\simeq u^*(N\otimes_{\mE\otimes\mE^{\op}}\mE)
\]
compatible with pullback, natural in $N$ and under extension of
scalars. For $N=\mE$ it identifies the enriched cyclic bar on
$\mathcal P_{\mE}(U)$, on realization, with the cyclic bar of $u^*\mE$
via inclusion of the free rank-one module.
\end{proposition}

\begin{proof}
The bimodule actions are precomposition and postcomposition, the
latter through the enriched functor $Y\mapsto Y\otimes_{u^*\mE}u^*N$.
Pullback preserves relative tensor products and induces the coherent
lax comparisons on mapping objects. Test Nisnevich descent for
$(F_N)_U(X,Y)$ by mapping out of $T\in\SH(U)$. The tensor--Hom
adjunction reduces this to descent for maps from
$T\otimes X$ to $Y\otimes_{u^*\mE}u^*N$ in the presentable module
categories. The underlying spectra, module actions, and their
coherences descend along symmetric monoidal pullback. This argument
does not require the target to be in the small category. Mapping
objects are exact in each variable, as is tensoring with the coefficient
bimodule. The same descent verification applies to compact modules.

For the calculation over $U$, suppress pullback notation for $\mE$
and $N$. For $X\in\mathcal P_{\mE}(U)$ and any right
$\mE$-module $Q$, evaluation induces
\begin{equation}\label{equation:dualizable-module-evaluation}
Q\otimes_\mE\underline{\operatorname{Hom}}_\mE(X,\mE)
\xrightarrow{\sim}\underline{\operatorname{Hom}}_\mE(X,Q)
\end{equation}
For $X=T\otimes\mE$ with $T$ dualizable over $U$, both sides identify
with $T^\vee\otimes Q$ by adjunction and duality, and the map is
the identity under these identifications.
Both sides carry finite colimits in $X$ to finite limits and preserve
retracts. The equivalence extends to the thick closure of the free
generators and then to $\mathcal P_{\mE}(U)$ by Nisnevich descent.
Indeed, for an \'etale map, pullback commutes with internal module Hom
by the smooth adjunction and projection formula (also for modules,
where the smooth left adjoint has its action via the projection
formula). It commutes with relative tensor products as well.
After pulling back a trivializing Nisnevich cover, the mapping-object
comparison for arbitrary base change is an equivalence by the free
generator computation and exactness and preservation of retracts.

Taking $Q=Y\otimes_\mE N$ in
\eqref{equation:dualizable-module-evaluation} gives
\[
\begin{aligned}
(F_N)_U(X,Y)
&\simeq (Y\otimes_\mE N)\otimes_\mE
  \underline{\operatorname{Hom}}_\mE(X,\mE)\\
&\simeq N\otimes_{\mE\otimes\mE^{\op}}
  \bigl(\underline{\operatorname{Hom}}_\mE(X,\mE)\otimes Y\bigr)
\end{aligned}
\]
The first balance pairs the right action on $Y$ with the left action
on $N$; the second pairs the right action on $N$ with the left action
on the mapping object. Realizing the two two-sided bars for these
commuting actions gives the second equivalence.
The two factors of $\mE\otimes\mE^{\op}$ act on $N$ on the right
through its right and left module actions, respectively.

Since $\underline{\operatorname{Hom}}_\mE(\mE,X)\simeq X$,
enriched co-Yoneda gives an equivalence of $(\mE,\mE)$-bimodules
\[
\int_{\SH(U)}^{X\in\mathcal P_{\mE}(U)}
\underline{\operatorname{Hom}}_\mE(X,\mE)\otimes X
\xrightarrow{\sim}\mE
\]
The left action is by postcomposition with left multiplication on
$\mE$, and the right action is that on $X$. Since the relative tensor
product preserves colimits, substituting this equivalence into the
coend of $(F_N)_U$ gives the result. On the full enriched subcategory
with the single object $\mE$, the same inner evaluation is the
multiplication equivalence $\mE\otimes_\mE\mE\simeq\mE$.
The two evaluations commute with inclusion, so this inclusion induces
an equivalence on coends with coefficients $F_N$.
The relative tensor product is computed by the two-sided bar, using the bimodule resolution
$[n]\mapsto\mE^{\otimes(n+2)}$ of $\mE$
\cite[Construction~4.4.2.7 and Theorem~4.4.2.8]{lurie.higheralgebra}.
Tensoring with $N$ gives $[n]\mapsto N\otimes\mE^{\otimes n}$: the
inner faces multiply adjacent factors, the outer faces use the two
actions on $N$, and the degeneracies insert the unit. When $N=\mE$
the inclusion of the free module respects cyclic operators, so the
equivalence respects the circle action.

The evaluations commute with pullback and parametrized coefficient
maps. Given $\mE\to\mE'$ and an $\mE$-bimodule map $N\to N'$ to the
restriction of an $\mE'$-bimodule, extension of scalars and the coefficient
map induce the comparison. On the bar of the free module this applies
$\mE\to\mE'$ and $N\to N'$ to the respective factors, proving naturality
in the algebra as well. For $N=\mE$ the identity of the free module
maps to the unit of $\mE$.
\end{proof}

The relative coends in Proposition~\ref{proposition:dualizable-relative-ring-bar}
are pulled back from $S$. Proposition~\ref{proposition:cartesian-coend-comparison}
therefore gives both
\[
\MHH(\mathcal P_{\mE},F_N)\longrightarrow N\otimes_{\mE\otimes\mE^{\op}}\mE
\]
and
\begin{equation}\label{equation:pointwise-ring-comparison}
\begin{gathered}
\motiviclocalization{U\mapsto\operatorname{THH}
  (\mathcal P_{\mE}(U);\operatorname{map}_{\SH(U)}(\tu_U,(F_N)_U))}\\
\longrightarrow N\otimes_{\mE\otimes\mE^{\op}}\mE 
\end{gathered}
\end{equation}

The map \eqref{equation:pointwise-ring-comparison} respects the
assembly maps for $N$: over $U$ both pairings tensor the coefficient
with a section of the sphere, and the coefficient counit commutes
with this action.
On the right the assembly maps are equivalences because the relative
tensor product is linear in $N$. Thus
\eqref{equation:pointwise-ring-comparison} also factors through the
$\PP^1$-assembly telescope of the pointwise Hochschild functor.
For $N=\mE$ and
$\mE=\Sigma^\infty_{\PP^1}M_+$, the enriched target in
\eqref{equation:pointwise-ring-comparison} is the suspension spectrum
of $B^{\mathrm{cyc}}M$ with a disjoint base point by
Lemma~\ref{lemma:cyclicbar}. This is the comparison used after the
pointwise Dennis trace in Lemma~\ref{lemma:trace-of-A-assembly}.

\begin{example}[Coefficients from an algebra endomorphism]\label{example:algebra-endomorphism-coefficients}
Let $\varphi:\mE\to\mE$ be an endomorphism of an associative motivic
ring spectrum over $S$. Use $\mE$ as a bimodule with left
multiplication and right action given by multiplication after
$\varphi$. For $u:U\to S$ and $Y\in\mathcal P_{\mE}(U)$, tensoring
$Y$ over $u^*\mE$ with the pullback of this bimodule gives $Y$ with
its right action restricted along $u^*\varphi$. Indeed, the left
action identifies the underlying relative tensor product with $Y$,
and the right action on the bimodule induces the restricted action.
The corresponding coefficient at $(X,Y)$ is the enriched mapping
object from $X$ to this right module, computed in the ambient module
category.
\end{example}

\subsection*{Base change and Betti realization}
\begin{lemma}\label{lemma:betti-enriched-hochschild}
For a morphism $f:T\to S$ of qcqs schemes and an associative ring
spectrum $R\in\SH(S)$, there is a natural circle-equivariant equivalence
\[
f^*\left(\int_{\SH(S)}^{P\in\mathcal P_R(S)}
\Mor_{\mathcal P_R(S)}(P,P)\right)
\simeq
\int_{\SH(T)}^{P\in\mathcal P_{f^*R}(T)}
\Mor_{\mathcal P_{f^*R}(T)}(P,P)
\]
Let $R$ be an associative motivic ring spectrum over $\mathbb C$.
There is a natural equivalence of spectra with circle action
\[
\operatorname{Re}_{\mathrm B}\left(
  \int_{\SH(\mathbb C)}^{P\in\mathcal P_R(\mathbb C)}
    \Mor_{\mathcal P_R(\mathbb C)}(P,P)\right)
\simeq \operatorname{THH}(\operatorname{Re}_{\mathrm B}R)
\]
If $R$ is commutative, the equivalence is one of commutative ring
spectra with circle action, with the commutative ring structure on
the enriched coend given by the tensor of $R$ with the circle in
$\operatorname{CAlg}(\SH(\mathbb C))$.
\end{lemma}

\begin{proof}
Proposition~\ref{proposition:dualizable-relative-ring-bar} for $N=R$
identifies the enriched coend with the cyclic ring bar via the
inclusion of the free module. This identification respects cyclic
operators and hence circle actions.
For $f:T\to S$, symmetric monoidality of $f^*$ identifies the pullback
of the cyclic ring bar degreewise with the cyclic bar of $f^*R$.
Pullback preserves its realization, proving the base-change formula.

Complex Betti realization is symmetric monoidal and preserves colimits
\cite[\S5]{LevineComparison}. It carries the cyclic bar of $R$ to the
cyclic bar of $\operatorname{Re}_{\mathrm B}R$ degreewise and commutes
with geometric realization. If $R$ is commutative, in degree $n$
the tensor of $n+1$ copies of $R$ is their coproduct in
$\operatorname{CAlg}(\SH(\mathbb C))$. The simplicial operators and
cyclic rotations are maps of commutative algebras. This is the
simplicial presentation of the tensor with the circle.
Betti realization carries this presentation to the corresponding
one for $\operatorname{Re}_{\mathrm B}R$, and geometric realizations
of commutative algebras are computed on the underlying spectra.
\end{proof}

\begin{example}[A summand for a split square-zero extension]
\label{example:hochschild-square-zero}
Let $S$ be a qcqs scheme, let $N\in\SH(S)$, and let
$R=\tu_S\oplus N$ be the split square-zero algebra. In the cyclic bar
of $R$, the tensor summands are graded by the number of $N$-factors.
The bar operators preserve this grading, with a face giving zero on
a summand whenever it multiplies two $N$-factors. The summand with
one $N$-factor in degree $n$ consists of $n+1$ copies of $N$, indexed
by its position from $0$ to $n$. The face $d_i$ for $i<n$ merges
positions $i$ and $i+1$. The last face sends position $n$ to $0$ and
fixes the other positions, and the degeneracies insert a unit. These are the operators
of $\Delta^1/\partial\Delta^1$, with position $0$ corresponding to
the basepoint. Realization therefore gives a summand
\[
(\Sigma^\infty_+ S^1)\odot N
\simeq N\oplus\Sigma_{S^1}N
\]
of the $\SH(S)$-enriched Hochschild coend for $\mathcal P_R$ by
Proposition~\ref{proposition:dualizable-relative-ring-bar}. The displayed splitting is
in $\SH(S)$, and the summand as a whole inherits the circle action
from the cyclic bar. Over $\mathbb C$, that lemma identifies its Betti
realization with the summand with one $\operatorname{Re}_{\mathrm B}N$-factor
in $\operatorname{THH}(\operatorname{Re}_{\mathrm B}R)$.
\end{example}

\begin{proposition}\label{proposition:betti-hochschild-retract}
For an associative motivic ring spectrum $R$ over a qcqs scheme $S$,
and an $(R,R)$-bimodule $N$, the coefficients $F_N$ of
Proposition~\ref{proposition:dualizable-relative-ring-bar} give a natural map
\[
\MHH(\mathcal P_R,F_N)\longrightarrow N\otimes_{R\otimes R^{\op}}R
\]
Take $N=R$ in the following assertions.
If $R$ is commutative, the composite with the augmentation to $R$
admits a section in $\SH(S)$. If $B$ is an associative ring spectrum
and $R=B\odot\tu_S$, the target of the comparison identifies with
$\operatorname{THH}(B)\odot\tu_S$ and the comparison admits a section in $\SH(S)$.
Let $R$ be an associative motivic ring spectrum over $\mathbb C$.
There are natural maps of spectra
\[
\begin{aligned}
\operatorname{Re}_{\mathrm B}\MHH(R)
&\longrightarrow\operatorname{THH}(\operatorname{Re}_{\mathrm B}R),\\
\operatorname{Re}_{\mathrm B}
\bigl(\partial_1^{\mot}K_{\add}^{\mot,\lace}\bigr)
   (\mathcal P_R,\Mor_{\mathcal P_R})
&\longrightarrow\operatorname{THH}(\operatorname{Re}_{\mathrm B}R)
\end{aligned}
\]
The second map uses the telescope of
Theorem~\ref{theorem:intrinsic-motivic-DM}.
If there is a map of algebras $c(\operatorname{Re}_{\mathrm B}R)\to R$
whose Betti realization is the identity, both maps have sections.
Here $c$ is the constant-spectrum functor of
Proposition~\ref{prop:pointwise-betti-retract}.
In particular, at $R=\tu_{\mathbb C}$ both sections are induced by
the identity of the free module on the tensor unit and exhibit the
ordinary sphere spectrum as a retract.
\end{proposition}

\begin{proof}
\textbf{Construction of comparison maps.}
The first map is the comparison of
Propositions~\ref{proposition:cartesian-coend-comparison} and
\ref{proposition:dualizable-relative-ring-bar} for $F_N$.
For $N=R=\tu_S$ it is the trace of Lemma~\ref{lemma:unit-trace-retraction}.

For commutative $R$, the degree-zero inclusion at the free right
module on the tensor unit gives $R\to\MHH(R)$, since the endomorphism
object of this module is $R$. Under the comparison this is the
degree-zero inclusion into the ring bar. Its augmentation is the
identity in degree zero, giving the first section.

For $R=B\odot\tu_S$, the adjunction unit maps $B$ to the ordinary
endomorphism algebra of the free right $R$-module on the tensor unit.
The resulting map of cyclic bars gives
$\operatorname{THH}(B)\to\operatorname{THH}(\mathcal P_R(S))$.
Compose with Proposition~\ref{proposition:global-sections-ordinary-thh}
and take the adjoint to obtain
$\operatorname{THH}(B)\odot\tu_S\to\MHH(R)$.
On the free module the composite with the comparison applies the
adjunction unit followed by the tensor--mapping counit on each bar
factor. The triangle identity identifies the composite with the
identity on the cyclic bar of $B\odot\tu_S$, whose realization is
$\operatorname{THH}(B)\odot\tu_S$ by symmetric monoidality and
preservation of colimits.

\smallskip
\noindent\textbf{Betti realization.} Over $\mathbb C$, Betti realization gives the first comparison.
For the second map,
\eqref{equation:pointwise-ring-comparison} with $N=R$ gives the map
to the same enriched coend. It extends over the assembly telescope
by coefficient linearity. Lemma~\ref{lemma:betti-enriched-hochschild}
identifies the Betti realization of the common target with
$\operatorname{THH}(\operatorname{Re}_{\mathrm B}R)$.

\smallskip
\noindent\textbf{Compatible sections.} For the sections, pull the algebra map $c(\operatorname{Re}_{\mathrm B}R)\to R$
back to each smooth $U$ over $\mathbb C$. The endomorphism object of
the free right module on $\tu_U$ is $R|_U$. Adjunction for tensoring
ordinary spectra with $\tu_U$ gives a map of ordinary endomorphism
algebras
\[
\operatorname{Re}_{\mathrm B}R
\longrightarrow
\operatorname{map}_{\mathcal P_R(U)}(R|_U,R|_U)
\]
Using this object and map in the ordinary Hochschild bar gives a
map from the constant presheaf with value
$\operatorname{THH}(\operatorname{Re}_{\mathrm B}R)$ to
$U\mapsto\operatorname{THH}(\mathcal P_R(U))$. These maps commute
with restriction because the algebra map and the free module are
pulled back from $\mathbb C$. Motivic localization followed by
Betti realization takes this constant presheaf to its value, by
the argument of Proposition~\ref{prop:pointwise-betti-retract}.
The map to the initial stage followed by the telescope unit gives
the section for the second comparison. At $U=\operatorname{Spec}\mathbb C$,
the ordinary bar maps to the spectral global sections of $\MHH(R)$
by Proposition~\ref{proposition:global-sections-ordinary-thh}.
Adjunction gives a map $c(\operatorname{THH}(\operatorname{Re}_{\mathrm B}R))
\to\MHH(R)$, whose realization gives the section for the first
comparison.

In both composites, the comparison to the enriched bar applies the
tensor--mapping counit to each ordinary mapping spectrum. Restricted
to the bar at the free module, this is the bar map of
$c(\operatorname{Re}_{\mathrm B}R)\to R$ by adjunction. The enriched
coend identifies the bar at that module with the relative ring bar
by enriched co-Yoneda. Hence after Betti realization both composites
are induced by the identity of $\operatorname{Re}_{\mathrm B}R$.
For the sphere the algebra lift is the identification
$c(\operatorname{Re}_{\mathrm B}\tu_{\mathbb C})\simeq\tu_{\mathbb C}$.
The ordinary Hochschild bar of the sphere is constant at the
sphere, and the map in degree zero is the identity of the free
module on the tensor unit.
\end{proof}

\subsection*{Compatibility of the Betti comparisons}
For an associative motivic ring spectrum $R$ over $\mathbb C$, the Betti
realization of the composite of the Dennis trace with
\eqref{equation:pointwise-ring-comparison}, followed by the equivalence
of Lemma~\ref{lemma:betti-enriched-hochschild}, agrees with the comparison
of Proposition~\ref{prop:pointwise-betti-retract} followed by the ordinary
Dennis trace, using Morita invariance of $\operatorname{THH}$.
Write $B=\operatorname{Re}_{\mathrm B}R$ and
$E=R\otimes_{R\otimes R^{\op}}R$.
Over $u:U\to\operatorname{Spec}\mathbb C$, the relative Betti functor in
Proposition~\ref{prop:pointwise-betti-retract} gives an exact family of
functors from $\mathcal P_R(U)$ to $\operatorname{Perf}(B)$ indexed by
$U(\mathbb C)$, with the path coherences. Naturality of the ordinary
Dennis trace for this family compares the $K$-theory map of that
proposition with the Hochschild map to
\[
\operatorname{map}_{\Sp}(\Sigma^\infty_+U(\mathbb C),\operatorname{THH}(B))
\]
Here the ordinary Hochschild homology of $\operatorname{Perf}(B)$ is
identified with $\operatorname{THH}(B)$ by the inclusion of the free
module $B$.

To identify this family map with the realization of
\eqref{equation:pointwise-ring-comparison}, apply relative Betti
realization to the ordinary-to-enriched bar comparison over $U$.
The relative functor is symmetric monoidal and preserves colimits.
The realized counits on the ordinary mapping-spectrum factors agree,
after comparison of the internal mapping objects, with the counits
for the realized modules precomposed with the maps of ordinary mapping
spectra induced by relative Betti realization. The comparisons of
internal mapping objects are equivalences for a source free on a
dualizable spectrum $T$, since
$\underline{\operatorname{Hom}}_{u^*R}(T\otimes u^*R,Y)$ is computed
by $T^\vee\otimes Y$. They remain equivalences under finite colimits
and retracts in the source, and this calculation is local for the
Nisnevich topology, whose covers give analytic local sections.
Consequently these maps of mapping objects are those of the coherent
family of exact functors above. They preserve the composition and unit
maps, so they compare the bars in sheaves of spectra on $U(\mathbb C)$,
not just their stalks. The realized enriched coend is the constant
sheaf with value $\operatorname{THH}(B)$: the inclusion of the free
module identifies its cyclic bar with the cyclic ring bar by the proof
of Lemma~\ref{lemma:betti-enriched-hochschild}. The family of ordinary
Hochschild bars uses this same identification, since the free module
realizes to the constant family with value $B$.

Finally, the smooth adjunction used in constructing
\eqref{equation:pointwise-ring-comparison} identifies a map
$\Sigma^\infty_{\PP^1}U_+\to E$ with a map $\tu_U\to u^*E$.
Its Betti realization is the map corresponding to the relative
realization of the adjoint: the adjunction unit is induced by the
diagonal $U\to U\times_{\mathbb C}U$, and relative realization carries
it to the analytic diagonal. The same identification holds for maps
from ordinary spectra tensored with these suspension spectra, since
realization preserves such tensors. The maps of bars thus give the
same natural map to the displayed cochain presheaf. The adjunction for
motivic localization followed by Betti realization, as in
Proposition~\ref{prop:pointwise-betti-retract}, gives the claimed
compatibility after precomposing with \eqref{eq:pointwise-k-comparison}.
No algebra lift is required for this compatibility.

\subsection*{Coends on subcategories generated by invertible spectra}
\begin{lemma}\label{lemma:finite-sphere-coend-comparison}
Let $k$ be an algebraically closed field of exponential characteristic $p$.
Write $\mathcal T=\operatorname{thick}(\tu_k[1/p])$ for the thick
subcategory of $\SH(k)[1/p]$ generated by $\tu_k[1/p]$. Its objects
are obtained from $\tu_k[1/p]$ by ordinary suspensions and
desuspensions, finite colimits, and retracts.
The canonical comparison
\[
\operatorname*{colim}_{(X\to Y)\in\operatorname{TwAr}(\mathcal T)}
\Mor_{\SH(k)[1/p]}(Y,X)
\longrightarrow
\int_{\SH(k)[1/p]}^{X\in\mathcal T}\Mor_{\SH(k)[1/p]}(X,X)
\]
is an equivalence, and both objects are canonically equivalent to
$\tu_k[1/p]$.
\end{lemma}

\begin{proof}
Let $c:\Sp[1/p]\to\SH(k)[1/p]$ be the constant-spectrum functor.  It is symmetric
monoidal and preserves colimits, and it is fully faithful by
\cite[Theorem~6.1]{ZargarComparison}; in characteristic zero this is
\cite[Theorem~1]{LevineComparison}.  On compact objects, $c$ identifies
$\Sp[1/p]^\omega$ with $\operatorname{thick}(\tu_k[1/p])$.  For compact objects $P,Q$ of
$\Sp[1/p]$, dualizability
gives natural equivalences
\[
\Mor_{\SH(k)[1/p]}(cP,cQ)
\simeq(cP)^\vee\otimes cQ
\simeq c(P^\vee\otimes Q)
\simeq c\bigl(\operatorname{map}_{\Sp[1/p]}(P,Q)\bigr)
\]
compatible with units and composition. Full faithfulness and
exactness of $c$ identify the ordinary mapping spectrum from $cP$ to
$cQ$ with $\operatorname{map}_{\Sp[1/p]}(P,Q)$. The action of this
spectrum on the localized motivic unit is its image under $c$.
Under the displayed duality equivalences, the comparison counit is
adjoint to the image under $c$ of the evaluation map for $P,Q$.
Compare the ordinary bar of Lemma~\ref{lemma:fixed-base-ordinary-cyclic-bar}
with the enriched coend bar formula of Proposition~\ref{cycbar} in
$\SH(k)[1/p]$. The comparison applies the counit to the factors for
the composable arrows and the identity to the closing coefficient.
Each counit is an equivalence, so the comparison is an equivalence
in every degree.  Since $c$ preserves colimits, both realizations are
$c(\operatorname{THH}(\Sp[1/p]^\omega))$.  Morita invariance (see page~\pageref{paragraph:pointwise-dennis-trace})
identifies $\operatorname{THH}(\Sp[1/p]^\omega)$ with
$\operatorname{THH}(\mathbb S[1/p])$. Inverting $p$ is a smashing
localization \cite[\S7.2.3]{lurie.higheralgebra}, so its cyclic bar
is constant up to equivalence at $\mathbb S[1/p]$ and realizes to
$\mathbb S[1/p]$.
Since the constant-spectrum functor preserves the
unit, it sends $\mathbb S[1/p]$ to $\tu_k[1/p]$;
see the construction in \cite[proof of Lemma~6.5]{LevineComparison}.
\end{proof}

\begin{corollary}\label{corollary:invertible-generator-coefficients}
For a qcqs scheme $S$, an invertible $\mathcal L\in\SH(S)$ and
$N\in\SH(S)$, there is a canonical equivalence
\[
\int_{\SH(S)}^{X\in\operatorname{thick}(\mathcal L)}
\Mor_{\SH(S)}(X,X)\otimes N\simeq N
\]

Let $k$ be algebraically closed of exponential characteristic $p$, and let
$\mathcal L\in\SH(k)[1/p]$ be invertible.  Let $\operatorname{thick}(\mathcal L)$ denote the
thick subcategory of $\SH(k)[1/p]$ generated by $\mathcal L$.
For every exact $\SH(k)[1/p]$-enriched bimodule $M$ on $\operatorname{thick}(\mathcal L)$,
the canonical comparison
\[
\operatorname*{colim}_{(X\to Y)\in\operatorname{TwAr}(\operatorname{thick}(\mathcal L))}
M(Y,X)
\longrightarrow
\int_{\SH(k)[1/p]}^{X\in\operatorname{thick}(\mathcal L)}M(X,X)
\]
is an equivalence.  In particular, for any $N\in\SH(k)[1/p]$, the
bimodule
\[
M_N(X,Y)=\Mor_{\SH(k)[1/p]}(X,Y)\otimes N
\]
has both coends canonically equivalent to $N$.  This applies to
$\mathcal L=\Sigma^{a,b}\tu_k[1/p]$ for all $a,b\in\mathbb Z$.
\end{corollary}

\begin{proof}
Every object of $\operatorname{thick}(\mathcal L)$ is dualizable.
For objects $X,Y$ in this subcategory, composition gives an equivalence
\[
\Mor_{\SH(S)}(X,\mathcal L)\otimes\Mor_{\SH(S)}(\mathcal L,Y)
\simeq\Mor_{\SH(S)}(X,Y),
\]
since it contracts $\mathcal L\otimes\mathcal L^\vee$ in
$X^\vee\otimes\mathcal L\otimes\mathcal L^\vee\otimes Y$.
On the diagonal, enriched co-Yoneda identifies the coend of the left
side with $\Mor_{\SH(S)}(\mathcal L,\mathcal L)\simeq\tu_S$.
Tensoring with $N$ commutes with the coend.

Tensoring by $\mathcal L$ identifies $\operatorname{thick}(\tu_k[1/p])$
with $\operatorname{thick}(\mathcal L)$ by an exact equivalence.
It preserves enriched mapping objects and identifies the comparison
counits with those on $\operatorname{thick}(\tu_k[1/p])$.
By Lemma~\ref{lemma:finite-sphere-coend-comparison}, each of these
counits is an equivalence, so the ordinary and enriched bar formulas
agree degreewise for $M$.
For $M=\Mor_{\SH(k)[1/p]}|_{\operatorname{thick}(\mathcal L)}$, cancellation of $\mathcal L$
identifies these bars with those on $\operatorname{thick}(\tu_k[1/p])$, whose realization
is $\tu_k[1/p]$ by Lemma~\ref{lemma:finite-sphere-coend-comparison}.
Tensoring the entire bar with $N$ gives the assertion for $M_N$, since
tensor products preserve colimits in $\SH(k)[1/p]$.
\end{proof}

\subsection*{Comparison for compact coefficients}
\begin{remark}[Compactness and dualizability]
\label{remark:compact-rigid-bases}
If $\SH(S)$ is
compactly generated and every compact motivic spectrum is dualizable, then
\[
\SH(S)^\omega=\SH(S)^{\mathrm{dual}},
\qquad
\Mor_{\SH(S)^\omega}(X,Y)\simeq X^\vee\otimes Y
\]
Indeed, since $\tu_S$ is compact, a dualizable $X$ is compact by the
equivalence
\[
\Map_{\SH(S)}(X,-)
\simeq\Map_{\SH(S)}(\tu_S,X^\vee\otimes-)
\]
and preservation of colimits by $X^\vee\otimes-$.  The mapping-object
formula is the tensor--Hom adjunction for dualizable $X$.
This holds, for example, over fields of characteristic zero; see
\cite[Remark~8.2]{NSO}.
More generally, let $k$ be a field of exponential characteristic $p$.
Every compact object of
$\SH(k)[1/p]$ is dualizable. Indeed, the Tate shifts of suspension
spectra of smooth $k$-schemes compactly generate this category and
are dualizable by
\cite[Theorem~3.2.1]{ElmantoKhanPerfection}.
Dualizable objects form a thick subcategory, so the assertion follows.
\end{remark}

\begin{example}[A nondualizable compact spectrum over an imperfect field]\label{example:nondualizable-compact-imperfect-field}
Let $k=\mathbb F_p(t)$, let $L=k(t^{1/p})$, and let
$f:\operatorname{Spec}(L)\to\operatorname{Spec}(k)$ be the structure
map. The open subscheme $U=\mathbb A^1_k\setminus V(x^p-t)$ is smooth
over $k$, so its suspension spectrum is compact. It is not dualizable
in $\SH(k)$.

\smallskip
\noindent\textbf{The localization sequence.} Indeed, write $a:\mathbb A^1_k\to\operatorname{Spec}(k)$ for the
projection and $i:\operatorname{Spec}(L)\hookrightarrow\mathbb A^1_k$
for the closed immersion cut out by $x^p-t$. Applying $a_\sharp$ to
the localization sequence gives a cofiber sequence
\[
\Sigma^\infty_{\PP^1}U_+\longrightarrow\tu_k
\longrightarrow\Sigma^{2,1}f_*\tu_L
\]
For the last term, smooth purity identifies $a_\sharp$ with $a_!$
composed with the Thom twist of the trivial tangent line.
The projection formula for $i_!=i_*$ and properness of $f$ then
identify $a_\sharp i_*\tu_L$ with $\Sigma^{2,1}f_*\tu_L$.

\smallskip
\noindent\textbf{The obstruction from algebraic $K$-theory.} Suppose that $f_*\tu_L$ is dualizable.
Since $f$ is a universal homeomorphism, the counit $f^*f_*\to\id$
is an equivalence \cite[Proposition~2.2.1]{ElmantoKhanPerfection}.
Let $C$ be the cofiber of the adjunction unit $\tu_k\to f_*\tu_L$.
The triangle identity gives $f^*C=0$, so $f_*\tu_L\otimes C=0$ by the
projection formula. The triangle identities for $f_*\tu_L$
would exhibit $(f_*\tu_L)^\vee$ as a retract of
$(f_*\tu_L)^\vee\otimes f_*\tu_L\otimes (f_*\tu_L)^\vee$. Consequently $(f_*\tu_L)^\vee\otimes C=0$.
The mapping spectrum from $f_*\tu_L$ to $C$ would then vanish, so
$\id_{f_*\tu_L}$ would lift along $\tu_k\to f_*\tu_L$.

Tensoring this split projection with the algebraic $K$-theory spectrum
$\mathrm{KGL}_k$ would make $f_*\tu_L\otimes\mathrm{KGL}_k$ a retract of
the free rank-one $\mathrm{KGL}_k$-module. Its pullback to $L$ is
$\mathrm{KGL}_L$, so the retract is nonzero. Since the endomorphism
ring of the rank-one module in the homotopy category is
$K_0(k)=\mathbb Z$, the split projection would be an equivalence.
By the projection formula and base change for $\mathrm{KGL}$, this
map identifies with the adjunction unit
$\mathrm{KGL}_k\to f_*\mathrm{KGL}_L$. On $K_1$ it induces the
inclusion $k^\times\to L^\times$, which misses $t^{1/p}$. An equivalence would induce an isomorphism
on $K_1$. Thus $f_*\tu_L$ is not dualizable. If
$\Sigma^\infty_{\PP^1}U_+$ were dualizable, the cofiber sequence
above would make $\Sigma^{2,1}f_*\tu_L$ dualizable. Since the shift
is invertible, this would make $f_*\tu_L$ dualizable. Thus inverting $p$ in the general compact dualizability
statement above cannot be omitted over imperfect fields.
\end{example}

When compact motivic spectra over $S$ are dualizable
(see Remark~\ref{remark:compact-rigid-bases}), we can compute
the enriched coend on compact modules over an associative motivic
ring spectrum by the following enriched coend calculation.
For coefficients in a
bimodule $N$, the result is a relative tensor product in $\SH(S)$.

\begin{proposition}\label{proposition:relative-ring-bar}
Let $S$ be a qcqs scheme such that every compact object of $\SH(S)$
is dualizable. Let $\mE$ be an $\bE_1$-algebra in $\SH(S)$ and let $N$
be an $(\mE,\mE)$-bimodule.  For $U\xrightarrow{\varphi_U}S$ and compact right
$\varphi_U^*\mE$-modules $X$ and $Y$, define
\[
(F_N)_U(X,Y)=
\Mor_{\Mod_{\varphi_U^*\mE}(\SH(U))}
\bigl(X,Y\otimes_{\varphi_U^*\mE}\varphi_U^*N\bigr)
\]
The mapping object is formed in $\SH(U)$ using the presentable module
category; its second argument need not be compact.  Pullback supplies the
lax base-change maps. The Nisnevich descent verification in the proof
makes $F_N$ a motivic bimodule on $\Mod_{\mE}(\SH)^\omega$.
There is a natural equivalence in $\SH(S)$
\[
\int_{\SH(S)}^{X\in\Mod_{\mE}(\SH(S))^\omega}(F_N)_S(X,X)
\simeq N\otimes_{\mE\otimes\mE^{\op}}\mE
\]
The relative tensor product is formed in $\SH(S)$.  In particular,
\[
\int_{\SH(S)}^{P\in\SH(S)^\omega}\Mor_{\SH(S)}(P,P)\simeq\tu_S
\]
\end{proposition}

\begin{proof}
The Nisnevich descent verification in
Proposition~\ref{proposition:dualizable-relative-ring-bar} applies
unchanged to compact modules.

Free modules $K\otimes\mE$ on compact spectra $K\in\SH(S)$ are
compact by the free--forgetful adjunction, since filtered colimits
of modules are computed on underlying spectra. They compactly
generate $\Mod_\mE(\SH(S))$: mapping out of these free modules
tests maps out of the compact generators of $\SH(S)$ into the
underlying spectrum. Hence their thick closure is precisely the
compact modules. If every compact motivic spectrum over $S$ is
dualizable, these modules belong to $\mathcal P_\mE(S)$, and
the converse is Example~\ref{moduleexample}. Thus
$\mathcal P_\mE(S)=\Mod_\mE(\SH(S))^\omega$ and the coend calculation
of Proposition~\ref{proposition:dualizable-relative-ring-bar} over $S$
applies to the compact modules. With $\mE=N=\tu_S$ the cyclic bar
of the unit is constant at $\tu_S$ and evaluation of the identity
of the free module is the unit.
\end{proof}

\subsection*{Localization of mapping objects and the relative ring bar}
Let $\mE$ be an associative motivic ring spectrum over a qcqs scheme
$S$, and let $n\geq1$ be an integer.
By the
compact-generation argument in the proof of
Proposition~\ref{proposition:relative-ring-bar}, the compact right
$\mE$-modules are the thick subcategory generated by the free modules
$K\otimes\mE$, for $K\in\SH(S)^\omega$. Here $\otimes$ denotes the
action of $\SH(S)$ on $\Mod_\mE(\SH(S))$. For a compact right $\mE$-module $P$ and $K\in\SH(S)^\omega$, the module
$K\otimes P$ is compact. For a free generator $P=K'\otimes\mE$, the module
$K\otimes P\simeq(K\otimes K')\otimes\mE$ is free on the compact
spectrum $K\otimes K'$. Exactness and preservation of retracts by
$K\otimes-$ extend the claim to the thick subcategory generated by
the free modules.

Inverting $n$ gives an extension--restriction adjunction between
right $\mE$-modules in $\SH(S)$ and right $\mE[1/n]$-modules in
$\SH(S)[1/n]$. Write $P[1/n]$ for extension of scalars along
$\mE\to\mE[1/n]$. For compact right $\mE$-modules $P,Q$, the adjunction induces
an equivalence of motivic mapping objects
\begin{equation}\label{equation:localized-module-mapping-object}
\Mor_{\Mod_\mE(\SH(S))}(P,Q)[1/n]\simeq
\Mor_{\Mod_{\mE[1/n]}(\SH(S)[1/n])}(P[1/n],Q[1/n])
\end{equation}
Indeed, testing against a compact $K\in\SH(S)$ and using the
tensor--Hom adjunction reduces this to the fact that mapping out of
the compact module $K\otimes P$ commutes with the filtered-colimit
telescope computing $Q[1/n]$. Extension--restriction identifies the
result with the mapping space into the right-hand side. Compact
objects generate $\SH(S)$, so these tests detect the claimed
equivalence.

Now take $S=\operatorname{Spec}k$ for a field of exponential
characteristic $p$ and set $n=p$.
Each $K[1/p]$ is dualizable by
Remark~\ref{remark:compact-rigid-bases}. Hence the evaluation
equivalence \eqref{equation:dualizable-module-evaluation} holds
after inverting $p$ on free modules and then on their thick closure,
by exactness and preservation of retracts. Keep the original compact modules as indexing objects and let
$\mathcal C_p$ denote their enriched category with mapping objects
$\Mor(P,Q)[1/p]$. The mapping-object comparison respects units
and composition and identifies $\mathcal C_p$, up to enriched
equivalence, with the full enriched subcategory on the localized
images of the original compact modules. Since inverting $p$ is
symmetric monoidal and preserves colimits, the localized enriched
coend is computed in $\mathcal C_p$ with the localized coefficients.
In this subcategory the free module $\mE[1/p]$ represents the
contravariant coefficient $\Mor(-,\mE)[1/p]$, so enriched co-Yoneda
gives the evaluation equivalence
\[
\int_{\SH(k)[1/p]}^{P\in\mathcal C_p}
\Mor(P,\mE)[1/p]\otimes P[1/p]\simeq\mE[1/p]
\]
with its two $\mE[1/p]$-actions. Evaluation at the free module sends
its identity to the unit. Applying the relative tensor product to
this evaluation equivalence, as in
Proposition~\ref{proposition:relative-ring-bar}, gives
\begin{equation}\label{equation:localized-relative-ring-bar}
\left(\int_{\SH(k)}^{P\in\Mod_\mE(\SH(k))^\omega}
\Mor_{\Mod_\mE(\SH(k))}(P,P)\right)[1/p]
\simeq
\mE[1/p]\otimes_{\mE[1/p]\otimes\mE[1/p]^{\op}}\mE[1/p]
\end{equation}

\begin{corollary}\label{corollary:relative-circle}
Under the hypotheses of Proposition~\ref{proposition:relative-ring-bar},
if $\mE$ is commutative, there is a natural equivalence in $\SH(S)$
\[
\int_{\SH(S)}^{P\in\Mod_{\mE}(\SH(S))^\omega}
\Mor_{\Mod_{\mE}(\SH(S))}(P,P)
\simeq\mE\otimes S^1
\]
Here the right-hand side denotes the underlying motivic spectrum of the
tensor of $\mE$ with the circle in $\operatorname{CAlg}(\SH(S))$,
the category of commutative motivic ring spectra.
The enriched coend carries a canonical $S^1$-action.
\end{corollary}

\begin{proof}
The proof of Proposition~\ref{proposition:relative-ring-bar} identifies
the compact modules over $S$ with $\mathcal P_{\mE}(S)$.
By Proposition~\ref{proposition:dualizable-relative-ring-bar} with $N=\mE$,
the enriched coend is equivalent, compatibly with the circle action,
to the realization of the cyclic bar with degree-$n$ term
$\mE^{\otimes(n+1)}$.
This term is the underlying motivic spectrum of the coproduct in
$\operatorname{CAlg}(\SH(S))$ of copies of $\mE$ indexed by the $n+1$
simplices in degree $n$ of the standard simplicial circle. In the standard cyclic ordering of the factors,
the faces multiply adjacent factors, with the last face multiplying
the last and first factors. The degeneracies insert the unit. Thus the
realization of this simplicial commutative algebra is $\mE\otimes S^1$
in $\operatorname{CAlg}(\SH(S))$. The forgetful functor to $\SH(S)$
preserves geometric realizations by
\cite[Corollary~3.2.3.2]{lurie.higheralgebra}, which gives the
asserted equivalence of underlying motivic spectra.
The cyclic structure of the simplicial circle rotates the $n+1$
tensor factors in degree $n$. Its realization gives the rotation
action on $\mE\otimes S^1$, which the asserted equivalence
transports to the enriched coend.

The collapse $S^1\to *$ induces the augmentation
$\mE\otimes S^1\to\mE$ in $\operatorname{CAlg}(\SH(S))$.
In simplicial degree $n$, this map multiplies the $n+1$ factors
of $\mE$.
\end{proof}

\subsection*{Object classes and Euler characteristics}
For a motivic stable category $\mC$, an object $X\in\mC(S)$ gives
a point of the core. The natural map of Corollary~\ref{initiality}
from its localized suspension spectrum to $K_{\add}^{\mot}(\mC)$
gives the object class in $\pi_{0,0}K_{\add}^{\mot}(\mC)$.
For a cofiber sequence $X\to Y\to Z$, apply the source, target, and
cofiber functors to the object class of $X\to Y$ in the arrow category.
The Additivity Principle of Remark~\ref{remark:additivityprinciple-motivic}
identifies the class of $Y$ with the sum of the classes of $X$ and $Z$.
If every compact spectrum in $\SH(S)$ is dualizable, then
$\mathcal P_R(S)=\Mod_R(\SH(S))^\omega$ by the proof of
Proposition~\ref{proposition:relative-ring-bar}. For every qcqs $S$,
the object classes give
\[
\kappa_R:K_0(\mathcal P_R(S))
\longrightarrow \pi_{0,0}K_{\add}^{\mot}(R)
\]
This is the map of
Proposition~\ref{prop:module-whitehead-class}, since both maps
assign the same object class to each module.

\begin{proposition}\label{proposition:commutative-ring-euler-trace}
Let $S$ be qcqs and let $R$ be a commutative motivic ring spectrum over $S$.
There is a natural morphism of motivic spectra
\[
\rho_R:K_{\add}^{\mot}(R)\longrightarrow R
\]
For every $M\in\mathcal P_R(S)$, one has
\[
(\rho_R)_*\kappa_R([M])=\operatorname{tr}_R(\id_M),
\qquad (\rho_R)_*\kappa_R([R])=1_R
\]
For $Y\in\mathcal D_S(S)$, this specializes to
\[
(\rho_R)_*\kappa_R([Y\otimes R])=(u_R)_*\chi(Y)
\]
where $u_R:\tu_S\to R$ is the unit.
\end{proposition}

\begin{proof}
Define $\rho_R$ by the pointwise Dennis trace, the direct comparison
\eqref{equation:pointwise-ring-comparison} with $N=R$, and the
augmentation of the enriched ring bar to $R$. By Proposition~\ref{proposition:dualizable-relative-ring-bar},
this augmentation multiplies the $n+1$ factors in simplicial degree $n$. The pointwise trace takes
the class of $M$ to its degree-zero identity class. The counit used
in \eqref{equation:pointwise-ring-comparison} sends this class to
$\id_M$ in the enriched coend. Every $M\in\mathcal P_R(S)$ is dualizable as an $R$-module.
Indeed, extension of scalars preserves duals, dualizable modules form a
thick subcategory, and their duals and the duality identities descend
along Nisnevich covers by descent for modules.
Write $M^\vee$ for the dual in the symmetric monoidal category of
$R$-modules. Under the equivalence $\Mor(M,M)\simeq M\otimes_R M^\vee$
of underlying motivic spectra, the evaluation in Proposition~\ref{proposition:dualizable-relative-ring-bar}
identifies the degree-zero augmentation with the symmetry followed by
$M^\vee\otimes_R M\to R$. The identity corresponds to coevaluation,
so its image under the augmentation is $\operatorname{tr}_R(\id_M)$.
The remaining formulas follow from
$\operatorname{tr}_R(\id_R)=1_R$ and preservation of traces by the
symmetric monoidal free-module functor.
\end{proof}

\begin{corollary}\label{corollary:commutative-ring-euler-kernels}
Let $R$ be a commutative motivic ring spectrum over a qcqs scheme $S$.
Suppose $1\mapsto 1_R$ induces an isomorphism
$\mathbb Z\simeq\pi_{0,0}R$.
Write $\chi_R([M])=\operatorname{tr}_R(\id_M)$.
Then $\kappa_R$ restricts to a homomorphism
\[
\ker(\chi_R)\longrightarrow\ker((\rho_R)_*)
\]
which is injective, respectively surjective, if and only if
$\kappa_R$ is injective, respectively surjective.
\end{corollary}

\begin{proof}
By Proposition~\ref{proposition:commutative-ring-euler-trace},
$(\rho_R)_*\kappa_R=\chi_R$, so $\kappa_R$ maps $\ker(\chi_R)$ into
$\ker((\rho_R)_*)$. Both trace homomorphisms take values in $\mathbb Z$
via the unit isomorphism. Since $(\rho_R)_*\kappa_R([R])=1$,
$\chi_R$ is split by $1\mapsto[R]$, and $(\rho_R)_*$ is split by
$1\mapsto\kappa_R([R])$.
In these decompositions, $\kappa_R$ is the identity on the
$\mathbb Z$ summand and the indicated homomorphism on the kernels.
The injectivity and surjectivity criteria follow.
\end{proof}

\subsection*{The sphere trace and its kernel}
\begin{lemma}\label{lemma:unit-trace-retraction}
\textup{(i)} For every qcqs scheme $S$, the class of the identity of the tensor
unit gives a map $\tu_S\to\MHH(\mathcal D_S)$ with a canonical
retraction in $\SH(S)$.

\textup{(ii)} Let $k$ be a field of exponential characteristic $p$. The unit
\[
\eta:\tu_k[1/p]\longrightarrow\MHH(\SH^\omega)[1/p]
\]
admits a canonical retraction in $\SH(k)[1/p]$
\[
\operatorname{tr}:\MHH(\SH^\omega)[1/p]\longrightarrow\tu_k[1/p]
\]
\end{lemma}

\begin{proof}
For (i), apply Proposition~\ref{proposition:dualizable-relative-ring-bar}
with $\mE=N=\tu_S$; here $\mathcal P_{\tu_S}=\mathcal D_S$.
The relative coends are the units over each $U$, compatibly with
pullback. The first map in
Proposition~\ref{proposition:cartesian-coend-comparison} is the trace
$\MHH(\mathcal D_S)\to\tu_S$. At $f:X\to Y$ over $U$, its cocone
map is
\[
Y^\vee\otimes X\xrightarrow{\id\otimes f}
Y^\vee\otimes Y\xrightarrow{\mathrm{ev}}\tu_U
\]
The structure map at $\id_{\tu_U}$ gives a section since evaluation
there is the identity. These structure maps commute with pullback;
Nisnevich localization and evaluation at $S$ give the retraction.

For (ii), by \eqref{equation:field-twisted-arrow-colimit}, $\MHH(\SH^\omega)$
is the colimit of the diagram
$(X\to Y)\mapsto\Mor_{\SH(k)}(Y,X)$ over $\operatorname{TwAr}(\SH(k)^\omega)$.
Inverting $p$ is a smashing localization, given by
$Z\mapsto Z\otimes\tu_k[1/p]$: tensoring the telescope defining
$\tu_k[1/p]$ with $Z$ gives the telescope of multiplication by $p$
on $Z$. Since localization is a left adjoint, applying it to this colimit
gives the source $\MHH(\SH^\omega)[1/p]$ of $\operatorname{tr}$.

After inverting $p$, the comparison of Proposition~\ref{cycbar}
followed by \eqref{equation:localized-relative-ring-bar} for the unit
algebra gives $\operatorname{tr}:\MHH(\SH^\omega)[1/p]\to\tu_k[1/p]$.
This composite uses the enriched coend on the original compact objects
followed by localization, and its coend cocone is induced by evaluation.

The components of the trace admit the following description. At an arrow $f:X\to Y$, the component is
\[
\Mor_{\SH(k)}(Y,X)[1/p]\longrightarrow
Y[1/p]^\vee\otimes X[1/p]
\xrightarrow{\id\otimes f[1/p]}
Y[1/p]^\vee\otimes Y[1/p]
\xrightarrow{\mathrm{ev}}\tu_k[1/p]
\]
It sends $g$ to $\operatorname{tr}_{Y[1/p]}(f[1/p]g)$, equivalently
to $\operatorname{tr}_{X[1/p]}(gf[1/p])$ by trace cyclicity.

The unit $\eta$ is the colimit structure map at the arrow
$\id_{\tu_k}$, under the identification
\[
\Mor_{\SH(k)}(\tu_k,\tu_k)[1/p]\simeq\tu_k[1/p]
\]
The displayed component at this arrow is the identity of
$\tu_k[1/p]$.  Consequently $\operatorname{tr}\eta=\id$.
\end{proof}

For any qcqs $S$, write $[\id_X]\in\pi_{0,0}\MHH(\mathcal D_S)$
for the degree-zero identity class of $X\in\mathcal D_S(S)$.
The trace in Lemma~\ref{lemma:unit-trace-retraction}\textup{(i)} sends
this class to $\chi(X)$, so
\[
[\id_X]-\chi(X)[\id_{\tu_S}]
\]
belongs to the kernel of the trace, with the scalar acting by
precomposition. For $X=\Sigma^{2n,n}\tu_S$, multiplicativity of
the Euler characteristic gives $\chi(X)=\chi(\PP^1)^n$.
Since $\PP^1$ is invertible, duality and multiplicativity give
$\chi(\PP^1)^2=1$. Thus the scalar is $1$ for even $n$.

\begin{corollary}\label{corollary:sphere-comparison-kernel}
Over $\mathbb C$, the comparison from $\MHH(\SH^\omega)$ to the
$\SH(\mathbb C)$-enriched coend of the enriched mapping bimodule on
$\SH(\mathbb C)^\omega$ has a kernel in bidegree $(0,0)$ containing
a free abelian subgroup of countably infinite rank.
\end{corollary}
\begin{proof}
Since the exponential characteristic over $\mathbb C$ is $1$, the
trace retraction of Lemma~\ref{lemma:unit-trace-retraction}\textup{(ii)} is the bar
comparison of Proposition~\ref{cycbar} followed by the coend equivalence
of Proposition~\ref{proposition:relative-ring-bar} for
$\mE=N=\tu_{\mathbb C}$.
For $n\geq 1$, let $T_n=\Sigma^{2n,n}\tu_{\mathbb C}$. The
zero-simplices at the identities of $T_n$ and $\tu_{\mathbb C}$ give
classes in $\pi_{0,0}\MHH(\SH^\omega)$. The trace retraction sends
each class to the Euler characteristic of its object. Both Euler
characteristics are $1$ in $\pi_{0,0}\tu_{\mathbb C}\cong
\mathrm{GW}(\mathbb C)\cong\mathbb Z$, where $\mathrm{GW}(\mathbb C)$
is the Grothendieck--Witt ring
(Remark~\ref{rem:degree-zero-whitehead-problem}). Indeed, Betti
realization induces the unital map $\mathbb Z\to\mathbb Z$ on the
endomorphism rings of the units, preserves traces, and sends $T_n$
to $S^{2n}$ \cite[\S5]{LevineComparison}.
Thus the differences
\[
[\operatorname{id}_{T_n}]-[\operatorname{id}_{\tu_{\mathbb C}}]
\]
lie in the kernel of the trace retraction. This is also the kernel of
the enriched coend comparison in bidegree $(0,0)$, since the map
following the comparison is an equivalence.

The Betti trace functional in degree $2m$ obtained from
\eqref{equation:motivic-hochschild-chow-trace} takes value $1$ on the
$n$-th difference if $m=n$ and $0$ otherwise, for $m\geq 1$.
Indeed, the rational Chow motive of $T_n$ has one-dimensional Betti
homology in degree $2n$, and the unit has Betti homology in degree
zero. These values show that the differences are integrally linearly
independent.
\end{proof}

\subsection*{Comparison of enriched presheaf categories}
\begin{lemma}\label{lemma:Levine-Saunier-localization}
For a qcqs scheme $S$, consider the two $\SH(S)$-enrichments on
the objects of $\mathcal D_S(S)$ with mapping objects
$\operatorname{map}_{\mathcal D_S(S)}(X,Y)\odot\tu_S$ and
$\Mor_{\SH(S)}(X,Y)$, respectively. Restriction of enriched presheaves
along the counit from the first enrichment to the second is fully
faithful if and only if the evaluation trace
\[
\operatorname*{colim}_{(X\to Y)\in\operatorname{TwAr}(\mathcal D_S(S))}
\Mor_{\SH(S)}(Y,X)\longrightarrow\tu_S
\]
is an equivalence. This colimit is formed at $S$ before Nisnevich
localization.

Let $k$ be a field of exponential characteristic $p$. Let
$\mathcal A$ and $\mathcal B$ be the $\SH(k)[1/p]$-enriched categories
with objects those of $\SH(k)^\omega$ and mapping objects
\[
\mathcal A(X,Y)=\operatorname{map}_{\SH(k)^\omega}(X,Y)\odot\tu_k[1/p],
\qquad
\mathcal B(X,Y)=\Mor_{\SH(k)}(X,Y)[1/p]
\]
The counits define an enriched functor $s:\mathcal A\to\mathcal B$.
Write $\mathrm P_{\SH(k)[1/p]}(\mathcal D)$ for the category of
$\SH(k)[1/p]$-enriched presheaves on an enriched category $\mathcal D$.
Then enriched left Kan extension
\[
s_!:\mathrm P_{\SH(k)[1/p]}(\mathcal A)
\longrightarrow\mathrm P_{\SH(k)[1/p]}(\mathcal B)
\]
is a localization, meaning that its right adjoint $s^*$ is fully faithful
(or, equivalently, that the counit $s_!s^*\to\id$ is an equivalence),
if and only if the trace map
$\operatorname{tr}:\MHH(\SH^\omega)[1/p]\to\tu_k[1/p]$ of
Lemma~\ref{lemma:unit-trace-retraction} is an equivalence.
If $k$ is algebraically closed, put
$\mathcal T=\operatorname{thick}(\tu_k[1/p])$.  The canonical counit maps
\[
\operatorname{map}_{\mathcal T}(X,Y)\odot\tu_k[1/p]
\longrightarrow\Mor_{\SH(k)[1/p]}(X,Y),
\qquad X,Y\in\mathcal T
\]
are equivalences. Consequently, they define an equivalence of
$\SH(k)[1/p]$-enriched categories and induce an equivalence of their
enriched presheaf categories.
The ordinary and enriched coends on
$\operatorname{thick}(\tu_k[1/p])$ therefore agree for every exact
$\SH(k)[1/p]$-enriched bimodule on that category.
\end{lemma}

\begin{proof}
For the integral assertion, compute the counit of left Kan extension
and restriction on the enriched presheaf represented by $Z$, evaluated
at $X$. Its source is the coend of $\Mor_{\SH(S)}(X,Y)$ and
$\Mor_{\SH(S)}(Y,Z)$ over the first enrichment in the statement.
By the spectral bar formula of Lemma~\ref{lemma:fixed-base-ordinary-cyclic-bar},
this is the ordinary coend in $Y$. Duality writes its factors as
$X^\vee\otimes Y$ and $Y^\vee\otimes Z$. Tensoring preserves colimits,
so the counit is $X^\vee\otimes t\otimes Z$, where $t$ is the evaluation
trace in the statement. Indeed, composition contracts the two middle
factors by evaluation. Taking $X=Z=\tu_S$ proves necessity.
Conversely, an equivalence on these representables gives an equivalence
on all enriched presheaves, since they are generated by representables
under tensors and colimits and both functors in the counit preserve
these operations.

Over $k$, apply the same counit calculation to the representable
at $Z$ evaluated at $X$, with $X,Z\in\SH(k)^\omega$. The indexing
objects are the original compact spectra. Their images after inverting
$p$ are dualizable by Remark~\ref{remark:compact-rigid-bases}.
For compact $X$, the canonical map
\begin{equation}\label{equation:localized-motivic-mapping-object}
\Mor_{\SH(k)}(X,Y)[1/p]\longrightarrow
\Mor_{\SH(k)[1/p]}(X[1/p],Y[1/p])
\end{equation}
is the equivalence \eqref{equation:localized-module-mapping-object}
for the unit algebra.
Thus duality extracts the outer factors $X[1/p]^\vee$ and $Z[1/p]$
from the coend. By \eqref{equation:field-twisted-arrow-colimit}, the
ordinary coend of the middle factors $Y[1/p]\otimes Y[1/p]^\vee$
is $\MHH(\SH^\omega)[1/p]$. Composition contracts these factors by the
trace of Lemma~\ref{lemma:unit-trace-retraction}\textup{(ii)}, so the counit is
$X[1/p]^\vee\otimes\operatorname{tr}\otimes Z[1/p]$.
The representable and tensor-unit tests above give the field criterion.

For algebraically closed $k$, the proof of
Lemma~\ref{lemma:finite-sphere-coend-comparison} identifies the mapping-object
counits on $\operatorname{thick}(\tu_k[1/p])$ with equivalences compatible with units and
composition.  Hence the enriched functor on this subcategory and its presheaf
functor are equivalences.  For the last assertion, apply Corollary~\ref{corollary:invertible-generator-coefficients}
with $\mathcal L=\tu_k[1/p]$.
\end{proof}

For the two enrichments of $\SH(\mathbb C)^\omega$,
Corollary~\ref{corollary:sphere-comparison-kernel} shows that $s^*$
is not fully faithful and $s_!$ is not a localization.
On $\operatorname{thick}(\tu_{\mathbb C})$ the two enrichments
give equivalent presheaf categories.

\subsection*{A bar description of the fiber}
\begin{lemma}\label{lemma:unit-trace-fibre-bar}
Over a qcqs scheme $S$, form the bar of
Proposition~\ref{proposition:stable-lace-bar} for $\mathcal D_S$ and
its mapping bimodule before Nisnevich localization. In degree $n$
over $U$, let $t_{n,U}$ denote its trace map to $\tu_U$. On a chain
$X_0\to\cdots\to X_n$ this map pairs the composite of the chain with
$\Mor(X_n,X_0)$ by the categorical trace. For the integral trace of
Lemma~\ref{lemma:unit-trace-retraction} one has
\[
\fib\bigl(\MHH(\mathcal D_S)\to\tu_S\bigr)
\simeq
\left(L_{\mathrm{Nis}}^{\SH}
  \left(U\longmapsto
    \left|[n]\longmapsto\fib(t_{n,U})\right|\right)\right)(S)
\]

Let $k$ be a field of exponential characteristic $p$.
Let $B_\bullet\in\Fun(\Delta^{\op},\allowbreak\SH(k))$ be the stable lace bar of
Proposition~\ref{proposition:stable-lace-bar}, evaluated at
$(\SH^\omega,\Mor)$ over $k$. By the field evaluation in
\eqref{equation:field-twisted-arrow-colimit}, its degree $n$ term is
\[
B_n=\operatorname*{colim}_{(X_0\to\cdots\to X_n)
\in\Fun([n],\SH(k)^\omega)^\simeq}
\Mor_{\SH(k)}(X_n,X_0)
\]
For a chain $X_0\xrightarrow{f_1}X_1\to\cdots
\xrightarrow{f_n}X_n$, the map
$t_n:B_n[1/p]\to\tu_k[1/p]$ is induced on the coefficient
$\Mor_{\SH(k)}(X_n,X_0)[1/p]$ by the localized mapping-object comparison
\eqref{equation:localized-motivic-mapping-object}. Put
$f=f_n\circ\cdots\circ f_1$. After the comparison, precompose with
$f[1/p]$ and take the trace on the endomorphism object of $X_0[1/p]$,
so that a coefficient $g$ contributes
$\operatorname{tr}(g\circ f[1/p])$. For $n=0$ take $f=\id_{X_0}$.
These maps define a morphism
\[
t_\bullet:B_\bullet[1/p]\longrightarrow
\operatorname{const}(\tu_k[1/p])
\]
of simplicial objects in $\SH(k)[1/p]$.  For the trace map of
Lemma~\ref{lemma:unit-trace-retraction}, there is an equivalence in
$\SH(k)[1/p]$
\[
\fib(\operatorname{tr})\simeq
\left|[n]\longmapsto\fib(t_n)\right|
\]
\end{lemma}

\begin{proof}
For dualizable coefficients, the trace cocone of
Lemma~\ref{lemma:unit-trace-retraction} on chains commutes with pullback.
Sectionwise realization, Nisnevich localization
(Lemma~\ref{lemma:indexed-nisnevich-localization}), and evaluation at $S$
are exact. Applied to the augmentation, they give the first formula
because the unit section already satisfies descent.

For compact coefficients, the cocone of Lemma~\ref{lemma:unit-trace-retraction}\textup{(ii)}
defines $t_\bullet$ on the bar of Proposition~\ref{proposition:stable-lace-bar}. Suppress localization
notation and write $g:X_n\to X_0$ for the coefficient.
The last face replaces $g$ by $gf_n$ and leaves the traced composite
unchanged. The first face replaces $g$ by $f_1g$, and trace cyclicity
identifies the resulting trace on $X_1$ with that on $X_0$.
The inner faces compose adjacent arrows and the degeneracies insert
identities. Inverting $p$ commutes with realization, so the realization
of $t_\bullet$ is $\operatorname{tr}$.

Realization in $\SH(k)[1/p]$ is exact
\cite[Proposition~1.1.4.1]{lurie.higheralgebra} and realizes the
constant target to $\tu_k[1/p]$. Thus
$\left|[n]\longmapsto\fib(t_n)\right|\simeq\fib(\operatorname{tr})$.
\end{proof}

\section{Motivic \texorpdfstring{$A$}{A}-theory and the motivic Whitehead splitting}
\label{section:MotivicAtheoryandthemotivicWhiteheadsplitting}

The additive motivic $K$-theory of associative motivic ring spectra
introduced in Section~\ref{section:AdditivemotivicKtheory} defines motivic
$A$-theory when applied to the motivic spherical loop ring. For bar--loop
complete $X$, the trace of assembly restricted along the sphere unit
is the section of the cyclic bar projection. At the point we compare its
sphere unit with the pointwise construction and, over $\mathbb C$, use
Betti realization to recover Waldhausen's $A$-theory and the smooth
Whitehead spectrum of a point as retracts.

For a pointed motivic space $X$, write $\Omega_{S^1}X$ for the
internal loop object $*\times_X *$ in $\H_*(S)$. It is grouplike
under loop composition.
Adjoining a disjoint basepoint and applying motivic suspension spectra
gives the associated motivic $\bE_1$-ring spectrum.

\begin{definition}\label{definition:motivic-A-theory}
The motivic $A$-theory of a pointed motivic space $X$ is
\[
A(X):=
K_{\add}^{\mot}
\bigl(\Sigma^{\infty}_{\PP^1}(\Omega_{S^1}X)_+\bigr)
\]
\end{definition}

\begin{proposition}\label{proposition:A-pointed-functor}
The assignment $X\mapsto A(X)$ defines a functor
\[
A:\H_*(S)\longrightarrow\SH(S)
\]
given by the composite
\[
\begin{aligned}
\H_*(S)&\xlongrightarrow{\ \Omega_{S^1}\ }
\Alg_{\bE_1}^{\mathrm{gp}}(\H(S))\xlongrightarrow{\ (-)_+\ }
\Alg_{\bE_1}(\H_*(S))\\
&\xlongrightarrow{\ \Sigma^\infty_{\PP^1}\ }
\Alg_{\bE_1}(\SH(S))\xlongrightarrow{\ K_{\add}^{\mot}\ }\SH(S)
\end{aligned}
\]
The last functor assigns to a motivic $\bE_1$-ring spectrum the
additive motivic $K$-theory of the module category of Example~\ref{moduleexample}.
\end{proposition}

\begin{proof}
The loop-space functor takes pointed maps to morphisms of grouplike
$\bE_1$-objects. Adjoining a disjoint basepoint and applying the symmetric
monoidal motivic suspension-spectrum functor therefore give a functor to
motivic $\bE_1$-ring spectra. Composing with additive motivic $K$-theory
proves the assertion.
\end{proof}

\begin{remark}
Since $\PP^1\simeq S^1\wedge\bG_m$, the functor
$\Omega_{\PP^1}\simeq\Omega_{S^1}\Omega_{\bG_m}$ also takes values in
grouplike $\bE_1$-objects. Replacing simplicial loops by $\PP^1$-loops
therefore gives the functor $X\mapsto A(\Omega_{\bG_m}X)$.
\end{remark}

\subsection*{Bar--loop completeness}
To construct the assembly map we need to recover a pointed motivic
space from its simplicial loop object. Write
\[
L_{\bA^1}^{\mathrm{spc}}:\Shv_{\Anima}(S)\longrightarrow\H(S)
\]
for unstable $\bA^1$-localization of Nisnevich sheaves of spaces, and write
\[
L_{\bA^1}^{\mathrm{st}}:
\Sp_{\PP^1}(\Shv_{\Anima}(S))\longrightarrow\SH(S)
\]
for its $\PP^1$-stable counterpart, as in
Section~\ref{section:AdditivemotivicKtheory}.

\begin{lemma}\label{lemma:A1-localization-products}
The functor $L_{\bA^1}^{\mathrm{spc}}$ preserves finite products.  Hence, if
$M$ is a monoid object of $\H(S)$, regarded as an $\bA^1$-local Nisnevich
sheaf, then there is a canonical equivalence
\[
L_{\bA^1}^{\mathrm{spc}}
\left|[n]\longmapsto M^{\times n}\right|_{\Shv_{\Anima}(S)}
\simeq
\left|[n]\longmapsto M^{\times n}\right|_{\H(S)}
\]
Moreover, for every $Y\in\Shv_{\Anima}(S)$, there is a canonical
equivalence in $\SH(S)$
\[
L_{\bA^1}^{\mathrm{st}}\Sigma^\infty_{\PP^1}Y_+
\simeq
\Sigma^\infty_{\PP^1}
\bigl(L_{\bA^1}^{\mathrm{spc}}Y\bigr)_+
\]
\end{lemma}

\begin{proof}
The generating maps for $\bA^1$-localization are the projections
$U\times\bA^1\to U$.  Their products with representable sheaves are again
projections of this form.  Fix a generating projection. The sheaves whose product with it is
a local equivalence are closed under colimits, since cartesian product
and the reflector preserve colimits. Representable sheaves generate
under colimits, so the product with any sheaf is a local equivalence.
For a fixed sheaf, the maps whose product with it is a local
equivalence form a strongly saturated class containing the generating
projections. This class therefore contains every local equivalence.  By the symmetric monoidal localization criterion
\cite[Proposition~2.2.1.9]{lurie.higheralgebra}, $\bA^1$-localization
is therefore compatible with the cartesian symmetric monoidal structure
and preserves finite products.  It preserves geometric
realizations because it is a left adjoint.  Applying it levelwise to the
bar construction proves the first displayed equivalence.  For the second equivalence, the composite
\[
\Shv_{\Anima}(S)
\xrightarrow{\ \Sigma^\infty_{\PP^1}(-)_+\ }
\Sp_{\PP^1}(\Shv_{\Anima}(S))
\xrightarrow{\ L_{\bA^1}^{\mathrm{st}}\ }
\SH(S)
\]
inverts unstable $\bA^1$-equivalences and factors canonically through
$L_{\bA^1}^{\mathrm{spc}}$.  The resulting factor is the motivic
$\PP^1$-suspension spectrum functor, which gives the asserted
equivalence.
\end{proof}

\begin{remark}
Let $\mC$ be a cartesian symmetric monoidal $\infty$-category that admits
geometric realizations and totalizations and in which finite products preserve
geometric realizations separately.
The bar and loop constructions form an adjunction
\[
B: \Mon(\mC) \adjunctionarrows \mC_{*}: \Omega
\]
In the cartesian monoidal setting, comonoid structures are canonical, so
the bar--cobar adjunction of \cite[Theorem~5.2.2.17]{lurie.higheralgebra}
specializes to this bar--loop adjunction.
\end{remark}

For a grouplike $\bE_1$-object $G$ of $\H(S)$, write
\[
BG=\left|[n]\longmapsto G^{\times n}\right|_{\H(S)}
\]
for its bar construction. The bar--loop adjunction gives a counit
$B\Omega_{S^1}X\to X$, with simplicial loop functor $\Omega_{S^1}$; see \cite[\S5.2.6]{lurie.higheralgebra} and
Lemma~\ref{lemma:A1-localization-products} for its compatibility with
motivic localization. A pointed motivic space $X$ is
\emph{bar--loop complete} if this counit is an equivalence.

\begin{remark}\label{remark:bar-loop-connectivity}
For $X\in\H_*(S)$, write $\pi_0^{\bA^1}(X)$ for the
Nisnevich sheaf associated to $U\mapsto\pi_0(X(U))$.
Bar--loop completeness is equivalent to $\bA^1$-connectedness:
\[
B\Omega_{S^1}X\xrightarrow{\simeq}X
\quad\Longleftrightarrow\quad
\pi_0^{\bA^1}(X)=*
\]
Indeed, if this sheaf is terminal, the bar--loop correspondence in
$\Shv_{\Anima}(S)$ gives $B_{\mathrm{Nis}}\Omega_{S^1}X\simeq X$
\cite[Theorem~5.2.6.15]{lurie.higheralgebra}. The inclusion of
motivic spaces into Nisnevich sheaves preserves limits, so the loop
object is computed there. Lemma~\ref{lemma:A1-localization-products}
then identifies the motivic counit with the localization of the
Nisnevich counit, giving the equivalence.

Conversely, the sheaf $B_{\mathrm{Nis}}\Omega_{S^1}X$ is connected
since its bar has terminal degree-zero term and $\pi_0$ preserves
colimits. Localization preserves connectedness
\cite[\S2, Corollary~3.22]{MorelVoevodskyA1}; over qcqs bases this is
\cite[Remark~3.10]{BouisKunduConnectivity}. Indeed, by
\cite[Proposition~2.5]{BouisKunduConnectivity}, motivic localization
is the countable iteration of the singular construction followed by
Nisnevich sheafification. Each singular construction induces an
epimorphism on components since its input is the degree-zero term
of the simplicial realization. Sheafification and passage to the
colimit therefore preserve connectedness.
By Lemma~\ref{lemma:A1-localization-products}, this applies to
$B\Omega_{S^1}X$, and if the counit is an equivalence it applies to $X$.
No vanishing of the fundamental-group sheaf is required.
See Examples~\ref{example:bar-loop-completeness}--\ref{example:bar-loop-multiplicative-group}.
\end{remark}

\begin{example}[Classifying spaces]\label{example:bar-loop-completeness}
Let $G$ be a group scheme over $S$, viewed as a Nisnevich
sheaf of groups, and write
$BG=L_{\bA^1}^{\mathrm{spc}}B_{\mathrm{Nis}}G$.
The Nisnevich classifying sheaf $B_{\mathrm{Nis}}G$ is connected.
By Remark~\ref{remark:bar-loop-connectivity}, so is its motivic
localization $BG$, which is thus bar--loop complete. Examples include
$B\mathrm{GL}_n$, $B\mathrm{SL}_n$, $B\mathrm{Sp}_{2n}$,
$B\mathrm{PGL}_n$, and $B(\bG_m^r)$, as well as the classifying spaces
of tori, reductive group schemes, abelian schemes, and finite \'etale
group schemes over $S$. Here the classifying spaces are formed using
the Nisnevich topology.

Over every qcqs scheme $S$, the geometric models are
$B\bG_{m,S}\simeq\PP^\infty_S$ and
$B\mathrm{GL}_{n,S}\simeq\operatorname{Gr}_S(n,\infty)$.
Over $\operatorname{Spec}\mathbb Z$ these identifications are given by
\cite[\S4, Proposition~3.7]{MorelVoevodskyA1}. Pullback to $S$
preserves the motivic bar construction and the colimits defining the
geometric models.
\end{example}

\begin{example}[Motivic spheres]\label{example:bar-loop-spheres}
Write
$S^{p,q}=S^{p-q}\wedge(\bG_m,1)^{\wedge q}$ for $p\geq q\geq0$.
If $p>q$, the sphere before motivic localization is a simplicial
suspension in Nisnevich sheaves, so its sheaf of components is terminal.
By Remark~\ref{remark:bar-loop-connectivity}, its motivic localization
$S^{p,q}$ is bar--loop complete. This includes the simplicial
spheres $S^{n,0}$ for $n\geq1$, the projective line
$(\PP^1,\infty)\simeq S^{2,1}$, and all its positive smash powers.
\end{example}

\begin{example}[The multiplicative group]\label{example:bar-loop-multiplicative-group}
For every nonempty $S$, the pointed motivic space $(\bG_{m,S},1)$
fails the bar--loop criterion. Choose a residue field $k$ of $S$.
If the counit were an equivalence, pullback to $k$ would exhibit
$\bG_{m,k}$ as the realization in $\H(k)$ of a simplicial object
with terminal degree-zero term. This uses only preservation of
colimits and the terminal object by pullback. By taking its
realization in Nisnevich sheaves first and then localizing, as in
Remark~\ref{remark:bar-loop-connectivity}, this would make
$\bG_{m,k}$ connected. But $\bG_{m,k}$ is an $\bA^1$-invariant
sheaf of sets, since smooth $k$-schemes are reduced and polynomial
units over reduced rings are constant. Its coordinate is a section
over $\bG_{m,k}$ distinct from $1$, so its sheaf of components is
not terminal.
\end{example}

\subsection*{Assembly and the Whitehead spectrum}
\begin{proposition}\label{proposition:A-assembly}
Let $S$ be a qcqs base scheme. On the full subcategory of bar--loop
complete pointed motivic spaces in $\H_*(S)$, there is a natural
assembly transformation
\[
A(*)\wedge\Sigma^\infty_{\PP^1}(-)_+\longrightarrow A
\]
\end{proposition}

\begin{proof}
Use the Nisnevich bar $B_{\mathrm{Nis}}\Omega_{S^1}X$ of
Remark~\ref{remark:bar-loop-connectivity}.
The extension-of-scalars functor
\[
F_X:\mathcal D_S
\longrightarrow
\mathcal P_{\Sigma^\infty_{\PP^1}(\Omega_{S^1}X)_+},
\qquad
P\longmapsto P\wedge\Sigma^\infty_{\PP^1}(\Omega_{S^1}X)_+
\]
takes values in the indicated category by Example~\ref{moduleexample}.
It is exact and $\mathcal D_S$-linear, and
these structures are compatible with base change. On $F_X(P)$,
a loop $g$ acts by $\id_P\otimes L_g$, where $L_g$ is left
multiplication on the free right $\Sigma^\infty_{\PP^1}(\Omega_{S^1}X)_+$-module
on the tensor unit. Associativity makes $L_g$ a map of right modules,
and grouplikeness makes it an equivalence. The unit and multiplication coherences give a
linear natural action on $F_X$, compatible with pullback, and hence
a map of grouplike $\bE_1$-objects
\[
\Omega_{S^1}X\longrightarrow\operatorname{Aut}(F_X)
\]
Here $\operatorname{Aut}(F_X)$ is the Nisnevich sheaf of spaces of
natural self-equivalences of $F_X$. Delooping the action gives a
family of exact linear functors based at $F_X$, expressed by the map
\[
B_{\mathrm{Nis}}\Omega_{S^1}X\longrightarrow
\Mor_{\infty\Cat^{\mot}(S)}
\bigl(\mathcal D_S,\mathcal P_{\Sigma^\infty_{\PP^1}(\Omega_{S^1}X)_+}\bigr)
\]
Apply Lemma~\ref{lemma:parametrized-functor-pairing} to this family.
The source and target module categories have additive motivic
$K$-theories $A(*)$ and $A(X)$, respectively, giving
\[
A(*)\wedge
L_{\bA^1}^{\mathrm{st}}
\Sigma^\infty_{\PP^1}(B_{\mathrm{Nis}}\Omega_{S^1}X)_+
\longrightarrow A(X)
\]
By Lemma~\ref{lemma:A1-localization-products},
\[
L_{\bA^1}^{\mathrm{st}}\Sigma^\infty_{\PP^1}(B_{\mathrm{Nis}}\Omega_{S^1}X)_+
\simeq\Sigma^\infty_{\PP^1}(B\Omega_{S^1}X)_+
\]
The inverse of the bar--loop counit identifies the latter with
$\Sigma^\infty_{\PP^1}X_+$, as required.

For a pointed map $f:X\to Y$, the induced morphism of spherical
loop rings defines an extension-of-scalars functor carrying $F_X$ to
$F_Y$. Under this identification, the action transported from $F_X$ is
the restriction of the $\Omega_{S^1}Y$-action along $\Omega_{S^1}f$.
Indeed, extension of scalars sends left multiplication by a loop of $X$
to left multiplication by its image in the spherical loop ring of $Y$. Associativity of extension of
scalars supplies the coherence for compositions. Naturality of
Lemma~\ref{lemma:parametrized-functor-pairing}, of the localization
comparisons, and of the bar--loop counit therefore makes the resulting
assembly maps a natural transformation.
\end{proof}

\begin{definition}

Let $X$ be a pointed motivic space for which $B\Omega_{S^1}X\to X$ is an
equivalence.
The motivic Whitehead spectrum of $X$, denoted by $\Wh(X)$,
is the cofiber of the map
\[
\theta_X:\Sigma^\infty_{\PP^1}X_+
\simeq\tu_S\wedge\Sigma^\infty_{\PP^1}X_+
\xrightarrow{\ \eta\wedge\id\ }
A(*)\wedge\Sigma^\infty_{\PP^1}X_+
\xrightarrow{\ \mathrm{assembly}\ } A(X)
\]
Here $\eta:\tu_S\to A(*)$ is the unit.
\end{definition}

\subsection*{The cyclic bar construction}
The ordinary bar construction is distinct from the
cyclic bar construction.  If $M$ is an $\bE_1$-monoid in motivic spaces,
the cyclic bar construction is the realization
\[
B^{\mathrm{cyc}}M
:=
\left|[n]\longmapsto M^{\times(n+1)}\right|
\]
with the usual cyclic faces and degeneracies. For the spherical monoid ring, this bar computes the trace target over
each smooth parameter scheme.

\begin{lemma}
\label{lemma:cyclicbar}
Let $S$ be qcqs and let $M$ be an $\bE_1$-monoid in $\H(S)$. The
$\SH(S)$-enriched Hochschild coend of
$\mathcal P_{\Sigma^\infty_{\PP^1}M_+}(S)$ is naturally equivalent to
$\Sigma^\infty_{\PP^1}(B^{\mathrm{cyc}}M)_+$.
If $M$ is grouplike, there are natural maps
\[
BM\xlongrightarrow{s}B^{\mathrm{cyc}}M
\xlongrightarrow{p}BM
\]
such that $p\circ s=\id_{BM}$.
\end{lemma}

\begin{proof}
For $\mE=\Sigma^\infty_{\PP^1}M_+$,
Proposition~\ref{proposition:dualizable-relative-ring-bar} identifies
the enriched coend with the cyclic bar of $\mE$, compatibly with
pullback and extension of scalars. The suspension spectrum functor
preserves tensor products and realization, giving the asserted formula.

Suppose that $M$ is grouplike. The cyclic bar has the two-sided bar
description
\[
B^{\mathrm{cyc}}M\simeq B(*,M,M^{\mathrm{ad}})
\]
where $M^{\mathrm{ad}}$ denotes $M$ with the left conjugation action
$g\cdot x=gxg^{-1}$.
We describe the simplicial comparison before motivic localization.
For a group model, the degree-$n$ map is
\[
(m_0,\ldots,m_n)\longmapsto
(m_1,\ldots,m_n;\,m_0m_1\cdots m_n)
\]
Its inverse sends $(g_1,\ldots,g_n;x)$ to
$(xg_n^{-1}\cdots g_1^{-1},g_1,\ldots,g_n)$.
The cyclic last face sends $(m_0,\ldots,m_n)$ to
$(m_nm_0,m_1,\ldots,m_{n-1})$. Its product is $m_nxm_n^{-1}$, where
$x=m_0\cdots m_n$. This agrees with the last face of the action bar,
which drops $m_n$ and acts on $x$ by conjugation. The first and inner
faces preserve $x$ and, on the list $(m_1,\ldots,m_n)$, drop $m_1$ or
multiply adjacent entries, respectively. The degeneracies insert the unit.
For a grouplike $\bE_1$-object, the same comparison uses its coherent
multiplication and inversion, or equivalently its group model under
the bar--loop correspondence
\cite[Theorem~5.2.6.15]{lurie.higheralgebra} in Nisnevich sheaves.
The underlying Nisnevich object of $M$ is grouplike because the
inclusion of motivic spaces preserves finite products and loops.
Lemma~\ref{lemma:A1-localization-products} identifies the localization
of these bar constructions with their bars in $\H(S)$: localization
preserves finite products and geometric realizations. This gives the
asserted comparison internally in motivic spaces.

The unit is fixed under conjugation, so the maps
$*\to M^{\mathrm{ad}}\to *$ are $M$-equivariant.
In the two-sided bar, the induced section $s$ inserts the unit in the
conjugation coordinate, and the projection $p$ forgets that coordinate.
Hence $p\circ s=\id_{BM}$.
\end{proof}

\begin{lemma}
\label{lemma:trace-of-A-assembly}
Let $S$ be qcqs and $X$ a bar--loop complete pointed motivic space over
$S$. The pointwise comparison and the Dennis trace induce a natural map
\[
A(X)\longrightarrow
\Sigma^\infty_{\PP^1}(B^{\mathrm{cyc}}\Omega_{S^1}X)_+
\]
whose composite with $\theta_X$ is
\begin{equation}\label{equation:traced-assembly}
\Sigma^\infty_{\PP^1}X_+
\simeq\Sigma^\infty_{\PP^1}(B\Omega_{S^1}X)_+
\xrightarrow{\Sigma^\infty_{\PP^1}s_+}
\Sigma^\infty_{\PP^1}(B^{\mathrm{cyc}}\Omega_{S^1}X)_+ 
\end{equation}
\end{lemma}

\begin{proof}
For $\mE=\Sigma^\infty_{\PP^1}(\Omega_{S^1}X)_+$, compose the
pointwise Dennis trace with \eqref{equation:pointwise-ring-comparison}
for $N=\mE$ and the cyclic bar equivalence of Lemma~\ref{lemma:cyclicbar}.
Precomposing with the enriched comparison of
Section~\ref{section:AdditivemotivicKtheory} gives the stated map.
The compatibility with restriction is that of
Proposition~\ref{proposition:dualizable-relative-ring-bar}.

By enriched naturality the comparison carries the unit-restricted
assembly of Proposition~\ref{proposition:A-assembly} to the family
obtained by evaluating $F_X$ on $\tu_U$. This is
$u^*\Sigma^\infty_{\PP^1}(\Omega_{S^1}X)_+$, regarded as a right module
over itself, with loops acting by left multiplication. This action
extends to a map from the ordinary spherical group ring
$\bS[(\Omega_{S^1}X)(U)]$ to the ordinary endomorphism ring spectrum
of that module. The induced exact functor on perfect modules takes the
free module on the sphere and its loop action to the family just
described: it sends finite cell modules and retracts into the thick
subcategory generated by the free module over $U$. Naturality of the
ordinary Dennis trace thus reduces the calculation to the spherical
group ring. In the cyclic
nerve description of the ordinary Dennis trace, a string of
automorphisms is closed by the inverse of their composite
\cite[\S2, (2.10) and Lemma~2.11]{MadsenCyclotomicTrace}. For the displayed
family this calculation takes place in the full subcategory on the
free module on $\tu_U$. By Proposition~\ref{proposition:dualizable-relative-ring-bar},
its image in the cyclic bar is therefore
\[
(g_1,\ldots,g_n)\longmapsto
((g_1\cdots g_n)^{-1},g_1,\ldots,g_n)
\qquad (g_i\in(\Omega_{S^1}X)(U))
\]
in a simplicial group model of the section space of loops.
The product of the cyclic entries is the identity, so in the two-sided
bar description this is precisely the section $s$. These maps are
natural in $U$. Realizing the sectionwise bars, sheafifying, and applying
Lemma~\ref{lemma:A1-localization-products} gives
\eqref{equation:traced-assembly} under the bar--loop counit.
\end{proof}

\begin{theorem}
\label{theorem:Whiteheadsplitting}
Let $S$ be a qcqs scheme. For every bar--loop complete pointed motivic
space $X$ over $S$ there is a natural splitting in $\SH(S)$
\[
A(X)\simeq\Sigma^\infty_{\PP^1}X_+\oplus\Wh(X)
\]
\end{theorem}

\begin{proof}
We use the pointwise Dennis trace and
\eqref{equation:pointwise-ring-comparison} for the spherical loop
algebra of $X$. The retraction of $\theta_X$ is the composite
\[
A(X)\longrightarrow
\Sigma^\infty_{\PP^1}(B^{\mathrm{cyc}}\Omega_{S^1}X)_+
\xrightarrow{\Sigma^\infty_{\PP^1}p_+}
\Sigma^\infty_{\PP^1}(B\Omega_{S^1}X)_+
\xrightarrow{\simeq}\Sigma^\infty_{\PP^1}X_+ 
\]
The first map is that of Lemma~\ref{lemma:trace-of-A-assembly} and the
last is induced by the bar--loop counit. Under this counit,
\eqref{equation:traced-assembly} identifies the first map
precomposed with $\theta_X$ with $\Sigma^\infty_{\PP^1}s_+$.
Since $p s=\id$ by Lemma~\ref{lemma:cyclicbar}, the displayed composite
is a left inverse to $\theta_X$. Pairing it with the cofiber map to
$\Wh(X)$ gives the middle map from the cofiber sequence of $\theta_X$
to the split sequence for $\Sigma^\infty_{\PP^1}X_+\oplus\Wh(X)$.
The maps on the outer terms are identities, so the middle map is
an equivalence, naturally in $X$.
At the point both bars are terminal and the assembly functor is
extension of scalars along $\id_{\tu_S}$ by
Proposition~\ref{proposition:A-assembly}. Hence $\theta_*$ is the
sphere unit of $A(*)$.
\end{proof}

\subsection*{The pointwise sphere retraction}
For a smooth parameter scheme $U$, a family of spectra at the point
is an object of $\mathcal D_S(U)$. The dual is taken over $U$ itself
and commutes with pullback. Put
\[
\widetilde A_S(*)=\motiviclocalization{U\mapsto K(\mathcal D_S(U))}
\]
The classes of $\tu_U$ define the sphere unit
$\widetilde\eta:\tu_S\to\widetilde A_S(*)$.
Write $\widetilde\Wh_S(*)$ for its cofiber.

\begin{proposition}\label{prop:pointwise-sphere-retraction}
The sphere unit of $\widetilde A_S(*)$ admits a canonical retraction in
$\SH(S)$. The comparison $A(*)\to\widetilde A_S(*)$ from
Section~\ref{section:AdditivemotivicKtheory} sends the enriched sphere
unit to $\widetilde\eta$. The retraction of the enriched sphere unit in
Theorem~\ref{theorem:Whiteheadsplitting} is the composite of this
comparison with the pointwise retraction.
\end{proposition}

\begin{proof}
At $X=*$, the construction in Lemma~\ref{lemma:trace-of-A-assembly}
gives a map $\widetilde A_S(*)\to\tu_S$ before precomposing with
the enriched comparison. Over $U$, the ordinary Dennis trace takes
the class of $\tu_U$ to its identity \cite[Theorem~10.6]{blumberg2013a},
which coend evaluation sends to $\id_{\tu_U}$ by
Proposition~\ref{proposition:dualizable-relative-ring-bar}.
Adjunction gives the retraction of $\widetilde\eta$.
The unit compatibility follows from \eqref{eq:pointwise-k-comparison}.
Both bars at the point are terminal, so precomposing with this
comparison gives the retraction in Theorem~\ref{theorem:Whiteheadsplitting}.
\end{proof}

\subsection*{Comparison with Waldhausen's \texorpdfstring{$A$}{A}-theory}
\begin{proposition}\label{prop:betti-at-point}
Over $\mathbb C$, Waldhausen's $A_{\mathrm{top}}(*)$ is a retract
of both $\operatorname{Re}_{\mathrm B}A(*)$ and
$\operatorname{Re}_{\mathrm B}\widetilde A_{\bC}(*)$ through maps
under the sphere. Waldhausen's smooth Whitehead spectrum of a point,
the cofiber of the sphere unit in $A_{\mathrm{top}}(*)$, is a retract
of both $\operatorname{Re}_{\mathrm B}\Wh(*)$ and the Betti realization
of the cofiber of the sphere unit in $\widetilde A_{\bC}(*)$.
\end{proposition}

\begin{proof}
Apply Proposition~\ref{prop:pointwise-betti-retract} to $R=\tu_{\bC}$.
The lift is the identification of the constant sphere with $\tu_{\bC}$.
The definitions of $A(*)$ and $\widetilde A_{\bC}(*)$ identify the
motivic terms with the two versions of $K$-theory of $\mathcal D_{\mathbb C}$,
since $\mathcal P_{\tu_{\bC}}\simeq\mathcal D_{\mathbb C}$. The classical term is
$K(\Sp^\omega)\simeq A_{\mathrm{top}}(*)$ by
\cite{zbMATH03927168}. The retraction from $\operatorname{Re}_{\mathrm B}A(*)$
is the realized comparison followed by the retraction from
$\operatorname{Re}_{\mathrm B}\widetilde A_{\mathbb C}(*)$.
The sections take the sphere to the constant
sphere family, and evaluation on that family gives the sphere in
$\Sp^\omega$. The maps thus respect the sphere units. Taking their
cofibers gives the Whitehead retracts, since Betti realization
preserves cofibers.
\end{proof}

Remark~\ref{rem:betti-complement} detects classes in the complement of
the classical retract.

\subsection*{Dualizability for smooth proper schemes}
For a smooth proper morphism $f:X\to S$ over a qcqs scheme $S$,
the smooth projection formula gives
$(f_\sharp\tu_X)\otimes(-)\simeq f_\sharp f^*$. Its right adjoint is
$f_*f^*$. In particular the internal Hom from $f_\sharp\tu_X$ to
$\tu_S$ is $f_*\tu_X$. Under these identifications, the canonical map
\begin{equation}\label{equation:smooth-proper-duality}
f_*\tu_X\otimes T\longrightarrow
\underline{\operatorname{Hom}}_{\SH(S)}(f_\sharp\tu_X,T)
\simeq f_*f^*T
\end{equation}
is the projection map for $f_*$. It is an equivalence for all
$T\in\SH(S)$ by the projection formula for $f_!$ and properness.
Thus $f_\sharp\tu_X$ is dualizable with dual $f_!\tu_X$.

\subsection*{Quadratic covers}
\begin{example}[The deck transformation of a double cover]\label{example:double-cover-deck-class}
Over $U=\mathbb G_{m,\mathbb C}$, consider the double cover
$p\colon Y\to U$ defined by $z^2=t$. Its deck involution $\sigma$ is
given by $z\mapsto-z$.
Write $Y_+=Y\amalg U$ with the second summand as basepoint. By the
definition of smooth pushforward on representables, in $\SH(U)$ we have
\[
p_\sharp\tu_Y\simeq\Sigma^\infty_{\PP^1_U}Y_+
\]
Since $p$ is finite \'etale, this spectrum is dualizable by
\eqref{equation:smooth-proper-duality}.

\smallskip
\noindent\textbf{The parametrized class.} Tensoring with pullbacks of a dualizable spectrum over $U$ gives a
family of exact linear functors. Pairing with the sphere unit by
Lemma~\ref{lemma:parametrized-functor-pairing} gives
\[
\mathcal D_{\mathbb C}(U)^\simeq\longrightarrow
\Map_{\SH(\mathbb C)}(\Sigma^\infty_{\PP^1}U_+,A(*))
\]
The involution gives a loop at $p_\sharp\tu_Y$ whose square is
nullhomotopic by the composition simplex for $\sigma^2=\id$.
Translate the image loop to the zero component and subtract the
pullback of its restriction at $t=1$. The result is a class
$x\in\pi_{2,1}A(*)$, since $S^1\wedge(U,1)\simeq S^{2,1}$.
Reduction is a homomorphism, so $2x=0$.

\smallskip
\noindent\textbf{Descent of the deck transformation.} Over $Y$, the tautological root orders the two pulled-back sheets
as $(z,-z)$. On the \v{C}ech nerve the changes of ordering compose
as permutations and commute with the deck transposition. By naturality
of the parametrized object-class map, sending each sheet to a sphere
and each permutation to the corresponding permutation of summands
recovers the original family and its deck loop on this nerve.
The analytic \v{C}ech nerve realizes to $U(\mathbb C)$ because the
cover admits local sections. Hence the realized family with its loop
factors through the groupoid of finite sets and bijections. Its map to
$\Omega^\infty\operatorname{Re}_{\mathrm B}A(*)$ is induced by the
direct-sum-preserving constant-family construction. Group completion
gives the infinite loop space of the sphere by the
Barratt--Priddy--Quillen theorem \cite[\S4]{BarrattPriddy}. The singleton
represents the sphere unit, so the resulting spectrum map is the unit.
The reductions defining $x$ therefore land in the sphere summand of
$\pi_2\operatorname{Re}_{\mathrm B}A(*)$.

\smallskip
\noindent\textbf{Detection in real $K$-theory.} Let $a,b$ be the degree-one mod-two cohomology generators from the
parameter and automorphism circles, respectively, and let $L_c$ denote
the real line bundle with first Stiefel--Whitney class $c$. The unit
map to real $K$-theory sends a finite set to its real permutation
representation. Both monodromies transpose the sheets, so the real permutation bundle on
the torus is $\mathbb R\oplus L_{a+b}$. Reduction along both circles gives
the virtual bundle $L_{a+b}-L_a-L_b+\mathbb R$. Its total
Stiefel--Whitney class is $(1+a+b)/((1+a)(1+b))=1+ab$ since $a^2=b^2=0$.
Thus the realized sphere class is the nonzero Hopf square, and $x$ has
exact order two. By \cite[(1.2), $n=1$]{RSOFirstStems}, the unit map
$\pi_{2,1}\tu_{\mathbb C}\to\pi_{2,1}f_0\mathrm{KQ}_{\mathbb C}$
is surjective with kernel $\mathbb C^\times/(\mathbb C^\times)^{24}=0$.
The group on the right agrees with $\pi_{2,1}\mathrm{KQ}_{\mathbb C}$
by nonnegativity of the weight. The latter is $\mathbb Z/2$ by
\cite[following Proposition~4.4]{AROEffectiveHermitian}, since
$S^{2,1}$ is very effective.
The product of the motivic and constant topological Hopf maps realizes
to the Hopf square, so it is the sphere coordinate of $x$. The Whitehead
projection of $x$ vanishes after complex Betti realization. Does the
image of $x$ in $\pi_{2,1}\Wh(*)$ vanish?
\end{example}

\begin{remark}[Local Whitehead boundaries of quadratic covers]\label{remark:quadratic-cover-local-boundary}
Let $C$ be a smooth integral complex curve, let $c\in C$ be a closed
point, and let $f\in\mathbb C(C)^\times$. Choose an open neighborhood
$V$ of $c$ on which $f$ is invertible away from $c$, and put
$W=V\setminus\{c\}$. The double cover $z^2=f$ over $W$ and its
involution define a loop class in
$[S^1\wedge\Sigma^\infty_{\PP^1}W_+,A(*)]$ as in
Example~\ref{example:double-cover-deck-class}. Its localization boundary
is the image under the connecting homomorphism
\[
[S^1\wedge\Sigma^\infty_{\PP^1}W_+,A(*)]
\longrightarrow[\Sigma^\infty_{\PP^1}(V/W),A(*)]
\cong\pi_{2,1}A(*)
\]
where the final isomorphism uses homotopy purity and a local parameter
at $c$. The boundary is zero for $\operatorname{ord}_c(f)$ even and
is the class $x$ of Example~\ref{example:double-cover-deck-class}
for $\operatorname{ord}_c(f)$ odd.

Indeed, write $f=s^m v$ near $c$, where $s$ is a local parameter,
$m=\operatorname{ord}_c(f)$, and $v$ is a unit. Adjoin a square root
of $v$ and choose the point over $c$ corresponding to one of the two
square roots of $v(c)$. Removing the other point gives a Nisnevich
neighborhood of $c$. On its punctured complement, division by the
chosen square root of $v$ and by $s^{\lfloor m/2\rfloor}$ identifies
the cover, together with its involution, with the split double cover
when $m$ is even and with $z^2=s$ when $m$ is odd. This also applies
when $m<0$. In the even case the loop class is Nisnevich-locally
represented by the constant transposition, which extends across $c$
and has zero boundary. In the odd case, after shrinking the neighborhood, $s$ gives an
\'etale map to $\mathbb A^1$ whose fiber over $0$ is $c$. Nisnevich
excision and homotopy purity identify the localization cofiber with
$\mathbb A^1/(\mathbb A^1\setminus\{0\})$ and the boundary with that
of Example~\ref{example:double-cover-deck-class}
\cite[\S3, Theorem~2.23]{MorelVoevodskyA1}. The boundary sign is
immaterial since $2x=0$.

Consequently, the loop class in $A$-theory extends across $c$ exactly
when $\operatorname{ord}_c(f)$ is even. At every odd zero or pole its
Whitehead boundary is the image of $x$ in $\pi_{2,1}\Wh(*)$.
\end{remark}

\subsection*{Whitehead classes of dualizable spectra}
We now consider object classes at the point.
\begin{lemma}\label{lem:dualizable-euler}
Tensoring with dualizable motivic spectra defines a homomorphism
$\kappa:K_0(\mathcal D_S(S))\longrightarrow\pi_{0,0}A(*)$ taking
$[\tu_S]$ to $\eta_*(1)$.
\end{lemma}

\begin{proof}
For $X\in\mathcal D_S(S)$, tensoring over $U$ with $X|_U$ defines
a $\mathcal D_S$-linear exact endofunctor of $\mathcal D_S$ compatible
with restriction. Apply additive motivic $K$-theory and evaluate on
the unit class. A cofiber sequence $X\to Y\to Z$ gives a functor
to the arrow category of $\mathcal D_S$ by tensoring with $X\to Y$.
By the Additivity Principle of Remark~\ref{remark:additivityprinciple-motivic},
the target functor induces the sum of the maps induced by the source
and cofiber functors. Evaluation on the unit gives the Grothendieck
relation. Tensoring with $\tu_S$ induces the identity.
\end{proof}

\begin{proposition}\label{prop:module-whitehead-class}
For an associative motivic ring spectrum $R$ over a qcqs scheme $S$,
there is an object-class homomorphism
\[
\kappa_R:K_0(\mathcal P_R(S))\longrightarrow\pi_{0,0}K_{\add}^{\mot}(R)
\]
Extension along $R\to R'$ takes $\kappa_R([M])$ to
$\kappa_{R'}([M\otimes_R R'])$. In particular, extension along the
unit of $R$ induces $r_R:A(*)\to K_{\add}^{\mot}(R)$ with
\[
(r_R)_*\kappa([X])=\kappa_R([X\otimes R])\qquad(X\in\mathcal D_S(S))
\]
\end{proposition}

\begin{proof}
For $M\in\mathcal P_R(S)$, the functors $T\mapsto T\otimes M|_U$
give a linear exact morphism $\mathcal D_S\to\mathcal P_R$ by
Example~\ref{moduleexample}. Evaluation on the unit and the arrow-category
argument of Lemma~\ref{lem:dualizable-euler} give $\kappa_R$.
Extension of scalars commutes with restriction and takes each generator
$T\otimes R|_U$ to $T\otimes R'|_U$. Exactness and preservation of
retracts therefore give a functor $\mathcal P_R\to\mathcal P_{R'}$.
Postcomposition takes the functor for $M$ to the one for
$M\otimes_R R'$, proving both formulas.
\end{proof}

\begin{definition}
\label{def:whitehead-class-map}
Let $q:A(*)\to\Wh(*)$ be the canonical map in the cofiber
sequence defining the motivic Whitehead spectrum of the point.
The \emph{Whitehead class map} is the composite
\[
\delta:K_0(\mathcal D_S(S))\xrightarrow{\kappa}\pi_{0,0}A(*)
\xrightarrow{q_*}\pi_{0,0}\Wh(*)
\]
\end{definition}
Since $q\eta=0$ and $\epsilon\eta=\id$ for the point retraction
$\epsilon$ of Theorem~\ref{theorem:Whiteheadsplitting},
$\delta([\tu_S])=0$ and $\epsilon_*\kappa([\tu_S])=1$.

\begin{proposition}
\label{prop:whitehead-defect-universal}
Let $\epsilon$ be the point retraction of Theorem~\ref{theorem:Whiteheadsplitting}.
With $q:A(*)\to\Wh(*)$ the cofiber map, the pair
$(\epsilon,q)$ gives a splitting $A(*)\simeq\tu_S\oplus\Wh(*)$.
Let $\iota:\Wh(*)\to A(*)$ be the second-summand inclusion under this
splitting. On homotopy groups, this gives
\[
\pi_{0,0}A(*)\cong
\eta_*\pi_{0,0}\tu_S\oplus\iota_*\pi_{0,0}\Wh(*),
\qquad
\iota_*\pi_{0,0}\Wh(*)=\ker(\epsilon_*)
\]
Moreover, $\iota_*q_*=\id-\eta_*\epsilon_*$.
For every abelian group $B$ and homomorphism
$\varphi:\pi_{0,0}A(*)\to B$ with $\varphi\eta_*=0$, there is a unique
homomorphism $\overline\varphi:\pi_{0,0}\Wh(*)\to B$ such that
\[
\varphi=\overline\varphi\circ q_* ,
\qquad \varphi\circ\kappa=\overline\varphi\circ\delta
\]
\end{proposition}

\begin{proof}
In the splitting $(\epsilon,q)$, the projection onto the Whitehead
summand is $\iota q=\id-\eta\epsilon$. Thus
$\overline\varphi=\varphi\iota_*$ satisfies $\overline\varphi q_*=\varphi$,
and $q_*\iota_*=\id$ gives uniqueness. Precomposition with $\kappa$
gives the second factorization.
\end{proof}

\begin{corollary}\label{corollary:field-whitehead-euler}
For a qcqs scheme $S$ and $X\in\mathcal D_S(S)$, the point
retraction satisfies
\[
\epsilon_*\kappa([X])=\operatorname{tr}(\id_X)
\quad\text{in }\operatorname{End}_{\SH(S)}(\tu_S)
\]
Consequently $\kappa([X])=\eta_*\operatorname{tr}(\id_X)+\iota_*\delta([X])$.

Write $\chi:K_0(\mathcal D_S(S))\to\pi_{0,0}\tu_S$ for the Euler
characteristic. The map $\kappa$ is injective, respectively surjective,
if and only if the induced homomorphism
\[
\begin{aligned}
K_0(\mathcal D_S(S))/\mathbb Z[\tu_S]
&\longrightarrow
\bigl(\pi_{0,0}\tu_S/\mathbb Z\,\id_{\tu_S}\bigr)
\oplus\pi_{0,0}\Wh(*)\\
\bar x&\longmapsto
\bigl(\overline{\chi(x)},\delta(x)\bigr)
\end{aligned}
\]
is injective, respectively surjective. If $\pi_{0,0}\tu_S$ is
generated by $\id_{\tu_S}$, this is the map induced by $\delta$ to
$\pi_{0,0}\Wh(*)$. In particular this holds over $\mathbb C$, since
$\mathrm{GW}(\mathbb C)\cong\mathbb Z$.
\end{corollary}

\begin{proof}
By enriched naturality the pointwise comparison carries the class
defined by tensoring with $X$ to the ordinary object class of $X$ over
$S$, mapped into $\widetilde A_S(*)$. The ordinary Dennis trace takes
that class to the identity of $X$. In the point retraction of
Proposition~\ref{prop:pointwise-sphere-retraction}, the enriched coend
evaluation takes this identity to
\[
\tu_S\xrightarrow{\mathrm{coev}}X\otimes X^\vee
\xrightarrow{\mathrm{sym}}X^\vee\otimes X
\xrightarrow{\mathrm{ev}}\tu_S
\]
This is the categorical trace. The second formula follows from
Proposition~\ref{prop:whitehead-defect-universal}.

By additivity of trace the splitting identifies $\kappa(x)$ with
$(\chi(x),\delta(x))$ for every $x\in K_0(\mathcal D_S(S))$.
In particular $[\tu_S]$ maps to $(\id_{\tu_S},0)$.
For nonempty $S$, pull back to a residue field $k$ and apply the unit
of algebraic $K$-theory. The resulting homomorphism to
$\pi_{0,0}KGL_k=K_0(k)\cong\mathbb Z$ sends $\id_{\tu_S}$ to $1$.
Thus $\kappa$ identifies the cyclic subgroup generated by $[\tu_S]$
with the one generated by $(\id_{\tu_S},0)$. For empty $S$ both
subgroups are zero. The snake lemma applied to the two quotient
sequences identifies the kernel and cokernel of $\kappa$ with those
of the displayed homomorphism. Over $\mathbb C$, the scalar
identification of Remark~\ref{rem:degree-zero-whitehead-problem}
sends $\id_{\tu_{\mathbb C}}$ to the class of the rank-one unit
form, which generates $\mathrm{GW}(\mathbb C)$.
\end{proof}

\begin{remark}
\label{rem:degree-zero-whitehead-problem}
For a field $k$, Morel's computation
\cite[Corollary~4.11]{MorelICM} identifies the scalar group in
Corollary~\ref{corollary:field-whitehead-euler} with $\mathrm{GW}(k)$.
\end{remark}

\begin{remark}[Euler-zero representatives of Whitehead classes]\label{remark:euler-zero-representatives}
Under the identification of Remark~\ref{rem:degree-zero-whitehead-problem},
Betti realization over $\mathbb C$ induces the rank isomorphism
$\mathrm{GW}(\mathbb C)\cong\mathbb Z$. Since realization preserves
categorical traces, $\chi$ computes the Euler characteristic of the
Betti realization. For $x\in\ker\chi$,
Corollary~\ref{corollary:field-whitehead-euler} gives
$\kappa(x)=\iota_*\delta(x)$. In particular, the elements
\[
[\Sigma^{2n,n}\tu_{\mathbb C}]-[\tu_{\mathbb C}],\qquad
[\Sigma^\infty_{\PP^1}C_+]-(2-2g)[\tu_{\mathbb C}],\qquad
[\Sigma^\infty_{\PP^1}X_+]-24[\tu_{\mathbb C}]
\]
of $\ker\chi$ represent the Whitehead classes of a motivic sphere,
a smooth projective connected complex curve $C$ of genus $g$, and a
projective complex K3 surface $X$, respectively. Here $n\in\mathbb Z$,
and the Euler characteristic of $X$ is computed in
Example~\ref{example:whitehead-equal-betti}. For a complex elliptic
curve $E$ and $r\geq1$, the class
$[\Sigma^\infty_{\PP^1}(E^r)_+]$ already belongs to $\ker\chi$ by
multiplicativity of the Euler characteristic.
\end{remark}

\begin{proposition}\label{prop:variety-whitehead-classes}
Let $k$ be a field of characteristic zero. For a separated finite-type
$k$-scheme $X$, write $f:X\to\operatorname{Spec}(k)$ for its structure
morphism and $[X]=[X_{\mathrm{red}}]$ in $K_0(\operatorname{Var}_k)$.
The assignment
\[
[X]\longmapsto[(f_!\tu_X)^\vee]
\]
defines a ring homomorphism
\[
K_0(\operatorname{Var}_k)\longrightarrow K_0(\mathcal D_k(k))
\]
For smooth proper $X$, its image is
$[\Sigma^\infty_{\PP^1}X_+]$. Since $\delta([\tu_k])=0$,
composition with $\delta$ factors through a homomorphism of abelian groups
\[
K_0(\operatorname{Var}_k)/\mathbb Z[\operatorname{Spec}k]
\longrightarrow\pi_{0,0}\Wh(*)
\]
sending $[\mathbb A^n_k]-1$ to $\delta([\Sigma^{2n,n}\tu_k])$.
\end{proposition}

\begin{proof}
The motivic six operations, including localization, base change, and
projection formula, are established by Ayoub
\cite{WhiteheadAyoubSixI,WhiteheadAyoubSixII} and Cisinski--D\'eglise
\cite[Theorem~2.4.50]{WhiteheadCD}.
The localization triangle for the closed immersion
$X_{\mathrm{red}}\hookrightarrow X$ with empty open complement gives
$f_!\tu_X\simeq(f|_{X_{\mathrm{red}}})_!\tu_{X_{\mathrm{red}}}$.
Over the characteristic-zero field $k$, the reduced scheme admits a
finite stratification by smooth locally closed subschemes, obtained by
successively taking smooth loci. For a smooth stratum with structure map
$a:V\to\operatorname{Spec}(k)$, smooth purity identifies $a_!\tu_V$ with
$a_\sharp$ applied to the inverse Thom twist of $\tu_V$ by the tangent
bundle of $V$. This twist is compact
because it is invertible and the tensor unit is compact. The functor
$a_\sharp$ preserves compact objects since $a^*$ preserves filtered
colimits. Localization along the strata and closure of compact objects
under cofibers give compactness of $f_!\tu_X$. By
Remark~\ref{remark:compact-rigid-bases}, this object is dualizable, so its
dual belongs to $\mathcal D_k(k)$.
For a closed subscheme $Z\subset X$ with open complement $U$, push
the localization triangle forward to $k$ by $f_!$. This expresses the
compact-support class of $X$ as the sum of those of $U$ and $Z$.
Dualizing reverses the cofiber sequence and yields the scissors
relation for the dual classes. If
$g:Y\to\operatorname{Spec}(k)$ is another structure map and
$\operatorname{pr}_X:X\times_k Y\to X$ is the projection, base change
gives $(\operatorname{pr}_X)_!\tu_{X\times_k Y}\simeq f^*g_!\tu_Y$.
The projection formula then gives
$(f\times_k g)_!\tu_{X\times_k Y}\simeq f_!\tu_X\otimes g_!\tu_Y$.
Dualizing proves multiplicativity. The point maps to the tensor unit.
For a smooth proper morphism $f:X\to S$ with $S$ qcqs,
\eqref{equation:smooth-proper-duality} identifies $f_!\tu_X$ as the
dual of $f_\sharp\tu_X$. Biduality gives
$(f_!\tu_X)^\vee\simeq f_\sharp\tu_X=\Sigma^\infty_{\PP^1}X_+$.
Since $\delta([\tu_k])=0$, the composite factors through the quotient
by the class of the point. For a vector bundle $p:V\to S$ over any qcqs $S$, the relative
tangent bundle is $p^*V$. Smooth purity
\cite[Theorem~2.4.50(3)]{WhiteheadCD} and the projection formula give
\[
p_!\tu_V\simeq\operatorname{Th}_S(-V)\otimes p_\sharp\tu_V
\simeq\operatorname{Th}_S(-V),
\]
since scalar multiplication contracts $V$ onto the zero section.
Dualizing gives $\operatorname{Th}_S(V)$. For the trivial rank-$n$ bundle
over $k$ this is $\Sigma^{2n,n}\tu_k$. The formula follows from $\delta([\tu_k])=0$.
\end{proof}

\begin{remark}
For nonproper varieties, the dual compact-support construction need not
agree with the ordinary suspension spectrum. For example,
$\Sigma^\infty_{\PP^1}\mathbb A^1_{k,+}\simeq\tu_k$, whereas the
compact-support construction sends $[\mathbb A^1_k]$ to
$[\Sigma^{2,1}\tu_k]$.
\end{remark}

\subsection*{Hochschild homology of Chow motives}

The following calculation identifies a target for the Hochschild homology
comparisons of Section~\ref{section:ring-cyclic-comparison}, used below
to distinguish elliptic identity classes. Write $\SH(\mathbb C)_{\mathbb Q}^\omega$
for the compact objects of
$\SH(\mathbb C)_{\mathbb Q}$.

\begin{proposition}\label{prop:whitehead-chow-comparison}
There is an isomorphism
\[
\pi_0\operatorname{THH}\bigl(\SH(\mathbb C)_{\mathbb Q}^\omega\bigr)
\cong HH_0\bigl(\operatorname{Chow}(\mathbb C;\mathbb Q)\bigr)
\]
For a Chow motive $P$, the isomorphism takes the class represented by
the degree-zero simplex $\id_P$ in topological Hochschild homology to the class of the same
endomorphism in the Hochschild quotient.
\end{proposition}

\begin{proof}

The rational motivic comparison identifies
$\SH(\mathbb C)_{\mathbb Q}^\omega$ with geometric rational motives
\cite[Example~5.3.35, Corollary~16.2.14, Proposition~15.1.4, and Corollary~16.1.6]{WhiteheadCD}.
The bounded Chow weight structure has negative heart
$\operatorname{Chow}(\mathbb C;\mathbb Q)$, and its heart thickly
generates the compact category
\cite[Proposition~6.5.3 and \S6.6]{WhiteheadBondarko}.
For Chow motives $P$ and $Q$, their mapping spectrum in the stable
category of geometric rational motives is connective, by negativity
of the Chow heart.
Morita invariance of $\operatorname{THH}$ under thick generation
(see page~\pageref{paragraph:pointwise-dennis-trace}) reduces the
calculation to this connective spectral subcategory. By the spectral
cyclic bar definition, its THH is the realization of the simplicial
spectrum whose degree $n$ term is the colimit of
\[
\operatorname{map}(P_0,P_1)\wedge\cdots\wedge
\operatorname{map}(P_n,P_0)
\]
over tuples in the core of the Chow subcategory.
The mapping spectra are connective, and $\pi_0$ preserves colimits
of connective spectra. Thus $\pi_0$ of the realization is the
coequalizer of the two faces on $\pi_0$ from degree one to degree zero.

In degree zero the core colimit identifies endomorphisms under
conjugation by isomorphisms. In degree one the smash product has
$\pi_0$ given by
$\operatorname{Hom}(P,Q)\otimes_{\mathbb Q}\operatorname{Hom}(Q,P)$,
since the mapping spectra are connective and their homotopy groups
are rational. The two faces of $f\otimes g$ are $gf$ and $fg$.
The coequalizer of the two faces therefore imposes the relations
$[gf]_P=[fg]_Q$. These relations also account for the
degree-zero conjugation relations: for an isomorphism $u:P\to Q$
and an endomorphism $h$ of $P$, take $f=u$ and $g=hu^{-1}$.
Hence
\[
\pi_0\operatorname{THH}\bigl(\SH(\mathbb C)_{\mathbb Q}^\omega\bigr)
\cong
\frac{\displaystyle\bigoplus_{[P]}\operatorname{End}(P)}
{\displaystyle\langle[gf]_P-[fg]_Q\rangle}
\]
Here $P,Q$ range over Chow motives,
$\operatorname{End}(P)$ denotes endomorphisms in
$\operatorname{Chow}(\mathbb C;\mathbb Q)$, and the relations range
over morphisms $f:P\to Q$ and $g:Q\to P$.
The quotient is $HH_0$ of the Chow category. The inclusion of Chow motives preserves the degree-zero class represented
by $\id_P$.
\end{proof}

With compact coefficients, Proposition~\ref{proposition:global-sections-ordinary-thh} identifies
$\pi_{0,0}\MHH(\SH^\omega)$ with the zeroth homotopy group of the
topological Hochschild homology of $\SH(\mathbb C)^\omega$.
Rationalization preserves compact objects because its right adjoint
preserves filtered colimits. The exact functor $Y\mapsto Y_{\mathbb Q}$ on compact categories induces
a map on topological Hochschild homology. Taking $\pi_0$ and
applying Proposition~\ref{prop:whitehead-chow-comparison} gives a homomorphism
\begin{equation}\label{equation:motivic-hochschild-chow-trace}
\pi_{0,0}\MHH(\SH^\omega)
\longrightarrow HH_0\bigl(\operatorname{Chow}(\mathbb C;\mathbb Q)\bigr)
\end{equation}
This homomorphism sends the identity class of a compact motivic
spectrum whose rationalization is a Chow motive to the identity class
of that motive.
\subsection*{Detection of Whitehead classes over \texorpdfstring{$\mathbb C$}{C}}
We construct numerical invariants for dualizable coefficients directly
from relative Hodge realization.

\begin{theorem}\label{theorem:whitehead-betti-hodge}
Over $\mathbb C$, for every $j\ge0$ and every $a,b\ge0$ with $a+b>0$ there are
homomorphisms
\[
D_j:\pi_{0,0}\Wh(*)_{\mathbb Q}\longrightarrow\mathbb Q,
\qquad
D^{a,b}:\pi_{0,0}\Wh(*)_{\mathbb Q}\longrightarrow\mathbb C
\]
such that, for every smooth projective complex variety $X$ and $j>0$,
\[
D_j\bigl(\delta([\Sigma^\infty_{\PP^1}X_+])_{\mathbb Q}\bigr)
=\dim_{\mathbb Q}H_j(X(\mathbb C);\mathbb Q)
\]
while
\[
D_0\bigl(\delta([\Sigma^\infty_{\PP^1}X_+])_{\mathbb Q}\bigr)
=\dim_{\mathbb Q}H_0(X(\mathbb C);\mathbb Q)
-\chi(\Sigma^\infty_{\PP^1}X_+)
\]
Moreover,
\[
D^{a,b}\bigl(\delta([\Sigma^\infty_{\PP^1}X_+])_{\mathbb Q}\bigr)
=h^{a,b}(X)
\]
In particular, if $X$ is nonempty and equidimensional of positive dimension,
its Whitehead class has infinite order.
\end{theorem}

\begin{proof}
\textbf{Hodge realization.} We construct the functionals first on the additive motivic $K$-theory
of the rational sphere. Over a smooth complex parameter scheme $U$,
an object $P\in\mathcal P_{\tu_{\mathbb C,\mathbb Q}}(U)$ is dualizable
in rational motivic spectra over $U$. Indeed, rationalization takes
the dualizable generators to dualizable objects, and dualizability
is thick and Nisnevich local. Rational \'etale motivization takes the
dual of $P$ to a dualizable motive over $U$. The unit of rational
\'etale motives is compact, so this motive is compact by tensor--Hom
adjunction and hence constructible. Tubach's symmetric monoidal Hodge
realization \cite[\S3 and Theorem~6.5]{TubachHodgeRealisation} therefore
takes it to the bounded derived category of mixed Hodge modules over
$U$. Both functors commute with pullback, and the realized object is
dualizable in the ind-completed Hodge category.

For $u\in U(\mathbb C)$ write $H^i_u$ for the degree-$i$ cohomology
of the derived fiber of the realized dual of $P$, a rational mixed Hodge
structure. Associate to $P$
the following Laurent polynomial at $u$:
\[
\sum_{i,a,b}(-1)^{i+a+b}
 \dim_{\mathbb C}\operatorname{gr}_F^a
 \operatorname{gr}_{a+b}^W(H^i_u)_{\mathbb C}\,x^ay^b 
\]
Duality reverses triangles. The long exact sequence of fiber cohomology
and strictness of both filtrations on mixed Hodge structures give
additivity of this alternating sum. Its coefficients are locally
constant on $U(\mathbb C)$. Indeed, the underlying rational sheaf complex
is dualizable, so locally it is a constant perfect complex by the
stalk and duality argument in Proposition~\ref{prop:pointwise-betti-retract},
applied to rational complexes. On a smooth component of complex dimension
$d$, the perverse cohomology sheaves of such a complex have underlying
local systems shifted by $d$. Thus its perverse cohomology Hodge modules
are admissible variations by \cite[Theorem~3.27 and the subsequent remark]{SaitoMixed}.
For a smooth Hodge module corresponding to a variation on this
component, its derived fiber is the fiber of the variation shifted by
$d$. The ranks of the Hodge bundles on each weight-graded piece of
the variation are locally constant. Additivity applied to the finite
perverse truncation filtration gives local constancy for the original
complex. This argument is local on smooth affine opens.

\smallskip
\noindent\textbf{Compatibility with motivic families.} The polynomial gives a homomorphism from $K_0$ to the locally constant
functions on $U(\mathbb C)$ with values in $\mathbb Q[x^{\pm1},y^{\pm1}]$.
It commutes with pullback because the derived fiber of a pullback is
the derived fiber at the image point. Truncate connective $K$-theory
to $H K_0$, apply the homomorphism, and pull back the resulting
cochains along $U(\mathbb C)\to\pi_0(U(\mathbb C))$. This gives the
natural map of spectra
\[
K(\mathcal P_{\tu_{\mathbb C,\mathbb Q}}(U))
\longrightarrow
\operatorname{map}_{\Sp}\bigl(\Sigma^\infty_+ U(\mathbb C),
H(\mathbb Q[x^{\pm1},y^{\pm1}])\bigr)
\]
As in Proposition~\ref{prop:pointwise-betti-retract}, the cochain
presheaf on the right is the right-adjoint image of
$H(\mathbb Q[x^{\pm1},y^{\pm1}])$ under motivic localization followed
by complex Betti realization. Adjunction gives a map from the Betti
realization of pointwise $K$-theory to that spectrum. Precomposing
with the realized comparison \eqref{eq:pointwise-k-comparison} gives a
map out of $\operatorname{Re}_{\mathrm B}K_{\add}^{\mot}
(\tu_{\mathbb C,\mathbb Q})$. The comparison sends the unit to its
ordinary object class. Naturality for the functor defining
$\kappa_{\tu_{\mathbb C,\mathbb Q}}$ in
Proposition~\ref{prop:module-whitehead-class} then identifies the value
on each global object class with its polynomial at
$U=\operatorname{Spec}\mathbb C$. In particular the unit has polynomial $1$.

\smallskip
\noindent\textbf{Whitehead classes.} Precomposing with the Betti realizations of the Whitehead summand
inclusion and extension of scalars gives the composite
\[
\operatorname{Re}_{\mathrm B}\Wh(*)
\xrightarrow{\operatorname{Re}_{\mathrm B}\iota}
\operatorname{Re}_{\mathrm B}A(*)
\longrightarrow
\operatorname{Re}_{\mathrm B}K_{\add}^{\mot}(\tu_{\mathbb C,\mathbb Q})
\longrightarrow H(\mathbb Q[x^{\pm1},y^{\pm1}])
\]
The target is rational, and Betti realization preserves rationalization.
The composite therefore extends canonically to
$\operatorname{Re}_{\mathrm B}(\Wh(*)_{\mathbb Q})$. Applying Betti
realization to maps from $\tu_{\mathbb C}$ and composing with this
extension gives the polynomial functional on
$\pi_{0,0}(\Wh(*)_{\mathbb Q})$.
For $X$ smooth projective the dual of its
suspension spectrum realizes to the cohomology complex of $X$:
for its structure map $f$, the dual of $f_\sharp\tu_X$ is $f_*\tu_X$.
The group $H^i(X)$ is pure of weight $i$, so the sign in the polynomial
is positive on every nonzero term. On the motivic sphere
$\Sigma^{2n,n}\tu_{\mathbb C}$ the dual realizes to
$\mathbb Q(-n)[-2n]$, giving $(xy)^n$ for every $n\in\mathbb Z$.
Thus the coefficient of $x^ay^b$ gives the Hodge functional
(with values included in $\mathbb C$). Summing the coefficients with
$a+b=j$ gives the degree-$j$ Betti functional by Hodge decomposition
and the equality of Betti homology and cohomology dimensions. Each
Laurent polynomial has finite support, so the sum is defined on
every class. By Proposition~\ref{prop:whitehead-defect-universal}
and Corollary~\ref{corollary:field-whitehead-euler}, the inclusion sends
$\delta([P])$ to $\kappa([P])-\eta_*\chi([P])$. Over $\mathbb C$,
the Euler characteristic is an integer under
$\pi_{0,0}\tu_{\mathbb C}\simeq\mathbb Z$. The unit has polynomial $1$,
so the polynomial of the Whitehead class is the polynomial of the
object class minus $\chi([P])$. For $P=\Sigma^\infty_{\PP^1}X_+$
this gives the correction for $D_0$ and leaves the positive-degree
formulas unchanged.
If $X$ is nonempty, smooth projective, and of pure dimension $d>0$,
Poincar\'e duality identifies $H_{2d}(X(\mathbb C);\mathbb Q)$ with
$H^0(X(\mathbb C);\mathbb Q)$.
Its dimension is therefore the positive number of connected components
of $X(\mathbb C)$. The formula for $D_{2d}$ consequently gives a
nonzero image of the rationalized Whitehead class. Hence the integral
Whitehead class has infinite order, since every torsion class vanishes
after rationalization.
\end{proof}

\begin{corollary}\label{corollary:whitehead-K3-nonTate}
Let $X$ be a smooth projective K3 surface over $\mathbb C$.
Its rationalized Whitehead class
$\delta([\Sigma^\infty_{\PP^1}X_+])_{\mathbb Q}$ lies outside the
$\mathbb Q$-linear span of the rationalized Whitehead classes of the
motivic spheres $\Sigma^{2n,n}\tu_{\mathbb C}$, $n\in\mathbb Z$.
\end{corollary}

\begin{proof}
The detector $D^{2,0}$ of Theorem~\ref{theorem:whitehead-betti-hodge}
takes value $h^{2,0}(X)=1$ on the K3 class. Both the Tate motives
and the unit motive subtracted with its Euler-characteristic coefficient
in forming their Whitehead classes have only diagonal Hodge types.
Thus $D^{2,0}$ vanishes on the span of these sphere classes.
\end{proof}

\begin{corollary}\label{corollary:whitehead-tate-independence}
For $m,n\ge1$, the rationalized Whitehead classes of the motivic
spheres $\Sigma^{2n,n}\tu_{\mathbb C}$ satisfy
\[
D_{2m}\bigl(\delta([\Sigma^{2n,n}\tu_{\mathbb C}])_{\mathbb Q}\bigr)
=\begin{cases}1&m=n\\0&m\ne n\end{cases}
\]
Consequently, the rationalized classes for $n\ge1$ are linearly
independent over $\mathbb Q$, and the integral classes
$\delta([\Sigma^{2n,n}\tu_{\mathbb C}])$, $n\ge1$,
generate a free abelian subgroup of $\pi_{0,0}\Wh(*)$.
\end{corollary}

\begin{proof}
Under rational motivization, $\Sigma^{2n,n}\tu_{\mathbb C}$ is the Tate motive
$\mathbb Q(n)[2n]$, with one-dimensional Betti homology in degree
$2n$ and zero elsewhere.
Since the sphere summand contributes nothing in positive Betti degrees,
the construction in Theorem~\ref{theorem:whitehead-betti-hodge} gives
the stated Kronecker-delta values. The functionals $D_{2m}$ detect each
coefficient of a finite rational relation, proving rational linear
independence. Any integral relation would give a rational relation,
proving the final assertion.
\end{proof}

\begin{corollary}\label{corollary:whitehead-projective-spaces}
Let $S$ be a qcqs scheme.
For every $r\ge1$,
\[
\delta([\Sigma^\infty_{\PP^1}(\PP^r_S)_+])
=\sum_{n=1}^{r}\delta([\Sigma^{2n,n}\tu_S])
\]
For any section $x:S\to\PP^2_S$, the difference of the Whitehead
classes of the pointed suspension spectra of $(\PP^2_S,x)$ and
$\PP^1_S\wedge\PP^1_S$ is $\delta([\Sigma^{2,1}\tu_S])$.
Over $\mathbb C$ these two classes are distinct, and the displayed
class of projective space has infinite order.
\end{corollary}

\begin{proof}
The projective-space filtration has quotients
$\PP^n/\PP^{n-1}\simeq S^{2n,n}$
\cite[\S3, Corollary~2.18]{MorelVoevodskyA1}, and hence gives
$[\Sigma^\infty_{\PP^1}(\PP^r_S)_+]
=\sum_{n=0}^{r}[\Sigma^{2n,n}\tu_S]$.
Apply $\delta$, noting that $\delta([\tu_S])=0$. Since
$\Sigma^\infty_{\PP^1}(\PP^2_S)_+\simeq
\tu_S\oplus\Sigma^\infty_{\PP^1}(\PP^2_S,x)$
and
$\Sigma^\infty_{\PP^1}(\PP^1\wedge\PP^1)\simeq \Sigma^{4,2}\tu_S$,
subtracting the class of
$\Sigma^\infty_{\PP^1}(\PP^1\wedge\PP^1)$ from that of
$\Sigma^\infty_{\PP^1}(\PP^2_S,x)$ leaves the class of
$\Sigma^{2,1}\tu_S$. Over $\mathbb C$, Corollary~\ref{corollary:whitehead-tate-independence} gives infinite order for the displayed sum, and its degree-two detector takes value one on $\delta([\Sigma^{2,1}\tu_S])$.
\end{proof}

\begin{example}[Whitehead classes of two projective surfaces]
\label{example:whitehead-projective-surfaces}
Let $S$ be a qcqs scheme. The section at infinity gives a decomposition
$\Sigma^\infty_{\PP^1}(\PP^1_S)_+\simeq\tu_S\oplus\Sigma^{2,1}\tu_S$.
The suspension spectrum of $(\PP^1_S\times_S\PP^1_S)_+$ is the tensor
square of this spectrum. Distributing the tensor product over the
direct sum gives
\[
[\Sigma^\infty_{\PP^1}(\PP^1_S\times_S\PP^1_S)_+]
=[\tu_S]+2[\Sigma^{2,1}\tu_S]+[\Sigma^{4,2}\tu_S]
\]
The projective-space filtration in the proof of
Corollary~\ref{corollary:whitehead-projective-spaces} gives the
corresponding formula for $\PP^2_S$ with one copy of
$[\Sigma^{2,1}\tu_S]$. Applying the additive Whitehead class map gives
\[
\delta([\Sigma^\infty_{\PP^1}(\PP^1_S\times_S\PP^1_S)_+])
-\delta([\Sigma^\infty_{\PP^1}(\PP^2_S)_+])
=\delta([\Sigma^{2,1}\tu_S])
\]
Over $\mathbb C$, the detector $D_2$ of
Theorem~\ref{theorem:whitehead-betti-hodge} takes the values $2$ and $1$
on the two rationalized classes, respectively. Their integral
Whitehead classes are therefore distinct.
\end{example}

\begin{example}[The Whitehead class of the multiplicative group]
\label{example:whitehead-multiplicative-group}
Let $S$ be a qcqs scheme. The section at $1$ splits off the tensor unit
from $\Sigma^\infty_{\PP^1}(\bG_{m,S})_+$. The complementary summand
is the suspension spectrum of $(\bG_{m,S},1)$, namely
$\Sigma^{1,1}\tu_S$, whose $S^1$-suspension is $\Sigma^{2,1}\tu_S$.
Since the Whitehead class of the unit vanishes and suspension negates
classes in $K_0$, additivity gives
\[
\delta([\Sigma^\infty_{\PP^1}(\bG_{m,S})_+])
=-\delta([\Sigma^{2,1}\tu_S])
\]
Over $\mathbb C$, Corollary~\ref{corollary:whitehead-tate-independence}
shows that this class has infinite order. For a characteristic-zero
field $k$, the homomorphism in Proposition~\ref{prop:variety-whitehead-classes}
takes $[\bG_{m,k}]=[\mathbb A^1_k]-1$ to
$\delta([\Sigma^{2,1}\tu_k])$. In that homomorphism the object assigned
to $\bG_{m,k}$ is $(f_!\tu_{\bG_{m,k}})^\vee$ for the structure map
$f:\bG_{m,k}\to\operatorname{Spec}(k)$.
\end{example}

\begin{example}[Equal Betti numbers and distinct Whitehead classes]
\label{example:whitehead-equal-betti}
Let $X$ be a smooth projective complex K3 surface and let $Y$ be the
blow-up of $\PP^2_{\mathbb C}$ at $21$ distinct points. For $X$, the
triviality of the canonical bundle and Serre duality give
$h^{2,0}(X)=1$ and $\chi(\mathcal O_X)=2$, since
$H^1(X,\mathcal O_X)=0$. Noether's formula and the equality of the
topological Euler characteristic with the top Chern number give
$e(X)=12\chi(\mathcal O_X)=24$. Hodge symmetry gives $b_1(X)=0$,
and Poincar\'e duality gives $b_3(X)=0$ and $b_4(X)=1$. Thus
$b_2(X)=22$ and $h^{1,1}(X)=20$.

A point blow-up replaces a small four-ball by a disk bundle over
the exceptional $\PP^1$ with boundary $S^3$. Mayer--Vietoris gives
one additional degree-two class and leaves the other Betti numbers
unchanged. The exceptional divisor represents the new class, since
its normal bundle has degree $-1$ on that curve. Pullback on
cohomology is injective by Poincar\'e duality and the degree-one
property of the blow-up map, and it preserves Hodge types. Hence the
new class, of type $(1,1)$, increases $h^{1,1}$ by one at each point.
The middle Hodge row for $Y$ is therefore $(0,22,0)$. Both surfaces
have Betti numbers $(1,0,22,0,1)$.

Their Euler characteristics are both $24$, so the unit corrections
in the Hodge polynomial of Theorem~\ref{theorem:whitehead-betti-hodge}
cancel. The polynomial of the difference of the rationalized Whitehead
classes, taken in the order $X$ minus $Y$, is $x^2-2xy+y^2$.
Thus every $D_j$ vanishes on the difference, whereas $D^{2,0}$ takes
the value $1$. In particular, the integral Whitehead classes are distinct.
\end{example}

\begin{remark}[The complement of the Betti retraction]\label{rem:betti-complement}
For each of the two retractions onto $A_{\mathrm{top}}(*)$ in
Proposition~\ref{prop:betti-at-point}, the kernel on $\pi_0$ contains
a free abelian subgroup of countably infinite rank. Indeed, consider
the images in $\pi_0\operatorname{Re}_{\mathrm B}\widetilde A_{\mathbb C}(*)$
of the differences
\[
\kappa([\Sigma^{2n,n}\tu_{\mathbb C}])-\kappa([\tu_{\mathbb C}]),
\qquad n\geq1,
\]
under the realized pointwise comparison. The retraction on
$\operatorname{Re}_{\mathrm B}A(*)$ is the composite of this comparison
with the retraction on $\operatorname{Re}_{\mathrm B}\widetilde A_{\mathbb C}(*)$.
It thus suffices to check vanishing after the latter retraction. It
takes the two terms to $[\Sigma^{2n}\bS]$ and $[\bS]$ in
$K_0(\Sp^\omega)$. These classes agree since suspension acts by $-1$
on $K_0$. Thus the differences lie in the kernel of the retraction
on $\pi_0$.

After extension to rational sphere coefficients, the Hodge polynomial
in the proof of Theorem~\ref{theorem:whitehead-betti-hodge} sends the
$n$-th difference to $(xy)^n-1$. The polynomial is defined on the
Betti realization of pointwise $K$-theory, so these linearly independent
values detect the differences in the realized spectrum. They also
detect the original differences in $\pi_0\operatorname{Re}_{\mathrm B}A(*)$
by precomposition with the realized comparison.

In classical Waldhausen $A$-theory, $\pi_0 A_{\mathrm{top}}(*)\cong\mathbb Z$
is detected by Euler characteristic, and $\pi_0\Wh^{\mathrm{Diff}}(*)=0$
\cite{WaldhausenConcordanceStableHomotopy}. The two motivic Betti
realizations therefore differ from $A_{\mathrm{top}}(*)$ even after
rationalization.
\end{remark}

\begin{corollary}\label{corollary:whitehead-curve-K3-independence}
Let $C$ be a smooth projective connected complex curve of genus $g>0$,
and let $X$ be a smooth projective K3 surface over $\mathbb C$.
The Whitehead classes $\delta([\Sigma^{2n,n}\tu_{\mathbb C}])$ of the
motivic spheres with $n\geq1$,
together with
\[
\delta([\Sigma^\infty_{\PP^1}C_+]),\qquad
\delta([\Sigma^\infty_{\PP^1}X_+])
\]
have images in $\pi_{0,0}\Wh(*)_{\mathbb Q}$ that are linearly
independent over $\mathbb Q$. Their integral
classes generate a free abelian subgroup of $\pi_{0,0}\Wh(*)$.
\end{corollary}

\begin{proof}
In a finite rational relation, $D^{2,0}$ detects the K3
coefficient, since it vanishes on the curve and sphere classes.
Then $D_1$ detects $2g$ times the curve coefficient, and
Corollary~\ref{corollary:whitehead-tate-independence}
forces the remaining sphere coefficients to vanish.
\end{proof}

\begin{corollary}\label{corollary:whitehead-elliptic-powers}
Let $E$ be a complex elliptic curve. The Whitehead classes
\[
\delta\bigl([\Sigma^\infty_{\PP^1}(E^r)_+]\bigr),\qquad r\geq1
\]
have images that are linearly independent over $\mathbb Q$ in the
quotient of $\pi_{0,0}\Wh(*)_{\mathbb Q}$ by the $\mathbb Q$-linear
span of $\delta([\Sigma^{2n,n}\tu_{\mathbb C}])_{\mathbb Q}$,
$n\in\mathbb Z$, the rationalized Whitehead classes of these motivic spheres.
Consequently, their integral classes generate a free abelian subgroup
of infinite rank in $\pi_{0,0}\Wh(*)$.
\end{corollary}

\begin{proof}
The K\"unneth formula and $h^{1,0}(E)=h^{0,0}(E)=1$ give
\[
D^{a,0}\bigl(\delta([\Sigma^\infty_{\PP^1}(E^r)_+])_{\mathbb Q}\bigr)
=\binom{r}{a},\qquad a\geq1
\]
These detectors vanish on the indicated sphere classes and therefore descend
to the quotient. In a nonzero finite relation there, let $r$ be
the largest index with nonzero coefficient. Applying $D^{r,0}$
gives that coefficient, since $\binom{s}{r}=0$ for $s<r$ and
$\binom{r}{r}=1$. This contradicts the relation. Integral independence
follows.
\end{proof}

\begin{proposition}\label{corollary:whitehead-elliptic-isogeny-classes}
For each $r\ge1$ the class
$\kappa([\Sigma^\infty_{\PP^1}(E^r)_+])_{\mathbb Q}$ in
$\pi_{0,0}(A(*)_{\mathbb Q})$ is independent of the complex elliptic
curve $E$. The corresponding rational Whitehead classes are equal.
\end{proposition}

\begin{proof}
Let $U$ be smooth over a qcqs scheme $S$ and $Y\to U$ smooth
proper. Its relative suspension spectrum is dualizable by
\eqref{equation:smooth-proper-duality}. Tensoring with this
object and its pullbacks, applying Lemma~\ref{lemma:parametrized-functor-pairing},
and restricting along the unit gives a map
$\Sigma^\infty_{\PP^1}U_+\to A(*)$. Its value at a section $s:S\to U$
is $\kappa([\Sigma^\infty_{\PP^1}(s^*Y)_+])$ by
Lemma~\ref{lem:dualizable-euler}. Sections representing the same map
in the motivic homotopy category therefore give equal integral object
classes, and applying $q_*$ gives equal Whitehead classes.

Apply this construction to the $r$-fold fiber product of the smooth
projective Legendre family over
$U=\PP^1_{\mathbb C}\setminus\{0,1,\infty\}$, with affine equation
$y^2=x(x-1)(x-\lambda)$. Its value at $\lambda$ is
$\kappa([\Sigma^\infty_{\PP^1}(E_\lambda^r)_+])$.

In rational motivic spectra over $\mathbb C$ we may calculate with
finite correspondences by the equivalence with rational motives used
in the proof of Proposition~\ref{prop:whitehead-chow-comparison}. The map
\[
j:U\longrightarrow\mathbb A^1,\qquad
\lambda\longmapsto 256(1-\lambda+\lambda^2)^3/
                 (\lambda^2(1-\lambda)^2)
\]
is the restriction of a degree-six map of projective lines whose
poles are exactly the three removed points \cite[III, Proposition~1.7]{SilvermanEC}.
The restriction is finite and is flat since its source and target
are smooth integral curves. Its transpose graph defines a finite
correspondence from $\mathbb A^1$ to $U$. For $c\in\mathbb C$, its
composite with the point $c$ is
\[
\sum_{j(\lambda)=c}
\operatorname{length}\bigl(\mathcal O_{U,\lambda}/(j-c)\bigr)[\lambda]
\]
Indeed, intersection with $c\times U$ on the transpose graph cuts out
the effective Cartier divisor of $j-c$. The sum of the lengths is six
by finite flatness. This includes $c=0$ and $c=1728$.
In rational motives the point $c$ is inverse to the structure map
of $\mathbb A^1$ by $\mathbb A^1$-invariance. Hence the displayed
cycle gives the same morphism for every $c$. All fibers of the Legendre
family over the points in this sum have $j$-invariant $c$ and are
isomorphic over $\mathbb C$. Composing with the rationalized family
map therefore gives six times the object class of the $r$-th power
of any elliptic curve with invariant $c$. Division by six proves
the asserted equality in $\pi_{0,0}(A(*)_{\mathbb Q})$.
Applying $q_*$ gives the equality of Whitehead classes.
\end{proof}

\subsection*{The obstruction to comparison of Hochschild classes of elliptic curves}
For $r=1$, the pointwise Dennis trace sends the object class of
$\Sigma^\infty_{\PP^1}E_+$ to its degree-zero identity class. Thus the
elliptic identity classes agree rationally in motivically localized
sectionwise Hochschild homology, and hence in its assembly telescope.
Over $\mathbb C$, Proposition~\ref{proposition:global-sections-ordinary-thh}
identifies $\pi_{0,0}\MHH(\mathcal D_{\mathbb C})$ with
$\pi_0\operatorname{THH}(\mathcal D_{\mathbb C}(\mathbb C))$, preserving identity
classes. Since $\mathcal D_{\mathbb C}(\mathbb C)=\SH(\mathbb C)^\omega$, the Chow
homomorphism \eqref{equation:motivic-hochschild-chow-trace} sends these
classes to $[\id_{M(E)}]$.
For nonisogenous $E,E'$, trace on the additive functor
$\operatorname{Hom}_{\mathrm{HS}_{\mathbb Q}}
(H^1(E;\mathbb Q),H^1(-;\mathbb Q))$ distinguishes these classes.
Cyclicity kills the commutator relations for either variance of
cohomological realization. The trace is positive on $\id_{M(E)}$ and
zero on $\id_{M(E')}$ by \cite[\S6, Theorem~6.20]{WhiteheadDeligneMilne}.
For example, the complex tori with lattices $\mathbb Z[i]$ and
$\mathbb Z[e^{2\pi i/3}]$ have distinct rational endomorphism fields.
Thus neither stage admits a comparison to rational motivic Hochschild
homology preserving all elliptic identity classes. The ordinary Dennis
trace followed by the Chow homomorphism detects the difference in
$K_0(\mathcal D_{\mathbb C}(\mathbb C))\otimes\mathbb Q$, so the map from this group
to $\pi_{0,0}(A(*)_{\mathbb Q})$ has nonzero kernel. The difference of
the motivic object classes is torsion by compactness of $\tu_{\mathbb C}$
and is therefore killed by every homomorphism to the rational Chow
Hochschild group.

\subsection*{Change of coefficients}
\begin{proposition}\label{proposition:whitehead-coefficient-naturality}
Let $S$ be a qcqs scheme, and let $\epsilon:A(*)\to\tu_S$ be the
point retraction of Theorem~\ref{theorem:Whiteheadsplitting} for the unit $\eta:\tu_S\to A(*)$. Write
$\iota:\Wh(*)\to A(*)$ for the inclusion of the Whitehead summand
under this splitting. Let $R$ be an associative motivic ring spectrum
over $S$, and let $r_R:A(*)\to K_{\add}^{\mot}(R)$ be extension of
scalars along the unit of $R$. For $Y\in\mathcal D_S(S)$, one has
\[
(r_R)_*\iota_*\delta([Y])
=\kappa_R([Y\otimes R])
-\operatorname{tr}(\id_Y)\cdot\kappa_R([R]),
\]
where the scalar action is by $\pi_{0,0}\tu_S$.
For a map $R\to R'$ of associative motivic ring spectra, the induced
map on $\pi_{0,0}$ carries $(r_R)_*\iota_*(a)$ to
$(r_{R'})_*\iota_*(a)$ for every $a\in\pi_{0,0}\Wh(*)$.
In particular, any family of classes in
$\pi_{0,0}\Wh(*)_{\mathbb Q}$ whose images are linearly independent
over $\mathbb Q$ in $\pi_{0,0}(K_{\add}^{\mot}(R')_{\mathbb Q})$
also has linearly independent images over $\mathbb Q$ in
$\pi_{0,0}(K_{\add}^{\mot}(R)_{\mathbb Q})$.
\end{proposition}

\begin{proof}
Proposition~\ref{prop:whitehead-defect-universal} gives
\[
\iota_*\delta([Y])=\kappa([Y])-\eta_*\epsilon_*\kappa([Y])
\]
Applying $(r_R)_*$ gives the asserted formula by
Proposition~\ref{prop:module-whitehead-class}, since $r_R\eta$
represents the class of the free right $R$-module on the tensor unit.
Corollary~\ref{corollary:field-whitehead-euler} identifies
$\epsilon_*\kappa([Y])$ with $\operatorname{tr}(\id_Y)$.
For $R\to R'$, associativity of relative tensor products identifies
extension of scalars along $\tu_S\to R$ followed by
extension along $R\to R'$ with extension along $\tu_S\to R'$.
Composing with $\iota$ gives the compatibility on the whole Whitehead
group. After rationalization, a relation among the images over $R$
would therefore give the same relation among their images over $R'$.
\end{proof}

\subsection*{Rational coefficients}
We first change the coefficient ring by extension of scalars and
then rationalize the resulting additive motivic $K$-theory spectra.
The unit map $\tu_S\to\tu_{S,\mathbb Q}:=\tu_S\otimes\mathbb Q$
induces extension of scalars on the module categories of Example~\ref{moduleexample} and hence a
natural morphism
\[
A(*)=K_{\add}^{\mot}(\tu_S)
\longrightarrow
K_{\add}^{\mot}(\tu_{S,\mathbb Q})
\]

By \cite[Definition~6.1 and Corollary~6.2]{DegliseFaselJinKhanRational},
for every scheme $S$ there is a canonical equivalence of commutative motivic
ring spectra, compatible with base change,
\[
\tu_{S,\mathbb Q}\simeq H_{\mathrm{MW}}\mathbb Q_S,
\qquad
H_{\mathrm{MW}}\mathbb Q_S=M\mathbb Q_S\oplus HW\mathbb Q_S
\]
Here $H_{\mathrm{MW}}\mathbb Q_S$ is the rational Milnor--Witt motivic
cohomology spectrum of D\'eglise--Fasel--Jin--Khan,
$M\mathbb Q_S$ denotes their rational motivic cohomology spectrum
$H_{\mathrm M}\mathbb Q_S$, and $HW\mathbb Q_S$ is rational Witt
motivic cohomology.  Example~\ref{example:ring-products} gives the corresponding product
decomposition
\[
\mathcal P_{\tu_{S,\mathbb Q}}\simeq
\mathcal P_{M\mathbb Q_S}\times\mathcal P_{HW\mathbb Q_S}
\]
\begin{corollary}
\label{cor:rational-coefficient-linearization}
For every qcqs base scheme $S$ there is a canonical morphism
\[
A(*)\longrightarrow
K_{\add}^{\mot}(M\mathbb Q_S)\oplus K_{\add}^{\mot}(HW\mathbb Q_S)
\]
After
rationalizing source and target,
Theorem~\ref{theorem:Whiteheadsplitting}
gives a canonical morphism
\[
\Wh(*)_{\mathbb Q}\oplus\tu_{S,\mathbb Q}
\simeq A(*)_{\mathbb Q}
\longrightarrow
K_{\add}^{\mot}(M\mathbb Q_S)_{\mathbb Q}
\oplus
K_{\add}^{\mot}(HW\mathbb Q_S)_{\mathbb Q}
\]
\end{corollary}

\begin{proof}
Extension of scalars along the rationalization of the unit gives
$A(*)\to K_{\add}^{\mot}(\tu_{S,\mathbb Q})$, as in
Proposition~\ref{prop:module-whitehead-class}.
The product equivalence of Example~\ref{example:ring-products}
identifies the target with the direct sum in the first display
via the two factor projections. Rationalizing this map and applying
Theorem~\ref{theorem:Whiteheadsplitting} gives the second morphism.
\end{proof}

\begin{proposition}\label{proposition:rational-coefficient-tate-elliptic}
Let $E$ be a complex elliptic curve. The motivic spheres
$\Sigma^{2n,n}\tu_{\mathbb C}$, $n\in\mathbb Z$, and the suspension
spectra of smooth projective varieties give objects of
$\mathcal P_{\tu_{\mathbb C,\mathbb Q}}(\mathbb C)$
by extension from dualizable spectra.
Put
\[
t_n=\kappa_{\tu_{\mathbb C,\mathbb Q}}([\mathbb Q(n)[2n]])\quad(n\in\mathbb Z),
\qquad
e_r=\kappa_{\tu_{\mathbb C,\mathbb Q}}([M(E^r)])\quad(r\ge1)
\]
where $M(E^r)$ is the rational motive of $E^r$.
The images of the classes $t_n$, $n\in\mathbb Z$, and $e_r$, $r\ge1$,
in $\pi_{0,0}(K_{\add}^{\mot}(\tu_{\mathbb C,\mathbb Q})_{\mathbb Q})$
are jointly linearly independent over $\mathbb Q$.
Consequently, the original classes generate a free abelian subgroup of
$\pi_{0,0}K_{\add}^{\mot}(\tu_{\mathbb C,\mathbb Q})$.
\end{proposition}

\begin{proof}
Use the coefficient functionals on the rational-sphere coefficient
category constructed in the proof of Theorem~\ref{theorem:whitehead-betti-hodge},
before precomposition with the Whitehead inclusion or extension of
scalars. Write $D_{2m,\tu_{\mathbb C,\mathbb Q}}$ for the sum in
total degree $2m$ and $D^{a,0}_{\tu_{\mathbb C,\mathbb Q}}$ for the
coefficient of $x^a$. The values of the Betti and Hodge functionals are
\[
D_{2m,\tu_{\mathbb C,\mathbb Q}}(t_n)=\delta_{mn}\quad(m,n\in\mathbb Z),
\qquad
D_{\tu_{\mathbb C,\mathbb Q}}^{a,0}(t_n)=0,\quad D_{\tu_{\mathbb C,\mathbb Q}}^{a,0}(e_r)=\binom ra\quad(a>0)
\]
Here Betti realization sends $\mathbb Q(n)[2n]$ to $\mathbb Q[2n]$
for every integer $n$, and the Hodge values follow from the K\"unneth
formula as in Corollary~\ref{corollary:whitehead-elliptic-powers}.
Since the targets are $\mathbb Q$-vector spaces and
$\tu_{\mathbb C}$ is compact, these functionals extend uniquely to
$\pi_{0,0}(K_{\add}^{\mot}(\tu_{\mathbb C,\mathbb Q})_{\mathbb Q})$.
Consider a finite rational relation
\[
\sum_{n\in\mathbb Z}a_n(t_n)_{\mathbb Q}
+\sum_{r\ge1}b_r(e_r)_{\mathbb Q}=0
\]
where all coefficients are rational and only finitely many are nonzero.
If some $b_r$ is nonzero, take the largest such $r$.
Applying $D^{r,0}_{\tu_{\mathbb C,\mathbb Q}}$ kills every sphere term.
The terms indexed by $s<r$ vanish because $\binom{s}{r}=0$, and
those indexed by $s>r$ have zero coefficients by the choice of $r$.
The resulting equality is therefore $b_r=0$, contradicting $b_r\ne0$.
Thus every $b_r$ vanishes.
Applying $D_{2m,\tu_{\mathbb C,\mathbb Q}}$ to the remaining relation
gives $a_m=0$ for every integer $m$.
This proves rational linear independence and hence the asserted
integral independence.
\end{proof}

The obstruction following Proposition~\ref{corollary:whitehead-elliptic-isogeny-classes}
also rules out a Chow-valued comparison with the same identity-class
property for rational sphere coefficients: precomposition with extension
of scalars would give such a comparison on $\pi_{0,0}A(*)$ by
Proposition~\ref{prop:module-whitehead-class}.

\begin{corollary}\label{corollary:rational-coefficient-whitehead-persistence}
Let $E$ be a complex elliptic curve, and let
$\ell:A(*)\to K_{\add}^{\mot}(\tu_{\mathbb C,\mathbb Q})$
be extension of scalars. The images under $\ell_*\iota_*$ of the
Whitehead classes of the motivic spheres $\Sigma^{2n,n}\tu_{\mathbb C}$
for $n\ge1$ and of the powers $E^r$ for $r\ge1$ are jointly linearly
independent after rationalization.
\end{corollary}

\begin{proof}
Betti realization preserves traces and induces the rank isomorphism
$\mathrm{GW}(\mathbb C)\cong\mathbb Z$ on endomorphisms of the sphere
units by Remark~\ref{rem:degree-zero-whitehead-problem}, since it takes
the unit to the unit. It sends $\Sigma^{2n,n}\tu_{\mathbb C}$ to
$S^{2n}$, so each of these motivic spheres has Euler characteristic $1$.
Since $\chi(\Sigma^\infty_{\PP^1}E_+)=1-2+1=0$, multiplicativity gives
$\chi(\Sigma^\infty_{\PP^1}(E^r)_+)=0$ for $r\ge1$.
In the notation of Proposition~\ref{proposition:rational-coefficient-tate-elliptic},
the formula of Proposition~\ref{proposition:whitehead-coefficient-naturality}
identifies the two families with $t_n-t_0$ for $n\geq1$ and $e_r$ for
$r\geq1$, respectively. The joint independence of the $t_n$ (including
$t_0$) and the $e_r$ gives the result.
\end{proof}

\begin{corollary}\label{corollary:whitehead-MGL-persistence}
Over $\mathbb C$, consider the rationalization of the composite
\[
\Wh(*)\xrightarrow{\iota}A(*)\xrightarrow{r_{MGL}}
K_{\add}^{\mot}(MGL)
\]
The images of the Whitehead classes of the motivic spheres
$\Sigma^{2n,n}\tu_{\mathbb C}$, $n\geq1$, are linearly independent
over $\mathbb Q$ in
\[
\pi_{0,0}(K_{\add}^{\mot}(MGL)_{\mathbb Q})
\]
In the quotient of this vector space by the $\mathbb Q$-linear span
of the images of the sphere classes with $n\in\mathbb Z$, the images of
the positive powers of a fixed elliptic curve are linearly independent over
$\mathbb Q$. For each fixed power the image is independent of the
elliptic curve.
\end{corollary}

\begin{proof}
The orientation gives a unital map $MGL\to M\mathbb Q$.
In the rational sphere decomposition preceding
Corollary~\ref{cor:rational-coefficient-linearization}, the minus projector
corresponds to the Witt factor of $\mathrm{GW}(\mathbb C)_{\mathbb Q}$.
Since $W(\mathbb C)_{\mathbb Q}=0$, this projector is zero and
$M\mathbb Q\simeq\tu_{\mathbb C,\mathbb Q}$. By
Proposition~\ref{proposition:whitehead-coefficient-naturality},
extension of scalars along $MGL\to M\mathbb Q$ preserves the spans of
the indicated sphere classes and hence induces a map on the quotients.
A relation among elliptic classes in the $MGL$ quotient therefore
maps to a relation with the same coefficients in the $M\mathbb Q$
quotient. For the sphere classes with $n\geq1$, apply extension of
scalars before taking the quotients. The sphere classes have images
$t_n-t_0$, and the Whitehead classes of the positive powers of $E$
have images $e_r$, since $\chi(E^r)=0$ for $r\geq 1$.
The joint independence in
Proposition~\ref{proposition:rational-coefficient-tate-elliptic},
which includes $t_n$ for every $n\in\mathbb Z$, gives independence of
the images $t_n-t_0$ for $n\geq1$ and independence of the $e_r$
modulo the span of the images $t_n-t_0$ for all $n\in\mathbb Z$.

Independence of the choice of elliptic curve follows by applying the
rationalized coefficient map to the equality in
Proposition~\ref{corollary:whitehead-elliptic-isogeny-classes}.
\end{proof}

\begin{proposition}\label{proposition:whitehead-isogeny-rational-coefficients}
Let $E,E'$ be isogenous complex elliptic curves, and let $R$ be an
associative algebra in $\SH(\mathbb C)_{\mathbb Q}$. Then
\[
(r_R)_*\iota_*\delta([\Sigma^\infty_{\PP^1}E_+])
=(r_R)_*\iota_*\delta([\Sigma^\infty_{\PP^1}E'_+])
\]
This applies in particular to $M\mathbb Q$, $MGL_{\mathbb Q}$,
and $KGL_{\mathbb Q}$.
\end{proposition}

\begin{proof}
Proposition~\ref{corollary:whitehead-elliptic-isogeny-classes} identifies
the object classes after rationalization. For isogenous curves we obtain
an equivalence of the extended right $R$-modules themselves, hence
equality already in $K_0(\mathcal P_R(\mathbb C))$.
For an isogeny $f:E\to E'$, composing its graph with the transpose
graph gives $\deg(f)$ times the diagonal of $E'$. The reverse composite
is the cycle of $E\times_{E'}E$, the disjoint union of the graphs of
translations by the points of $\ker(f)$, each with multiplicity one
since $f$ is finite \'etale. For $a\in\ker(f)$, the difference between
the graph of translation by $a$ and the diagonal is pulled back from
the divisor $[a]-[0]$ along the difference map $(x,y)\mapsto y-x$.
This divisor class is torsion in $\operatorname{Pic}^0(E)$ since $a$
is torsion. Thus the reverse composite is $\deg(f)$ times the diagonal
in rational Chow correspondences. The transpose graph divided by
$\deg(f)$ therefore induces the inverse of $f_*:M(E)\to M(E')$.

Under the rational motivic comparison used in the proof of
Proposition~\ref{prop:whitehead-chow-comparison}, this gives an equivalence
\[
\bigl(\Sigma^\infty_{\PP^1}E_+\bigr)_{\mathbb Q}
\simeq
\bigl(\Sigma^\infty_{\PP^1}E'_+\bigr)_{\mathbb Q}
\quad\text{in }\SH(\mathbb C)_{\mathbb Q}
\]
Extension of scalars gives an equivalence in $\mathcal P_R(\mathbb C)$
\[
\Sigma^\infty_{\PP^1}E_+\otimes R
\simeq\Sigma^\infty_{\PP^1}E'_+\otimes R
\]
Both modules are free on dualizable spectra. The equivalence identifies their classes in $K_0(\mathcal P_R(\mathbb C))$. The Euler
characteristics $\chi(\Sigma^\infty_{\PP^1}E_+)$ and $\chi(\Sigma^\infty_{\PP^1}E'_+)$ both vanish.
Proposition~\ref{proposition:whitehead-coefficient-naturality}
gives the asserted equality.
\end{proof}

\begin{proposition}\label{proposition:whitehead-periodic-Tate-vanishing}
Let $R$ be an associative motivic ring spectrum over a qcqs scheme $S$
such that $\PP^1\otimes R\simeq R$ as right $R$-modules. For $n\in\mathbb Z$,
\[
(r_R)_*\iota_*\delta([(\PP^1)^{\otimes n}])
=\bigl(1-\chi((\PP^1)^{\otimes n})\bigr)\,\kappa_R([R])
\]
where $\pi_{0,0}\tu_S$ acts by precomposition. The class vanishes
for even $n$. For odd $n$ it equals
$(1-\chi(\PP^1))\,\kappa_R([R])$. Over $\mathbb C$ these
classes vanish, in particular for $R=KGL$.
\end{proposition}

\begin{proof}
Invertibility of $\PP^1$ and iteration of the given equivalence identify
$(\PP^1)^{\otimes n}\otimes R$ with $R$ as a right module for every integer $n$.
Proposition~\ref{proposition:whitehead-coefficient-naturality} therefore
gives the displayed formula, since $(r_R)_*\eta_*(1)=\kappa_R([R])$.
As in the calculation following
Lemma~\ref{lemma:unit-trace-retraction}, duality and multiplicativity
give $\chi(\PP^1)^2=1$ and
$\chi((\PP^1)^{\otimes n})=\chi(\PP^1)^n$, proving both parity assertions.
Over $\mathbb C$, Betti realization induces the rank isomorphism on
sphere scalars and preserves traces. The realization of
$(\PP^1)^{\otimes n}$ is $S^{2n}$, whose Euler characteristic is one.
For $KGL$, Bott periodicity is induced by multiplication by its
invertible Bott class
\cite[Theorem~6.8]{VoevodskyICM}
\cite[Remark~13.2.2]{WhiteheadCD}. This multiplication gives the
equivalence $\PP^1\otimes KGL\simeq KGL$ of right $KGL$-modules.
\end{proof}

\end{document}